\documentclass{amsart}

  \usepackage{amsthm} 
  \usepackage{amsmath} 
  \usepackage{amssymb} 
  \usepackage{mathtools} 

 \usepackage{graphicx}
 \usepackage{float}
  \usepackage{xspace}
  \usepackage[all]{xy}
  \usepackage{pinlabel}
  \usepackage{enumerate}
\usepackage[protrusion=true,expansion=false]{microtype}
    \usepackage{xfrac}
  \usepackage{xcolor}

  \usepackage[margin=1.3in]{geometry}
  \usepackage{tikz}
  \usetikzlibrary{patterns.meta}
  \usetikzlibrary{calc,through,backgrounds, arrows}
  \usetikzlibrary{decorations.pathmorphing, decorations.pathreplacing,positioning,fit}

\usepackage[normalem]{ulem}

  \usepackage[hidelinks]{hyperref}

  \newcommand{\calB}{\mathcal{B}}
  \newcommand{\calC}{\mathcal{C}}

  \newcommand{\calF}{\mathcal{F}}
  
  \newcommand{\calH}{\mathcal{H}}
  \newcommand{\calI}{\mathcal{I}}

  \newcommand{\calM}{\mathcal{M}}
  \newcommand{\calN}{\mathcal{N}}
  
  \newcommand{\calP}{\mathcal{P}}
  \newcommand{\calQ}{\mathcal{Q}}
  \newcommand{\calR}{\mathcal{R}}
  \newcommand{\calS}{\mathcal{S}}

  \newcommand{\CC}{\mathbb{C}}
  
  \newcommand{\EE}{\mathbb{E}}

  \newcommand{\NN}{\mathbb{N}}
  
  \newcommand{\PP}{\mathbb{P}}
  
  \newcommand{\RR}{\mathbb{R}}
  \renewcommand{\SS}{\mathbb{S}}

  \newcommand{\ZZ}{\mathbb{Z}}

  \newtheorem{theorem}{Theorem}[section]
     \newtheorem*{NNTheorem}{Theorem}
     \newtheorem*{NNcorollary}{Corollary}
     \newtheorem*{NNlemma}{Lemma}
     \newtheorem*{NNproposition}{Proposition}
  \newtheorem{proposition}[theorem]{Proposition}
  \newtheorem{corollary}[theorem]{Corollary}
  \newtheorem{lemma}[theorem]{Lemma}

  \newtheorem{introthm}{Theorem}
  \newtheorem{introcor}[introthm]{Corollary}

  \theoremstyle{definition}
  \newtheorem{definition}[theorem]{Definition}

  \newtheorem*{claim*}{Claim}
  
  \newtheorem{example}[theorem]{Example}
  
  \newtheorem*{question*}{Question}
  \newtheorem*{answer*}{Answer}
  \newtheorem*{application*}{Application}

  \theoremstyle{remark}
  \newtheorem{remark}[theorem]{Remark}
  \newtheorem*{remark*}{Remark}

\numberwithin{equation}{section}

  \newcommand{\secref}[1]{Section~\ref{#1}}
  \newcommand{\thmref}[1]{Theorem~\ref{#1}}
  \newcommand{\corref}[1]{Corollary~\ref{#1}}
  \newcommand{\lemref}[1]{Lemma~\ref{#1}}
  \newcommand{\propref}[1]{Proposition~\ref{#1}}

  \newcommand{\exaref}[1]{Example~\ref{#1}}

  \newcommand{\figref}[1]{Figure~\ref{#1}}
  \newcommand{\defref}[1]{Definition~\ref{#1}}

  \newcommand{\eqnref}[1]{Equation~\eqref{#1}}

  \DeclareMathOperator{\Vol}{Vol}
  \DeclareMathOperator{\Area}{Area}
  \DeclareMathOperator{\hol}{hol}
  \DeclareMathOperator{\sgn}{sgn}

\newcounter{kcomments}

  \newcommand{\param}{{\mathchoice{\mkern1mu\mbox{\raise2.2pt\hbox{$
  \centerdot$}}
  \mkern1mu}{\mkern1mu\mbox{\raise2.2pt\hbox{$\centerdot$}}\mkern1mu}{
  \mkern1.5mu\centerdot\mkern1.5mu}{\mkern1.5mu\centerdot\mkern1.5mu}}}

  \renewcommand{\setminus}{{\smallsetminus}}

  \newcommand{\from}{\colon\thinspace}

  \newcommand{\cC}{\calC}
  \newcommand{\cQ}{\calQ}
  \newcommand{\SC}{\calS\hspace*{-0.5pt}\calC}
  \newcommand{\Bad}{\mathsf{Bad}}
  \newcommand{\Gen}{\mathsf{Gen}}
  
  \newcommand{\Nzero}{\NN_0}
  \newcommand{\fall}[2]{(#1)_{#2}}
  
  \newcommand{\cH}{\calH}

  \newcommand{\CP}{{\mathbb C}\!\operatorname{P}^1}

  \DeclareMathOperator{\diam}{diam}
  \DeclareMathOperator{\height}{height}
  \DeclareMathOperator{\circum}{circ}
  \DeclareMathOperator{\sys}{sys}

\begin{document}

  \title[Geometry of random flat spheres]
  {Geometry of random flat spheres in the minimal stratum}

  \author{Kasra Rafi}
  \address{Department of Mathematics, University of Toronto, Toronto, ON, Canada}
  \email{rafi@math.toronto.edu}

 \author{Anton Zorich}
  \address{Institute of Mathematics of Jussieu, Universit\'e Paris Cité, Paris, France}
  \email{anton.zorich@imj-prg.fr}

  \date{December 19, 2026}

\begin{abstract}
We give a portrait of a Masur--Veech-random flat sphere of area $1/2$ in the minimal stratum of quadratic differentials $\cQ(n-4,-1^n)$, as the odd number $n$ of simple poles tends to infinity. We examine the geometry of such spheres from several complementary points of view and
show that a typical sphere consists of a small core with long, thin cylindrical spikes. The heights of these cylinders form a Poisson point process in the limit. The two tallest cylinders determine the limiting distribution of the diameter. Their expected heights tend to \(1/2\) and \(1/4\), respectively, and the expected diameter tends to \(3/4\). In contrast, the expected Cheeger constant tends to zero.

We establish Poisson statistics for short saddle connections, both between poles and from the zero to itself, and compute the asymptotic expected lengths of the shortest ones. We also determine the limiting distribution of the number of poles separated off by the shortest zero-to-zero saddle connection. For instance, the limiting probability that it separates off exactly two poles, and hence bounds a cylinder, is approximately \(23.47\%\).

We complete the paper with examples of flat spheres exhibiting unusual
geometric behavior. Some have diameter of order $1/\sqrt n$, while
others contain an embedded Euclidean disk occupying almost their
entire area. We also give examples showing that the pole-to-pole
systole and the Cheeger constant can each stay bounded away from zero
as $n$ tends to infinity.
\end{abstract}

  \maketitle
  \setcounter{tocdepth}{1}
  \tableofcontents

\section{Introduction}
\label{Sec:Introduction}

One can study random surfaces through different approaches: through generalizations of Brownian motion, through random covers or random triangulations. One of the recent approaches is to use natural measures on moduli spaces to ask what a typical surface looks like.  In the setting of hyperbolic surfaces, Mirzakhani's recursions for Weil--Petersson volumes made this approach remarkably effective. Mirzakhani used volume calculations as a tool for studying the geometry of random hyperbolic surfaces, especially as the genus tends to infinity \cite{mirzakhani:SV,mirzakhani:GV}.  The work that grew from this point of view now gives detailed information about both the length and Laplace spectra of a random hyperbolic surface, including Poisson statistics for short closed geodesics obtained in~\cite{Mirzakhani:Petri} and an asymptotically optimal spectral gap approaching $\frac{1}{4}$, recently proved in~\cite{Anantharaman:Monk:Friedman:Ramanujan:1, Anantharaman:Monk:Friedman:Ramanujan:2, Hide:Macera:Thomas:SpectralGap} (see subsection ``Context and previous work'' for more
details and for further references).

In general, we should not expect a single statistic to describe a random
surface.  Thus, it is natural to examine random geometry from several
complementary points of view.  Local length spectra can be regarded as point
processes, which record not only the number of short curves but also their
distribution and correlations.  Global geometric functions such as the
systole, diameter, and Cheeger constant capture different aspects of the
metric.  As these pieces of information accumulate, they begin to form a
coherent picture of what a typical surface looks like.

For flat surfaces, this program has an additional feature: the moduli space is divided into many strata, indexed by the orders of the zeros and poles, and different strata can have very different large-complexity geometry. We focus on the minimal stratum $\cQ(n-4,-1^n)$ of flat spheres, whose surfaces have one zero of degree $n-4$ and $n$ simple poles. The closed Masur--Veech volume formula in genus zero conjectured by Kontsevich and proved by Athreya--Eskin--Zorich~\cite{Athreya:Eskin:Zorich} makes the study of these geometric statistics and their relations particularly accessible.

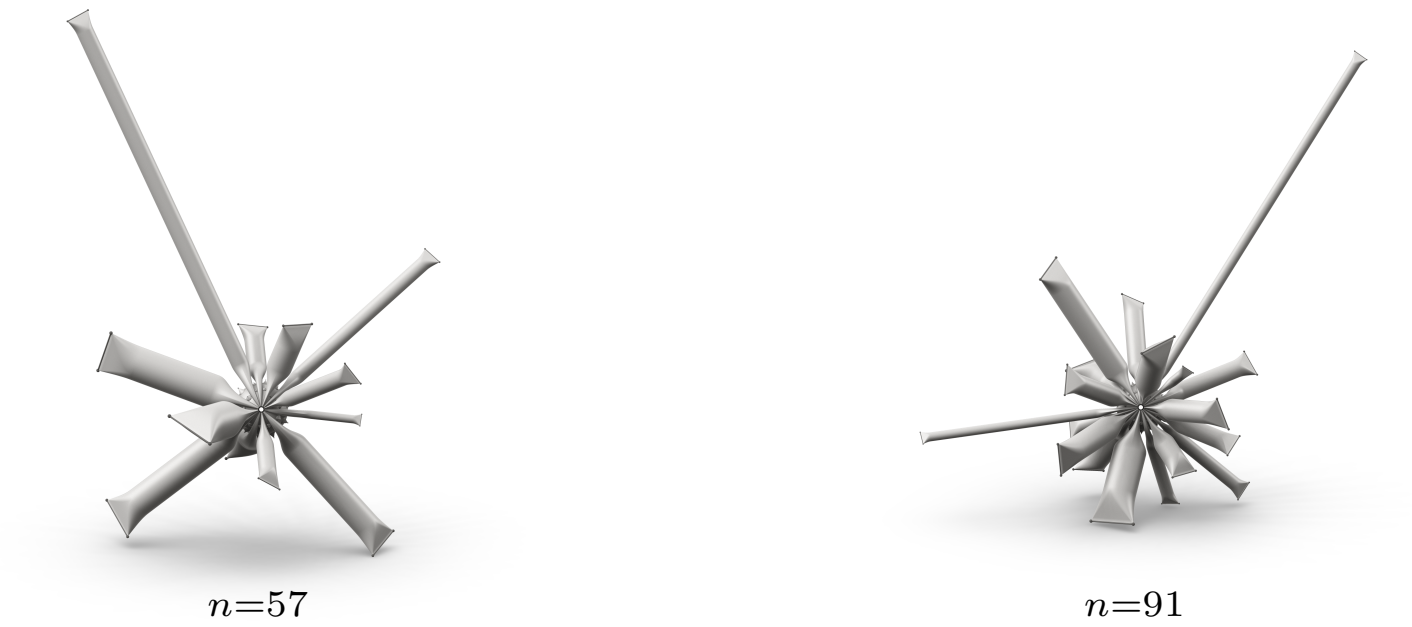
\begin{figure}[htb]
\centering
\includegraphics[scale=0.4]{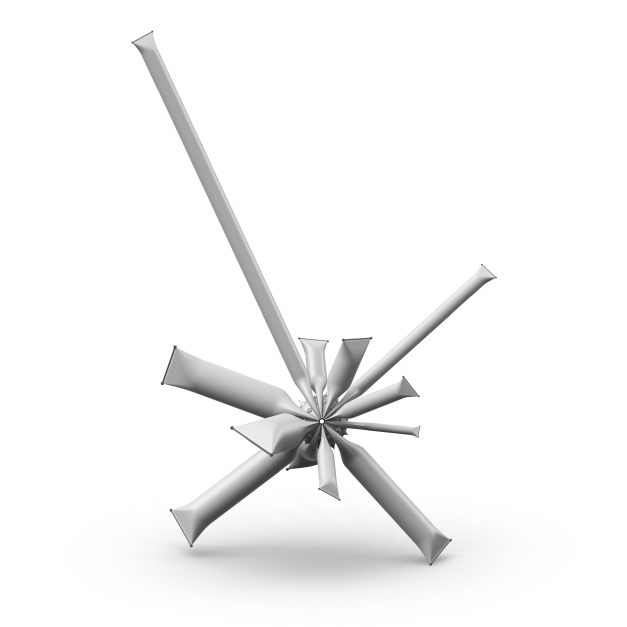}
\hspace*{40pt}
\includegraphics[scale=0.4]{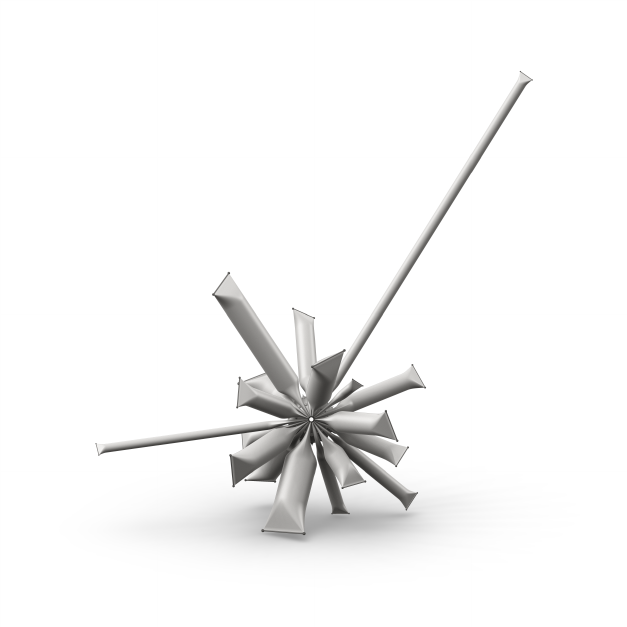}
\begin{picture}(0,0)(350,-76)
\put(110,-75){$\scriptstyle n=57$}
\put(275,-75){$\scriptstyle n=91$}
\end{picture}
\caption{Schematic illustration of the ear-and-core geometry as the number
of poles grows.}
\label{fig:urchins}
\end{figure}

\subsection*{Qualitative portrait of a random sphere in the minimal stratum} What does a random flat sphere with a large number of poles look like? It resembles a sea urchin (see Figure~\ref{fig:urchins}). The spines of our sea urchin are thin flat cylinders, which we call \textit{ears}. Each ear is folded shut at the top, with a simple pole (conical singularity with cone angle $\pi$) at each end of the fold. The bottoms of all the ears pass through the same point, the unique zero of the quadratic differential.

As the number of poles grows, the core of our sea urchin shrinks in
diameter and the ears get thinner and thinner. How many ears stick
out beyond a given height? For any fixed positive height this number
has a Poisson distribution in the limit.

Now put a point at the top of each of the two longest ears. To get
from one point to the other we have to go down one ear and up the
other. The distance between these two points is very nearly the
diameter of the sphere. When we fix the area of the sphere at $1/2$,
the average heights of the two longest ears tend to $1/2$ and $1/4$.
This is where the $3/4$ in the abstract comes from.

We can also cut a typical sphere into two pieces of comparable area
along a very short simple closed curve. This is how we show that the
expected Cheeger constant tends to zero.

\subsection*{The model}

For each integer $n>4$, let
\[
\cQ_n
:=
\left\{(X,q)\in \cQ(n-4,-1^n):\Area(X,q)=\frac12\right\}.
\]
Let $\mu_n$ be the Masur--Veech measure on $\cQ_n$, and
let $E$ be a measurable subset of $\cQ_n$.
Set
\[
V_n:=\mu_n(\cQ_n)=\Vol\cQ(n-4,-1^n),
\qquad
\PP_n(E):=\frac{\mu_n(E)}{V_n}\,.
\]
A random quadratic differential is a random point $(X_n,q_n)\in\cQ_n$
with law $\PP_n$.  We write $\EE_n$ for expectation with respect to this law.
All conical singularities are labeled.
The induced flat metric has one cone point of angle $(n-2)\pi$ and $n$ cone
points of angle $\pi$.
Unless otherwise specified, we assume that $n$ is odd.

Any saddle connection $\gamma$ joining a pair of poles ( i.e. any geodesic segment joining a pair of conical singularities of angle $\pi$ and having no singularities in its interior) on a flat sphere $(X,q)$ in a minimal stratum uniquely defines the associated maximal flat cylinder filled with parallel regular closed geodesics of length $2|\gamma|$. We call its closure in $X$, including $\gamma$ and its two poles, an \textit{ear}, or a \textit{pocket} as in~\cite{Athreya:Eskin:Zorich}.

For $(X,q)\in\cQ_n$, let $\SC_{\mathrm{pp}}(q)$ be the set of unoriented saddle connections joining pairs of simple poles.  Each saddle connection is counted once.  For $\gamma\in\SC_{\mathrm{pp}}(q)$, let $C_\gamma$ be the associated maximal ear.  Define
\[
\ell_q(C_\gamma):=\circum_q(C_\gamma)=2|\gamma|_q,
\qquad
h_q(C_\gamma):=\height_q(C_\gamma)=\frac{\Area_q(C_\gamma)}{\ell_q(C_\gamma)}.
\]

Recall that a quadratic differential defines both a flat metric and a
distinguished vertical direction. Thus, every saddle connection determines
a vector in the Euclidean plane, defined up to sign. This vector is called
its \textit{holonomy vector}. Put
\[
\RR^2_\pm:=\RR^2/\{\pm1\}.
\]
Let $m_2$ be Lebesgue measure on $\RR^2$. We denote by $m_\pm$ the
quotient Lebesgue measure on $\RR^2_\pm$, normalized so that
\[
m_\pm\{\mathbf v\in\RR^2_\pm:a<\|\mathbf v\|\le b\}
=
\frac{\pi}{2}(b^2-a^2).
\]

The holonomy of $\gamma$ is naturally defined up to sign, so we regard it as an element
\[
\hol_q(\gamma)\in\RR^2_\pm.
\]
For $\gamma\in\SC_{\mathrm{pp}}(q_n)$, define the normalized holonomy and
normalized area by
\[
\mathbf v_n(\gamma):=2\sqrt2\,n\,\hol_{q_n}(\gamma)\in\RR^2_\pm,
\qquad
U_n(\gamma):=2n\,\Area_{q_n}(C_\gamma).
\]
These scales are chosen so that the expected number of points in a bounded
window remains of order one and the limiting intensities take the simple forms
below.  We also define the \emph{normalized ear circumference} by
\[
L_n(\gamma):=\|\mathbf v_n(\gamma)\|
=2\sqrt2\,n|\gamma|_{q_n}
=\sqrt2\,n\ell_{q_n}(C_\gamma).
\]
The unscaled circumference $\ell_{q_n}(C_\gamma)$ is the length of a
primitive regular closed geodesic in $C_\gamma$, where ``regular'' means
that the geodesic avoids all singularities.
With these normalizations,
\[
h_{q_n}(C_\gamma)=\frac{U_n(\gamma)}{\sqrt2\,L_n(\gamma)}.
\]

The table below lists the point processes and the intensity measures
of their Poisson limits; the precise convergence statements follow below.
Every sum is taken over $\gamma\in\SC_{\mathrm{pp}}(q_n)$.
In the two area-filtered rows
we assume that $A\ge0$. We use the symbol $\delta$ to denote the Dirac mass.
In the intensity column, $x$ denotes normalized circumference and $h$
denotes height.

\begin{center}
\begingroup
\small
\renewcommand{\arraystretch}{1.9}
\begin{tabular}{@{}l@{\hspace{1em}}l@{\hspace{1em}}c@{\hspace{1em}}l@{}}
\textbf{Name} & \textbf{Defining equation} & \textbf{State space}
& \textbf{Limiting intensity} \\
\hline
\shortstack[l]{Holonomy\strut\\and area}
& $\displaystyle \eta_n^{\mathrm{hol},U}
   :=\sum_\gamma
   \delta_{(\mathbf v_n(\gamma),U_n(\gamma))}$
& $\RR^2_\pm\times\RR_{\ge0}$
& $\displaystyle \frac{e^{-u}}{2\pi^2}\,dm_\pm(\mathbf v)\,du$ \\
Holonomy
& $\displaystyle \eta_n^{\mathrm{hol}}
   :=\sum_\gamma\delta_{\mathbf v_n(\gamma)}$
& $\RR^2_\pm$
& $\displaystyle \frac{1}{2\pi^2}\,dm_\pm(\mathbf v)$ \\
\shortstack[l]{Ear\strut\\circumference}
& $\displaystyle \eta_n^{\mathrm{sc}}
   :=\sum_\gamma\delta_{L_n(\gamma)}$
& $(0,\infty)$
& $\displaystyle \frac{x}{2\pi}\,dx$ \\
\shortstack[l]{Area-filtered\strut\\holonomy}
& $\displaystyle \eta_{n,A}^{\mathrm{hol}}
   :=\sum_{U_n(\gamma)\ge A}
   \delta_{\mathbf v_n(\gamma)}$
& $\RR^2_\pm$
& $\displaystyle \frac{e^{-A}}{2\pi^2}\,dm_\pm(\mathbf v)$ \\
\shortstack[l]{Area-filtered\strut\\ear circumference}
& $\displaystyle \eta_{n,A}^{\mathrm{ear}}
   :=\sum_{U_n(\gamma)\ge A}
   \delta_{L_n(\gamma)}$
& $(0,\infty)$
& $\displaystyle e^{-A}\frac{x}{2\pi}\,dx$ \\
Height
& $\displaystyle \eta_n^{\mathrm{ht}}
   :=\sum_\gamma\delta_{h_{q_n}(C_\gamma)}$
& $(0,\infty)$
& $\displaystyle \frac{1}{2\pi h^3}\,dh$ \\
\hline
\end{tabular}
\endgroup
\end{center}
\bigskip

For each fixed surface and every $h>0$, only finitely many ears have
height at least $h$. Indeed, their circumferences are at most the area of
the surface divided by $h$, and there are only finitely many saddle connections
of bounded length.
Write the heights in decreasing order as
\[
H_{1,n}\ge H_{2,n}\ge H_{3,n}\ge\cdots,
\]
with missing terms set equal to $0$.

\subsection*{Poisson statistics}

Our primary result describes simultaneously the holonomy of a short
pole-to-pole saddle connection and the area of its ear.  The product form of
the limiting intensity is the source of the local geometric consequences that
follow. The abbreviation ``PPP'' denotes
``Poisson point process''.

The \textit{vague topology} on the space of locally finite measures on a
locally compact Hausdorff space $S$ is the weakest topology for which
$\mu\mapsto\int f\,d\mu$ is continuous for every $f\in C_c(S)$.
We use $\Longrightarrow$ for convergence in distribution of random measures
with this topology; the state spaces are listed in the table above.

\begin{introthm}[Holonomy-area Poisson limit]
\label{Thm:Intro-Holonomy-Area-Poisson}
As $n\to\infty$ through odd integers,
\[
\eta_n^{\mathrm{hol},U}
\Longrightarrow
\operatorname{PPP}(\Lambda_{\mathrm{hol},U})
\]
in the vague topology on
the space of locally finite measures on
$\RR^2_\pm\times\RR_{\ge0}$, where
\[
d\Lambda_{\mathrm{hol},U}(\mathbf v,u)
=
\frac{1}{2\pi^2}\,dm_\pm(\mathbf v)\,e^{-u}\,du.
\]
\end{introthm}

The product structure of the limiting intensity has a simple geometric
interpretation. In the limit, the holonomy vectors form a homogeneous
Poisson point process. The normalized areas of the corresponding ears
are independent of each other and of the holonomy vectors. Each of them
has an exponential distribution of mean one. Forgetting the areas or
retaining only the lengths of the holonomy vectors gives the following
consequences.

\begin{introcor}[Holonomy and scalar length spectra]
\label{Cor:Intro-Holonomy-Scalar}
As $n\to\infty$ through odd integers,
\[
\eta_n^{\mathrm{hol}}
\Longrightarrow
\operatorname{PPP}(\Lambda_{\mathrm{hol}}),
\qquad\text{where}\quad
d\Lambda_{\mathrm{hol}}(\mathbf v)=\frac{1}{2\pi^2}\,dm_\pm(\mathbf v)\,.
\]
The normalized ear-circumference process
$\eta_n^{\mathrm{sc}}$
is the norm pushforward of the process $\eta_n^{\mathrm{hol}}$;
equivalently, it records pole-to-pole lengths multiplied by $2\sqrt2\,n$.
We have
\[
\eta_n^{\mathrm{sc}}
\Longrightarrow
\operatorname{PPP}(\Lambda_{\mathrm{sc}}),
\qquad\text{where}\quad
d\Lambda_{\mathrm{sc}}(x)=\frac{x}{2\pi}\,dx\,.
\]
In particular, for $0\le a<b$,
\[
\Lambda_{\mathrm{sc}}((a,b])
=
\frac{b^2-a^2}{4\pi}\,.
\]
\end{introcor}

\begin{introcor}[Poisson limit with an area constraint]
\label{Cor:Intro-Poisson-Area}
For every fixed $A\ge0$,
\[
\eta_{n,A}^{\mathrm{hol}}
\Longrightarrow
\operatorname{PPP}(e^{-A}\Lambda_{\mathrm{hol}}),
\]
and
\[
\eta_{n,A}^{\mathrm{ear}}
\Longrightarrow
\operatorname{PPP}(\Lambda_A),
\qquad\text{where}\quad
d\Lambda_A(x)=e^{-A}\frac{x}{2\pi}\,dx.
\]
Equivalently,
\[
\Lambda_A((a,b])
=e^{-A}\cdot\Lambda_{\mathrm{sc}}((a,b])
=e^{-A}\cdot\frac{(b^2-a^2)}{4\pi}\,.
\]
The process $\eta_{n,A}^{\mathrm{ear}}$ records the normalized lengths of
primitive regular closed geodesics in ears satisfying $U_n\ge A$,
with each cylinder counted once.
\end{introcor}

We prove \thmref{Thm:Intro-Holonomy-Area-Poisson} and
Corollaries~\ref{Cor:Intro-Holonomy-Scalar} and~\ref{Cor:Intro-Poisson-Area}
together in \corref{Cor:Poisson-Limits}.

Knowing the circumference and the area of an ear, we know its height.
What is particularly convenient is that both the circumference and the
area are rescaled by factors proportional to $n$, so that their ratio
needs no rescaling. Thus \thmref{Thm:Intro-Holonomy-Area-Poisson} also
allows us to describe the limiting distribution of the heights of the ears.

\begin{introthm}[Poisson limit for ear heights]
\label{Thm:Intro-Poisson-Heights}
As $n\to\infty$ through odd integers, we have the following convergence in the vague topology on the space of locally finite measures on $(0,\infty)$.
\[
\eta_n^{\mathrm{ht}}
\Longrightarrow
\operatorname{PPP}(\Lambda_{\mathrm{ht}}),
\qquad
d\Lambda_{\mathrm{ht}}(h)=\frac{1}{2\pi h^3}\,dh.
\]
Equivalently,
\[
\Lambda_{\mathrm{ht}}((H,\infty))
=
\frac{1}{4\pi H^2}.
\]
If $H_1\ge H_2\ge H_3\ge\cdots$ are the ordered points of the limiting process, then
\[
(H_{1,n},H_{2,n})\Longrightarrow(H_1,H_2),
\]
and
\[
\lim_{n\to\infty}\EE_n[H_{1,n}]=\frac12,
\qquad
\lim_{n\to\infty}\EE_n[H_{1,n}+H_{2,n}]=\frac34.
\]
\end{introthm}

We prove \thmref{Thm:Intro-Poisson-Heights} in the more general
form of \thmref{Thm:Height-Order-Statistics}, where we consider
any fixed number of the largest ear heights.

\subsection*{Global geometry}

Denote by $R(q)$ the supremum of the radii of embedded flat disks in
$(X,q)$ disjoint from the singularities, in the sense of
\defref{Def:Embedded-Radius}. We abbreviate $R(q)$ to $R$ whenever the
underlying flat sphere is clear from the context. For a random flat sphere
$(X_n,q_n)\in\cQ_n$, we write $R_n=R(q_n)$. Let $\diam(q)$ denote the
diameter of the induced flat metric.
Small embedded radius does not rule out long, thin cylinders.  The diameter
comparison will separate these cylinders from the rest of the surface.

\begin{introthm}[Embedded-disk estimate]
\label{Thm:Intro-Embedded-Radius}
There are absolute constants $c,C>0$ such that, for every integer $n>4$ and every $r>0$,
\[
\PP_n\big(R_n>r\big)
\le
C\cdot\frac{n}{r^6}\cdot e^{-cnr^2}.
\]
Consequently,
\[
\EE_n\big[R_n\big]
\le
C\sqrt{\frac{\log n}{n}}\,.
\]
\end{introthm}

For the proof of \thmref{Thm:Intro-Embedded-Radius}, see
\propref{Prop:Embedded-Disk-Tail} and \corref{Cor:Expected-Embedded-Radius}.

How good is our estimate for the expected radius of the largest embedded
disk? For odd $n$ we show that it gives the right order of magnitude.
Namely, as $n$ tends to infinity through odd integers, we have
\[
 \PP_n\!\left(
 \frac1{16}\sqrt{\frac{\log n}{n}}
 \le R_n
 \le 5\sqrt{\frac{\log n}{n}}
 \right)\longrightarrow 1
 \qquad\text{and}\qquad
 \EE_n[R_n]\asymp\sqrt{\frac{\log n}{n}}.
\]
The proof of the lower bound is based on counting pairs of ears
(see \propref{Prop:Typical-Embedded-Radius} and
\corref{Cor:Order-Mean-Embedded-Radius}).

Although embedded disks become small, ears can retain heights of order one.
\corref{Cor:Core-Ambient-Diameter} shows that cutting off the ears whose heights
are large compared with the embedded radius, while retaining their
bottoms, leaves a \textit{core} of small diameter.
Long distances therefore come from traveling along these ears.  Combined
with the height process, this gives a diameter law determined by the two
largest ear heights.

\begin{introthm}[Expected diameter]
\label{Thm:Intro-Diameter}
As $n\to\infty$ through odd integers,
\[
\EE_n\left[\left|\diam(q_n)-H_{1,n}-H_{2,n}\right|\right]
\longrightarrow0.
\]
Consequently,
\[
\diam(q_n)\Longrightarrow H_1+H_2,
\qquad
\lim_{n\to\infty}\EE_n[\diam(q_n)]=\frac34.
\]
\end{introthm}

For the proof of \thmref{Thm:Intro-Diameter}, see
\thmref{Thm:Expected-Diameter}.

\begin{definition}[Tall ear]
\label{Def:Tall-Ear}
An ear $C_\gamma$ is \emph{tall} if its height exceeds half its
circumference, that is, if
\[
 h_q(C_\gamma)>\frac12\ell_q(C_\gamma)=|\gamma|_q.
\]
\end{definition}

Let $A_{\mathrm{tall}}(q)$ be the sum of the areas of all tall ears.
Their interiors are pairwise disjoint, as shown immediately after
the proof of \corref{cor:R-long:ear:circumference}. It follows from \corref{Cor:Total-Tall-Ear-Area} that for every odd
$n>4$ the expected fraction of the area occupied by tall ears is
\[
 \EE_n\left[\frac{A_{\mathrm{tall}}(q_n)}{\Area(X_n,q_n)}\right]
 =\frac{n}{\pi(n-2)}
 \longrightarrow\frac1\pi
 \qquad(n\to\infty,\ n\text{ odd}).
\]

Cutting off all tall ears and retaining their bottoms leaves a set
whose expected diameter tends to zero, although its expected share
of the area tends to $1-1/\pi$. Indeed, by
\corref{cor:R-long:ear:circumference}, every ear of height greater
than $\frac85 R$ is tall. Thus the remaining set lies in the
core, and its diameter in $X$ is at most $(8/\sqrt3)R$ by
\corref{Cor:Core-Ambient-Diameter}. The expectation of this bound
tends to zero by \thmref{Thm:Intro-Embedded-Radius}.

What is perhaps even more surprising is that the ears responsible
for the limiting diameter occupy, all together, a negligible part
of the area of the sphere. Indeed, the expected fraction of the area
occupied by the long ears of \defref{Def:Long-Ear} is of order
$1/\log n$ (see \propref{Prop:Total-Long-Ear-Area}).

\begin{figure}[htb]
\centering
\raisebox{-.5\height}{\includegraphics[width=.30\linewidth]{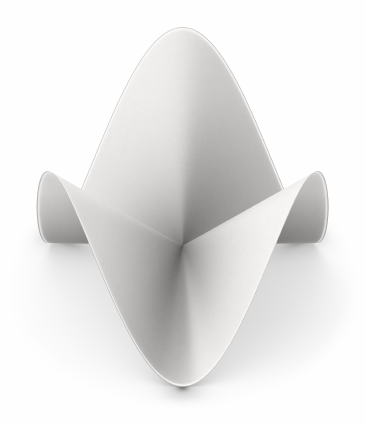}}
\quad
\raisebox{-.5\height}{\includegraphics[width=.30\linewidth]{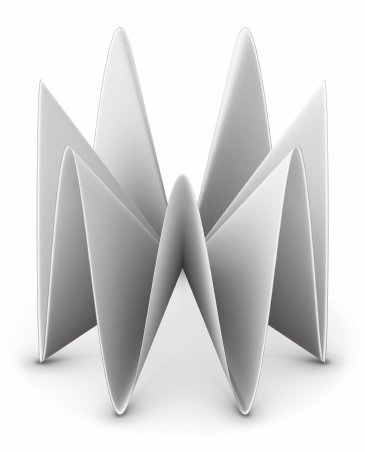}}
\caption{Cone points with angles $3\pi$ and $7\pi$. The folds on the right
illustrate how a set of small diameter can have large area:
on a Euclidean cone of angle $(n-2)\pi$, the ball of radius $r$ centered
at the vertex has diameter $2r$ and area $(n-2)\pi r^2/2$.}
\label{fig:monkey-saddles}
\end{figure}

\begin{remark}
\corref{cor:Intro-Diameter:hyperelliptic} below answers a question about the large-genus
asymptotics of the expected diameter in the hyperelliptic connected component
$\cH^{hyp}(2g-2)$ of the minimal stratum of holomorphic
\textit{Abelian} differentials, raised in~\cite{Masur:Rafi:Randecker:covering:radius}.
For both nonhyperelliptic components $\cH^{even}(2g-2)$ and
$\cH^{odd}(2g-2)$, the expected diameter of an area-one surface is
$O\big(\sqrt{\log g/g}\big)$ by
\cite[Theorem~B and Remark~1.1]{Masur:Rafi:Randecker:covering:radius}.
The following corollary shows that flat surfaces in the hyperelliptic
component behave quite differently.
\end{remark}
\begin{introcor}[Expected diameter for hyperelliptic surfaces]
\label{cor:Intro-Diameter:hyperelliptic}
Let $(\hat X,\omega_g)$ have the normalized Masur--Veech law on the
area-one locus of $\cH^{hyp}(2g-2)$, and let $(X,q_{2g+1})$ be its
quadratic-differential quotient, of area $1/2$. Write
$\EE_g^{\mathrm{hyp}}$ for expectation with respect to the above law
on $\cH^{hyp}(2g-2)$. Then, as $g\to\infty$,
\[
\EE_g^{\mathrm{hyp}}\left[\left|\diam(\omega_g)-\diam(q_{2g+1})\right|\right]
\longrightarrow0.
\]
Consequently,
\[
\diam(\omega_g)\Longrightarrow H_1+H_2,
\qquad
\lim_{g\to\infty}\EE_g^{\mathrm{hyp}}[\diam(\omega_g)]=\frac34.
\]
\end{introcor}

On the canonical cover each long ear unfolds into a cylinder whose
two ends attach to the lifted core. We prove
\corref{cor:Intro-Diameter:hyperelliptic} at the end of
\secref{Sec:Diameter}, just after \propref{Prop:Hyperelliptic-Diameter-Comparison}.

We measure bottlenecks using the Cheeger constant
\[
\mathfrak h(q)
:=
\inf_U
\frac{\operatorname{length}_q(\partial U)}
{\min\{\Area_q(U),\Area_q(X\setminus U)\}},
\]
where $U$ is open with piecewise smooth boundary and both $U$ and its
complement have positive area. A uniform upper bound for flat spheres
of area $1/2$ is given in \corref{cor:Coarse-Cheeger-Bound}.
Although their diameter has a nondegenerate limiting distribution, these random flat spheres develop increasingly narrow global bottlenecks.

\begin{introthm}[Expected Cheeger constant]
\label{Thm:Intro-Expected-Cheeger}
There is an absolute constant $C$ such that, for every odd integer $n>4$,
\[
 \mathfrak h(q)\le C\,R\quad\text{for $\mu_n$-almost every $q$},
 \qquad
 \EE_n\mathfrak h(q_n)=O\!\left(\sqrt{\frac{\log n}{n}}\right).
\]
In particular,
\[
\EE_n[\mathfrak h(q_n)]\longrightarrow0.
\]
One can take $C=16\sqrt3$.
\end{introthm}

We give two proofs of \thmref{Thm:Intro-Expected-Cheeger} at the end
of \secref{Sec:Cheeger}.
The estimate for the expectation follows from the pointwise bound
and \corref{Cor:Expected-Embedded-Radius}.

\begin{introcor}[Uniform Cheeger bound]
\label{cor:Coarse-Cheeger-Bound}
For every flat sphere $(X,q)$ of area $1/2$ with at most conical
singularities,
\[
\mathfrak h(q)<8.
\]
\end{introcor}
\begin{proof}
For $A=1/2$, \propref{Prop:Extremal-Cheeger:sup} below gives the
slightly better upper bound of approximately $7.69462$.
\end{proof}

The \emph{pole-to-pole systole} is the length of the shortest
saddle connection between poles:
\[
\sys_{\mathrm{pp}}(q)
:=\min_{\gamma\in\SC_{\mathrm{pp}}(q)}|\gamma|_q\,.
\]
The \textit{systole} $\sys(q)$
is the length of the shortest simple closed
regular geodesic, where ``regular'' means ``avoiding any singularities of the flat metric''.
We have seen that every saddle connection joining two poles
gives rise to a cylinder filled with closed geodesics of twice its
length. Conversely, simple closed regular geodesics appear in families
filling maximal cylinders. On a flat sphere in the minimal stratum
$\cQ(n-4,-1^n)$, every such cylinder defines a pocket with a pair of
simple poles at the top and the unique zero at the bottom.
Hence the length of the shortest simple closed regular geodesic
is twice the pole-to-pole systole,
\[
\sys(q)=2 \sys_{\mathrm{pp}}(q)\,.
\]

The holonomy Poisson limit gives the asymptotic distribution of
$2\sqrt2\,n\,\sys_{\mathrm{pp}}(q_n)=\sqrt2\,n\,\sys(q_n)$.
To pass to expectations, we also need to control rare large values.

\begin{introthm}[Expected systoles]
\label{Thm:Intro-Expected-Systole}
As $n\to\infty$ through odd integers,
\[
2\sqrt2\,n\,\EE_n[\sys_{\mathrm{pp}}(q_n)]\longrightarrow\pi,
\]
and hence
\[
\sqrt2\,n\,\EE_n[\sys(q_n)]\longrightarrow\pi.
\]
\end{introthm}
We prove \thmref{Thm:Intro-Expected-Systole} at the end of
\secref{Sec:Systole}, just after \corref{Cor:Systole-Tail}.

\begin{remark}[Comparison with Weil--Petersson measure]
\label{Rem:Hyperbolic-Comparison}
\emph{Random flat spheres project to all-but-random hyperbolic spheres.}

Denote by $X_n^\circ$ the hyperbolic sphere obtained by puncturing
a flat sphere $(X_n,q_n)$ at its poles and uniformizing the resulting
conformal structure. The projection
\begin{equation}
\label{eq:projection:Q:to:M}
\cQ_n\longrightarrow\calM_{0,n},\qquad (X_n,q_n)\longmapsto X_n^\circ
\end{equation}
is surjective.
Yet, as $n\to\infty$ through odd integers, the probability that
\[
\sys_{\mathrm{hyp}}(X_n^\circ)\le n^{-3/4}
\]
tends to $1$ for the projection of a random flat sphere and to $0$
for a Weil--Petersson random hyperbolic sphere.

Indeed, the open cylinder defining an ear $C_\gamma$
is an essential annulus, since its core curve separates two punctures
from the remaining $n-2$. Its conformal modulus equals
\[
M(C_\gamma)=\frac{h_{q_n}(C_\gamma)}{\ell_{q_n}(C_\gamma)}
=\frac{nU_n(\gamma)}{L_n(\gamma)^2}.
\]
Hence, by the extremal-length estimate and Maskit's
inequality~\cite[Proposition~1, Inequality~(2), p.~382]{maskit:HE},
\[
\sys_{\mathrm{hyp}}(X_n^\circ)
\le\frac{\pi}{M(C_\gamma)}
=\frac{\pi L_n(\gamma)^2}{nU_n(\gamma)}.
\]
For every fixed $B>1$, it follows from \corref{Cor:Intro-Poisson-Area}
that the limiting probability of having an ear with $1<L_n(\gamma)\le B$
and $U_n(\gamma)\ge1$ is
\[
1-\exp\left(-\frac{B^2-1}{4\pi e}\right),
\]
which can be made arbitrarily close to $1$ by choosing $B$ sufficiently
large. Thus $n\sys_{\mathrm{hyp}}(X_n^\circ)$ is bounded in probability.

On the other hand, W.~Hide and J.~Thomas~\cite[Theorem~1.1, p.~464,
and the display immediately preceding Equation~(1.1) on p.~465]{Hide:Thomas}
proved that for Weil--Petersson random hyperbolic spheres,
$\sqrt n\,\sys_{\mathrm{hyp}}(X_n^\circ)$ converges in distribution to a
nondegenerate random variable taking values in $(0,\infty)$.

The total variation distance between the pushforward of $\PP_n$
under~\eqref{eq:projection:Q:to:M} and the normalized Weil--Petersson
measure on $\calM_{0,n}$ therefore tends to $1$: the event
$\{\sys_{\mathrm{hyp}}\le n^{-3/4}\}$ alone gives a difference
of probabilities tending to $1$.
\end{remark}

\subsection*{Zero-to-zero saddle connections}

A saddle connection from the unique zero to itself is a simple loop
separating the sphere into two disks, each containing at least two poles.
We say that such a saddle connection has \emph{type $k$} if it separates
$k$ poles from the remaining $n-k$ poles, where $k<n/2$. We call the
disk containing $k$ poles the \emph{cap}. In particular, a cap of
type~$2$ is an ear.

How short is the shortest saddle connection from the zero to itself?
How many poles does it separate from the remaining poles? In particular,
what is the probability that it bounds an ear?

The answers to these questions can be expressed in terms of the Siegel--Veech
constants $c_{n,k}$ for saddle connections of type $k$, computed in
\propref{Prop:Zero-Zero-Siegel-Veech}. For each fixed $k\ge2$, put
\[
 a_k:=\lim_{n\to\infty}\frac{2\pi c_{n,k}}{n^2}
 =\frac{1}{\pi k}\int_0^{\pi/2}\sin^{k-1}\theta\,d\theta
\]
(see \lemref{Lem:ZZ-Type-Intensity}). In particular,
\[
 a_2=\frac1{2\pi},\qquad a_3=\frac1{12},\qquad a_4=\frac1{6\pi}.
\]

\begin{introthm}[Joint Poisson statistics]
\label{Thm:Intro-ZZ-Joint}
For any finite collection of types $k\ge2$, the point processes of
rescaled lengths $n|\gamma|$ of saddle connections of type $k$ converge
jointly, as $n\to\infty$ through odd integers, to independent Poisson
point processes with respective intensities $2a_k t\,dt$.
Each unoriented saddle connection is counted once.

In particular, for every fixed $T>0$, the number of saddle connections
of type $k$ of length at most $T/n$ converges in distribution to a
Poisson random variable of mean $a_kT^2$.

In the limit, the areas of the corresponding caps, multiplied by $2n$,
are independent of each other and of the lengths. For type $k$ the
limiting distribution of the normalized area is
\[
 \frac{u^{k-2}e^{-u}}{(k-2)!}\,du,\qquad u>0.
\]
\end{introthm}

For $k=2$ we recover the exponential distribution of normalized ear
areas in \thmref{Thm:Intro-Holonomy-Area-Poisson}.
We prove \thmref{Thm:Intro-ZZ-Joint} in \secref{Sec:ZZ-Joint-Moments}
by establishing the joint convergence of lengths and cap areas
stated in \thmref{AppZZ:thm:joint}.

We now allow saddle connections of all types to compete for the minimum.
Denote by $\sys_{\mathrm{zz}}(q_n)$ the length of the shortest zero-to-zero
saddle connection and by $K_n$ its type. This connection is unique
almost surely. Put
\[
 a_{\mathrm{tot}}:=\sum_{k=2}^{\infty}a_k=\frac{3\pi-4}{8}.
\]

\begin{introthm}[The shortest zero-to-zero saddle connection]
\label{Thm:Intro-ZZ-Systole}
As $n\to\infty$ through odd integers, the normalized length
$n\sys_{\mathrm{zz}}(q_n)$ and the type $K_n$ converge jointly to
independent random variables. For every $t\ge0$,
\[
 \lim_{n\to\infty}\PP_n\bigl(n\sys_{\mathrm{zz}}(q_n)>t\bigr)
 =e^{-a_{\mathrm{tot}}t^2}.
\]
Moreover,
\[
 \lim_{n\to\infty}n\,\EE_n[\sys_{\mathrm{zz}}(q_n)]
 =\frac{\sqrt\pi}{2\sqrt{a_{\mathrm{tot}}}}
 =\sqrt{\frac{2\pi}{3\pi-4}}.
\]
For every fixed integer $k\ge2$,
\[
 p_k:=\lim_{n\to\infty}\PP_n(K_n=k)
 =\lim_{n\to\infty}
   \frac{c_{n,k}}{\displaystyle\sum_{2\le j<n/2}c_{n,j}}
 =\frac{a_k}{a_{\mathrm{tot}}}.
\]
\end{introthm}

The proof of \thmref{Thm:Intro-ZZ-Systole} begins in
\secref{Sec:ZZ-Shortest} with the joint limiting law of the length
and type stated in \corref{AppZZ:cor:systole}. We identify $p_k$ with
the limiting ratio of Siegel--Veech constants in
\propref{Prop:ZZ-Type-Probability} and compute the limiting expectation
in \propref{AppZZ:meanodd}.

Thus the limiting probabilities $p_k$ are proportional to the
corresponding asymptotic Siegel--Veech constants. In particular,
\[
 p_2:p_3:p_4=1:\frac{\pi}{6}:\frac13.
\]
The probability that the shortest zero-to-zero saddle connection
bounds an ear tends to
\[
 p_2=\frac{4}{\pi(3\pi-4)}\approx23.47\%.
\]

In fact, $p_2>p_3>p_4>\cdots$ by \lemref{Lem:ZZ-Type-Intensity}.

W.~Hide and J.~Thomas~\cite[Theorem~1.7]{Hide:Thomas} proved an analogous
joint Poisson law for lengths of short geodesics on Weil--Petersson random
hyperbolic spheres. They classify the geodesics by the number of cusps
they separate off.

\subsection*{Extremal geometry}
How different can a minimal sphere be from a typical one?
Table~\ref{Tab:Extremal-Geometry} records the orders of growth of the infima
and suprema of four geometric quantities over $\cQ_n$, at area $1/2$, as
$n\to\infty$ through odd integers.  Here $\asymp$ denotes comparison up to
positive constants independent of $n$.  For the embedded radius we also
record convergence to the area upper bound $1/\sqrt{2\pi}$.
The precise finite-$n$ inequalities are proved in
\secref{s:extremal:values} and \secref{Sec:Cheeger:constants:of:flat:spheres}, in the statements cited in the caption.
\begin{table}[!htb]
\centering
\begingroup
\renewcommand{\arraystretch}{2}
\begin{tabular}{@{}lcc@{}}
\hline
Quantity & Infimum & Supremum \\
\hline
Pole-to-pole systole
& $0$
& $\asymp1$ \\
Diameter
& $\asymp n^{-1/2}$
& $+\infty$ \\
Embedded radius
& $0$
& $\displaystyle\frac{1}{\sqrt{2\pi}}-O(n^{-2})$ \\
Cheeger constant
& $0$
& $\asymp1$ \\[4pt]
\hline
\end{tabular}
\endgroup
\caption{Growth rates of extremal values for minimal spheres.
The precise systole bounds are proved in Propositions~\ref{prop:max:syst}
and~\ref{Prop:Systole-Upper-Bound} and Example~\ref{Ex:Folded-Cylinder};
the precise bounds for the remaining rows are proved in
Propositions~\ref{Prop:Extremal-Diameters} (diameter),
\ref{Prop:Extremal-Embedded-Radius} (embedded radius),
\ref{Prop:Extremal-Cheeger:inf:0} (Cheeger infimum),
\ref{Prop:Extremal-Cheeger:inf} and~\ref{Prop:Extremal-Cheeger:sup}
(Cheeger supremum).}
\label{Tab:Extremal-Geometry}
\end{table}

The diameter can be of order $n^{-1/2}$ or arbitrarily large, while the
pole-to-pole systole and Cheeger constant can stay bounded away from zero
as $n$ grows, although both tend to zero in expectation.
The examples in Section~\ref{s:extremal:values} are explicit:
modifications of a pillowcase give large pole-to-pole systoles;
folded cylinders give both small diameters and long thin spheres;
and folded regular polygons give large embedded disks and Cheeger
constants bounded away from zero (see \corref{cor:Cheeger:for:q:n:poly}).  The polygons approximate the
supremum of the embedded radius within $O(n^{-2})$.
These quantities need not vary together: \exaref{Ex:Large-Disk-Long-Ear}
combines a large embedded disk with arbitrarily large diameter and
arbitrarily small pole-to-pole systole and Cheeger constant.

\subsection*{Context and previous work}

Recall that meromorphic quadratic differentials with at most simple poles
at the marked points form the cotangent bundle of $\calM_{g,n}$.
On the principal stratum $\cQ(1^{4g-4+n},-1^n)$, Masur--Veech measure agrees,
up to normalization, with the volume induced by the canonical symplectic
structure~\cite[Sections~1.1 and~2.1]{Delecroix:Goujard:Zograf:Zorich}.
Restricting to the unit ball for the area norm gives a finite
measure.  For $n>5$, the minimal stratum $\cQ(n-4,-1^n)$ is a lower-dimensional locus
in this bundle over $\calM_{0,n}$, equipped with its own Masur--Veech measure.

The finiteness of Masur--Veech measure and the ergodicity of the
Teichm\"uller flow on each connected component of a fixed-area stratum
originate in the work of Masur and Veech
\cite{masur:IE,Veech:Gauss:measures,veech:TG}.  The Siegel--Veech transform
then relates the average number of saddle connections of a given type to
Masur--Veech volumes~\cite{Veech:Siegel}.  This relation is the starting
point for essentially all of our first-moment calculations.

The boundary geometry needed for more refined counts comes from the
classification of configurations of homologous saddle connections and the
principal boundary of strata.  This was developed by Eskin--Masur--Zorich
for Abelian differentials~\cite{Eskin:Masur:Zorich}, and by Masur--Zorich and
Boissy for quadratic differentials~\cite{Masur:Zorich,Boissy:configurations}.
In genus zero, the exact volume formulas and Siegel--Veech constants of
Athreya--Eskin--Zorich make these calculations especially explicit
\cite{Athreya:Eskin:Zorich}.  Applying the algorithm of
Eskin--Okounkov~\cite{Eskin:Okounkov}, Goujard computed exact volumes for
strata of quadratic differentials of dimension at most $11$
\cite{Goujard:vol}.  She also used the configuration classification to
derive a general formula for Siegel--Veech constants and evaluate it in
low-dimensional strata~\cite{Goujard:carea}.

On the probabilistic side, our point of comparison is the study of random
hyperbolic surfaces initiated by Mirzakhani.  The factorial-moment method of
Mirzakhani--Petri~\cite{Mirzakhani:Petri} is particularly relevant to our
Poisson limits.  Further work on length spectra and systoles includes
\cite{HeShenWuXue,LiuPetri,MonkThomas,ParlierWuXue,WuXue2}.
Diameter, Cheeger constants, and large-scale metric geometry are studied in
\cite{BuddCurien,BudzinskiCurienPetri_diameter,BudzinskiCurienPetri_cheeger,Monk}.
Spectral-gap estimates for closed Weil--Petersson random surfaces appear in
\cite{Lipnowski:Wright:3:16,WuXue1,
Anantharaman:Monk:Friedman:Ramanujan:1,
Anantharaman:Monk:Friedman:Ramanujan:2,Hide:Macera:Thomas:SpectralGap},
and the effect of cusps is studied in~\cite{HeWuXue,Hide1,ShenWu3}.
For length and spectral statistics in random covering models, see
\cite{MageePuder2,Hide2,HideMagee,MageeNaud,MageeNaudPuder}
and the references therein.

Closely related work on random flat surfaces includes
Masur--Rafi--Randecker's study of short saddle connections in the principal
stratum and certain other strata of Abelian differentials in large genus
\cite{Masur:Rafi:Randecker:SaddleConnections}, and their estimates for the
expected covering radius~\cite{Masur:Rafi:Randecker:covering:radius}.
We use the same broad strategy: compute factorial moments on a set of
probability tending to one, and bound large embedded disks by a taxing
construction that removes area while adding a handle.  The large-complexity
regime here is different: the genus stays zero while the number of poles
and the order of the unique zero tend
to infinity.  The exact genus-zero volumes let us keep track of both the
lengths and areas of ears.  Together with the genus-one estimate
from~\cite{Rafi:Zorich:Volumes}, used to bound the embedded radius, this
leads to the height, diameter, Cheeger constant, and expected pole-to-pole
systole results described above.

\subsection*{Volume inputs}

Cutting off an ear leaves a simpler sphere. The exact genus-zero volume
formula is therefore particularly useful here: it turns the geometric
surgeries below into explicit counting estimates. Only the embedded-disk
argument leaves genus zero, and for that step we need one volume bound from
the separate paper~\cite{Rafi:Zorich:Volumes}.
All volumes below use the area-$1/2$ normalization, with all singularities
labeled, as in~\cite[Remark~1.2 and Convention~4.1]{Athreya:Eskin:Zorich}.
These are also the conventions adopted in~\cite[\S2.1]{Rafi:Zorich:Volumes},
which refers to~\cite[Conventions~1--3]{Goujard:carea} for the area, lattice,
and labeling normalizations.

Following~\cite{Athreya:Eskin:Zorich}, define the
function $v$ on integers $m$ greater than or equal to $-1$ by
\begin{equation}
\label{eq:v}
v(m):=\cfrac{m!!}{(m+1)!!} \cdot \pi^m \cdot
\begin{cases}
\pi& \text{ when $m$ is odd}\\
2  & \text{ when $m$ is even}
\end{cases}
\end{equation}
where the double factorial
$m!!=m\cdot(m-2)\cdot\dots$ is the product of all
positive integers less than or equal to $m$ with the same parity as $m$. By convention we
set
$$
(-1)!! = 0!!=1 \ ,
$$
which implies that
\begin{equation}
\label{eq:v:for:small:n}
v(-1)=1\,,\quad
v(0)=2\,,\quad
v(1)=\frac{1}{2}\pi^2\,,\quad
v(2)=\frac{4}{3}\,\pi^2\,.
\end{equation}

\begin{NNTheorem}[M.~Kontsevich -- conjecture;
J.~Athreya, A.~Eskin, A.~Zorich -- proof]
By~\cite[Theorem~1.1]{Athreya:Eskin:Zorich}, the volume of any stratum $\cQ(m_1, \dots, m_p)$ of meromorphic quadratic differentials with at most simple poles on $\CP$ (i.e. $m_i\in \{-1\,;\,0\}\cup\NN$ for $i=1,\dots,p$, and $\sum_{i=1}^p m_i = -4$) is equal to
\begin{equation}
\label{eq:volume:in:genus:0}
\Vol\cQ(m_1, \dots, m_p) =  2\pi^2\cdot \prod_{i=1}^p v(m_i)\,,
\end{equation}
where all zeros, poles and marked regular points are labeled.
\end{NNTheorem}
In particular, since by convention $v(-1)=1$,
Formula~\eqref{eq:volume:in:genus:0} gives
\begin{equation}
\label{eq:Vol:minimal:g0}
  V_n=\Vol\cQ(n-4,-1^n) = 2\pi^2\cdot v(n-4)\,.
\end{equation}

The surgery used to bound the embedded radius in
\secref{Sec:Embedded-Disks} adds a handle and a zero of order $4$.
We use the following consequence of the genus-one volume
asymptotics in~\cite[Theorem~1.2]{Rafi:Zorich:Volumes}.

\begin{introthm}[Auxiliary genus-one volume bound]
\label{th:Taxing-Volume-Ratio}
There is an absolute constant $C>0$ such that, for every integer $n>4$,
\[
\frac{\Vol\cQ(n-4,4,-1^n)}{\Vol\cQ(n-4,-1^n)}\le C n.
\]
\end{introthm}

Indeed, for both parities of $m$, \cite[Theorem~1.2, Equation~(1.5)]{Rafi:Zorich:Volumes} gives
\[
\Vol\cQ(m,4,-1^{m+4})
=\frac m3\,v(m)v(4)\bigl(1+O(m^{-1})\bigr).
\]
Since $v(4)=16\pi^4/15$, setting $m=n-4$ and dividing by
\eqnref{eq:Vol:minimal:g0} yields
\[
\frac{\Vol\cQ(n-4,4,-1^n)}{\Vol\cQ(n-4,-1^n)}
=\frac{8\pi^2}{45}\,n+O(1).
\]
Enlarging $C$ covers the finitely many remaining values of $n$.
No other higher-genus volume estimate is needed here.

\subsection*{Ideas of the proof and organization}

The proof of the local Poisson limit begins in
\secref{Sec:Pocket-Siegel-Veech} with the Siegel--Veech formula for pocket
(ear) configurations with an area threshold.
The same section computes the constants for zero-to-zero saddle
connections according to the number of poles on each side.

In \secref{Sec:Axiomatic-Poisson} we formulate an
axiomatic Poisson criterion.  For disjoint open regions in the parameter
space, one checks joint factorial moments on a set of probability tending
to one where every tuple of configurations is admissible for the surgery
under consideration.  The criterion also allows smaller families of test
regions.  In our application we use products of holonomy regions and
bounded area intervals, and a tuple is admissible if the corresponding
ears have pairwise disjoint interiors.
In \secref{Sec:Bad-Set} we show that almost surely distinct tall ears
intersect only at their common zero.
The ears on the relevant length scale are tall with probability tending
to one.  In \secref{Sec:Ear-Surgery} we describe how to remove and reinsert
them, controlling the changes in the remaining ears and counting the
inverse gluing choices.  Finally, \secref{Sec:Factorial-Moments} computes
the factorial moments by disintegrating Masur--Veech measure.  Since each
surface is counted once for every chosen tuple of ears, that section first
bounds the contribution of the bad set with these multiplicities.
We then apply the criterion to prove \thmref{Thm:Intro-Holonomy-Area-Poisson}
and Corollaries~\ref{Cor:Intro-Holonomy-Scalar}
and~\ref{Cor:Intro-Poisson-Area}.

For the global geometry, \secref{Sec:Embedded-Disks} first bounds the
embedded radius by the taxing construction.  The area coordinate then lets
us recover ear heights from the joint Poisson limit in
\secref{Sec:Ear-Height-Statistics}.  A bounded height interval can receive
ears with arbitrarily small or large normalized holonomy, so this passage
needs a first-moment truncation estimate.  The geometric comparison
in \secref{Sec:Diameter} bounds the difference between the diameter and the
sum of the two largest ear heights by a constant times the embedded radius.

In \secref{Sec:Cheeger} we use the distance bound in the core to
construct a short dividing curve. A fan of triangles along the bottom
of each long ear leaves the rest of the ear as a single face with
two sides. We give two proofs, one using fillings modulo two and the
other using a fundamental-cycle separator.
Taking expectations in the resulting bound
for the Cheeger constant and applying \corref{Cor:Expected-Embedded-Radius}
proves the assertion about expectations in \thmref{Thm:Intro-Expected-Cheeger}.

In \secref{Sec:Systole} we count short ears with a lower bound on their
normalized areas. Averaging over the gluing sectors for a pair of ears
bounds the variance of the number of short ears satisfying this area condition. The Chebyshev inequality then gives a
tail bound for the pole-to-pole systole. For larger values,
\lemref{Lem:Systole-Embedded-Radius} bounds the pole-to-pole systole by
a constant times the embedded radius, so the embedded-disk estimate
completes the passage from the Poisson law to the expected value.

In \secref{App:ZZJoint} we prove Theorems~\ref{Thm:Intro-ZZ-Joint}
and~\ref{Thm:Intro-ZZ-Systole}. We establish a joint Poisson limit for
short zero-to-zero saddle connections of prescribed types and determine
the limiting distribution of the length and type of the shortest one.
We also compute its asymptotic mean length.

In \secref{Sec:Typical-Radius-Long-Ears} we determine the typical order
of the embedded radius and the order of the expected total area of
the $R$-long ears.
Section~\ref{s:extremal:values} combines explicit constructions with
deterministic bounds to obtain the extremal estimates in
the first three rows of
Table~\ref{Tab:Extremal-Geometry}.
\secref{Sec:Cheeger:constants:of:flat:spheres} relates the Cheeger constants of flat
spheres to those of planar domains and proves the bounds in the last row
of the table.
Appendix~\ref{App:Mean-Diameter}
records the diameter and systole calculations for flat tori and
pillowcases and computes their expected diameters, values we did not
find in the literature.
In Appendix~\ref{ss:Cheeger:constant:of:a:torus} we compute the
Cheeger constants of flat tori and pillowcases.

\subsection*{How we used AI}

Some of the ideas behind this project had been germinating for quite a long time. But the more specific idea that one could study random spheres in the minimal stratum $\cQ(n-4,-1^n)$ with odd $n$ by removing tall cylinders was inspired by the paper of Masur--Rafi--Randecker~\cite{Masur:Rafi:Randecker:SaddleConnections} on Poisson statistics for saddle connections of Abelian differentials. Our initial observation was that we could remove a cylinder by a \textit{local} surgery and that the interiors of distinct tall cylinders are disjoint. This suggested to us that tall cylinders should be ``uncorrelated''. That was how the project started about three years ago.

A year ago the project was already quite advanced and well structured.
We had obtained Poisson statistics for short pole-to-pole saddle
connections and for the areas of the corresponding cylinders.
When you know the circumference and the area of a flat cylinder, you
also know its height, so we had obtained the statistics of the heights
as well.

We were also familiar with the ``taxing technique'' of Masur--Rafi--Randecker~\cite{Masur:Rafi:Randecker:covering:radius}, so we knew that an upper bound for the volumes of the strata $\cQ(n-4,4,-1^n)$ in genus~$1$ would give us good control of the maximal embedded radius. We already knew the importance of the notion of the core, introduced in~\cite{rafi:TT} by one of the authors and used extensively in~\cite{Eskin:Kontsevich:Zorich} by the other. Together with the knowledge of the two largest heights and an estimate for the maximal embedded radius, this suggested a way to control the diameter. We planned to adapt the approach of Mirzakhani and Petri~\cite{Mirzakhani:Petri} in the hyperbolic setting to study the pole-to-pole systole.

We were very familiar with the Masur--Veech volumes and Siegel--Veech constants in genus zero computed by Athreya--Eskin--Zorich~\cite{Athreya:Eskin:Zorich}. Finally, we already had all the examples of surfaces with extremal values of geometric characteristics presented in Section~\ref{s:extremal:values}.

This was the state of the project a year ago, i.e., in December 2025,
before AI.

We started using AI around May 2026. The problem of obtaining an upper
bound for $\Vol\cQ(n-4,4,-1^n)$ grew into a separate
project~\cite{Rafi:Zorich:Volumes}, in which we made very limited use
of AI, almost exclusively for technical tasks. We used AI extensively,
however, in completing the present paper.

One of its roles was that of a librarian helping us explore the literature on subjects in which we are not experts. For example, the whole of Section~\ref{Sec:Cheeger-of-planar-domains} is a compilation of known results on the relative Cheeger constants of planar domains. We made every effort to locate the original sources, to read and understand them, to present the results in a form convenient for our applications, and to give full credit to their authors. This makes it particularly clear how simple our applications to flat spheres in Section~\ref{Sec:Cheeger:constants:min:stratum} are compared with the deep results collected in Section~\ref{Sec:Cheeger-of-planar-domains}.

AI also suggested proofs of several results, including the two proofs
of Theorem~\ref{Thm:Intro-Expected-Cheeger} and the proof of
Proposition~\ref{Prop:Extremal-Cheeger:sup}. It took us some additional
work to trace the ingredients of these proofs back to the original
literature. For example, we eventually recognized in the two proofs of
Theorem~\ref{Thm:Intro-Expected-Cheeger} adaptations of arguments of
Liokumovich--Nabutovsky--Rotman~\cite{Liokumovich:Nabutovsky:Rotman:Contracting}
and of Klein--Mozes~\cite{Klein:Mozes}, respectively. We had our own
proof of Theorem~\ref{Thm:Intro-Expected-Cheeger}, but we have to admit
that the two proofs presented here, largely based on suggestions made
by AI, are simpler and more elegant.

AI also helped us develop the second-moment arguments used in
Sections~\ref{Sec:Systole} and~\ref{Sec:Typical-Radius-Long-Ears}
to estimate the expected pole-to-pole systole and the maximal
embedded radius.

Finally, the contribution of AI was particularly substantial in
Section~\ref{App:ZZJoint}, devoted to short zero-to-zero saddle
connections. Our intuition that such saddle connections cutting off
two poles, which we already understood quite well, and those cutting
off three or more poles behave similarly proved only partially correct.
The idea of replacing caps by pockets, crucial to this section, was
suggested by AI.

We also used successive versions of ChatGPT to draft and revise parts
of the proofs, check calculations and logical arguments, identify
possible gaps, improve the exposition and prepare figures.
The authors take full responsibility for the mathematical content and
the final text.

\subsection*{Acknowledgements}
The authors are grateful to Giovanni Forni for numerous discussions at the preliminary stage of this project and sincerely hope that these discussions will continue. The authors cordially thank Elise Goujard
for extremely valuable help with the satellite project~\cite{Rafi:Zorich:Volumes} used in the current paper.
Various parts of the project were
performed during our stays at CIRM in Luminy, IMJ-PRG in Paris,
MPIM in Bonn, the Fields Institute in Toronto and the Yau Center for Mathematics in Beijing. We are grateful to all these institutions for their hospitality.  Kasra Rafi is supported by the NSERC Discovery grant RGPIN-05507.
Anton Zorich is supported by the ERC AdG 101141508 UniGeoDyM and
ANR-23-CE40-0020-02 MOST grants and by IUF.

\section{Siegel--Veech formulas}
\label{Sec:Pocket-Siegel-Veech}

The circumference of an ear does not determine its height: we also need
to know its area.  We therefore begin by computing the expected number of
ears whose circumference is at most a prescribed length and whose area
is at least a prescribed fraction of the surface.
\thmref{Thm:Siegel-Veech-Area} gives an exact expression for this
expectation.  It combines the calculation of the Siegel--Veech constant
for these cylinders by Athreya--Eskin--Zorich~\cite{Athreya:Eskin:Zorich}
with Goujard's formula for imposing an area
threshold~\cite{Goujard:carea}.
We then count zero-to-zero saddle connections by the number of poles on
each side, to see which topological types occur at lengths of order $1/n$.

For $(X,q)\in\cQ_n$, $0\le A<n$, and $L>0$, let
\[
N_{n,A}^{\mathrm{cyl}}(q,L)
:=
\#\left\{
C:\ 2n\Area_q(C)\ge A,
\quad
\ell_q(C)\le L
\right\},
\]
where $C$ ranges over maximal ears in $(X,q)$, each counted once without
an orientation.  Recall that $\ell_q(C)$ is the circumference of the ear,
twice the length of its pole-to-pole saddle connection, and that
$2\Area_q(C)$ is its fraction of the total area.  Thus the condition
$2n\Area_q(C)\ge A$ requires the ear to occupy at least the fraction
$A/n$ of the surface.

\begin{theorem}[Siegel--Veech formula with an area threshold]
\label{Thm:Siegel-Veech-Area}
For every integer $n>4$, every $0\le A<n$, and every $L>0$,
\[
\EE_n\left[N_{n,A}^{\mathrm{cyl}}(q_n,L)\right]
=
\frac{n(n-1)}{2\pi}
\left(1-\frac{A}{n}\right)^{n-3}L^2.
\]
Equivalently, on the unit-area differential $2q_n$,
\[
\EE_n\left[
\#\left\{
C:\ n\Area_{2q_n}(C)\ge A,
\quad
\ell_{2q_n}(C)\le L
\right\}
\right]
=
\frac{n(n-1)}{4\pi^2}
\left(1-\frac{A}{n}\right)^{n-3}\pi L^2.
\]
\end{theorem}

The second display makes the comparison with the unit-area Siegel--Veech
constants explicit; the first is the normalization used in the rest of the
paper.

\begin{proof}
We first work on the unit-area surface $S=(X,2q)$.  The area of an ear is
invariant under the $\mathrm{SL}_2(\RR)$ action, and the area-filtered count
is bounded by the unfiltered count.  Thus Veech's Siegel--Veech
formula~\cite{Veech:Siegel} applies to the filtered count and gives the
expectation in the second display as
\[
c_n(A)\,\pi L^2,
\]
where $c_n(A)$ is the Siegel--Veech constant for pocket configurations whose
cylinder has area at least $A/n$.

Fix one unordered pair of pole labels.  For the pocket configuration with this
pair and the unique zero of order $n-4$, Athreya--Eskin--Zorich
\cite[Theorem~4.5 and (4.29)]{Athreya:Eskin:Zorich} give
\[
c_{\mathrm{poc}}(0)
=
\frac{(n-4)+1}{2((n+1)-4)\pi^2}
=
\frac{1}{2\pi^2}.
\]
Their pocket constant uses the circumference cutoff, as we do here, and
their $c_{\mathcal C}$ is the unit-area constant; see~\cite[\S4.11 and
(4.19)]{Athreya:Eskin:Zorich}.  Summing over the $\binom n2$ unordered
pairs of poles therefore gives
\[
c_n(0)=\binom n2 c_{\mathrm{poc}}(0)
=
\frac{n(n-1)}{4\pi^2}.
\]

It remains to determine how the area threshold changes this constant.
Each pocket configuration has just one cylinder,
and its boundary stratum $\calQ(n-6,-1^{n-2})$ is nonempty.
For $n=5$ this is the pillowcase stratum $\calQ(-1^4)$, and for $n=6$
it is the pillowcase stratum with one marked regular point.  Since
$\dim_{\CC}\calQ(n-4,-1^n)=n-1$, Goujard's formula for the area of a
distinguished cylinder~\cite[Appendix~A.1, Theorem~2]{Goujard:carea} gives
the same ratio for every pair of poles, hence also for their sum:
\[
\frac{c_n(A)}{c_n(0)}=\left(1-\frac{A}{n}\right)^{n-3}.
\]
Goujard measures a pocket by its shortest saddle connection, whereas we
use its circumference.  Passing between these conventions multiplies the filtered
and unfiltered constants by the same factor, so their ratio is unchanged.
The formula
is continuous in the threshold, so strict and non-strict area inequalities
give the same expectation.

This proves the unit-area formula.  Finally,
$n\Area_{2q}(C)=2n\Area_q(C)$ and
$\ell_{2q}(C)=\sqrt2\,\ell_q(C)$.  Substituting $\sqrt2 L$ into that
formula proves the area-$1/2$ statement.
\end{proof}

For fixed $A$, the area factor satisfies
$\left(1-A/n\right)^{n-3}\to e^{-A}$, giving the exponential area dependence
in the limiting intensity.  This first-moment calculation does not yet
establish asymptotic independence between different ears; that is the purpose of the
factorial moments in \secref{Sec:Factorial-Moments}.

\subsection*{Zero-to-zero saddle connections}

A saddle connection from the unique zero to itself is a simple loop:
a repeated regular point would force its trajectory to be periodic.
If one side contains $k$ poles, Gauss--Bonnet gives an angle of
$(k-1)\pi$ at the zero on that side.  In particular, each side contains
at least two poles.  We call this a connection of type $(k,n-k)$,
choosing $k<n/2$; the smaller side is uniquely determined since $n$ is odd.
For $2\le k<n/2$, let $N_{n,k}(q,L)$ count the unoriented connections of
this type with length at most $L$.

For $k\ge3$, the Siegel--Veech constant is a product of the volumes
of the two components obtained by contracting the connection, with
factors recording the pole labels, gluing choices, and division of area.
Write
\[
W_r:=\Vol\cQ(r-4,-1^r)=2\pi^2v(r-4),\qquad r\ge3,
\]
using the volume normalization of \eqnref{eq:volume:in:genus:0} for both
parities of $r$.

\begin{proposition}[Siegel--Veech constants for zero-to-zero connections]
\label{Prop:Zero-Zero-Siegel-Veech}
For every odd $n>4$, every $2\le k<n/2$, and every $L>0$,
\[
\EE_n[N_{n,k}(q_n,L)]=2\pi c_{n,k}L^2,
\]
where
\[
c_{n,2}=\frac{n(n-1)}{4\pi^2},
\]
and, for $3\le k<n/2$,
\begin{equation}
\label{Eq:Zero-Zero-Siegel-Veech-Constant}
c_{n,k}
=\frac18\binom nk(k-2)(n-k-2)
\frac{(k-2)!(n-k-2)!}{(n-3)!}
\frac{W_kW_{n-k}}{W_n}.
\end{equation}
Uniformly for $2\le k<n/2$,
\[
c_{n,k}\ll\frac{n^{7/2}}{[k(n-k)]^{3/2}}
\ll n^2k^{-3/2},
\]
with absolute implied constants.  Moreover, along any sequence with
$k\to\infty$ and $k<n/2$,
\[
c_{n,k}\sim\frac{1}{(2\pi)^{3/2}}
\frac{n^{7/2}}{[k(n-k)]^{3/2}}.
\]
\end{proposition}

\begin{proof}
On the full-measure set described in~\cite[\S2.1 and
Proposition~2.1]{Athreya:Eskin:Zorich}, the connections with $k=2$ are
exactly the bottoms of ears, and those with $k\ge3$ are the loops of
type~II, which do not bound cylinders.  The cylinder configurations of
type~IV require two distinct zeros and hence do not occur here.
For $k=2$, \thmref{Thm:Siegel-Veech-Area}, with $A=0$, gives the stated
formula, since the bottom length is the circumference of the ear.
For $n=5$ there are no other cases.

Now fix $3\le k<n/2$ and a set of $k$ pole labels.  Contracting a loop
that separates these poles gives strata $\cQ(k-4,-1^k)$ and
$\cQ(n-k-4,-1^{n-k})$, of complex dimensions $k-1$ and $n-k-1$.
The contraction point remains distinguished:
$W_3=2\pi^2$ is the pillowcase volume with all four poles labeled, whereas
$W_4=4\pi^2$ includes a marked regular point, which doubles the volume
in our normalization; see~\cite[(4.8)]{Athreya:Eskin:Zorich}.

For this fixed choice of labels, the unit-area Siegel--Veech constant is
given by~\cite[Theorem~4.4 and (4.26)]{Athreya:Eskin:Zorich}.
The factor $(k-2)(n-k-2)$ records the choices of slit directions at the
two contraction points.  The factorial ratio comes from dividing the
area between components of dimensions $k-1$ and $n-k-1$:
\[
\int_0^1 y^{k-2}(1-y)^{n-k-2}\,dy
=\frac{(k-2)!(n-k-2)!}{(n-3)!},
\]
where $y$ is the fraction of the total area in the component with $k$
original poles.  There are $\binom nk$ choices of these pole labels.
The connections are already unoriented and $k<n/2$, so no additional
factor of two is needed.  Summing the constants gives
\eqnref{Eq:Zero-Zero-Siegel-Veech-Constant}.
At area $1/2$, the mean count is $2\pi L^2$ times this unit-area constant;
see~\cite[(4.16) and (4.19)]{Athreya:Eskin:Zorich}.

By \eqnref{eq:v} and Stirling's formula, for either parity of $r$,
\[
W_r=2\sqrt{2\pi}\,\frac{\pi^{r-2}}{\sqrt r}
\left(1+O(r^{-1})\right).
\]
In particular, $W_r\asymp\pi^{r-2}/\sqrt r$, with absolute constants
for all $r\ge3$.  Combining this with
\[
\binom nk\frac{(k-2)!(n-k-2)!}{(n-3)!}
=\frac{n(n-1)(n-2)}{k(k-1)(n-k)(n-k-1)}
\]
proves the uniform bound for $k\ge3$; the explicit formula covers $k=2$.
Keeping the leading constants gives
\[
c_{n,k}=\frac{1}{(2\pi)^{3/2}}
\frac{n^{7/2}}{[k(n-k)]^{3/2}}
\left(1+O\left(\frac1k+\frac1{n-k}\right)\right),
\]
which proves the asymptotic.
\end{proof}

In particular, if $k\to\infty$ and $k=o(n)$, then
\[
\EE_n[N_{n,k}(q_n,L)]
\sim\frac{n^2L^2}{\sqrt{2\pi}\,k^{3/2}},
\]
and if $k/n \to p$ with $0 < p < \tfrac 12$, then
\[
\EE_n[N_{n,k}(q_n,L)]
\sim\frac{L^2}{\sqrt{2\pi}}\,
\frac{\sqrt{n}}{[p(1-p)]^{3/2}}.
\]

Thus short connections that cut off many poles are less frequent than
those that cut off only a few.  More precisely, summing the uniform bound
and applying Markov's inequality gives, for every $K\ge3$ and $t>0$,
\begin{equation}
\label{Eq:Zero-Zero-Type-Tail}
\PP_n\left(\sum_{K\le k<n/2}N_{n,k}(q_n,t/n)\ge1\right)
\le C\frac{t^2}{\sqrt K}.
\end{equation}
At lengths of order $1/n$, it is therefore unlikely that a connection
cuts off many poles.  For example, for fixed $\delta\in(0,1/2)$ and $t>0$,
the probability that some connection of length at most $t/n$ has at
least $\delta n$ poles on each side is $O_\delta(t^2n^{-1/2})$.

We will use \eqnref{Eq:Zero-Zero-Type-Tail} in the proof of \corref{AppZZ:cor:systole}
to pass from a fixed finite collection of types, as in
\thmref{AppZZ:thm:joint}, to the shortest zero-to-zero saddle
connection among all types.

We conclude this section by computing the constants $a_k$ which
determine the intensities in \thmref{Thm:Intro-ZZ-Joint}.

\begin{lemma}
\label{Lem:ZZ-Type-Intensity}
For every fixed integer $k\ge2$, as $n$ tends to infinity through odd
integers, we have
\[
 a_k=\lim_{n\to\infty}\frac{2\pi c_{n,k}}{n^2}
 =\frac{I_k}{\pi k},\qquad
 I_k:=\int_0^{\pi/2}\sin^{k-1}\theta\,d\theta.
\]
Equivalently,
\[
 I_k=\frac12\mathrm{B}\left(\frac{k}{2},\frac12\right)
 =\frac{\sqrt\pi\,\Gamma(k/2)}{2\Gamma((k+1)/2)}
 =\frac{(k-2)!!}{(k-1)!!}
 \begin{cases}
  1 & \text{if $k$ is even},\\
  \pi/2 & \text{if $k$ is odd}.
 \end{cases}
\]
Both $a_k$ and the limiting probabilities $p_k$ of
\thmref{Thm:Intro-ZZ-Systole} decrease strictly with $k$. As $k\to\infty$,
\[
 I_k=\sqrt{\frac{\pi}{2k}}\left(1+\frac1{4k}+O(k^{-2})\right),
 \qquad
 a_k=\frac{1}{\sqrt{2\pi}\,k^{3/2}}
 \left(1+\frac1{4k}+O(k^{-2})\right).
\]
\end{lemma}

\begin{proof}
The substitution $x=\sin^2\theta$ gives the expressions for $I_k$
in terms of the beta and gamma functions. Integration by parts gives
\[
 I_k=\frac{k-2}{k-1}I_{k-2}\quad(k\ge3),\qquad
 I_1=\frac{\pi}{2},\quad I_2=1,
\]
which yields the double factorial formula.

For $k=2$ the formula for $c_{n,2}$ in
\propref{Prop:Zero-Zero-Siegel-Veech} gives $a_2=1/(2\pi)$.
For fixed $k\ge3$, the volume asymptotics in the proof of that
Proposition give $W_{n-k}/W_n\to\pi^{-k}$. Simplifying the factorials
in~\eqref{Eq:Zero-Zero-Siegel-Veech-Constant}, we obtain
\[
 \lim_{n\to\infty}\frac{2\pi c_{n,k}}{n^2}
 =\frac{\pi(k-2)}{4k(k-1)}\frac{W_k}{\pi^k}.
\]
By~\eqref{eq:v} and the double factorial formula above,
$W_k=2\pi^2v(k-4)=4\pi^{k-2}I_{k-2}$. The last limit thus equals
$I_k/(\pi k)$ by the recurrence for $I_k$.

Since $0<\sin\theta<1$ for $0<\theta<\pi/2$, we have $I_{k+1}<I_k$.
Thus, for $p_k=a_k/a_{\mathrm{tot}}$, we get
$p_{k+1}/p_k=a_{k+1}/a_k<k/(k+1)<1$.
The asymptotics follow from Stirling's formula.
\end{proof}

\section{An axiomatic Poisson criterion}
\label{Sec:Axiomatic-Poisson}

An ear on a flat sphere determines a point in the space of holonomies
and areas.  More generally, we may wish to record the shape of each
occurrence of a geometric configuration on a random surface.  The shapes
may themselves be points of a moduli space.  When do these points form
a Poisson process in the limit?

Fix a few disjoint regions in the space of shapes and count the
configurations in each.  To compute joint factorial moments of these
counts, we would like to cut out several configurations at once and
integrate over the resulting pieces.  Such a surgery may be possible
only for certain tuples.  Suppose, however, that outside a set of
surfaces of vanishing probability we can count every tuple this way.
It then suffices to show that the factorial moments on the remaining
surfaces tend to those of independent Poisson variables.  We need no
bound on the counts on the excluded surfaces.

\subsection{Configurations and the Poisson criterion}
\label{Sec:Poisson-Criterion}

Let $(\Omega_\kappa,\PP_\kappa)$ be probability spaces indexed by
$\kappa\to\infty$, and let $E$ be a locally compact second countable
Hausdorff space.  For $\omega\in\Omega_\kappa$, let
$\cC_\kappa(\omega)$ be a finite or countable collection of configurations.
Each $C\in\cC_\kappa(\omega)$ determines a parameter
\[
\tau_\kappa(C)\in E.
\]
The parameter includes whatever rescaling is needed to obtain a nontrivial
limit.  Record one point for each configuration by setting
\[
\eta_\kappa=\sum_{C\in\cC_\kappa(\omega)}\delta_{\tau_\kappa(C)}.
\]
For a Borel set $I\subset E$, write
\[
N_\kappa(I)=\eta_\kappa(I)=\#\{C\in\cC_\kappa(\omega): \tau_\kappa(C)\in I\}.
\]
We assume that all counts and tuple counts below are measurable and that
$\eta_\kappa$ is locally finite almost surely: it assigns finite mass to
every compact subset of $E$.

For ears, $\kappa=n$, $\Omega_n=\cQ_n$, and
$\PP_n=\mu_n/V_n$.  We index each ear by its pole-to-pole saddle connection
$\gamma\in\SC_{\mathrm{pp}}(q)$ and take
\[
E=\RR^2_\pm\times\RR_{\ge0},
\qquad
\tau_n(\gamma)=(\mathbf v_n(\gamma),U_n(\gamma)).
\]
Thus a point records normalized holonomy and area.  Local finiteness
follows since a fixed surface has only finitely many saddle connections
of bounded length.

Let $\calN(E)$ denote the space of locally finite point measures on $E$,
allowing repetitions among their points.  We equip it with the vague
topology, the weakest topology for which $\nu\mapsto\int_E f\,d\nu$ is
continuous for every $f\in C_c(E)$; see, for example,
\cite[\S4.1]{Kallenberg17}.  Convergence of random point measures below
means convergence in distribution for this topology.

Let $\Lambda$ be a locally finite Borel measure on $E$.  A point process
$\eta$ is a Poisson point process with intensity $\Lambda$, written
$\eta\sim\operatorname{PPP}(\Lambda)$, if, for any pairwise disjoint
Borel sets $I_1,\dots,I_m$ of finite $\Lambda$-measure, the counts
$\eta(I_1),\dots,\eta(I_m)$ are independent Poisson random variables with
means $\Lambda(I_1),\dots,\Lambda(I_m)$.  In the ear example the candidate
intensity is
\[
d\Lambda_{\mathrm{hol},U}(\mathbf v,u)
=\frac{1}{2\pi^2}\,dm_\pm(\mathbf v)\,e^{-u}\,du.
\]
The first-moment calculation identifies the intensity; higher joint
moments are needed to establish the Poisson law.

Factorial moments are the expected numbers of ordered choices of distinct
configurations.  For example, if $I,J\subset E$ are disjoint regions with
finite counts, then
\[
N_\kappa(I)\bigl(N_\kappa(I)-1\bigr)N_\kappa(J)
\]
counts ordered choices of two distinct configurations with parameters in
$I$ and one with parameter in $J$.  Disjointness of $I$ and $J$ says
nothing about how the three configurations meet on the surface.
A surgery might require them to be disjoint, or it might impose further
conditions on the tuple as a whole.

\begin{samepage}
\begin{definition}[Admissible tuples]
Fix pairwise disjoint Borel sets $\mathbf I=(I_1,\dots,I_m)$ in $E$\label{Def:Disjoint-Tuple-Count}
with finite counts almost surely, and let $\mathbf r=(r_1,\dots,r_m)\in\Nzero^m$.
For each $j$, choose in order $r_j$ distinct configurations with
parameters in $I_j$.  The total number of such tuples is
\[
\prod_{j=1}^m\bigl(N_\kappa(I_j)\bigr)_{r_j},
\qquad (x)_r=x(x-1)\cdots(x-r+1),\quad (x)_0=1.
\]
In each application we specify which of these tuples are
\emph{admissible}.  We denote their number by
$D_{\kappa,\mathbf r}(\mathbf I)=D_{\kappa,\mathbf r}(I_1,\dots,I_m)$.
\end{definition}
\end{samepage}

In our application a tuple is admissible if the corresponding ears
have pairwise disjoint interiors.

\begin{definition}[Test regions]
\label{Def:Approximating-Test-Class}
A \emph{test region} is a Borel set $I\subset E$ with compact closure
and $\Lambda(\partial I)=0$.  A family $\mathcal T$ of test regions is
a \emph{test class} for $\Lambda$ if it satisfies the approximation
condition stated after \thmref{Thm:Axiomatic-Poisson}.
\end{definition}

The condition $\Lambda(\partial I)=0$ ensures that the limiting process
almost surely has no point on the boundary of $I$.  A Borel set satisfying
this condition is called a \emph{continuity set} for $\Lambda$.

\begin{definition}[Geometric and moment hypotheses]
\label{Def:Poisson-Axioms}
Fix pairwise disjoint Borel sets $\mathbf I=(I_1,\dots,I_m)$ with
$\Lambda(I_j)<\infty$ and $N_\kappa(I_j)<\infty$ almost surely.
We ask for a measurable bad set $\Bad_\kappa(\mathbf I)$ with complement
\[
\Gen_\kappa(\mathbf I)=\Omega_\kappa\setminus\Bad_\kappa(\mathbf I)
\]
such that the following conditions hold.

\begin{enumerate}[({A}1)]
\item The bad set has vanishing probability:
$\PP_\kappa(\Bad_\kappa(\mathbf I))\to0$.

\item On the good set every tuple is admissible: for every
$\mathbf r\in\Nzero^m$,
\[
D_{\kappa,\mathbf r}(\mathbf I)
=\prod_{j=1}^m\bigl(N_\kappa(I_j)\bigr)_{r_j}
\quad\text{almost surely on }\Gen_\kappa(\mathbf I).
\]

\item For every $\mathbf r\in\Nzero^m$, the expected number of admissible
tuples on the good set satisfies
\[
\EE_\kappa\!\left[D_{\kappa,\mathbf r}(\mathbf I)\,
\mathbf 1_{\Gen_\kappa(\mathbf I)}\right]
\longrightarrow\prod_{j=1}^m\Lambda(I_j)^{r_j}.
\]
\end{enumerate}
\end{definition}

The good set may depend on the regions.  In this formulation we use the
same good set for all moment orders, although this requirement can be
relaxed; see the remark at the end of \secref{Sec:Poisson-Criterion-Proof}.
We take the limits with the regions and orders fixed.  In (A3) we may
equivalently take the conditional expectation
of $D_{\kappa,\mathbf r}(\mathbf I)$ given $\Gen_\kappa(\mathbf I)$,
since by (A1) the probability of the good set tends to one.

\begin{theorem}[Axiomatic Poisson limit]
\label{Thm:Axiomatic-Poisson}
Let $I_1,\dots,I_m$ be pairwise disjoint Borel subsets of $E$ with
$\Lambda(I_j)<\infty$ and $N_\kappa(I_j)<\infty$ almost surely.
If (A1)--(A3) of \defref{Def:Poisson-Axioms} hold for this family, then,
for every
$k_1,\dots,k_m\in\Nzero$, we have
\[
\PP_\kappa\big(N_\kappa(I_1)=k_1,\dots,N_\kappa(I_m)=k_m\big)
\longrightarrow
\prod_{j=1}^m e^{-\Lambda(I_j)}\frac{\Lambda(I_j)^{k_j}}{k_j!}.
\]
If (A1)--(A3) hold for every finite family of pairwise disjoint relatively
compact open sets with boundaries of $\Lambda$-measure zero, then, in the
vague topology on $\calN(E)$,
\[
\eta_\kappa\Longrightarrow\operatorname{PPP}(\Lambda).
\]
The same joint count limit then holds for all finite families of pairwise
disjoint test regions.  For these conclusions it also suffices to verify
(A1)--(A3) for every finite family of pairwise disjoint regions in a
test class for $\Lambda$.
\end{theorem}

The first assertion concerns a single family of regions.  It requires
neither relative compactness nor a condition on their boundaries.

\paragraph{\textit{Using a smaller family of regions.}}
If we verify (A1)--(A3) for every finite family of pairwise disjoint
open test regions, no further approximation argument is needed.
Sometimes, however, it is much easier to calculate factorial moments
for a smaller family of regions, such as boxes.  To use such a family
$\mathcal T$, we require the following approximation property.
Given a test region $I$ and $\epsilon>0$, we must be able to choose
finitely many pairwise disjoint
$U_1,\dots,U_r\in\mathcal T$ contained in $I$ and cover the remainder
by finitely many $V_1,\dots,V_s\in\mathcal T$ with
\[
I\setminus\bigcup_{a=1}^r U_a\subset\bigcup_{b=1}^s V_b,
\qquad
\sum_{b=1}^s\Lambda(V_b)<\epsilon.
\]
Either family may be empty, and the $V_b$ may overlap.
The open test regions form a test class.  In $\RR^d$ with a locally
integrable intensity density, bounded open boxes already suffice.

\smallskip
\paragraph{\textit{Application to ears.}}
We use products $\calB\times[\alpha,\beta)$ prescribing ranges of
normalized holonomy and area, where $\calB\subset\RR^2_\pm$ is Borel
and bounded, $m_\pm(\partial\calB)=0$, and $0\le\alpha<\beta<\infty$.
For odd $n$ we verify the three hypotheses for ears as follows.
Given finitely many disjoint such products, choose $M$ larger than all
the normalized holonomy norms in their union.  On the good set
$\Gen_n(M)$ of \defref{Def:Bad-Set}, each ear in these regions has
height greater than $\log n/n$.
\begin{center}
\begin{tabular}{@{}ll@{}}
Input & Verification for ears \\
\hline
(A1) Vanishing bad-set probability & \propref{Prop:Bad-Set-Volume} \\
(A2) All tuples are admissible & \corref{Cor:Good-Set-Disjointness} \\
(A3) Factorial-moment limits & \propref{Prop:Factorial-Moments-Regions} \\
\end{tabular}
\end{center}
For large $n$ the height bound ensures that these ears have pairwise
disjoint interiors almost surely, as required in (A2).  It also gives us
room to perform the surgery used in (A3): removing one ear may decrease
the heights of the others, but by \corref{Cor:Successive-Ear-Removal}
we can still remove any fixed number of them in succession for all
sufficiently large $n$.  We apply the criterion in
\corref{Cor:Poisson-Limits} to prove \thmref{Thm:Intro-Holonomy-Area-Poisson}.

\subsection{Proof of the criterion}
\label{Sec:Poisson-Criterion-Proof}

The probabilistic step is Brun's method: mixed factorial moments with the
Poisson values determine independent Poisson counts.  We include the
inclusion--exclusion proof; the one-variable factorial-moment inversion
inequalities appear in~\cite[Proposition~5.2.V]{DaleyVereJones03}.

\begin{lemma}[Brun's method]
\label{Lem:Brun-Method}
Let $\mathbf N_\kappa=(N_{\kappa,1},\dots,N_{\kappa,m})$ be random vectors with values in $\Nzero^m$.  Suppose that there are $\lambda_1,\dots,\lambda_m\ge0$ such that, for every $\mathbf r\in\Nzero^m$,
\[
\EE_\kappa\left[\prod_{j=1}^m(N_{\kappa,j})_{r_j}\right]\longrightarrow\prod_{j=1}^m\lambda_j^{r_j}.
\]
Then $\mathbf N_\kappa$ converges in distribution to a vector of independent Poisson random variables with means $\lambda_1,\dots,\lambda_m$.
\end{lemma}

\begin{proof}
Fix $\mathbf k=(k_1,\dots,k_m)\in\Nzero^m$.  We will bound its point
probability between finite inclusion--exclusion sums.  With the convention
$\binom{x}{a}=0$ if $a>x$, set, for an integer $L\ge0$,
\[
B_L(\mathbf x,\mathbf k)=\sum_{|\mathbf r|\le L}(-1)^{|\mathbf r|}\prod_{j=1}^m\binom{x_j}{k_j+r_j}\binom{k_j+r_j}{k_j},
\qquad \mathbf x\in\Nzero^m,
\]
where $\mathbf r\in\Nzero^m$ and $|\mathbf r|=\sum_j r_j$.
If some $x_j<k_j$, then $B_L(\mathbf x,\mathbf k)=0$.  Otherwise, by
Vandermonde's identity,
\[
B_L(\mathbf x,\mathbf k)=\prod_{j=1}^m\binom{x_j}{k_j}\sum_{a=0}^L(-1)^a\binom{\sum_j(x_j-k_j)}{a}.
\]
The Bonferroni inequalities give
\[
B_{2L+1}(\mathbf x,\mathbf k)\le \mathbf 1_{\{\mathbf x=\mathbf k\}}\le B_{2L}(\mathbf x,\mathbf k).
\]
Taking expectations and using
\[
\binom{N_{\kappa,j}}{k_j+r_j}\binom{k_j+r_j}{k_j}
=
\frac{(N_{\kappa,j})_{k_j+r_j}}{k_j!r_j!},
\]
we obtain
\[
\lim_{\kappa\to\infty}\EE_\kappa[B_L(\mathbf N_\kappa,\mathbf k)]
=
\prod_{j=1}^m\frac{\lambda_j^{k_j}}{k_j!}
\sum_{|\mathbf r|\le L}(-1)^{|\mathbf r|}\prod_{j=1}^m\frac{\lambda_j^{r_j}}{r_j!}.
\]
With $\lambda=\lambda_1+\cdots+\lambda_m$, the last sum is
$\sum_{a=0}^L(-\lambda)^a/a!$.  The odd truncations bound the liminf of
the point probabilities from below, and the even truncations bound the
limsup from above.  Letting $L\to\infty$ in these bounds yields
\[
\PP_\kappa(\mathbf N_\kappa=\mathbf k)
\longrightarrow
\prod_{j=1}^m e^{-\lambda_j}\frac{\lambda_j^{k_j}}{k_j!}.
\]
Since the limiting point masses sum to one, this proves the lemma.
\end{proof}

\begin{proof}[Proof of \thmref{Thm:Axiomatic-Poisson}]
Fix $\mathbf I=(I_1,\dots,I_m)$ satisfying (A1)--(A3) and write
$G_\kappa=\Gen_\kappa(\mathbf I)$.  By (A1), $\PP_\kappa(G_\kappa)\to1$.
Thus for all sufficiently large $\kappa$ we may condition on $G_\kappa$.
By (A2) and (A3), for every $\mathbf r\in\Nzero^m$,
\[
\EE_\kappa\!\left[\prod_{j=1}^m\bigl(N_\kappa(I_j)\bigr)_{r_j}
  \,\middle|\,G_\kappa\right]
=\frac{\EE_\kappa[D_{\kappa,\mathbf r}(\mathbf I)\mathbf1_{G_\kappa}]}
       {\PP_\kappa(G_\kappa)}
\longrightarrow\prod_{j=1}^m\Lambda(I_j)^{r_j}.
\]
By \lemref{Lem:Brun-Method}, the counts therefore converge jointly under
the conditional law to independent Poisson variables with means
$\Lambda(I_1),\dots,\Lambda(I_m)$.  The same holds without conditioning,
since for any event $B$,
\[
\left|\PP_\kappa(B)-\PP_\kappa(B\mid G_\kappa)\right|
\le \PP_\kappa(G_\kappa^c)\longrightarrow0.
\]

Now suppose that (A1)--(A3) hold for every finite disjoint family in a test
class $\mathcal T$.  The joint count limit also holds for pairwise
disjoint finite unions of disjoint elements of $\mathcal T$: apply the
first assertion to all the constituent sets and sum the limiting
independent Poisson variables.

Let $I_1,\dots,I_m$ be pairwise disjoint test regions and fix
$\epsilon>0$.
By the approximation property of $\mathcal T$, choose inner approximations
$I_j^-$, each a finite disjoint union of members of $\mathcal T$, and
finitely many $V_{j,b}\in\mathcal T$ such that
\[
I_j^-\subset I_j,
\qquad
I_j\setminus I_j^-\subset\bigcup_b V_{j,b},
\qquad
\sum_{j,b}\Lambda(V_{j,b})<\epsilon.
\]
The inner approximations $I_1^-,\dots,I_m^-$ are pairwise disjoint, so their
counts converge to independent Poisson variables.  For each covering
region, the one-region case gives
\[
\lim_{\kappa\to\infty}\PP_\kappa\big(N_\kappa(V_{j,b})>0\big)
=
1-e^{-\Lambda(V_{j,b})}
\le \Lambda(V_{j,b}).
\]
The vectors of counts on $I_j$ and on $I_j^-$ agree unless some covering
region contains a point.  A union bound therefore gives
\[
\limsup_{\kappa\to\infty}
\PP_\kappa\left(\exists j:\ N_\kappa(I_j)\ne N_\kappa(I_j^-)\right)
\le
\sum_{j,b}\Lambda(V_{j,b})
<\epsilon.
\]
Also $0\le\Lambda(I_j)-\Lambda(I_j^-)<\epsilon$.  Poisson probabilities
are continuous in their means, so letting $\epsilon\to0$ proves the claimed
joint count convergence.  The covering regions may overlap, and their
good sets need not agree: only the individual count limits enter this bound.
In particular, it requires no unconditional first-moment estimate.

Refining overlapping regions into disjoint pieces gives joint count
convergence for arbitrary finite families of relatively compact Borel sets
whose boundaries have $\Lambda$-measure zero.  The point-process
convergence criterion
\cite[Theorem~11.1.VII]{DaleyVereJones08} then gives
\[
\eta_\kappa\Longrightarrow\operatorname{PPP}(\Lambda).
\]

It remains to justify the stated choices of test regions.  On a locally
compact second countable Hausdorff space, regularity of $\Lambda$ gives
relatively compact open neighborhoods with boundary of measure zero:
one may take superlevel sets of continuous compactly supported functions,
avoiding the countably many levels of positive measure.  Given a test
region $I$, use $\Lambda(\partial I)=0$ to choose a compact
$K\subset\operatorname{int} I$ with $\Lambda(I\setminus K)<\epsilon/2$,
and such an open neighborhood $U$ with
$K\subset U\subset\overline U\subset\operatorname{int} I$.
The compact set $\overline I\setminus U$ has measure less than
$\epsilon/2$, so it is contained in a relatively compact open set $V$
with $\Lambda(\partial V)=0$ and $\Lambda(V)<\epsilon$.  Thus $U$ and $V$
give the required approximation.  If $\Lambda(I)=0$, take no inner region
and cover $\overline I$ by $V$ alone.

For open boxes in $\RR^d$, take a fine grid in a large box containing
$\overline I$, and retain the interiors of the cells whose closures lie
in $\operatorname{int} I$.  The omitted portion lies in the cells meeting
$\partial I$ and on finitely many grid faces.  Slightly enlarged boundary
cells have bounded overlap and lie in a shrinking neighborhood of
$\partial I$, so their total measure tends to zero with the mesh size.
The grid faces have measure zero and can be covered by finitely many thin
open boxes of arbitrarily small total measure.  This proves the required
approximation for open boxes.  Using the same grid with half-open cells
also proves it for half-open boxes.
\end{proof}

\begin{remark*}
The good set may even depend on an upper bound for the moment orders.
For each fixed $s$, it suffices to choose a good set $G_{\kappa,s}$
of probability tending to one for which (A2) and (A3) hold
simultaneously for all $|\mathbf r|\le s$.
Indeed, fix a vector of counts $\mathbf k$ and a truncation order $L$.
The two Bonferroni sums in the proof of \lemref{Lem:Brun-Method} involve
only factorial moments of total order at most
\[
s=|\mathbf k|+2L+1.
\]
Condition on $G_{\kappa,s}$ in both bounds.  As in the proof of
\thmref{Thm:Axiomatic-Poisson}, the conditional moments have the
required limits and removing the conditioning changes the point
probability by $o(1)$.  We let $L\to\infty$ only after taking the
limits in $\kappa$.
\end{remark*}

\subsection{Lengths and other functions of configurations}
\label{Sec:Poisson-Pushforwards}

We often want to retain only a length or another geometric quantity.
For ears, the projection $(\mathbf v,u)\mapsto\mathbf v$ records the
normalized holonomy, while the map
\[
(\mathbf v,u)\longmapsto\|\mathbf v\|,\qquad \mathbf v\ne0,
\]
records the normalized circumference.  Excluding $\mathbf v=0$ makes
no difference, since no saddle connection has zero length and the
limiting intensity gives this set measure zero.  Restricting either
map further to $u\ge A$ gives the corresponding area-filtered process.

There are two ways to obtain the Poisson limit.  One can apply
\thmref{Thm:Axiomatic-Poisson} directly to the new parameter in a locally
compact second countable Hausdorff space.  Check that the new counts and
tuple counts are measurable, the projected process is locally finite
almost surely, and its pushforward intensity is locally finite.
The hypotheses (A1)--(A3) are checked on inverse images of finite families
of disjoint relatively compact open sets whose boundaries have zero
pushforward intensity.  These inverse images need not be relatively
compact or have boundaries of zero $\Lambda$-measure.

Alternatively, one can start from convergence of the joint process.
Here a truncation may be needed: ears with arbitrarily large normalized
area can still have holonomy in a fixed compact set, and vague convergence
does not control configurations whose parameters escape every compact
subset of $E$.  The next corollary asks for an unconditional first-moment
bound on this omitted part.  It also explicitly assumes local finiteness
of the projected process: local finiteness on $E$ alone does not guarantee
finite counts on a noncompact preimage.

\begin{corollary}[Functions of the parameters]
\label{Cor:Admissible-Pushforward}
Assume $\eta_\kappa\Longrightarrow\operatorname{PPP}(\Lambda)$ on
$\calN(E)$, as in \thmref{Thm:Axiomatic-Poisson}.  Let $F$ be a locally
compact second countable Hausdorff space, let $E_0\subset E$ be Borel, and
let $T:E_0\to F$ be Borel.  Suppose that
\[
\Lambda_T:=T_*(\Lambda|_{E_0})
\]
is locally finite, and that the point processes
\[
\zeta_\kappa
:=
\sum_{\substack{C\in\cC_\kappa(\omega)\\ \tau_\kappa(C)\in E_0}}
\delta_{T(\tau_\kappa(C))}
\]
are locally finite almost surely.  Suppose also that, for every relatively
compact Borel set $J\subset F$ with $\Lambda_T(\partial J)=0$, writing
\[
I=E_0\cap T^{-1}(J),
\]
there are relatively compact Borel sets $I_L\subset I$ with
$\Lambda(\partial I_L)=0$ such that
\[
\Lambda(I\setminus I_L)\longrightarrow0
\]
and
\[
\lim_{L\to\infty}\limsup_{\kappa\to\infty}
\EE_\kappa\big[N_\kappa(I)-N_\kappa(I_L)\big]=0.
\]
Then
\[
\zeta_\kappa\Longrightarrow\operatorname{PPP}(\Lambda_T)
\]
in the vague topology on $\calN(F)$.
\end{corollary}

\begin{proof}
Let $J_1,\dots,J_m\subset F$ be pairwise disjoint relatively compact Borel
sets with $\Lambda_T(\partial J_j)=0$.  Set
\[
I_j=E_0\cap T^{-1}(J_j).
\]
Choose $I_{j,L}\subset I_j$ as in the hypothesis.  For fixed $L$, these
are disjoint relatively compact sets with $\Lambda(\partial I_{j,L})=0$.
The assumed convergence of $\eta_\kappa$ therefore implies that the vector
\[
  \big(N_\kappa(I_{1,L}),\dots,N_\kappa(I_{m,L})\big)
  \]
converges to independent Poisson variables with means $\Lambda(I_{j,L})$.
These means tend to $\Lambda_T(J_j)$.  If two counts differ, at least
one point has been discarded. Thus
\[
\PP_\kappa\left(\exists j:\ N_\kappa(I_j)\ne N_\kappa(I_{j,L})\right)
\le
\sum_{j=1}^m
\EE_\kappa\big[N_\kappa(I_j)-N_\kappa(I_{j,L})\big].
\]
By the tail assumption, the right-hand side tends to zero when we take first
$\limsup_{\kappa\to\infty}$ and then $L\to\infty$.  Comparing with the
truncated vector, as in the preceding proof, gives
\[
\big(\zeta_\kappa(J_1),\dots,\zeta_\kappa(J_m)\big)
\Longrightarrow
\big(\operatorname{Pois}(\Lambda_T(J_1)),\dots,\operatorname{Pois}(\Lambda_T(J_m))\big),
\]
with independent coordinates.  The same point-process convergence criterion gives the vague convergence.
\end{proof}

We will use \corref{Cor:Admissible-Pushforward} to deduce
Corollaries~\ref{Cor:Intro-Holonomy-Scalar} and~\ref{Cor:Intro-Poisson-Area}
from \thmref{Thm:Intro-Holonomy-Area-Poisson}.
For the projection to holonomy, a bounded Borel region $J\subset\RR^2_\pm$
with $m_\pm(\partial J)=0$ has preimage $I=J\times\RR_{\ge0}$.
Take $I_L=J\times[0,L]$.  The exponential area density gives
$\Lambda_{\mathrm{hol},U}(I\setminus I_L)\to0$, and
\lemref{Lem:Area-Tail}, applied to $\overline J$, supplies the first-moment
bound.  The same area truncation applies to normalized circumferences and
to the area-filtered processes; see \corref{Cor:Poisson-Limits}.
Ear height is also a function of the joint parameters,
$h=u/(\sqrt2\,\|\mathbf v\|)$, for $\mathbf v\ne0$ and $u>0$.
To prove \thmref{Thm:Intro-Poisson-Heights}, we apply \corref{Cor:Admissible-Pushforward}
to this map. We verify the required truncation estimate in the proof of
\thmref{Thm:Height-Order-Statistics}.

\section{Tall ears and the bad set}
\label{Sec:Bad-Set}

We begin the proof of \thmref{Thm:Intro-Holonomy-Area-Poisson} by
verifying Hypotheses (A1) and (A2) of \defref{Def:Poisson-Axioms}.
We need a set of probability tending to one on which ears of small
circumference have disjoint interiors.  We obtain
this by comparing height and circumference.  Ears that are sufficiently tall relative to their
circumference cannot overlap, and the Siegel--Veech formula of
\secref{Sec:Pocket-Siegel-Veech} shows that, with high probability, every ear
of circumference at most $B/n$ has this property, for each fixed $B>0$.

For the geometric discussion, we work on the full-measure locus described in
\cite[\S2.1 and Proposition~2.1]{Athreya:Eskin:Zorich}.  On this locus the
boundary of each ear in $X$ is a single saddle
connection from the unique zero to itself, and distinct ears have
nonparallel directions.  See also
\cite{Masur:Zorich,Boissy:configurations} for the underlying classification.

Recall from \defref{Def:Tall-Ear} that the ear $C_\gamma$ is tall if
$h_q(C_\gamma)>|\gamma|_q$. We call $\gamma$ its \emph{top} and the
boundary saddle connection from the unique zero to itself its
\emph{bottom}. The top, including its two poles, lies in the interior
of the ear as a subset of $X$.

\begin{proposition}[Intersection of tall ears]
\label{Prop:Tall-Ears-Intersection}
For $\mu_n$-almost every $(X,q)\in\cQ_n$, two distinct tall ears have disjoint
interiors and can intersect only at the unique zero of $q$.
\end{proposition}

\begin{proof}
Let $C_1$ and $C_2$ be distinct tall ears on the full-measure locus above,
with tops $\gamma_1$ and $\gamma_2$, and assume
$|\gamma_1|_q\le |\gamma_2|_q$.  If their interiors overlap, a regular closed
geodesic in $C_1$ meets the interior of $C_2$.  Their directions are
nonparallel, so this geodesic crosses the bottom of $C_2$ transversely.
Being regular, it avoids the poles and traverses the height of $C_2$ twice
before returning through the bottom.  Indeed, unfolding across the top gives
a cylinder of height $2h_q(C_2)$, and the segment between entry and exit
lifts to a segment joining its two boundary components.  Its length is therefore at least
$2h_q(C_2)$, whereas the entire closed geodesic has length
\[
2|\gamma_1|_q\le 2|\gamma_2|_q<2h_q(C_2).
\]
This contradiction proves disjointness of the interiors.

Since their tops lie in their interiors, the ears can meet only along
their bottoms.
An intersection of the bottoms away from the zero would be transverse,
since their directions are nonparallel, and would force the adjacent
cylinder interiors to overlap.  Hence they can meet only at the unique zero.
\end{proof}

It remains to exclude ears with both small circumference and small height.
We use the height cutoff $\log n/n$, whose ratio to the circumference bound
$B/n$ tends to infinity.
This leaves room for the height changes caused by removing any fixed number
of short ears, as \corref{Cor:Successive-Ear-Removal} will show.
The cutoff is still small enough that the excluded set has vanishing
probability.

\begin{definition}[Bad and good sets]
\label{Def:Bad-Set}
Fix $B>0$.  Define $\Bad_n(B)\subseteq\cQ_n$ to be the set of $(X,q)$ containing an ear $C_\gamma$ such that
\[
|\gamma|_q\le\frac{B}{2n}
\qquad\text{and}\qquad
h_q(C_\gamma)\le\frac{\log n}{n}.
\]
Define
\[
\Gen_n(B):=\cQ_n\setminus\Bad_n(B).
\]
\end{definition}

The area-threshold formula from \secref{Sec:Pocket-Siegel-Veech} gives the
required estimate by counting these ears with multiplicity.

\begin{proposition}[Volume of the bad set]
\label{Prop:Bad-Set-Volume}
For every fixed $B>0$ and every odd $n>4$,
\[
\frac{\mu_n\big(\Bad_n(B)\big)}{\Vol\cQ(n-4,-1^n)}
\le
\frac{2B^3}{3\pi}
\frac{(n-1)(n-3)}{n^2}
\frac{\log n}{n}.
\]
In particular,
\[
\PP_n\big(\Gen_n(B)\big)\longrightarrow1.
\]
\end{proposition}

\begin{proof}
Let $Z_n(q)$ be the number of ears satisfying the two inequalities in
\defref{Def:Bad-Set}.  Then
$\PP_n(\Bad_n(B))\le\EE_n[Z_n]$.
Write $w=\ell_q(C)$ and $x=2\Area_q(C)$ for the circumference and area
fraction of an ear.  By \thmref{Thm:Siegel-Veech-Area}, the expected number
with $w\le L$ and $x\ge s$ is
\[
\frac{n(n-1)}{2\pi}(1-s)^{n-3}L^2,
\qquad 0\le s<1.
\]
Taking differences in both variables, we see that the joint mean counting
measure has density
\[
\frac{n(n-1)(n-3)}{\pi}\,w(1-x)^{n-4}\,dw\,dx,
\qquad w>0,\quad 0<x<1.
\]
Since $x=2wh$, changing from area fraction to height gives
\begin{equation}
\label{Eq:Ear-Circumference-Height-Intensity}
\frac{2n(n-1)(n-3)}{\pi}\,
w^2(1-2wh)^{n-4}\,dw\,dh,
\qquad w,h>0,\quad 2wh<1.
\end{equation}
In particular, the cutoff boundaries have zero mean measure.
Using $(1-2wh)^{n-4}\le1$ on its support and enlarging the integration
domain to the full rectangle $0<w\le B/n$, $0<h\le\log n/n$, we obtain
\[
\begin{aligned}
\PP_n(\Bad_n(B))
&\le \frac{2n(n-1)(n-3)}{\pi}
\int_0^{B/n}w^2\,dw\int_0^{\log n/n}dh\\
&=\frac{2B^3}{3\pi}
\frac{(n-1)(n-3)}{n^2}\frac{\log n}{n}.
\end{aligned}
\]
The right-hand side tends to zero for fixed $B$.
\end{proof}

Thus the probability estimate (A1) in \defref{Def:Poisson-Axioms} holds for
this choice of good set.  Every short ear on the good set has height above
the cutoff.  We now show that the corresponding ears have pairwise
disjoint interiors almost surely, which verifies (A2) in our application.

\begin{corollary}[Disjointness on the good set]
\label{Cor:Good-Set-Disjointness}
Fix $B>0$.  For every sufficiently large odd $n$ and every $(X,q)\in\Gen_n(B)$,
each ear whose top saddle connection satisfies
\[
|\gamma|_q\le\frac{B}{2n}
\]
is tall.  Consequently, for $\mu_n$-almost every $(X,q)\in\Gen_n(B)$, every finite collection of such ears has pairwise disjoint interiors.
\end{corollary}

\begin{proof}
Choose $n$ so large that $B/2\le\log n$.  For $(X,q)\in\Gen_n(B)$, every
ear with $|\gamma|_q\le B/(2n)$ satisfies
\[
h_q(C_\gamma)>\frac{\log n}{n}\ge\frac{B}{2n}\ge|\gamma|_q.
\]
Thus these ears are tall, and \propref{Prop:Tall-Ears-Intersection} gives
the last assertion.
\end{proof}

\begin{corollary}[Total area of the tall ears]
\label{Cor:Total-Tall-Ear-Area}
Let $A_{\mathrm{tall}}(q)$ be the sum of the areas of all tall ears on
$(X,q)\in\cQ_n$. For every odd integer $n>4$,
\[
\EE_n[A_{\mathrm{tall}}(q_n)]=\frac{n}{2\pi(n-2)}
\longrightarrow\frac{1}{2\pi}
\qquad (n\to\infty,\ n\text{ odd}).
\]
Since the sphere has area $1/2$, the expected fraction occupied by tall
ears tends to $1/\pi$.
\end{corollary}

\begin{proof}
Write $w$ for the circumference of an ear and $x=2wh$ for its area
fraction. Its top has length $w/2$, so the tallness condition $h>w/2$
is equivalent to $w^2<x$. By \propref{Prop:Tall-Ears-Intersection},
the sum of the areas is almost surely the area of the union.
Using the joint density of $w,x$ in the proof of
\propref{Prop:Bad-Set-Volume} and weighting each ear by its area $x/2$ gives
\[
\begin{aligned}
\EE_n[A_{\mathrm{tall}}(q_n)]
&=\frac{n(n-1)(n-3)}{\pi}
  \int_0^1\frac{x}{2}(1-x)^{n-4}
            \left(\int_0^{\sqrt{x}}w\,dw\right)dx\\
&=\frac{n(n-1)(n-3)}{4\pi}\int_0^1 x^2(1-x)^{n-4}\,dx
 =\frac{n}{2\pi(n-2)}.
\end{aligned}
\]
In the last equality we used
$\int_0^1 x^2(1-x)^{n-4}\,dx=2/[(n-1)(n-2)(n-3)]$.
\end{proof}

\section{Removing and gluing ears}
\label{Sec:Ear-Surgery}

It remains to verify Hypothesis (A3) in the proof of
\thmref{Thm:Intro-Holonomy-Area-Poisson}. In
\secref{Sec:Factorial-Moments} we will compute factorial moments by
removing an ordered collection of ears and integrating over the resulting
pieces, a smaller minimal sphere and one pillowcase for each removed ear.  Removing an ear also changes the zero at
its bottom, so disjointness of the interiors alone does not guarantee
that the other ears remain unchanged.  We describe the removal and its inverse, control their
effect on the remaining ears, and count the possible inverse gluings.
No component is rescaled.

\subsection{The surgery}
\label{Sec:Ear-Surgery-Construction}

Let $C$ be an ear on a minimal sphere $S$ with an odd number $n\ge7$ of poles.
Write $d=n-4$ for the order of its zero $z$, and put
$a=|\gamma_C|$, where $\gamma_C$ is the top of $C$.
For almost every $S$, the bottom of $C$ is a single saddle connection
from $z$ to itself, of length $2a$.
We first describe the removal and its inverse on the sphere, then justify
the merging and splitting of the zero on the orienting double cover.

\begin{figure}[htbp]
\centering
\includegraphics[width=\linewidth]{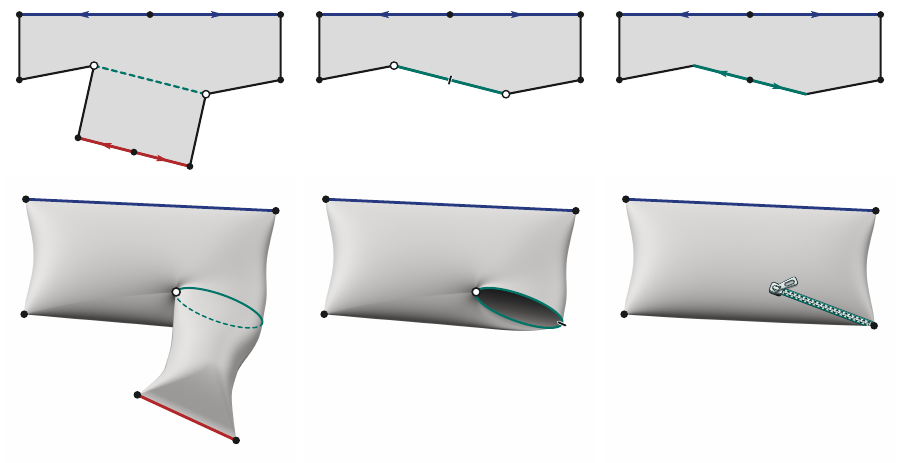}
\caption{A sphere with an ear (left), the surface obtained by cutting
off the ear (middle), and the sphere obtained by zipping the boundary
(right).  The top row shows planar unfoldings and the bottom row shows
schematic views of the corresponding flat surfaces.  The white circles
in each of the first two unfoldings represent the same simple zero, which
becomes regular after zipping.  In our setting the initial zero has odd
order $d\geq 3$; zipping leaves a zero of order $d-1$, which must then
be merged with the new pole.}
\label{Fig:Ear-Cutting-Zipping}
\end{figure}

\paragraph{\textit{Removing an ear.}}
Cut off $C$ along its bottom.  On the boundary circle of the remaining
component, mark the point opposite $z$.  This divides the boundary into
two segments of length $a$, which we identify isometrically, matching
their endpoints.  This \emph{zipping} closes the boundary.  The two poles
of $C$ have disappeared, and $z$ has been replaced by a zero $Z$ of
order $d-1$ and a newborn pole $P$.  They are joined by a saddle connection
$\sigma$ of length $a$, with the same unoriented holonomy as $\gamma_C$.
Thus the zipped sphere belongs to $\cQ(n-5,-1^{n-1})$.
Figure~\ref{Fig:Ear-Cutting-Zipping} illustrates these first two steps.

We now contract $\sigma$, merging $Z$ with $P$ into a zero of order
$d-2$.  The resulting sphere $S'$ belongs to
$\cQ(n-6,-1^{n-2})$.  For almost every initial sphere this contraction
is defined all the way to the merging endpoint and preserves area,
as we verify below.

We also zip the boundary of the removed ear, using the same two marked
points.  This produces a pillowcase $\Pi$.  Its poles $P_1,P_2$ are the
original top poles, with the smaller original label assigned to $P_1$;
the two new poles $P_4,P_3$ come respectively from $z$ and its opposite
point on the bottom.  The top remains $\gamma_C$, and the opposite
saddle connection joins $P_3$ to $P_4$, also with length $a$.
The pillowcase retains the height and twist of $C$, so
\[
\Area(\Pi)=\Area(C)=2a\,h(C),
\qquad \Area(S')+\Area(\Pi)=\Area(S).
\]
Thus removal gives the disconnected pair $S'\sqcup\Pi$; zipping and merging
preserve the area of the remainder.

\begin{figure}[htbp]
\centering
\includegraphics[width=0.95\linewidth]{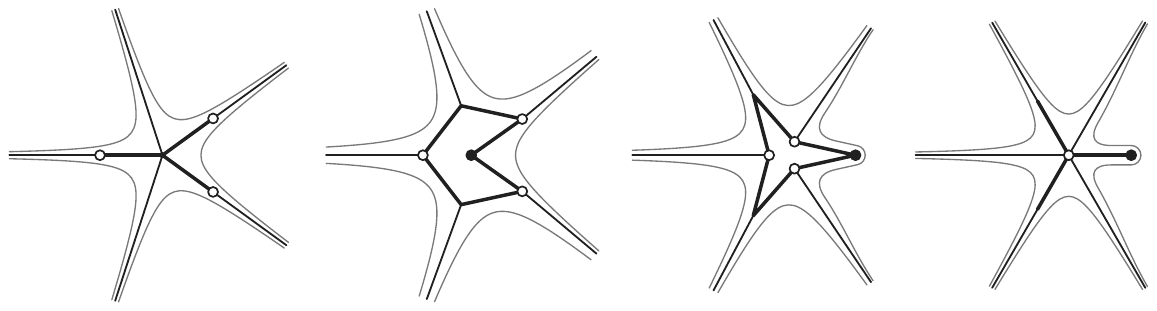}
\caption{Splitting a zero of odd degree $k$ into a zero and a simple pole.
Each sector on the left has flat angle $\pi$. All the lines in the
four pictures represent the same direction in the flat metric. The
$(k+3)/2$ slit endpoints come together to form the single zero $Z$ of
order $k+1$. The black vertex becomes the simple pole.}
\label{Fig:Ear-Zero-Splitting}
\end{figure}

\paragraph{\textit{Adding an ear.}}
Conversely, take a minimal sphere $S'$ with an odd number $n'=n-2\ge5$ of poles and a
pillowcase $\Pi$ with a distinguished top $\gamma$ joining $P_1,P_2$.
Put $a=|\gamma|$.  Split the zero of order $n'-4$ on $S'$ into a zero
$Z$ of order $n'-3$ and a pole $P$, joined by a saddle connection
$\sigma$ with the holonomy of $\gamma$; see
Figure~\ref{Fig:Ear-Zero-Splitting}.
There are $n'-2$ choices of a lift of this unoriented direction to the
cone at the original zero, whose angle is $(n'-2)\pi$.
We verify below that, for almost every prescribed direction, each choice
produces the full connection of length $a$.

Slit the resulting sphere along $\sigma$, and slit $\Pi$ along the
opposite saddle connection joining $P_3,P_4$.  Identify the boundaries
isometrically, matching $Z$ with $P_4$ and $P$ with $P_3$.
The image of $P$ becomes regular, while the image of $Z$ becomes a zero of
order $n'-2$.  We obtain a minimal sphere with $n'+2$ poles and a
distinguished maximal ear whose top is $\gamma$ and whose height and
area are those of $\Pi$.  These steps reverse removal once the sector
and pole labels are specified.  The multiplicity of this correspondence,
and the effect of inserting several ears, are recorded in
\lemref{Lem:Inverse-Ear-Gluing}.

\paragraph{\textit{Justifying the contraction.}}
To verify that $\sigma$ can be contracted completely, we give the finite
cut-and-paste construction on the orienting double cover.  This is the
star surgery of Bowen--Rafi--Vallejos
\cite[\S4]{Bowen:Rafi:Vallejos:StarSurgery} in the following special case.
Write $k=(n-5)/2\ge1$.  On the orienting double cover of the zipped
sphere, $Z$ lifts to two zeros $Z_-,Z_+$ of order $k$, exchanged by the
involution $\iota$.  The lift of $\sigma$ is a segment from $Z_-$ to
$Z_+$ of holonomy $v$, with $|v|=2a$, whose midpoint $p$ lies over $P$.
At $Z_-$ take all $k+1$ rays of holonomy $v/2$, and at $Z_+$ take all
$k+1$ rays of holonomy $-v/2$.  These are the two full stars used in
the construction.  Each ray has length $a$, and $\iota$ exchanges the
stars.

For almost every original sphere these stars are embedded and meet only
at $p$.  Indeed, cutting and zipping, with the height and twist of $C$
retained, is a local change of period coordinates, so the zipped sphere
may be assumed generic.  A zero-to-pole connection is alone in its
homologous configuration
\cite[Example~2.1(a) and Theorem~2.2]{Boissy:configurations}, and on the
full-measure locus of \cite[Remark~1.8]{Boissy:configurations} no other
saddle connection is parallel to it.  Thus the lifted segment is the
only saddle connection parallel to $v$ between zeros of the cover, up to
orientation.  Rays of one star cannot first meet at a regular point,
by uniqueness of straight-line continuation.  An encounter with a zero,
or an additional meeting of the two oppositely directed stars, would
give another parallel saddle connection.  The prescribed segment allows
just the meeting at its midpoint.  Likewise, another fixed point on
either star would, by reflection under $\iota$, give a competing parallel
connection between $Z_-$ and $Z_+$.

Cut along both stars.  Above each old zero the cut surface has $k+1$
corners of angle $2\pi$.  At each corner, glue its two adjacent boundary
edges by translation, matching points at the same distance from the
corner.  This cyclically identifies the tips of each star.
The stars meet only at a tip; the paired boundary segments are otherwise
disjoint, so the two gluings commute and are equivariant.
Their union is an embedded tree; the surgery replaces a disk by a disk
and does not change the genus of the cover.
All tips merge to one zero: the $2k$ other tips contribute angle $2\pi$
each, and the two corners over $p$ contribute $\pi$ each.  The resulting
angle is $2\pi(2k+1)$, giving a zero of order $2k$.  The old centers
become regular points.  The quotient is a sphere in
$\cQ(n-6,-1^{n-2})$; all other pole labels are unchanged.
The construction preserves area and absolute periods, and identifies
the complements of the cuts by translations.
Every forward cutting segment has length $a$ from one of $Z_-,Z_+$,
and every inverse cutting segment has length $a$ from the merged zero.
No embedded metric ball around these zeros is required.

Using the shorter stars of displacements $tv/2$ and $-tv/2$, for
$0\le t<1$, contracts the relative period to $(1-t)v$ while leaving
absolute periods fixed.  On the quotient, $\sigma$ consequently has
length $(1-t)a$.  Thus the finite construction realizes the contraction
described above, including its zero-merging endpoint; compare
\cite[\S5.1]{Calsamiglia:Deroin:Francaviglia}.

\paragraph{\textit{Justifying the splitting.}}
On the cover of a minimal sphere with an odd number $n'\ge5$ of poles, the unique zero
has order $n'-3=2k$.  At this zero, $\iota$ rotates the cone through half
its total angle, namely $(2k+1)\pi$.
For a prescribed $v$ of length $2a$, choose $k+1$
consecutive rays of holonomy $-v/2$ in the cyclic order of the $2k+1$
such rays, and also take their images under $\iota$.  The angular gaps
within each block are $2\pi$; the two gaps between the blocks are $\pi$.
Reverse the preceding gluing.  It produces two zeros of order $k$ and
a straight segment of length $2a$ between them: the two $\pi$ corners
give its regular midpoint.  The quotient has a zero-to-pole slit of
length $a$.  There are $2k+1=n'-2$ choices, corresponding to the lifts
of the prescribed unoriented direction in the quotient cone of angle
$(n'-2)\pi$ (see Figure~\ref{Fig:Ear-Zero-Splitting}).

For almost every prescribed direction, all these choices are available
at any finite length $a$.  Exclude the countable set of directions
parallel to a nonzero absolute period of the cover.  Since the cover has
only one zero, a ray hitting a singularity, or two rays meeting away from
their common origin, would give a straight return from that zero to itself.
Its holonomy would be a nonzero absolute period parallel to $v$, contrary
to this exclusion.
The same argument using $\iota$ excludes other fixed points on the
cuts.  Hence the rays form an embedded tree, and the inverse gluing
extends along them to their full length.  The forward and inverse cuts
consist of length-$a$ segments issuing from zeros of the corresponding
surfaces.
The new connection $\sigma$ is straight and has no singularity in its
interior, so it can be slit open to attach the pillowcase as described
above.

\paragraph{\textit{Period coordinates.}}
Fix a local branch of the one-ear surgery, including the pole labels and
the sector choice.  Write $\widehat S,\widehat S'$ and $\widehat\Pi$ for
the orienting covers of $S,S'$ and $\Pi$.
Choose a straight segment $\delta$ in the ear from $z$ to $P_1$.
The full lifts of $\gamma_C$ and $\delta$ are closed cycles
$\alpha,\beta$ on $\widehat S$, which intersect once.
With compatible orientations their periods are
\[
\zeta=2\hol(\gamma_C),\qquad w=2\hol(\delta).
\]
The same cycles form an integral symplectic basis on the pillowcase
torus $\widehat\Pi$, with the same periods; here $\delta$ joins $P_4$
to $P_1$.

On the cover of the zipped remaining sphere, the contraction cuts form
an embedded tree containing the lift of $\sigma$.  Choose an integral
symplectic homology basis outside a regular neighborhood of this tree,
which is a topological disk.  These cycles persist through both the
zipping and the merging, with unchanged periods.  They form a basis on $\widehat S'$ and, viewed
on $\widehat S$, are disjoint from $\alpha,\beta$.
Together with $\alpha,\beta$ they therefore form an integral symplectic
basis on $\widehat S$: their intersection matrix is the standard
symplectic matrix, so the full-rank lattice they span has index one.
Write $\mathbf p$ for the complementary periods. In these coordinates the surgery is given by
\[
(\mathbf p,\zeta,w)\longmapsto
\bigl(\mathbf p;(\zeta,w)\bigr).
\]
For odd $n$, the covers of both minimal spheres have just one zero,
so their relative homology is absolute homology.  Their covering
involutions, as well as that of the pillowcase torus, act by $-1$ on
absolute homology.  Hence these are integral period coordinates for
the Masur--Veech normalization of \cite[\S4.1]{Athreya:Eskin:Zorich}.
The coordinate identification has Jacobian one and preserves cone measure
exactly.

To relate this to height and twist, choose a local representative
$\zeta=|\zeta|e^{i\theta}$.  Taking $\delta$ with horizontal displacement
$0\le t<|\zeta|$, measured along the bottom from $z$ to the vertical
projection of $P_1$, gives $w=2e^{i\theta}(t+ih)$, where $h=h(C)$.
The twist ranges over a full circumference because shifting it by
$|\zeta|/2$ interchanges the labeled poles $P_1,P_2$.
For fixed $\zeta$, the real Jacobian of $(t,h)\mapsto w$ is $4$.
The pillowcase cone measure is consequently
$4\,dm_\pm(\zeta)\,dh\,dt$, as in
\cite[\S4.11, proof of Theorem~4.5]{Athreya:Eskin:Zorich}.
This factor comes from expressing the period $w$ in height and twist
coordinates, not from the surgery map.

\subsection{Persistence of the remaining ears}

The length of the cuts controls how much the height of another ear
can change.  Consider the merging of the zero with the
newborn pole or the inverse splitting.
On the sphere, each slit for the surgery or its inverse starts at the
zero and has length $a$. Let $D$ be a maximal ear of height $h>a$.
A slit can enter $D$ only through its bottom and can reach a height
of at most $a$ above it. Thus the part of $D$ at height strictly greater
than $a$ survives isometrically, including the folded top and its two
labeled poles.

Let $h'$ be the height of the maximal ear with this top after surgery.
We have $h'\ge h-a$.
If $h'>a$, applying the same argument to the inverse surgery gives
$h\ge h'-a$. This last inequality is automatic if $h'\le a$. Hence
\begin{equation}
\label{Eq:Ear-Height-Rel-Lipschitz}
|h'-h|\le a.
\end{equation}
The saddle connections forming the bottom of the ear
need not persist. The bound is independent of the number of slits and
hence of the order of the zero.

\begin{lemma}[Tall-ear persistence]
\label{Lem:Tall-Ear-Persistence}
Let $n\ge7$ be odd.  For almost every minimal sphere $(X,q)$ with $n$ poles,
let $C,D$ be distinct tall ears with tops $\gamma_C,\gamma_D$, and put
\[
a=|\gamma_C|_q,\qquad b=|\gamma_D|_q,\qquad h=h_q(D).
\]
If $h>a$, removing $C$ produces a minimal sphere $(X',q')$ with $n-2$
poles on which $\gamma_D$ persists, with the same pole labels and holonomy,
as the top of a maximal ear $D'$.  Moreover,
\begin{equation}
\label{Eq:Tall-Ear-Persistence}
\big|h_{q'}(D')-h_q(D)\big|\le a,
\qquad
\big|\Area_{q'}(D')-\Area_q(D)\big|\le2ab.
\end{equation}
In particular, $D'$ is tall if $h>a+b$.  These assertions hold at any area,
without normalizing $q'$.
\end{lemma}

\begin{proof}
By \propref{Prop:Tall-Ears-Intersection}, $C$ and $D$ meet only at the zero.
Cutting off $C$ and identifying the two boundary halves therefore leaves
$D$ unchanged.  Under merging, the top $\gamma_D$ survives
with the same pole labels and holonomy, and \eqnref{Eq:Ear-Height-Rel-Lipschitz}
bounds the change in height by $a$.
Multiplication by the circumference $2b$ gives the area bound;
if $h>a+b$, the new height exceeds $b$, so $D'$ is tall.
\end{proof}

For successive removals the errors simply add.  In the following statement
the surviving ears are tracked by their labeled tops. The bounds are uniform over all orders of removal.

\begin{corollary}[Removing several ears]
\label{Cor:Successive-Ear-Removal}
Let $n$ be odd and $n-2m\ge5$.  For almost every minimal sphere $(X,q)$
with $n$ poles, let $C_1,\ldots,C_m$ be distinct ears with tops
$\gamma_1,\ldots,\gamma_m$, and set
$a_i=|\gamma_i|_q$.  Suppose
\[
h_q(C_i)>\sum_{j=1}^m a_j\qquad\text{for every }i.
\]
Then these ears can be removed in any prescribed order, without rescaling.
Write $q_J$ for the surface after removing the ears indexed by $J$.
Every remaining ear $C_i^J$ is
tall, has its original top holonomy, and satisfies
\begin{equation}
\label{Eq:Successive-Ear-Removal}
\big|h_{q_J}(C_i^J)-h_q(C_i)\big|\le\sum_{j\in J}a_j,
\qquad
\big|\Area_{q_J}(C_i^J)-\Area_q(C_i)\big|
\le2a_i\sum_{j\in J}a_j.
\end{equation}
In particular, fix $m,B$ and take $n$ odd and sufficiently large.
On almost every surface in $\Gen_n(B)$ these assertions apply to any
$m$ ears whose tops have length at most $B/(2n)$.  With the original normalization
$U_i=2n\Area_q(C_i)$ and $U_i^J=2n\Area_{q_J}(C_i^J)$, one has
\[
|U_i^J-U_i|\le\frac{|J|B^2}{n}.
\]
\end{corollary}

\begin{proof}
We may require the genericity used in \lemref{Lem:Tall-Ear-Persistence}
at each stage.  Each branch of the single-ear surgery, with the removed
ear parameters retained, is a local change of period coordinates;
pulling back a null set in the remaining stratum therefore gives a null
set.  There are only countably many choices of ears and finitely many
orders for each tuple.

Initially all the ears are tall.  After removing those indexed by $J$,
successive applications of \lemref{Lem:Tall-Ear-Persistence} give
\[
h_{q_J}(C_i^J)>\sum_{j\notin J}a_j.
\]
Thus the surviving ears are still tall and have pairwise disjoint interiors,
and each has the margin required for the next removal.  Induction gives
\eqnref{Eq:Successive-Ear-Removal}.  On $\Gen_n(B)$ the initial heights
exceed $\log n/n$, whereas $\sum_j a_j\le mB/(2n)$, so the hypothesis
holds once $\log n\ge mB/2$.  Multiplying the area estimate by $2n$
gives the last bound.
\end{proof}

\subsection{Inverse gluing and multiplicity}

We now record the pieces from which a sphere with $K$ chosen ears is
reconstructed: a remaining sphere and one pillowcase for each removed ear.
The pillowcases will need a little extra height to allow for the changes
caused by subsequent insertions.
Write $H_n=\log n/n$.  For $K\ge1$, $B>0$, and odd $n$ with
$n-2K\ge5$, let $\calP_{n,K}(B)$ be the space of disconnected surfaces
\[
S'\sqcup\Pi_1\sqcup\cdots\sqcup\Pi_K
\]
of total area $1/2$.  Here $S'$ belongs to the cone over
$\cQ(n-2K-4,-1^{n-2K})$, and each $\Pi_j$ is a pillowcase with a
distinguished top $\gamma_j$ of length $a_j\le B/(2n)$ joining its
locally labeled poles $P_1,P_2$.
The pillowcase height $\widehat h_j$ is measured from this top to the
opposite parallel saddle connection joining $P_3,P_4$, so
$\Area(\Pi_j)=2a_j\widehat h_j$.
In gluing, $P_4$ is identified with the zero and $P_3$ with the newborn
pole; the smaller of the two chosen original pole labels is assigned
to $P_1$.  We write $\lambda_{n,K}$ for the measure induced from the product
of the cone Masur--Veech measures on the total-area-$1/2$ slice.
The choices of original pole labels and gluing sectors are not included
in $\calP_{n,K}(B)$; after removal the surviving poles are relabeled in
their original order.

On the other side of the construction, let $\calI_{n,K}(B)$ be the space
of surfaces in $\cQ_n$ with an
ordered tuple of $K$ distinct ears whose tops have length at most $B/(2n)$
and whose heights exceed $H_n$.  This space carries the pullback of $\mu_n$,
so its measure counts
each surface once for every such ordered tuple.  This is the incidence
space for the ear count, whereas $\calP_{n,K}(B)$ records the disconnected
pieces without the discrete gluing choices.

The reconstructed surface may still lie in $\Bad_n(B)$ because of another
short ear of height at most $H_n$.  In \secref{Sec:Factorial-Moments} we
will estimate the contribution of such surfaces to the factorial moments.

\begin{lemma}[Inverse gluing of tall ears]
\label{Lem:Inverse-Ear-Gluing}
Fix $K\ge1$ and $B>0$.  For all sufficiently large odd $n$, removal in
the order $1,\ldots,K$ defines, up to null sets, a locally
measure-preserving map
\[
\Phi_{n,K}:\calI_{n,K}(B)\longrightarrow\calP_{n,K}(B)
\]
with multiplicity at most
\begin{equation}
\label{Eq:Ear-Surgery-Multiplicity}
M_K(n)=\prod_{j=0}^{K-1}(n-4-2j)
       \prod_{j=0}^{K-1}\binom{n-2j}{2}.
\end{equation}
Over the subset
\[
\calP_{n,K}^{+}(B)
:=\{\widehat h_j>2H_n\text{ for every }j\},
\]
the multiplicity is exactly $M_K(n)$ almost everywhere.  Every
choice of pole labels and sectors gives an inverse, by inserting the
ears in the order $K,\ldots,1$.  Its image has the prescribed top
holonomies and satisfies
\begin{equation}
\label{Eq:Inverse-Ear-Errors}
\begin{aligned}
|h_q(C_j)-\widehat h_j|&\le\sum_{i<j}a_i,\qquad h_q(C_j)>H_n,\\
|2n\Area_q(C_j)-2n\Area(\Pi_j)|
&\le4na_j\sum_{i<j}a_i\le\frac{(K-1)B^2}{n}.
\end{aligned}
\end{equation}
No rescaling of the components is performed.
\end{lemma}

\begin{proof}
First insert one ear into a minimal sphere with an odd number $n'\ge5$ of poles.
By \secref{Sec:Ear-Surgery-Construction}, splitting its zero produces
the connection $\sigma$ from $Z$ to the newborn pole $P$, with length
$a$ and the prescribed top holonomy, for all $n'-2$ sector choices and
almost every direction.  The excluded directions remain null at successive
insertions by Fubini's theorem, since the next pillowcase direction is a free
parameter.  We must check that attaching the pillowcase along $\sigma$
does not change an ear already inserted.

Suppose such an ear $D$ has height $h>2a$.  Applying
\eqnref{Eq:Ear-Height-Rel-Lipschitz} to the splitting gives an ear $\widetilde D$ with the same labeled top and
\[
|h(\widetilde D)-h|\le a,\qquad h(\widetilde D)>a.
\]
The newborn pole $P$ cannot lie in the interior of this ear.  In fact,
the covering involution on its lifted cylinder acts as a half-turn and
has exactly two fixed points there, already occupied by the two poles
of the old top.

The slit $\sigma$ cannot enter $\widetilde D$.  Its endpoint $P$ lies
outside the ear, so any excursion into the ear must return through the
bottom.  Unfolding across the top gives an excursion of length at least
$2h(\widetilde D)>a=|\sigma|$, a contradiction.  Parallel boundary
coincidences are excluded on the same full-measure locus.  We may
therefore slit along $\sigma$ and attach the pillowcase without changing
$\widetilde D$.  Its bottom still meets the zero, so it remains maximal.
The attached pillowcase becomes a maximal ear of its prescribed height.
This argument applies to every sector choice, including one that pointed
into $D$ before the zero was split.

Now choose $n$ large enough that $\log n>KB$.  Throughout insertion of
data in $\calP_{n,K}^{+}(B)$, the total possible height loss is at most
$KB/(2n)$.  Thus every previously inserted ear has height greater than
$H_n$ and greater than twice the top length of the next ear.  The
one-step argument applies inductively and proves
\eqnref{Eq:Inverse-Ear-Errors}.  In particular the resulting tuple lies
in $\calI_{n,K}(B)$.

Conversely, \corref{Cor:Successive-Ear-Removal} defines $\Phi_{n,K}$ on
$\calI_{n,K}(B)$ for large $n$.  At each step the pillowcase records the
removed ear and its twist; together with the pole labels and splitting
sector, it recovers exactly the preceding surface.  Inserting in the
reverse order is therefore genuinely inverse to removal; once the
discrete choices are retained, different branches
cannot give the same surface with the same ordered tuple.  For the
$(j+1)$st removal there are $\binom{n-2j}{2}$ choices of top pole labels,
and the remaining zero has cone angle $(n-4-2j)\pi$, giving
$n-4-2j$ inverse choices.  This proves the upper multiplicity bound
and the asserted equality up to null sets.  No factor $K!$ is
present, since the ears in the tuple are ordered.

The period-coordinate identification in
\secref{Sec:Ear-Surgery-Construction}, applied at each removal, preserves
the product cone measure.  The construction also preserves total area
and commutes with common scaling of all components.  The source and
product cones have the same complex dimension $n-1$, so radial
disintegration gives preservation of the total-area-$1/2$ slice measures.
\end{proof}

\section{Factorial moments on the good set}
\label{Sec:Factorial-Moments}

The remaining input for the Poisson criterion of
\secref{Sec:Axiomatic-Poisson} is the convergence of joint factorial
moments.  We calculate these moments by integrating over the smaller
sphere and pillowcases produced by ear removal.  Although their areas
satisfy a common constraint, the normalized volume density approaches a
product.

\subsection{The contribution of the bad set}

The Poisson criterion of \secref{Sec:Axiomatic-Poisson} requires no
estimate for the factorial moments of the unrestricted counts on
the bad set.  To compute the factorial moments on the good set, we
first integrate over the disconnected pieces without imposing any
restriction on the surface obtained by gluing.  Although the gluing in
\lemref{Lem:Inverse-Ear-Gluing} preserves the distinguished ears, the
glued surface may contain another short, shallow ear.  We must therefore
subtract the contribution of the gluings which produce surfaces in
the bad set.  In doing so, we need only count distinguished tuples
of short ears above the height cutoff.

Recall that $H_n=\log n/n$.  For every $q\in\cQ_n$, put
\[
T_{n,B}(q):=
\#\{\gamma\in\SC_{\mathrm{pp}}(q):
       |\gamma|_q\le B/(2n),\ h_q(C_\gamma)>H_n\}.
\]

\begin{proposition}[Weighted bad-set estimate]
\label{Prop:Weighted-Bad-Set}
For every fixed $B>0$ and positive integers $r,K$, as $n\to\infty$
through odd integers,
\[
\EE_n\big[\fall{T_{n,B}}{r}\big]=O_{r,B}(1)
\]
and
\begin{equation}
\label{Eq:Weighted-Bad-Set}
\EE_n\big[\fall{T_{n,B}}{K}\,
          \mathbf1_{\Bad_n(B)}\big]
=O_{K,B}\!\left(\sqrt{\frac{\log n}{n}}\right).
\end{equation}
\end{proposition}

\begin{proof}
We first bound the moments of the number of short ears above the height
cutoff on the whole stratum.  We then use the Cauchy--Schwarz inequality to combine this bound
with the estimate for the probability of the bad set.  The density of the disconnected
pieces computed along the way will also give the asymptotic moments below.

For the moment bound we compute the measure of the disconnected pieces,
without restricting the surface obtained by gluing.  Write
$d=n-2r-1$ for the complex dimension of the remaining stratum, and put
\[
\zeta_j=2\hol(\gamma_j),\qquad
x_0=2\Area(S'),\qquad x_j=2\Area(\Pi_j).
\]
The pillowcase cone element from
\secref{Sec:Ear-Surgery-Construction} is
$4\,dm_\pm(\zeta_j)\,dh_j\,dt_j$, with
$0\le t_j<\|\zeta_j\|$ and $x_j=2\|\zeta_j\|h_j$.
Integrating the twist gives $2\,dm_\pm(\zeta_j)\,dx_j$.
Integrating over the area-$1/2$ shapes of $S'$ gives the radial element
$\frac12V_{n-2r}x_0^{d-1}\,dx_0$.
Set $s=x_0+\cdots+x_r$, write $x_j=sy_j$ and
$\zeta_j=\sqrt{s}\,\xi_j$, and use $y_0=1-\sum_{j=1}^r y_j$.
The radial power is $s^{d+2r-1}=s^{n-2}$, whose integral over $0<s<1$
is $1/(n-1)$.  Passing from the cone to the total-area-$1/2$ slice
multiplies by $2(n-1)$; together with the preceding factor $1/2$, these
factors give $\frac12\cdot\frac1{n-1}\cdot2(n-1)=1$.
Thus the pushforward of $\lambda_{n,r}$ to the circumference
vectors and area fractions, now again denoted by $\zeta_j,x_j$, is
\begin{equation}
\label{Eq:Disconnected-Model-Density}
2^r V_{n-2r}
\left(1-\sum_{j=1}^r x_j\right)^{n-2r-2}
\prod_{j=1}^r dm_\pm(\zeta_j)\,dx_j,
\qquad x_j>0,\quad\sum_jx_j<1.
\end{equation}

For $r=1$, this recovers the density in
\eqnref{Eq:Ear-Circumference-Height-Intensity} after multiplying by the
gluing multiplicity $M_1(n)=(n-4)\binom n2$ and dividing by $V_n$.
Indeed, write $w=\|\zeta_1\|$ and $x_1=2wh$.
Integrating the direction gives $\pi w\,dw$, and $dx_1=2w\,dh$ at fixed
$w$, so the coefficient of $w^2(1-2wh)^{n-4}\,dw\,dh$ is
\[
4\pi(n-4)\binom n2\frac{V_{n-2}}{V_n}
=\frac{2n(n-1)(n-3)}{\pi},
\]
by \eqnref{eq:volume:in:genus:0}.

In the scaled coordinates
$\mathbf v_j=\sqrt2\,n\zeta_j$ and $u_j=nx_j$, the density in
\eqnref{Eq:Disconnected-Model-Density} becomes
\begin{equation}
\label{Eq:Scaled-Model-Density}
\frac{V_{n-2r}}{n^{3r}}
\mathbf1_{\{\sum_j u_j<n\}}
\left(1-\frac{\sum_j u_j}{n}\right)^{n-2r-2}
\prod_{j=1}^r dm_\pm(\mathbf v_j)\,du_j,
\qquad u_j>0.
\end{equation}
The vector domains are $\|\zeta_j\|\le B/n$, or equivalently
$\|\mathbf v_j\|\le\sqrt2 B$.

For large $n$, $\calI_{n,r}(B)$ records exactly the ordered tuples counted
by $\fall{T_{n,B}}{r}$.  The multiplicity bound of
\lemref{Lem:Inverse-Ear-Gluing} gives
\[
\EE_n\big[\fall{T_{n,B}}{r}\big]
\le \frac{M_r(n)}{V_n}\lambda_{n,r}(\calP_{n,r}(B)).
\]
Integrating \eqnref{Eq:Disconnected-Model-Density} over the vector disks
and the full area simplex gives
\[
\lambda_{n,r}(\calP_{n,r}(B))
=V_{n-2r}\left(\frac{\pi B^2}{n^2}\right)^r
\frac{\Gamma(n-2r-1)}{\Gamma(n-r-1)}.
\]
Here $m_\pm(\{\|\zeta\|\le B/n\})=\pi B^2/(2n^2)$.
For fixed $r$, the gamma ratio is $O_r(n^{-r})$, while
$M_r(n)=O_r(n^{3r})$ and $V_{n-2r}/V_n=O_r(1)$ by
\eqnref{eq:volume:in:genus:0}.  This proves the moment bound using only
the upper multiplicity bound, not the factorial-moment asymptotic.

Expressing $T_{n,B}^{2K}$ as a finite linear combination of falling
factorials now gives $\EE_n[T_{n,B}^{2K}]=O_{K,B}(1)$.
The Cauchy--Schwarz inequality and \propref{Prop:Bad-Set-Volume} imply
\[
\EE_n\big[\fall{T_{n,B}}{K}\mathbf1_{\Bad_n(B)}\big]
\le \EE_n[T_{n,B}^{2K}]^{1/2}
       \PP_n(\Bad_n(B))^{1/2}
=O_{K,B}\!\left(\sqrt{\frac{\log n}{n}}\right).
\]
\end{proof}

\subsection{The factorial-moment calculation}

We now impose the holonomy and area constraints of the axiomatic Poisson
criterion.  The density just computed describes the disconnected pieces;
the surgery estimates will compare their areas with those of the original
ears.

Recall the parameter space and candidate intensity
\[
E:=\RR^2_\pm\times\RR_{\ge0},
\qquad
d\Lambda_{\mathrm{hol},U}(\mathbf v,u)
=
\frac{1}{2\pi^2}\,dm_\pm(\mathbf v)\,e^{-u}\,du.
\]
For $(X,q)\in\cQ_n$ and $\gamma\in\SC_{\mathrm{pp}}(q)$, put
\[
\tau_{n,q}(\gamma)
:=
\left(2\sqrt2\,n\,\hol_q(\gamma),\,2n\,\Area_q(C_\gamma)\right)
\in E.
\]
For a Borel set $\calR\subset E$, define its holonomy radius by
\[
\rho(\calR):=\sup\{\|\mathbf v\|:(\mathbf v,u)\in\calR\},
\]
with $\rho(\emptyset)=0$.  If $\rho(\calR)<\infty$, write
\[
N_{n,\calR}(q)
:=
\#\left\{
\gamma\in\SC_{\mathrm{pp}}(q):
\tau_{n,q}(\gamma)\in\calR
\right\}.
\]
This count is finite, even when the area coordinate is unbounded, since
a fixed surface has only finitely many saddle connections of bounded
length.  For pairwise disjoint such sets $\calR_1,\dots,\calR_k$ and
$\mathbf r\in\Nzero^k$, we use the tuple count
$D_{n,\mathbf r}(\calR_1,\dots,\calR_k;q)$ of
\defref{Def:Disjoint-Tuple-Count}.  In our application a tuple is
admissible precisely when the associated ears have pairwise disjoint
interiors.

The rectangular test class $\mathcal T_{\mathrm{hol},U}$ consists of sets
\[
\calB\times[\alpha,\beta),
\]
where $\calB\subset\RR^2_\pm$ is Borel and bounded with
$m_\pm(\partial\calB)=0$, and $0\le\alpha<\beta<\infty$.
Here ``rectangular'' refers to the product of a holonomy region and an
area interval; $\calB$ itself need not be a planar rectangle.

To verify the approximation property stated after
\thmref{Thm:Axiomatic-Poisson}, consider a test region $I$ in the
sense of \defref{Def:Approximating-Test-Class}.  Choose a bounded
disk in the holonomy plane modulo sign and $L>0$ such that the
product of the disk with $[0,L)$ contains $\overline I$.  Subdivide
the disk into small radial and angular cells, assigning the origin
to a single cell, and subdivide $[0,L)$ into half-open intervals.
The resulting product cells are pairwise disjoint and have boundaries of zero
$\Lambda_{\mathrm{hol},U}$-measure.  Retain the cells contained
in $I$.  The cells meeting both $I$ and its complement cover the
remainder.  Since each such cell is connected, it meets $\partial I$.
Thus these cells lie in a shrinking neighborhood of $\partial I$,
and their total measure tends to zero with the mesh size.

The main calculation verifies Hypothesis (A3) on the rectangular test class.

\begin{proposition}[Factorial moments in rectangular regions]
\label{Prop:Factorial-Moments-Regions}
Let
\[
\calR_i=\calB_i\times[\alpha_i,\beta_i)\subset\RR^2_\pm\times\RR_{\ge0},
\qquad i=1,\dots,k,
\]
be pairwise disjoint regions, where each $\calB_i$ is a bounded Borel set with
$m_\pm(\partial\calB_i)=0$, and where
\[
0\le\alpha_i<\beta_i<\infty.
\]
Let $\mathbf r=(r_1,\dots,r_k)\in\Nzero^k$.  Choose
\[
M > \max_{1\le i\le k}\rho(\calR_i).
\]
Then
\[
\lim_{n\to\infty}
\frac{1}{\mu_n(\Gen_n(M))}
\int_{\Gen_n(M)}
D_{n,\mathbf r}(\calR_1,\dots,\calR_k;q)\,d\mu_n(X,q)
=
\prod_{i=1}^k
\Lambda_{\mathrm{hol},U}(\calR_i)^{r_i}.
\]
For all sufficiently large $n$, \corref{Cor:Good-Set-Disjointness} gives
\[
D_{n,\mathbf r}(\calR_1,\dots,\calR_k;q)
=
\prod_{i=1}^k\fall{N_{n,\calR_i}(q)}{r_i}
\]
for almost every $q\in\Gen_n(M)$, so the same limit holds for the mixed
factorial moments of the counts $N_{n,\calR_i}$ conditional on
$\Gen_n(M)$.
\end{proposition}

\begin{proof}
Let $K=r_1+\cdots+r_k$.  The case $K=0$ is immediate, so assume $K>0$.
The argument follows the pocket disintegration of Athreya--Eskin--Zorich
\cite[Section~4.11, proof of Theorem~4.5]{Athreya:Eskin:Zorich} and
the factorial-moment organization of Masur--Rafi--Randecker
\cite{Masur:Rafi:Randecker:SaddleConnections}.
List the $K$ entries of the tuple as $j=1,\dots,K$, and write
\[
\calR^{(j)}=\calB^{(j)}\times[\alpha^{(j)},\beta^{(j)})
\]
for the corresponding region, with repetitions according to the numbers $r_i$.
Let $\widehat\cQ_n$ be the cover of $\Gen_n(M)$ whose fiber over $(X,q)$ is the set of tuples counted by
$D_{n,\mathbf r}(\calR_1,\dots,\calR_k;q)$.  Its measure counts each surface
once for each such tuple, so
\[
\int_{\Gen_n(M)}
D_{n,\mathbf r}(\calR_1,\dots,\calR_k;q)\,d\mu_n(X,q)
=
\mu_n(\widehat\cQ_n).
\]

Since $M>\rho(\calR^{(j)})$, every distinguished saddle connection has length
$<M/(2\sqrt2\,n)<M/(2n)$, hence is among the short saddle connections
controlled by $\Gen_n(M)$, and its height exceeds $H_n$.
Thus $\widehat\cQ_n$ is a subset of $\calI_{n,K}(M)$.
We apply the removal map of \lemref{Lem:Inverse-Ear-Gluing}.
In its target $\calP_{n,K}(M)$, let $\widetilde\cQ_n$ be the subset
defined by
\[
\mathbf v_j=2\sqrt2\,n\hol(\gamma_j)\in\calB^{(j)},\qquad
u_j=2n\Area(\Pi_j)\in[\alpha^{(j)},\beta^{(j)}).
\]
The coordinates $u_j$ record the areas of the disconnected pillowcases,
which need not equal the areas of the original ears.  The holonomy
coordinates, in contrast, are preserved by removal.

By \eqnref{Eq:Scaled-Model-Density},
\begin{equation}
\label{Eq:Rectangular-Model-Volume}
\begin{split}
\lambda_{n,K}(\widetilde\cQ_n)
={}&\frac{V_{n-2K}}{n^{3K}}
\prod_{j=1}^K m_\pm(\calB^{(j)})\\
&\quad\times
\int_{\prod_{j=1}^K[\alpha^{(j)},\beta^{(j)})}
\mathbf1_{\{\sum_j u_j<n\}}
\left(1-\frac{\sum_j u_j}{n}\right)^{n-2K-2}
du_1\cdots du_K.
\end{split}
\end{equation}
To compare this with $\mu_n(\widehat\cQ_n)$, we must allow for three
possible losses.  The pillowcases need enough height for all gluing choices
to be available; the small area changes must not cross the endpoints of
the prescribed intervals; and the glued surface must lie in $\Gen_n(M)$.
We handle the first two by excluding small ranges of pillowcase areas.
Put
\[
\epsilon_n=\frac{(K-1)M^2}{n},\qquad
\delta_n=4M H_n,\qquad
L=1+\max_j\beta^{(j)}.
\]
Keep the vector constraints $\mathbf v_j\in\calB^{(j)}$ and restrict
temporarily to $0\le u_j\le L$.
Discard the disconnected data for which some $u_j\le\delta_n$, or some $u_j$
is within $\epsilon_n$ of an endpoint $\alpha^{(j)}$ or $\beta^{(j)}$.
The density in \eqnref{Eq:Scaled-Model-Density}, multiplied by
$M_K(n)/V_n$, is uniformly bounded on this fixed parameter range:
the power is at most one, and
$M_K(n)V_{n-2K}/(V_n n^{3K})=O_K(1)$ by
\eqnref{eq:volume:in:genus:0} and
\eqnref{Eq:Ear-Surgery-Multiplicity}.
Thus the measure of these discarded data, multiplied by the upper bound
$M_K(n)$ for the number of gluing choices, is
\[
O_{K,M,\calR}\big(V_n(\delta_n+\epsilon_n)\big)=o(V_n),
\]
where the constant may depend on the fixed rectangular regions.

Outside these ranges all pillowcase heights exceed $2H_n$, since
$u_j=4na_j\widehat h_j\le2M\widehat h_j$.
Hence, for almost every such tuple, \lemref{Lem:Inverse-Ear-Gluing}
gives exactly $M_K(n)$ inverse branches, all with distinguished heights
greater than $H_n$.
Both \corref{Cor:Successive-Ear-Removal} and
\eqnref{Eq:Inverse-Ear-Errors} bound the change of each normalized area
by $\epsilon_n$, while the top holonomies are unchanged.  Away from
the endpoint strips, the rectangular constraints therefore agree in
the disconnected pieces and on every inverse image.  Conversely, the image of any
tuple in $\widehat\cQ_n$ has $u_j\le\beta^{(j)}+\epsilon_n<L$ for
large $n$, so the temporary area cutoff omits no such image.

It remains to exclude inverse images outside $\Gen_n(M)$.
The measure of these surfaces, counted with their distinguished tuples,
is at most
\[
\int_{\Bad_n(M)}\fall{T_{n,M}(q)}{K}\,d\mu_n(q)
=O_{K,M}\!\left(V_n\sqrt{\frac{\log n}{n}}\right)=o(V_n)
\]
by \propref{Prop:Weighted-Bad-Set}.  On the discarded area ranges the upper
multiplicity bound controls the measure of distinguished tuples as well.
Combining these comparisons gives
\begin{equation}
\label{Eq:Incidence-Model-Comparison}
\mu_n(\widehat\cQ_n)
=M_K(n)\lambda_{n,K}(\widetilde\cQ_n)+o(V_n).
\end{equation}
This additive estimate also applies when a vector region has zero
$m_\pm$-measure.

The integral in \eqnref{Eq:Rectangular-Model-Volume} tends, by dominated
convergence on the bounded area box, to
\[
\prod_{j=1}^K
\int_{\alpha^{(j)}}^{\beta^{(j)}}e^{-u}\,du
=\prod_{j=1}^K
\left(e^{-\alpha^{(j)}}-e^{-\beta^{(j)}}\right).
\]
Finally,
\[
M_K(n)\sim\frac{n^{3K}}{2^K},
\qquad
\frac{\Vol\cQ(n-2K-4,-1^{n-2K})}{\Vol\cQ(n-4,-1^n)}
\longrightarrow
\frac{1}{\pi^{2K}},
\]
the latter by~\eqref{eq:volume:in:genus:0}.  Since
$\mu_n(\Gen_n(M))/\Vol\cQ(n-4,-1^n)\to1$, the normalized integral tends to
\[
\prod_{j=1}^K
\frac{m_\pm(\calB^{(j)})}{2\pi^2}
\left(e^{-\alpha^{(j)}}-e^{-\beta^{(j)}}\right)
=
\prod_{i=1}^k
\Lambda_{\mathrm{hol},U}(\calR_i)^{r_i}. \qedhere
\]
\end{proof}

The limiting density factors into the holonomy measure and an exponential
area density, with one factor for each distinguished ear.  The calculation
only uses bounded area intervals.  To forget the area coordinate, we must
also control ears of large normalized area whose holonomy remains in a
fixed compact set.

\begin{lemma}[Area-tail estimate]
\label{Lem:Area-Tail}
Let $K\subset\RR^2_\pm$ be compact.  Then
\[
\lim_{B\to\infty}\limsup_{n\to\infty}
\EE_n\big[N_{n,K\times[B,\infty)}(q_n)\big]=0.
\]
Here $N_{n,K\times[B,\infty)}$ is the number of saddle connections $\gamma$
such that $\mathbf v_n(\gamma)\in K$ and $U_n(\gamma)\ge B$.
\end{lemma}

\begin{proof}
Choose $L_K>0$ such that $\|\mathbf v\|\le L_K$ for every $\mathbf v\in K$.
If
\[
\tau_{n,q}(\gamma)\in K\times[B,\infty),
\]
then $2n\Area_q(C_\gamma)\ge B$ and
\[
\ell_q(C_\gamma)=2|\gamma|_q\le \frac{L_K}{\sqrt2\,n}.
\]
Therefore, for all $n>B$,
\[
N_{n,K\times[B,\infty)}(q)
\le
N_{n,B}^{\mathrm{cyl}}\left(q,\frac{L_K}{\sqrt2\,n}\right).
\]
By \thmref{Thm:Siegel-Veech-Area},
\[
\EE_n\big[N_{n,K\times[B,\infty)}(q_n)\big]
\le
\frac{L_K^2}{4\pi}\frac{n-1}{n}
\left(1-\frac{B}{n}\right)^{n-3}.
\]
Taking first $n\to\infty$ and then $B\to\infty$ gives the claim.
\end{proof}

We can now apply the axiomatic criterion to prove \thmref{Thm:Intro-Holonomy-Area-Poisson} and
Corollaries~\ref{Cor:Intro-Holonomy-Scalar} and~\ref{Cor:Intro-Poisson-Area}.

\begin{corollary}[Poisson limits]
\label{Cor:Poisson-Limits}
As $n\to\infty$ through odd integers,
\[
\eta_n^{\mathrm{hol},U}
\Longrightarrow
\operatorname{PPP}(\Lambda_{\mathrm{hol},U}).
\]
Consequently, the holonomy, scalar length, and area-filtered limits in
\corref{Cor:Intro-Holonomy-Scalar} and \corref{Cor:Intro-Poisson-Area} also
hold.
\end{corollary}

\begin{proof}
For pairwise disjoint test regions
$\calR_1,\dots,\calR_k\in\mathcal T_{\mathrm{hol},U}$, choose
\[
M>\max_{1\le i\le k}\rho(\calR_i)
\]
and take $\Gen_n(M)$ as the good set.  With the ear parameters
$\tau_{n,q}$ and admissibility as above,
\propref{Prop:Bad-Set-Volume}, \corref{Cor:Good-Set-Disjointness}, and
\propref{Prop:Factorial-Moments-Regions} verify Hypotheses (A1), (A2), and (A3)
of \defref{Def:Poisson-Axioms}, after discarding the null exceptional sets.
Thus \thmref{Thm:Axiomatic-Poisson} gives the joint Poisson limit.
\thmref{Thm:Intro-Holonomy-Area-Poisson} is proved. The remaining limits follow
from \corref{Cor:Admissible-Pushforward}.  For the nonproper maps that forget
the $u$-coordinate, the required truncation estimate is
\lemref{Lem:Area-Tail}; for the scalar processes, apply it to the compact set
of holonomy vectors whose norm lies in the chosen compact length window.
This proves Corollaries~\ref{Cor:Intro-Holonomy-Scalar}
and~\ref{Cor:Intro-Poisson-Area}.
\end{proof}

\section{Embedded disks}
\label{Sec:Embedded-Disks}

To prove \thmref{Thm:Intro-Embedded-Radius}, we estimate the largest
Euclidean disk that embeds in a random surface
in $\cQ_n$.  In \propref{Prop:Diameter-Comparison}, its radius will bound
the error in approximating the diameter by the two largest ear heights.
Following Masur--Rafi--Randecker, we remove a small parallelogram from the
middle of an embedded disk and identify its opposite sides.  This produces
a genus-one surface with an additional zero and less area.  Comparing
volumes gives an exponential tail for the embedded radius and an
expectation that tends to zero with $n$.

\begin{definition}[Embedded radius]
\label{Def:Embedded-Radius}
Let $(X,q)\in\cQ_n$, and let $D_r\subset\RR^2$ be the open Euclidean
disk of radius $r$.  By an \emph{embedded flat disk} we mean the image of
an injective local isometry $F:D_r\to(X,q)$ into the regular part of the
surface.  Define
\[
R(q)
:=
\sup\left\{
r>0:
\text{such a map }F\text{ exists}
\right\}.
\]
Distances measured within the disk are Euclidean; shorter paths through
its complement are allowed.
\end{definition}

For $r>0$, we abbreviate
\[
E_n(r):=\{(X,q)\in\cQ_n:R(q)>r\}.
\]
An embedded disk of radius $r$ has area $\pi r^2$, and the surface has
area $1/2$. Thus $R(q)\le r_{\max}:=1/\sqrt{2\pi}$ and $E_n(r)$ is empty
for $r\ge r_{\max}$.

To estimate the measure of $E_n(r)$, we first allow the area to vary so that
the surgery can be measured in period coordinates.  Write $C\cQ(\kappa)$ for
the full area cone over $\cQ(\kappa)$.  Inside each chosen disk, the position
and the two side vectors of the parallelogram give six real parameters.
The next proposition controls both the volume contributed by these choices
and the number of sources that can produce the same target.

\begin{proposition}[Taxing map]
\label{Prop:Taxing-Map}
There are absolute constants $c_0,c_1,C_0,D_0>0$ with the following
property. For every integer $n>4$, let
\[
\widehat E_n(r)
:=
\left\{(X,\lambda q):(X,q)\in E_n(r),\ \frac12\le\lambda\le1\right\},
\]
viewed as a subset of $C\cQ_n$.
For those $r$ for which $E_n(r)$ is not empty,
there is a measurable bundle
\[
\calF_n(r)\longrightarrow\widehat E_n(r)
\]
whose fibers have Lebesgue measure at least $c_0r^6$, and a map
\[
\Psi_{n,r}\from\calF_n(r)\to C\cQ(n-4,4,-1^n)
\]
of degree at most $D_0$, piecewise smooth in period coordinates, whose
Jacobian lies between $C_0^{-1}$ and $C_0$ almost everywhere.
Every differential in the image has area at most
\[
\frac12-c_1r^2.
\]
\end{proposition}

\begin{proof}
This is the ``middle of the disk'' taxing construction of
\cite[Definition~5.2 and Lemma~5.3]{Masur:Rafi:Randecker:covering:radius}, adapted to the present
quadratic strata.  We give the details needed to keep all estimates uniform.

Write $q'=\lambda q$ and $r_\lambda=\sqrt\lambda r$.  Fix
$(X,q')\in\widehat E_n(r)$ and choose a flat coordinate on an embedded
disk of radius strictly larger than $r_\lambda$.

Fix a compact positive-measure set $\mathcal P\subset\CC^3$ of triples
$(z,v,w)$ with the following properties.  The point $z$ lies in the disk of
radius $1/16$, and the parallelogram centered at $z$,
\[
P(z;v,w):=\{z+sv+tw:-1/2\le s,t\le1/2\},
\]
lies in the disk of radius $1/4$.  Its side vectors satisfy
\[
|v|,|w|\asymp1,
\qquad
|\operatorname{Im}(v\overline w)|\ge a
\]
for an absolute constant $a>0$.  For instance, a small compact neighborhood
of a fixed rectangle and its center has these properties.

Use the rescaled triples $(z,v,w)\in r_\lambda\mathcal P$ inside the chosen disk,
with its center as the origin.  Their Lebesgue measure is
\[
\lambda^3r^6\operatorname{Leb}(\mathcal P)\ge c_0r^6.
\]
The corresponding parallelogram is embedded, avoids the singularities, and
has area at least $c_1\lambda r^2$, where we take $c_1=a$. Since each
normalized parallelogram lies in $D_{1/4}$, we have $c_1\le\pi/16$.

Define $\Psi_{n,r}$ by removing the interior of $P$ and identifying opposite
sides by translations.  This operation adds one handle.  The four vertices of
$P$ are identified, and the total angle at the resulting point is
\[
8\pi-(\text{sum of the interior angles of }P)=8\pi-2\pi=6\pi,
\]
so the new singularity is a zero of order $4$.  We give it the label $\tau$.
The original zero of order
$n-4$ and the $n$ simple poles are unchanged.  Hence the image lies in
$C\cQ(n-4,4,-1^n)$.  Since the surgery removes the parallelogram, the image of
$(X,\lambda q)$ has area at most
\[
\lambda\left(\frac12-c_1r^2\right)
\le \frac12-c_1r^2.
\]

We make the disk choices measurably so that they do not introduce
additional multiplicity.  On a sufficiently small period-coordinate
chart, continue the center of the chosen disk with constant relative
holonomy from the original zero along a fixed path.  After shrinking the
chart, the disk $D_{r_\lambda}$ about this center remains embedded.  A countable cover
by these charts, followed by a disjoint measurable partition subordinate
to the cover, makes a single disk choice on each source surface.  The
surgery on each piece is thus the restriction of a smooth local construction.

The position and two side vectors account for the increase from $n-1$ to
$n+2$ complex dimensions.  To compute the Jacobian in the Masur--Veech
normalization, work on the orienting double cover, using the integral
anti-invariant relative homology lattice to normalize period coordinates
as in \cite[\S4.1]{Athreya:Eskin:Zorich}.  The disk has two lifts exchanged
by the covering involution $\iota$, and surgery adds one handle in each.
With endpoints at the old marked points, relative homology splits integrally
into the old relative homology and the two new handle lattices.  Indeed,
old relative cycles can be represented outside the two disks, and the
boundary of each disk bounds the corresponding once-punctured torus after
surgery.  If $a_+,b_+$ are the handle cycles on one sheet, write
$a_-:=\iota a_+$ and $b_-:=\iota b_+$.

Let $Z_+$ be the lift of the old zero from which the chosen path to the
disk center starts, and put $Z_-:=\iota Z_+$.  These lifts coincide for
odd $n$ and are distinct for even $n$.  Extend the path to the corner
$z-(v+w)/2$.  Before removing the parallelogram, deform the extended
path within the two lifted disks, keeping its endpoints fixed, so that
it avoids both lifts of the parallelogram except at its terminal corner.
This deformation does not change the holonomy, since each lifted disk
admits a single flat coordinate.  After surgery we obtain a path
$e_+$ from $Z_+$ to a lift $\tau_+$ of $\tau$.  Put $e_-:=\iota e_+$ and $\tau_-:=\iota\tau_+$.
Then
\[
\partial(e_+-e_-)=(\tau_+-\tau_-)-(Z_+-Z_-).
\]
For any integral anti-invariant relative class $\gamma$ on the target,
the coefficients of $\partial\gamma$ at $\tau_+$ and $\tau_-$ are of the
form $k,-k$.  Subtracting $k(e_+-e_-)$ leaves a class with boundary
supported on the old marked points.  Since $\iota$ exchanges the two
handle lattices, their anti-invariant part has integral basis
$a_+-a_-,b_+-b_-$.  Thus an integral basis of the old anti-invariant
lattice extends to one for the target by adjoining
\[
e_+-e_-,\qquad a_+-a_-,\qquad b_+-b_-.
\]
The old periods are unchanged, and the three new periods are
\[
2c+2z-v-w,\qquad 2v,\qquad 2w,
\]
where $c$ is the constant holonomy from the old zero to the chosen disk
center on this chart.  The fiber block therefore has complex determinant
$8$ and real Jacobian $64$.  This proves the required uniform bounds in
Masur--Veech coordinates.  The factor $\lambda^3$ has already been
included in the fiber volume by using the rescaled parameters.

To bound the degree, we must recognize the removed parallelogram from the
target surface.  A gap in saddle-connection lengths identifies its sides.
The label $\tau$ identifies the new zero even when $n=8$, in which case
both zeros have order $4$.  The two side loops are
saddle connections from $\tau$ to itself of length at most $r_\lambda/2$.
Every other saddle connection from $\tau$ to itself must leave the modified
disk $D_{r_\lambda}$.  To see this, unfold its initial segment to a corner of $P$.
A straight ray leaving that corner through the exterior of the convex
parallelogram cannot meet $P$ again, except by following a side to the next
corner, which is precisely a side loop.  A non-side saddle connection must
therefore cross the untouched annulus between $D_{r_\lambda/4}$ and $\partial D_{r_\lambda}$
both on leaving and on returning; its length is at least $3r_\lambda/2$.
This lower bound concerns the portions of the saddle connection in the
unchanged Euclidean annulus, so shortcuts outside the disk do not affect it.
Consequently the two side loops are exactly the two shortest unoriented
saddle connections from $\tau$ to itself.

Recover the two side loops, cut along them, and fill the
resulting boundary by its Euclidean parallelogram.  This recovers the source
surface.  Our partition then determines its chosen disk, and hence the
triple $(z,v,w)$ up to a uniformly bounded number of sign, side-order, and
corner choices.  These choices involve only the four sides at $\tau$, not
$n$ or $r$.  Thus the degree is bounded by an absolute constant.
\end{proof}

The taxing map trades a six-real-dimensional family of choices for a definite
area loss in the target.  Since the target has complex dimension $n+2$,
its cone volume scales as the $(n+2)$nd power of area.  The fixed area loss
therefore gives the exponential factor in the following tail estimate; the remaining
dependence on $n$ comes from \thmref{th:Taxing-Volume-Ratio}.

\begin{proposition}[Embedded-disk tail]
\label{Prop:Embedded-Disk-Tail}
There are absolute constants $c,C>0$ such that, for every integer $n>4$ and every $r>0$,
\[
\PP_n\big(R_n>r\big)
\le
C\frac{n}{r^6}e^{-cnr^2}.
\]
\end{proposition}

\begin{proof}
If $E_n(r)$ is empty, the probability is zero. We may therefore assume
that $E_n(r)$ is nonempty, in which case $0<r<r_{\max}$.
We compare the volume of the source bundle with the portion of the target cone
allowed by the area loss, and then normalize by $V_n$.
Let
\[
d_n^{\mathrm{src}}=n-1,
\qquad
d_n^{\mathrm{tar}}=n+2
\]
be the complex dimensions of the source and target cones, and let
$\nu_n^{\mathrm{src}}$ and $\nu_n^{\mathrm{tar}}$ be their Masur--Veech
measures.  Radial disintegration of the source cone gives
\[
\nu_n^{\mathrm{src}}(\widehat E_n(r))
=
\frac12\mu_n(E_n(r))
\int_{1/2}^1\lambda^{d_n^{\mathrm{src}}-1}\,d\lambda
=
\frac{1-2^{-d_n^{\mathrm{src}}}}{2d_n^{\mathrm{src}}}
\mu_n(E_n(r)).
\]
By \propref{Prop:Taxing-Map}, the fiber-volume, Jacobian, and degree bounds
imply
\[
c_0r^6\,\nu_n^{\mathrm{src}}(\widehat E_n(r))
\le
C_0D_0\,\nu_n^{\mathrm{tar}}
\left\{Y:\Area(Y)\le\frac12-c_1r^2\right\}.
\]
In the proof of \propref{Prop:Taxing-Map}, each normalized parallelogram
has area at least $c_1$ and lies in the disk of radius $1/4$, so
$c_1\le\pi/16$. Since $r_{\max}=1/\sqrt{2\pi}$, we have
\[
2c_1r^2\le 2c_1r_{\max}^2=\frac{c_1}{\pi}\le\frac{1}{16}.
\]
Thus $\frac12-c_1r^2>0$. Homogeneity of the target cone gives
\[
\nu_n^{\mathrm{tar}}
\left\{\Area\le\frac12-c_1r^2\right\}
=
(1-2c_1r^2)^{d_n^{\mathrm{tar}}}
\frac{1}{2d_n^{\mathrm{tar}}}
\Vol\cQ(n-4,4,-1^n).
\]
Substituting the source and target cone volumes into the volume comparison
and using $1-x\le e^{-x}$ gives, after adjusting constants,
\begin{align*}
\mu_n(E_n(r))
&\le
C r^{-6}
\frac{d_n^{\mathrm{src}}}{d_n^{\mathrm{tar}}}
\frac{(1-2c_1r^2)^{d_n^{\mathrm{tar}}}}
{1-2^{-d_n^{\mathrm{src}}}}
\Vol\cQ(n-4,4,-1^n)
\\
&\le
C r^{-6}e^{-cnr^2}\Vol\cQ(n-4,4,-1^n).
\end{align*}
Dividing by $V_n=\Vol\cQ(n-4,-1^n)$ and applying
\thmref{th:Taxing-Volume-Ratio} gives
\[
\PP_n\big(R_n>r\big)
\le
C\frac{n}{r^6}e^{-cnr^2}.\qedhere
\]
\end{proof}

The fixed total area bounds the embedded radius uniformly, so the tail
estimate also controls its expectation.

\begin{corollary}[Expected embedded radius]
\label{Cor:Expected-Embedded-Radius}
There is an absolute constant $C>0$ such that, for every integer $n>4$,
\[
\EE_n\big[R_n\big]
\le
C\sqrt{\frac{\log n}{n}}.
\]
In particular, as $n\to\infty$ through all integers,
\[
\EE_n\big[R_n\big]\longrightarrow0.
\]
\end{corollary}

\begin{proof}
Choose $A>0$ with $cA^2>9/2$ and put $\rho_n=A\sqrt{\log n/n}$.
Since $R_n\le r_{\max}$, \propref{Prop:Embedded-Disk-Tail} gives
\[
\EE_n[R_n]
\le \rho_n+r_{\max}\,\PP_n\big(R_n>\rho_n\big)
\le \rho_n+C n\rho_n^{-6}e^{-cn\rho_n^2}.
\]
The last term is $O(n^{4-cA^2}(\log n)^{-3})=O(n^{-1/2})$,
which proves the corollary and completes the proof of
\thmref{Thm:Intro-Embedded-Radius}.
\end{proof}

\section{Ear height statistics}
\label{Sec:Ear-Height-Statistics}

An ear's height is its area divided by its circumference.  Since both
quantities are normalized by factors proportional to $n$ in the joint
Poisson limit of \corref{Cor:Poisson-Limits}, their ratio needs no further
rescaling. To prove \thmref{Thm:Intro-Poisson-Heights}, we determine
the limiting height process and its largest
points, in particular the two largest heights, whose sum will approximate
the diameter in the next section.

For $(X,q)\in\cQ_n$ and $H>0$, write
\[
N_{n,\ge H}^{\mathrm{ht}}(q)
:=
\#\{C:h_q(C)\ge H\},
\]
where $C$ ranges over maximal ears in $(X,q)$.

We begin with the exact finite-$n$ intensity, obtained directly from the
area-filtered Siegel--Veech formula.

\begin{proposition}[Height intensity]
\label{Prop:Height-Intensity}
For $h>0$, the intensity density of $\eta_n^{\mathrm{ht}}$ is
\[
\nu_n(h)
=
\frac{1}{2\pi}\frac{n}{n-2}\frac{1}{h^3}.
\]
In particular, for every $H>0$,
\[
\EE_n\left[N_{n,\ge H}^{\mathrm{ht}}(q_n)\right]
=
\frac{1}{4\pi}\frac{n}{n-2}\frac{1}{H^2}.
\]
\end{proposition}

\begin{proof}
Integrating the joint circumference--height density in
\eqnref{Eq:Ear-Circumference-Height-Intensity} over the circumference $\ell$,
then setting $x=2h\ell$ and evaluating the beta integral, gives
\begin{align*}
\nu_n(h)
&=
\frac{2n(n-1)(n-3)}{\pi}
\int_0^{1/(2h)}
(1-2h\ell)^{n-4}\ell^2\,d\ell\\
&=
\frac{n(n-1)(n-3)}{4\pi h^3}
\int_0^1(1-x)^{n-4}x^2\,dx\\
&=
\frac{1}{2\pi}\frac{n}{n-2}\frac{1}{h^3}.
\end{align*}
Integrating from $H$ to $\infty$ gives the claimed formula for
$\EE_n[N_{n,\ge H}^{\mathrm{ht}}(q_n)]$.
\end{proof}

The finite-$n$ intensity already converges to the desired limiting density.
To obtain the full height process from \corref{Cor:Poisson-Limits}, we must
control one additional issue: a bounded interval of heights can receive ears
with arbitrarily small or large normalized holonomy.  The joint density in
\eqnref{Eq:Ear-Circumference-Height-Intensity} bounds both contributions,
while \propref{Prop:Height-Intensity} controls the largest heights when we
pass to order statistics and expectations.

\begin{theorem}[Poisson height process and order statistics]
\label{Thm:Height-Order-Statistics}
The point processes $\eta_n^{\mathrm{ht}}$ converge in distribution to a
Poisson point process on $(0,\infty)$ with intensity
\[
\nu(h)\,dh
=
\frac{1}{2\pi h^3}\,dh.
\]
Write $H_{1,n}\ge H_{2,n}\ge\cdots$ for the ordered points of
$\eta_n^{\mathrm{ht}}$, with missing terms set equal to $0$.
Let $H_1\ge H_2\ge\cdots$ be the ordered points of the limiting process.  If
$E_1,E_2,\dots$ are independent exponential random variables of mean $1$ and
\[
T_k:=E_1+\cdots+E_k,
\]
then, for every $k\ge1$,
\[
(H_1,\dots,H_k)\stackrel{d}{=}
\left(\frac{1}{2\sqrt{\pi T_1}},\dots,
\frac{1}{2\sqrt{\pi T_k}}\right).
\]
For every fixed $k\ge1$,
\[
(H_{1,n},\dots,H_{k,n})
\Longrightarrow
(H_1,\dots,H_k),
\]
and
\[
\lim_{n\to\infty}\EE_n[H_{k,n}]
=
\EE[H_k]
=
\frac{1}{2\sqrt\pi}
\frac{\Gamma(k-\frac12)}{\Gamma(k)}.
\]
In particular,
\begin{equation}
\label{Eq:Expected-Largest-Ear-Heights}
\lim_{n\to\infty}\EE_n[H_{1,n}]=\frac12,
\qquad
\lim_{n\to\infty}\EE_n[H_{2,n}]=\frac14,
\qquad
\lim_{n\to\infty}\EE_n[H_{1,n}+H_{2,n}]=\frac34.
\end{equation}
Moreover, for every $H>0$,
\[
\PP(H_1\le H)
=
\exp\left(-\frac{1}{4\pi H^2}\right).
\]
\end{theorem}

\begin{proof}
We first realize the height process as a pushforward of the holonomy--area
process and justify the required truncation.  We then pass to the largest
points and use the first-moment bound above to obtain uniform integrability.
Let
\[
E_0=(\RR^2_\pm\setminus\{0\})\times(0,\infty),
\qquad
\Phi(\mathbf v,u)=\frac{u}{\sqrt2\,\|\mathbf v\|}.
\]
Every ear has positive area, so $\eta_n^{\mathrm{ht}}$ is the pushforward of
$\eta_n^{\mathrm{hol},U}|_{E_0}$ by $\Phi$.  In polar coordinates on
$\RR^2_\pm$, the angular variable has total length $\pi$, and hence
\[
\Phi_*(\Lambda_{\mathrm{hol},U}|_{E_0})(dh)
=
\left(
\frac{\sqrt2}{2\pi}\int_0^\infty r^2e^{-\sqrt2hr}\,dr
\right)dh
=
\frac{1}{2\pi h^3}\,dh.
\]

To control the ears omitted by a holonomy truncation, let $J\subset(0,\infty)$ be a
relatively compact continuity set for this measure, and choose
$0<a<b<\infty$ with $J\subset[a,b]$.  Put
\[
I=\Phi^{-1}(J),
\qquad
I_L=I\cap\{L^{-1}\le\|\mathbf v\|\le L\}.
\]
On $I_L$ we have $\sqrt2\,a/L\le u\le\sqrt2\,bL$, so these sets are
relatively compact in $E_0$.  They are continuity sets since $J$ is one and
the radial cutoff boundaries have zero measure.  Moreover,
$\Lambda_{\mathrm{hol},U}(I\setminus I_L)\to0$.  Rescaling the density in
\eqnref{Eq:Ear-Circumference-Height-Intensity} by
$x=\|\mathbf v_n(\gamma)\|=\sqrt2\,n\,\ell_q(C_\gamma)$ gives
the following mean density in the variables $(x,h)$:
\[
\frac{(n-1)(n-3)}{\sqrt2\pi n^2}
x^2\left(1-\frac{\sqrt2hx}{n}\right)_+^{n-4}\,dx\,dh.
\]
Uniformly for $h\in[a,b]$ and all sufficiently large $n$, this is bounded,
up to an absolute constant, by $x^2e^{-cax}\,dx\,dh$.  Let $Z_{n,L}(J)$
count the ears for which $h_q(C_\gamma)\in J$ and
$\|\mathbf v_n(\gamma)\|\notin[L^{-1},L]$.  Then
\[
\limsup_{n\to\infty}
\EE_n[Z_{n,L}(J)]
\le C
\int_a^b
\left(
\int_0^{L^{-1}}x^2\,dx
+
\int_L^\infty x^2e^{-cax}\,dx
\right)dh,
\]
and the right-hand side tends to zero as $L\to\infty$.  Thus
\corref{Cor:Admissible-Pushforward} applied to the holonomy--area process gives
\[
\eta_n^{\mathrm{ht}}
\Longrightarrow
\operatorname{PPP}\left(\frac{1}{2\pi h^3}\,dh\right).
\]

Let $\eta$ denote this limiting process, and set
\[
\Lambda_{\mathrm{ht}}((H,\infty))
=
\int_H^\infty\frac{1}{2\pi h^3}\,dh
=
\frac{1}{4\pi H^2}.
\]
The limiting Poisson process is almost surely simple and has only finitely
many points in $(H,\infty)$ for every $H>0$.  To pass from vague convergence
to the largest points, fix $0<\epsilon<H$.  The restrictions of the processes
to $[\epsilon,H]$ converge, and the ordered-point map on this compact interval
is almost surely continuous at the limiting process.  Moreover,
\[
\sup_n\PP_n(H_{1,n}>H)
\le
\sup_n\EE_n[N_{n,\ge H}^{\mathrm{ht}}(q_n)]
\le \frac{C}{H^2},
\]
while convergence of the counts on $[\epsilon,H]$ gives
\[
\lim_{n\to\infty}
\PP_n\big(\eta_n^{\mathrm{ht}}([\epsilon,H])<k\big)
=
\PP\left(\operatorname{Pois}
\left(\frac{1}{4\pi\epsilon^2}-\frac{1}{4\pi H^2}\right)<k\right).
\]
For fixed $H$, the last expression tends to zero as $\epsilon\downarrow0$.
Letting first $\epsilon\downarrow0$ and then $H\to\infty$ therefore yields
\[
(H_{1,n},\dots,H_{k,n})\Longrightarrow(H_1,\dots,H_k)
\]
for every fixed $k$.

We can identify the law of the largest heights by using the tail intensity
as a coordinate.  It reverses their order and transforms the limiting
intensity into Lebesgue measure.  Thus, by the mapping theorem, the points
$\Lambda_{\mathrm{ht}}((H_i,\infty))$ form a rate-one Poisson process on
$(0,\infty)$.  If its ordered points are
\[
T_k=E_1+\cdots+E_k,
\]
with $E_1,E_2,\dots$ independent exponential random variables of mean $1$,
then inverting the tail function gives, simultaneously for all $k\ge1$,
\[
H_k=\frac{1}{2\sqrt{\pi T_k}}.
\]
Since $T_k$ has the Gamma$(k,1)$ distribution,
\[
\EE[H_k]
=
\frac{1}{2\sqrt\pi}\EE[T_k^{-1/2}]
=
\frac{1}{2\sqrt\pi}\frac{\Gamma(k-\frac12)}{\Gamma(k)}.
\]

Convergence of these order statistics does not yet give convergence of
their expectations.  Integrating the uniform tail bound for $H_{1,n}$
obtained above gives
\[
\sup_n\EE_n\left[H_{1,n}\mathbf 1_{\{H_{1,n}>H\}}\right]
\le
H\sup_n\PP_n(H_{1,n}>H)
+\int_H^\infty\sup_n\PP_n(H_{1,n}>t)\,dt
\le
\frac{C}{H}\longrightarrow0.
\]
Since $H_{k,n}\le H_{1,n}$, the family $\{H_{k,n}\}_n$ is uniformly integrable
for each fixed $k$, and the convergence of expectations follows.  The special
values for $k=1,2$ follow from the formula above, and
\[
\PP(H_1\le H)
=
\PP\big(\eta((H,\infty))=0\big)
=
\exp\left(-\frac{1}{4\pi H^2}\right).
\]
Taking $k=2$ in the joint convergence above and using
\eqnref{Eq:Expected-Largest-Ear-Heights} completes the proof of
\thmref{Thm:Intro-Poisson-Heights}.
\end{proof}

\section{Expected diameter}
\label{Sec:Diameter}

For large $n$, the diameter of a random sphere is typically close to the
sum of the heights of its two tallest ears. We show that after removing
all ears that are long compared with the embedded radius, the core has
diameter at most a universal constant times that radius.
The estimates of the previous two sections turn this comparison into
both a limiting law and the asymptotic expected diameter.

For $(X,q)\in\cQ_n$, write
\[
\diam(q):=\max_{x,y\in X}d_q(x,y).
\]
Also, let
\[
H_1(q)\ge H_2(q)\ge\cdots
\]
be the heights of the maximal ears in $(X,q)$ in decreasing order,
counted once for each $\gamma\in\SC_{\mathrm{pp}}(q)$, with missing
terms set equal to $0$. Put $H_{i,n}=H_i(q_n)$.

\begin{definition}[$R$-long ears and the core $Y_q$]
\label{Def:Long-Ear}
Let $n>4$ be any integer and let $(X,q)\in\cQ_n$.
An ear is \emph{$R$-long} if its height $h$ is strictly greater
than $\frac85 R$.

Consider the completion of the open cylinder defining the ear
$C_\gamma$ with respect to its intrinsic flat metric. One boundary
circle folds onto the top $\gamma$. We call the image in $X$ of the
other boundary circle the \emph{bottom} of $C_\gamma$. The map from
this circle to $X$ need not be injective.

Denote by $U_\gamma$ the union of the open cylinder and its folded
top $\gamma$, including the two poles. The \emph{core} of $(X,q)$ is
\[
 Y_q:=X\setminus
 \bigcup_{\substack{\gamma\in\SC_{\mathrm{pp}}(q)\\
                    h_q(C_\gamma)>8R/5}} U_\gamma.
\]
\end{definition}

The set $U_\gamma$ is open in $X$, since the fold gives a full
neighborhood of each point of the top, including its endpoints.
Thus $Y_q$ is compact and contains the unique zero $z$. The bottom
is $C_\gamma\setminus U_\gamma$. Indeed, a sequence tending to the
bottom in the completed cylinder cannot converge to a point of the
open cylinder or of its folded top in $X$, where a full neighborhood
is already covered by the cylinder with its top folded. On the
full-measure subset of
\secref{Sec:Bad-Set}, $U_\gamma$ is the interior of $C_\gamma$ in $X$.
On exceptional surfaces even the whole bottom may lie in this interior.

\begin{lemma}[An embedded disk in an ear]
\label{lm:8:5}
Let $n>4$ be any integer and let $(X,q)\in\cQ_n$. Every ear of
height $h$ and circumference $2a$ contains an embedded open disk
of radius
\[
 r=\frac58\min\{a,h\}.
\]
If $a\ne h$, the ear contains an embedded open disk of strictly
larger radius.
\end{lemma}

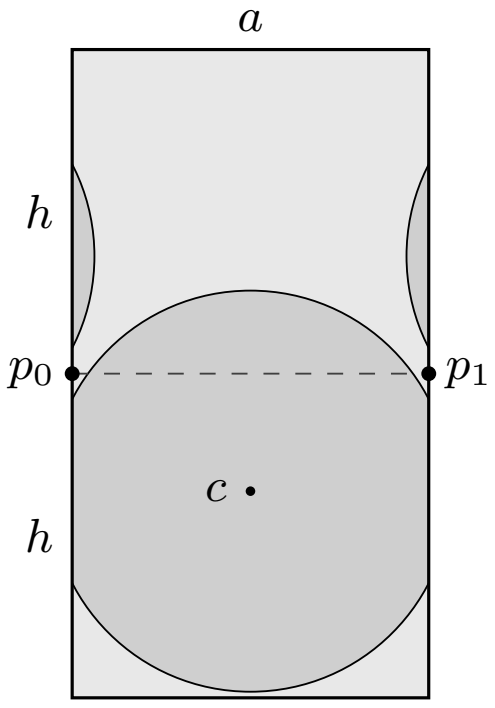
\begin{figure}[htb]
\centering
\begin{tikzpicture}[scale=1.34,font=\small]
  \def\earheight{1.6}
  \pgfmathsetmacro{\earwidth}{1.1*\earheight}
  \def\diskradius{0.99}
  \def\bottomgap{0.03}
  \pgfmathsetmacro{\centerheight}{\diskradius+\bottomgap}

  \coordinate (c) at ({\earwidth/2},\centerheight);
  \coordinate (p0) at (0,\earheight);
  \coordinate (p1) at (\earwidth,\earheight);
  \coordinate (left image) at ({-\earwidth/2},{2*\earheight-\centerheight});
  \coordinate (right image) at ({3*\earwidth/2},{2*\earheight-\centerheight});
  \def\rectanglepath{(0,0) rectangle (\earwidth,{2*\earheight})}

  \fill[gray!18] \rectanglepath;
  \begin{scope}
    \clip \rectanglepath;
    \foreach \diskcenter in {c,left image,right image}
      \filldraw[fill=gray!38,draw=black,line width=0.35pt]
        (\diskcenter) circle[radius=\diskradius];
  \end{scope}
  \draw[black!75,dashed,line width=0.35pt] (p0)--(p1);
  \draw[black,line width=0.6pt] \rectanglepath;

  \node[circle,fill,inner sep=0pt,minimum size=1.8pt] at (c) {};
  \node[left=1pt] at (c) {$c$};
  \foreach \pole/\anchor/\name in {p0/east/p_0,p1/west/p_1} {
    \node[circle,fill,inner sep=0pt,minimum size=2.8pt] at (\pole) {};
    \node[anchor=\anchor,inner sep=3pt] at (\pole) {$\name$};
  }
  \node[above] at ({\earwidth/2},{2*\earheight}) {$a$};
  \node[left] at (0,{1.5*\earheight}) {$h$};
  \node[left] at (0,{0.5*\earheight}) {$h$};
\end{tikzpicture}
\caption{An unfolded ear. The parts of the disk crossing the vertical
sides reappear after half-turns about $p_0$ and $p_1$. For clarity
we leave a small gap at the bottom.}
\label{fig:unfolded:ear}
\end{figure}

\begin{proof}
Take the metric completion of the open cylinder defining the ear
with respect to its intrinsic flat metric. Make the identifications
on the top boundary circle, leaving the bottom circle unglued.
Cut the resulting surface along the two vertical segments joining
the poles $p_0,p_1$ to the bottom and unfold it along the top saddle
connection to obtain a rectangle of width $a$ and height $2h$ (see
\figref{fig:unfolded:ear}). Repeating the rectangle by half-turns
about the lifts of the poles gives the strip $\RR\times(0,2h)$.
The only nontrivial identifications in this open strip are horizontal
translations by nonzero multiples of $2a$ and half-turns about the
points $(ka,h)$, $k\in\ZZ$. Possible identifications on the bottom
of the ear play no role.

Put $m=\min\{a,h\}$ and place the center $c$ of the open disk of
radius $r=5m/8$ at $(a/2,r)$. Since $r<h$, the disk lies entirely
in the strip. The Euclidean distance from $c$ to the nearest lift
of a pole is
\[
 \sqrt{\left(\frac a2\right)^2+(h-r)^2}
 \ge \sqrt{\left(\frac m2\right)^2+\left(\frac{3m}{8}\right)^2}
 =\frac{5m}{8}=r.
\]
Thus every such half-turn moves $c$ by at least $2r$, while every
nontrivial translation moves it by at least $2a>2r$. The open disk
is therefore disjoint from all its nontrivial images and embeds
into the ear.

If $a\ne h$, the inequality in the last display is strict. We can
then increase the radius slightly, moving $c$ upwards by the same
amount, and the disk still embeds into the ear.
\end{proof}

\begin{corollary}[$R$-long ears are tall]
\label{cor:R-long:ear:circumference}
For every integer $n>4$ and every $(X,q)\in\cQ_n$, the height $h$
and circumference $\ell=2a$ of any $R$-long ear satisfy
\[
 a<\frac85 R<h.
\]
In particular, every $R$-long ear is tall in the sense of
\defref{Def:Tall-Ear}.
\end{corollary}
\begin{proof}
By \lemref{lm:8:5} and \defref{Def:Long-Ear},
\[
 \min\{a,h\}\le\frac85 R<h.
\]
Hence $a<h$, so the strict estimate in \lemref{lm:8:5} gives
$R>5a/8$.
\end{proof}

\smallskip\noindent\emph{The bottoms of the long ears belong to the core.}
To see this for every $(X,q)\in\cQ_n$, irrespective of the parity
of $n$, we adapt the first part of the proof of
\propref{Prop:Tall-Ears-Intersection}. We claim that the sets
$U_\gamma$ corresponding to distinct tall ears are pairwise disjoint.

On the orienting double cover, the two lifts of $\gamma$ join at
the ramification points over its endpoints to form a regular closed
geodesic. The maximal open cylinder containing it is invariant under
the involution, which interchanges its ends. The geodesic is its
middle waist curve. The two open halves project to the same maximal
open cylinder on $X$, since one end of the latter meets the two poles
and the other meets $z$, the image of every zero on the cover.
Thus the full preimage of $U_\gamma$ is an open cylinder of height
$2h$ and circumference $2a$, where $h$ is the height of $C_\gamma$
and $a=|\gamma|_q$.

Suppose two such cylinders intersect. If they are parallel, they
coincide by maximality and their middle waist curves project to
the same top. Otherwise, order them so that $a_1\le a_2$. A waist
curve of the first cylinder through a point of the intersection
traverses the full height of the second, since its height coordinate
in the second cylinder varies with constant nonzero slope. This is
impossible, since the entire waist curve has length
\[
 2a_1\le 2a_2<2h_2.
\]
This proves the claim. By \corref{cor:R-long:ear:circumference},
it applies to the $R$-long ears. Since the sets $U_\gamma$ are open,
each is disjoint from the closures of the others. Hence the
bottom of every $R$-long ear lies in $Y_q$, even when two such bottoms
share a saddle connection.

For example, stretch the folded cylinder of \exaref{Ex:Folded-Cylinder}
vertically, contracting it horizontally by the same factor. For a
sufficiently large factor the horizontal ear is $R$-long, since
$\pi R^2\le 1/2$. Its closure is $X$, so it is the only $R$-long
ear. The core is precisely its folded bottom, a tree of $n-2$ saddle
connections joining $z$ to the $n-2$ poles on the bottom.
\begin{remark}[Optimality of the constant $8/5$]
\label{Rem:Long-Ear-Sharp}
We give an example in $\cQ_5$ with $h=a=8R/5$.
Take a cylinder of height $h=a=1/2$ and circumference $2a$.
Fold the top circle by $x\mapsto -x$ modulo $2a$. Divide the bottom
circle at $0,a/2,3a/2$ and fold each of the three arcs at its midpoint.
This is a variation of \exaref{Ex:Folded-Cylinder}.

The three division points give a single zero $z$ of cone angle $3\pi$.
The three midpoints and the two fixed points on the top circle
give five simple poles. The resulting closed orientable surface has
total curvature $5\pi-\pi=4\pi$ and hence is a sphere. Since both
boundary circles contain singularities, the horizontal cylinder is
maximal and its closure is an ear.

To bound $R$ from above, unroll the cylinder into the strip
$\RR\times[0,a]$. Join each lift $(ka,a)$ of a top pole to the two
lifts $((k\pm 1/2)a,0)$ of $z$ on the bottom, for every $k\in\ZZ$.
This tiles the strip by acute isosceles triangles of base $a$ and height
$a$. The radius of the circumscribed circle is
\[
 \frac{a^2+(a/2)^2}{2a}=\frac{5a}{8}.
\]
Every point of such a triangle is within $5a/8$ of some vertex.
Indeed, joining the circumcenter to the three side midpoints divides
the triangle into three quadrilaterals, each contained in the closed
disk of radius $5a/8$ centered at the corresponding vertex.

Thus every point of the sphere is within $5a/8$ of a singularity.
A path from the center of an embedded disk to a singularity must
leave the disk, so its length is at least the radius of the disk.
Hence $R\le 5a/8$. The opposite inequality follows from
\lemref{lm:8:5}, giving $R=5a/8=5/16$. Since this ear is not tall,
we can neither decrease the constant $8/5$ in \defref{Def:Long-Ear}
nor replace the strict inequality there by a non-strict one.

The constant $8/5$ is optimal in each stratum $\cQ_n$ for every
integer $n>4$. Indeed, keep the three division points on the bottom
circle and insert $n-5$ additional points before folding each of the
resulting $n-2$ arcs at its midpoint. All the division points are
identified to a single zero of cone angle $(n-2)\pi$. The $n-2$
midpoints and the two poles on the top circle give $n$ simple poles.
All vertices of the above tiling still represent singularities, so
the same argument gives $R=5a/8=5/16$.
\end{remark}

We now show that every point of $Y_q$ is close to the unique zero $z$
no matter whether the zero has even or odd degree.

\begin{lemma}[Core diameter]
\label{Lem:Core-Diameter}
For every integer $n>4$, every $(X,q)\in\cQ_n$ and every point
$x$ of the core $Y_q$, the distance to the unique zero $z$ satisfies
\[
 d_q(x,z)\le K_0R.
\]
One can take $K_0=4/\sqrt3\approx 2.3094$.
\end{lemma}
\begin{proof}
Suppose that $x\in Y_q$ and that $D:=d_q(x,z)>K_0R$.
Choose $r$ with $R<r<D/K_0$. We first find a pole-to-pole
saddle connection $\gamma$ of length $a<2r$ such that $x\in U_\gamma$.

Let $\pi:\widehat X\to X$ be the orienting double cover, so that
$\pi^\ast q=\omega^2$, and let $\iota$ be the corresponding involution.
Choose a lift $\hat x$ of $x$. Whether $x$ is a regular point or a
simple pole, $\hat x$ is a regular point of $\omega$. All zeros of
$\omega$ lie over $z$, hence at distance at least $D>2r$ from $\hat x$.
Following straight segments from $\hat x$ in flat coordinates gives
a local isometry $F:B_{2r}(0)\to\widehat X$ with $F(0)=\hat x$.
Put $B=B_{2r}(0)$. We claim that $F$ is not injective.

Suppose that $F$ is injective. If $x$ is a simple pole, then $\iota$
fixes $\hat x$ and $\iota F(u)=F(-u)$ throughout $B$. For any
$w\in\partial B$, the open disk $B_r(w/2)$ and its image $B_r(-w/2)$
under the half-turn are disjoint, with boundaries tangent at the
origin. Thus $\pi\circ F$ embeds $B_r(w/2)$ in the regular part
of $X$, contradicting $r>R$.

Suppose now that $x$ is a regular point. In the coordinates of $B$,
any identification by $\iota$ is a half-turn $u\mapsto 2c-u$.
Once $\iota F(u)=F(2c-u)$ holds at one point, it holds throughout
$B\cap B_{2r}(2c)$. The resulting open lenses for distinct centers
$c$ are disjoint, by injectivity of $F$. The centers $c$ correspond
precisely to the ramification points in $F(B)$ lying over simple poles.

The centrally symmetric octagon in Figure~\ref{fig:disk-lenses} represents $(\widehat X,\omega)$. Opposite sides are identified by translations, and all the vertices are identified with a single zero. The central symmetry realizes the involution $\iota$.  The six fixed points of the involution are represented by the center of the octagon, by the midpoints of the four pairs of opposite sides and by the point obtained by identifying all the vertices. The first five are regular points of $(\widehat X,\omega)$; they project to five simple poles of $(X,q)\in\cQ(1,-1^5)$.

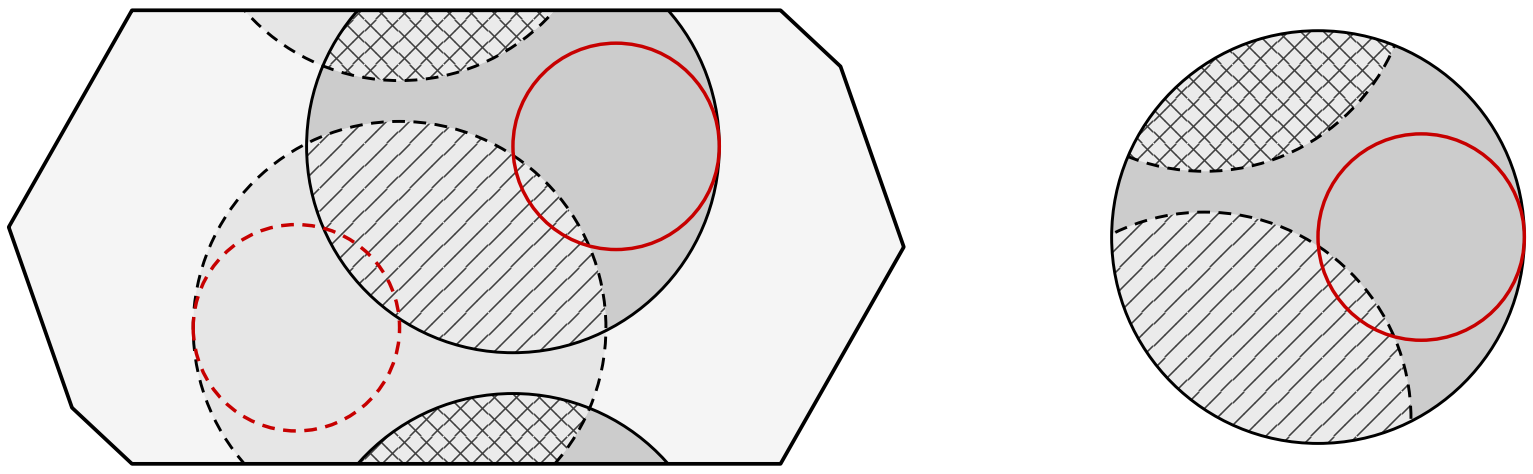
\begin{figure}[htb]
\centering
\begin{tikzpicture}[scale=1.5,
    disk boundary/.style={black,line width=0.55pt},
    image boundary/.style={black,line width=0.55pt,dash pattern=on 2.4pt off 1.6pt},
    inner boundary/.style={red!78!black,line width=0.65pt},
    lens stripes/.style={pattern={Lines[angle=#1,distance=3pt,line width=0.29pt]},
                         pattern color=black!75}]
  \def\diskradius{0.91}
  \pgfmathsetmacro{\halfradius}{\diskradius/2}
  \coordinate (lower bend) at (intersection cs:first line={(2,-0.12)--(1.66,0.85)},
      second line={(1.43,-1)--(1.93,-0.12)});
  \coordinate (upper bend) at (intersection cs:first line={(2,-0.12)--(1.66,0.85)},
      second line={(1.43,1)--(1.59,0.85)});
  \def\octagon{(-1.43,-1) -- (1.43,-1) -- (lower bend) -- (upper bend) --
               (1.43,1) -- (-1.43,1) --
               ($(0,0)!-1!(lower bend)$) -- ($(0,0)!-1!(upper bend)$) -- cycle}
  \def\diskcenter{(0.25,0.4)}
  \def\imagecenter{(-0.25,-0.4)}
  \def\innercircle{\diskcenter ++(\halfradius,0) circle[radius=\halfradius]}
  \def\lowerdisk{(0.25,-1.6)}
  \def\upperimage{(-0.25,1.6)}
  \def\paintlens#1#2#3{%
    \begin{scope}
      \clip #1 circle[radius=\diskradius];
      \fill[black!8] #2 circle[radius=\diskradius];
      \path[lens stripes=45] #2 circle[radius=\diskradius];
      \ifnum#3=2
        \path[lens stripes=-45] #2 circle[radius=\diskradius];
      \fi
    \end{scope}}

  \begin{scope}
    \clip \octagon;
    \fill[black!4] \octagon;
    \foreach \diskpoint in {\diskcenter,\lowerdisk}
      \fill[black!20] \diskpoint circle[radius=\diskradius];
    \foreach \diskpoint in {\imagecenter,\upperimage}
      \fill[black!10] \diskpoint circle[radius=\diskradius];
    \paintlens{\diskcenter}{\imagecenter}{1}
    \paintlens{\diskcenter}{\upperimage}{2}
    \paintlens{\lowerdisk}{\imagecenter}{2}
    \foreach \diskpoint in {\imagecenter,\upperimage}
      \draw[image boundary] \diskpoint circle[radius=\diskradius];
    \foreach \diskpoint in {\diskcenter,\lowerdisk}
      \draw[disk boundary] \diskpoint circle[radius=\diskradius];
    \draw[inner boundary] \innercircle;
    \draw[rotate=180,image boundary,inner boundary] \innercircle;
  \end{scope}
  \draw[black,line width=0.7pt,line join=round] \octagon;

  \begin{scope}[shift={(3.55,-0.4)}]
    \fill[black!20] \diskcenter circle[radius=\diskradius];
    \paintlens{\diskcenter}{\imagecenter}{1}
    \paintlens{\diskcenter}{\upperimage}{2}
    \begin{scope}
      \clip \diskcenter circle[radius=\diskradius];
      \foreach \diskpoint in {\imagecenter,\upperimage}
        \draw[image boundary] \diskpoint circle[radius=\diskradius];
    \end{scope}
    \draw[disk boundary] \diskcenter circle[radius=\diskradius];
    \draw[inner boundary] \innercircle;
  \end{scope}
\end{tikzpicture}
\caption{The lenses show where the embedded disk $F(B)$ overlaps
its image under $\iota$. The open arcs cut out by the lenses on
$\partial B$ are pairwise disjoint and do not cover the circle.
For any $w\in\partial B$ outside these arcs, the disk $B_r(w/2)$
projects injectively to $(X,q)$.}
\label{fig:disk-lenses}
\end{figure}

For $w\in\partial B$, the disk $B_r(w/2)$ lies in $B$ and is tangent to its boundary at $w$. We seek $w$ for which $\pi\circ F$ is injective on this disk. The disk $B_r(w/2)$ contains two points identified by $\iota$ precisely when it contains the center $c$ of such a half-turn. Indeed, the midpoint of an identified pair is $c$, and any neighborhood of $c$ contains an identified pair. Thus each $c$ excludes the directions $w\in\partial B$ satisfying $|w/2-c|<r$, or equivalently, $|w-2c|<2r$. Each nonempty excluded set is a proper open arc bounding a lens constructed above. The excluded open arcs are pairwise disjoint.
Indeed, if two of them contained the same point $w$, moving $w$
slightly towards the origin would give a point in both corresponding
open lenses, contradicting their disjointness.
Pairwise disjoint proper open arcs cannot cover the connected circle $\partial B$. For some $w$, therefore, $\pi\circ F$ embeds $B_r(w/2)$ in the regular part of $X$. This contradicts $r>R$ and thus proves the claim.

In both cases we have found distinct $u,v\in B$ with $F(u)=F(v)$.
Put $p=v-u$. In translation coordinates the identification extends
to $F(s)=F(s+p)$ throughout the connected overlap $B\cap(B-p)$.
In particular, $F(-p/2)=F(p/2)$. Thus the segment joining $-p/2$
to $p/2$ projects under $F$ to a closed regular geodesic through
$\hat x$ of length $|p|<4r$ (see also
\cite[proof of Lemma~2.2]{Masur:Rafi:Randecker:covering:radius}).

Let $C$ be the maximal cylinder containing this geodesic and let
$\ell\le |p|$ be its circumference. The cylinder is invariant under
$\iota$. Indeed, otherwise $C$ and $\iota(C)$ would be disjoint
parallel maximal cylinders, so $\pi$ would embed $C$ in $X$.
Each boundary component of $C$ contains a zero of $\omega$. Hence
$z$ would lie on both sides of the simple closed curve obtained by
projecting a waist curve of $C$ to the sphere. This is impossible.
The involution interchanges the ends of $C$ and has two fixed points
on its middle waist curve. The two open halves of $C$ project to
the same cylinder. This cylinder is maximal, since one end meets $z$
and the other meets the two simple poles corresponding to the fixed
points. Denote by $\gamma$ the projection of the middle waist curve.
Then $a=|\gamma|_q=\ell/2<2r$. Since $\hat x$ belongs to the open
cylinder $C$, we have
\[
 x\in\pi(C)=U_\gamma.
\]
If $x$ is a pole, it is one of the two endpoints of $\gamma$.
Since $x\in Y_q$, \defref{Def:Long-Ear} implies that the height $h$
of $C_\gamma$ satisfies $h\le 8R/5$.

Represent $C$ as $(\RR/2a\ZZ)\times(0,2h)$ and choose a lift of $x$
at height at most $h$ above the lower boundary circle in the intrinsic
completion of $C$. This circle contains a preimage of $z$. Since its circumference
is $2a$, in the unfolded strip we can choose a copy of this preimage
at horizontal distance at most $a$ from the chosen lift of $x$.
The straight segment joining the two points projects to a path
from $x$ to $z$. Thus
\[
D^2\le a^2+h^2.
\]
If $a<r$, then $D^2<(1+64/25)r^2<16r^2/3$, a contradiction.

It remains to consider $r\le a<2r$. Put $t=\sqrt{r^2-a^2/4}$.
We claim that $h<r+t$. Otherwise, as in the proof of \lemref{lm:8:5},
place the center of an open disk of radius $r$ midway between the
vertical sides of the rectangle in \figref{fig:unfolded:ear} at
height $r$ above the bottom. In the unfolded strip $\RR\times(0,2h)$
the center has coordinates $(a/2,r)$ and the lifts of the poles are
$(ka,h)$, $k\in\ZZ$. Since $h\ge r+t$, the open disk
lies entirely in this strip and the distance from its center to the
nearest lift of a pole satisfies
\[
 \sqrt{\left(\frac a2\right)^2+(h-r)^2}
 \ge \sqrt{\left(\frac a2\right)^2+t^2}=r.
\]
Thus every half-turn about a lift of a pole moves the center by at
least $2r$. The same holds for translations by nonzero multiples of
the circumference $2a$, since $a\ge r$. These are all the nontrivial
identifications in the strip. Even in the case of tangency the open
disks are disjoint. Hence our disk embeds into the ear, contradicting
$r>R$.

\begin{samepage}
Since $a^2=4(r^2-t^2)$ and $h<r+t$, the diagonal estimate gives
\[
\begin{aligned}
D^2&\le a^2+h^2<4(r^2-t^2)+(r+t)^2\\
   &=5r^2+2rt-3t^2\\
   &=\frac{16}{3}r^2-3\left(t-\frac r3\right)^2
     \le\frac{16}{3}r^2.
\end{aligned}
\]
Thus $D<4r/\sqrt{3}=K_0r$, contradicting our choice of $r$.
\end{samepage}
\end{proof}

We first explain how to measure the distance from a point of an ear
to its bottom, allowing arbitrary identifications on the bottom
circle. For $x\in U_\gamma$, denote by $\rho_\gamma(x)$ its height
above the bottom. We have
\[
 \rho_\gamma(x)=d_q(x,X\setminus U_\gamma).
\]
Indeed, in the unfolded cylinder of height $2h$, a lift of $x$ at
height $t$ gives $\rho_\gamma(x)=\min\{t,2h-t\}$. This function is
invariant under the involution and is locally $1$-Lipschitz on
$U_\gamma$, including the folded top. It tends to zero at the bottom,
since both boundary circles of the unfolded cylinder project to the
bottom. Thus any path from $x$ leaving $U_\gamma$ has length at least
$\rho_\gamma(x)$ up to its first exit. A vertical segment from $x$
to the bottom realizes this bound.

\begin{corollary}
\label{Cor:Core-Ambient-Diameter}
For every integer $n>4$ and every $(X,q)\in\cQ_n$, every
length-minimizing path in $X$ joining two points of $Y_q$ stays in
$Y_q$. In particular, the core is connected. Its intrinsic distance
coincides with the restriction of $d_q$, and
\[
 \diam_{d_q}(Y_q)\le 2K_0 R,
 \qquad 2K_0=8/\sqrt3\approx 4.6188.
\]
\end{corollary}
\begin{proof}
Suppose that a length-minimizing path joining two points of the
core enters $U_\gamma$ for some $R$-long ear of height $h$ and
circumference $2a$. Consider a maximal open subinterval on which
the path stays in $U_\gamma$. Both endpoints of this excursion lie
on the bottom. If the excursion avoids the folded top, it is a
straight segment in the open cylinder. Its height $\rho_\gamma$ is
affine in arclength and cannot be positive between two zero endpoint
values.

If the excursion reaches the folded top, the distance formula above
shows that its length is at least $2h>2a$ by
\corref{cor:R-long:ear:circumference}. Choose a preimage of each
endpoint on the bottom circle of the completed cylinder. The natural
map from this completion to $X$ is $1$-Lipschitz. Thus the shorter
arc joining these preimages projects to a path of length at most $a$
joining the endpoints of the excursion. This contradicts length
minimality.

Thus any two points of the core are joined in the core by a
length-minimizing path in $X$. Finally, by \lemref{Lem:Core-Diameter},
for $x_1,x_2\in Y_q$ we have
\[
 d_q(x_1,x_2)\le d_q(x_1,z)+d_q(z,x_2)\le 2K_0R.
\]
\end{proof}

We can now compare the diameter of the sphere with the sum of the
two largest ear heights. Passing between the tops of two distinct
$R$-long ears costs the sum of their heights, up to an error
bounded by the diameter of the core.

\begin{proposition}[Diameter comparison]
\label{Prop:Diameter-Comparison}
For every integer $n>4$ and every $(X,q)\in\cQ_n$ we have
\[
\left|
\diam(q)-H_1(q)-H_2(q)
\right|
\le
K R.
\]
One can take $K=2K_0=8/\sqrt3\approx 4.6188$.
\end{proposition}

\begin{proof}
By \corref{Cor:Core-Ambient-Diameter}, the diameter of $Y_q$ is at
most $2K_0R$. By \corref{cor:R-long:ear:circumference} and the
argument following it, the bottom of every $R$-long ear belongs
to $Y_q$, and its circumference $2a$ satisfies $a<8R/5$.

Suppose that $x_1\in U_{\gamma_1}$ and $x_2\in U_{\gamma_2}$ for
two distinct $R$-long ears. Join each point to the corresponding
bottom by a vertical segment, choosing either preimage on the top
circle when there is a choice. The sum of the lengths of these
segments is at most $H_1(q)+H_2(q)$. Joining their endpoints in
the core gives a path of length at most $H_1(q)+H_2(q)+2K_0R$.
The same bound holds when one or both points belong to $Y_q$.
If both points belong to the same $U_\gamma$, cylinder coordinates
give a path of length at most $\sqrt{h^2+a^2}\le H_1(q)+8R/5$.
Thus
\[
\diam(q)\le H_1(q)+H_2(q)+2K_0R.
\]

For the lower bound, a path from the top of any ear to $z$ must
reach the bottom and hence has length at least the height of the ear.
Thus $\diam(q)\ge H_1(q)$. If $H_2(q)>8R/5$, the sets
$U_{\gamma_1}$ and $U_{\gamma_2}$ of the two tallest ears are disjoint.
A path between their tops must descend the first ear and ascend the
second, even if the bottoms meet. Hence $\diam(q)\ge H_1(q)+H_2(q)$.
If $H_2(q)\le8R/5$, the first bound gives
$\diam(q)\ge H_1(q)+H_2(q)-8R/5$.
Since $2K_0=8/\sqrt3>8/5$, the proposition follows with $K=8/\sqrt3$.
\end{proof}

The comparison reduces the random diameter to the two largest ear heights,
with an error controlled by a quantity whose expectation tends to zero.
We can now prove \thmref{Thm:Intro-Diameter}, which we restate here.

\begin{theorem}[Limit law and expected diameter]
\label{Thm:Expected-Diameter}
As $n\to\infty$ through odd integers,
\[
\EE_n\left[
\left|
\diam(q_n)-H_{1,n}-H_{2,n}
\right|
\right]
\longrightarrow0.
\]
Consequently,
\[
\diam(q_n)\Longrightarrow H_1+H_2,
\qquad
\lim_{n\to\infty}\EE_n[\diam(q_n)]
=
\frac34.
\]
\end{theorem}

\begin{proof}
By \propref{Prop:Diameter-Comparison} and
\corref{Cor:Expected-Embedded-Radius},
\[
\EE_n\left[
\left|
\diam(q_n)-H_{1,n}-H_{2,n}
\right|
\right]
\le
K\EE_n[R_n]
\longrightarrow0.
\]
The difference therefore tends to zero in probability.  The joint
convergence of $(H_{1,n},H_{2,n})$ in
\thmref{Thm:Height-Order-Statistics} and Slutsky's theorem give the limiting
law of the diameter. Recall that if $X_j\Longrightarrow X$ and $Y_j$ tends
to zero in probability, then $X_j+Y_j\Longrightarrow X$, without any
independence assumption.

To pass to expectations, observe that
\[
\begin{aligned}
 &\left|\EE_n[\diam(q_n)]-\EE_n[H_{1,n}+H_{2,n}]\right|\\
 &\qquad\le
 \EE_n\left[\left|\diam(q_n)-H_{1,n}-H_{2,n}\right|\right]
 \longrightarrow0.
\end{aligned}
\]
The limit of the expected diameter now follows
from \eqnref{Eq:Expected-Largest-Ear-Heights}.
\thmref{Thm:Intro-Diameter} is proved.
\end{proof}

On the canonical double cover each $R$-long ear unfolds into a
cylinder of twice the height. Its two ends remain close through the
lifted core, which explains why passing to the cover does not double
the limiting diameter.

\begin{proposition}[Diameter of the canonical double cover]
\label{Prop:Hyperelliptic-Diameter-Comparison}
There is an absolute constant $C>0$ such that, for every odd integer
$n>4$ and every $(X,q)\in\cQ_n$, the canonical double cover
$\pi:(\hat X,\omega)\to(X,q)$ satisfies
\[
0\le\diam(\omega)-\diam(q)\le C\,R(q).
\]
One can take $C=K_0=4/\sqrt3$. Here $\omega^2=\pi^*q$, so the cover
has area one and lengths are not rescaled.
\end{proposition}

\begin{proof}
Put $D=\diam(q)$. Since $\pi$ does not increase distances,
$\diam(\omega)\ge D$. To prove the upper bound we use the fact that
the zero $z$ has a unique lift $\hat z$, since $n$ is odd. For every
$\hat x\in\hat X$ we have
\[
 d_\omega(\hat x,\hat z)=d_q(\pi(\hat x),z)\le D.
\]
Indeed, a length-minimizing path from $\pi(\hat x)$ to $z$ has no
simple pole in its interior, since the cone angle at a pole is $\pi$.
It therefore lifts from $\hat x$ to $\hat z$ with the same length,
even when $\pi(\hat x)$ is a pole. The opposite inequality follows
by projection.

Consider two points $\hat x_1,\hat x_2\in\hat X$. If at least one of
them belongs to $\hat Y_q=\pi^{-1}(Y_q)$, its distance to $\hat z$
is at most $K_0R$ by \lemref{Lem:Core-Diameter}. Joining both
points to $\hat z$ gives
\[
 d_\omega(\hat x_1,\hat x_2)\le D+K_0R.
\]

Suppose now that both points lie outside $\hat Y_q$. Recall that
for each $R$-long ear $C_\gamma$ of height $h$ and circumference
$2a$, the set $\pi^{-1}(U_\gamma)$ is a maximal open cylinder of
height $2h$ and circumference $2a$, with
$a<8R/5<h$ by \corref{cor:R-long:ear:circumference}.
Each boundary circle of its intrinsic completion contains a point
mapping to $\hat z$, since each end of a maximal cylinder meets a
zero and $\hat z$ is the only zero of $\omega$. The images of the
two boundary circles always meet at $\hat z$ and may even share
saddle connections.

\smallskip\noindent\emph{The points lie in distinct lifted cylinders.}
Denote the heights of the corresponding ears by $h_1,h_2$ and their
circumferences by $2a_1,2a_2$. Join each $\hat x_i$ to a preimage
of $\hat z$ on the nearer boundary circle by a straight segment.
Its vertical displacement is at most $h_i$ and we can take its
horizontal displacement to be at most $a_i$. Since $a_i<h_i$,
\[
 d_\omega(\hat x_i,\hat z)
 \le\sqrt{h_i^2+a_i^2}\le h_i+\frac{a_i}{2}.
\]
As in the proof of \propref{Prop:Diameter-Comparison}, a path
between the tops of these two ears has length at least $h_1+h_2$.
Hence
\[
 d_\omega(\hat x_1,\hat x_2)
 \le h_1+h_2+\frac{a_1+a_2}{2}
 \le D+\frac85 R.
\]

\smallskip\noindent\emph{The points lie in the same lifted cylinder.}
Let $s\le t$ be their height coordinates in the cylinder of height
$2h$ and circumference $2a$, and put $d=t-s$. If $d\le h$, a
straight segment in the cylinder gives
\[
 d_\omega(\hat x_1,\hat x_2)
 \le\sqrt{d^2+a^2}\le h+a\le D+\frac85 R,
\]
since a path from the top of the ear to $z$ has length at least $h$.

Suppose that $d>h$. Since $d>h>a$, the straight segment gives
\[
 d_\omega(\hat x_1,\hat x_2)\le\sqrt{d^2+a^2}\le d+\frac a2.
\]
Alternatively, join the lower point vertically to the lower boundary
circle and the upper point vertically to the upper boundary circle.
The sum of the lengths of these two segments is
\[
 s+(2h-t)=2h-d.
\]
On each boundary circle an arc of length at most $a$ joins the exit
point to a preimage of $\hat z$. Thus
\[
 d_\omega(\hat x_1,\hat x_2)\le 2h-d+2a.
\]
Taking the arithmetic mean of the two bounds gives
\[
 d_\omega(\hat x_1,\hat x_2)
 \le\frac12\left(d+\frac a2+2h-d+2a\right)
 =h+\frac54a\le D+2R.
\]
Since $K_0=4/\sqrt3>2$, taking the supremum over all pairs of points
gives $\diam(\omega)\le D+K_0R$.
\end{proof}

\begin{proof}[Proof of \corref{cor:Intro-Diameter:hyperelliptic}]
Choose a random flat sphere $(X,q_{2g+1})$ with law $\PP_{2g+1}$
and take its canonical double cover $(\hat X,\omega_g)$. We first
show that the resulting Abelian differential has the normalized
Masur--Veech law on the area-one locus $\cH_1^{hyp}(2g-2)$.

Denote the canonical double cover construction by
\[
 F:\cQ_{2g+1}\longrightarrow\cH_1^{hyp}(2g-2).
\]
The hyperelliptic quotient recovers the original flat sphere up to
the labeling of its $2g+1$ poles. The two choices of sign of the
Abelian differential are exchanged by the hyperelliptic involution.
Thus the generic degree of $F$ is $(2g+1)!$.

Let $\hat z$ be the unique zero of $\omega_g$. Since the hyperelliptic
involution acts by $-\mathrm{Id}$ on absolute homology, we have
\[
 H_1^-(\hat X,\{\hat z\};\ZZ)
 =H_1(\hat X,\{\hat z\};\ZZ)
 \simeq H_1(\hat X;\ZZ).
\]
Thus the periods of $\omega_g$ over the same integral basis give
local coordinates on both strata. In particular, the lattices
defining the Masur--Veech measures coincide, so the Jacobian in
period coordinates is one. The covering construction doubles the
area and takes $r^2q$ to $r\omega$. Disintegrating both measures
with respect to the same radial parameter $r$ therefore identifies
the volume elements on the loci of area $1/2$ downstairs and area
$1$ upstairs. See
\cite[\S4.1, pp.~1333--1334, in particular Convention~4.1 and
Equation~(4.2)]{Athreya:Eskin:Zorich}.
For a detailed comparison of the different normalizations of the
Masur--Veech measure on strata of meromorphic quadratic differentials
in genus zero, see Delecroix--Goujard--Zograf--Zorich~\cite[Appendix~A]{Delecroix:Goujard:Zograf:Zorich:Meanders},
in particular Corollary~A.10 and Equation~(A.12), which apply directly
to our situation.

Denote by $\nu_g$ the Masur--Veech measure on $\cH_1^{hyp}(2g-2)$.
Taking into account the degree of $F$ and then normalizing, we get
\[
 F_*\mu_{2g+1}=(2g+1)!\,\nu_g,
 \qquad
 F_*\PP_{2g+1}
 =\frac{\nu_g}{\nu_g\big(\cH_1^{hyp}(2g-2)\big)}.
\]
By \propref{Prop:Hyperelliptic-Diameter-Comparison} and
\corref{Cor:Expected-Embedded-Radius},
\[
\EE_g^{\mathrm{hyp}}\left[\left|\diam(\omega_g)-\diam(q_{2g+1})\right|\right]
\le C\EE_{2g+1}[R_{2g+1}]
\longrightarrow0.
\]
The difference of the two diameters therefore tends to zero in
probability. By \thmref{Thm:Expected-Diameter},
$\diam(q_{2g+1})\Longrightarrow H_1+H_2$, so Slutsky's theorem gives
the same limiting law for $\diam(\omega_g)$. As in the proof of
\thmref{Thm:Expected-Diameter}, we also have
\[
\begin{aligned}
 &\left|\EE_g^{\mathrm{hyp}}[\diam(\omega_g)]
       -\EE_{2g+1}[\diam(q_{2g+1})]\right|\\
 &\qquad\le
 \EE_g^{\mathrm{hyp}}\left[\left|\diam(\omega_g)
       -\diam(q_{2g+1})\right|\right]\longrightarrow0.
\end{aligned}
\]
Since $\EE_{2g+1}[\diam(q_{2g+1})]\to3/4$, this proves
\corref{cor:Intro-Diameter:hyperelliptic}.
\end{proof}

\section{Expected Cheeger constant}
\label{Sec:Cheeger}

Our goal is to construct a simple closed curve of length bounded by
a constant times $R$ with at least a third of the total area
on each side, up to an arbitrarily small error. The difficulty is
that the diameter of a long ear can be much larger than $R$.

Recall that the Cheeger constant of $(X,q)\in\cQ_n$ is
\[
\mathfrak h(q)
:=
\inf_U
\frac{\operatorname{length}_q(\partial U)}
{\min\{\Area_q(U),\Area_q(X\setminus U)\}},
\]
where the infimum is over open subsets $U\subset X$ with piecewise smooth
boundary and with both $U$ and $X\setminus U$ of positive area.

Our first proof of Theorem~\ref{Thm:Intro-Expected-Cheeger}
is a variation of the following result.
\begin{NNTheorem}[{\cite[Theorem~6.1(A)]{Liokumovich:Nabutovsky:Rotman:Contracting}}]
Let $M$ be a Riemannian 2-sphere, $p$ a point in $M$. For every
positive $\epsilon$ there exists a simple loop on $M$ of length at most $2 \max_{x\in M} \operatorname{dist}(x, p) + \epsilon$ based
at $p$ that divides $M$ into two discs with areas in the interval
\[
 \left(\frac{1}{3}\Area(M)-\epsilon^2,\,
       \frac{2}{3}\Area(M)+\epsilon^2\right).
\]
\end{NNTheorem}
We have to adapt both the statement and the proof to our needs. We first prove Lemma~\ref{lm:epsilon:mesh}, which is quite parallel to the first part of the proof of~\cite[Theorem~6.1(A)]{Liokumovich:Nabutovsky:Rotman:Contracting}. The rest of the proof is specific to our flat spheres with long ears.

To the best of our knowledge, the underlying filling argument goes back to M.~Gromov (see~\cite[\S1.2]{Gromov}). In graph theory, the construction of a \textit{fundamental-cycle separator} is used to balance face weights by closing a path in a spanning tree with a single additional edge (see~\cite[\S5.3, Lemma~5.3.1]{Klein:Mozes}).

\begin{lemma}
\label{lm:epsilon:mesh}
Let $n>4$ be odd and let $(X,q)\in\cQ(n-4,-1^n)$ be a flat sphere
of arbitrary area with zero $z$. For every $\epsilon>0$, every finite
flat triangulation of $X$ admits a finite flat refinement with edges
of length at most $\epsilon$ whose $1$-skeleton contains a spanning
tree $T$ rooted at $z$ such that the path in $T$ from each vertex
to $z$ is length-minimizing in $X$.
\end{lemma}
\begin{proof}
Subdivide the triangulation so that all singularities are vertices
and all edges have length at most $\epsilon$. From each vertex draw
a length-minimizing segment to $z$. No pole can lie in the interior
of such a segment, since its cone angle is $\pi$. Subdivide at all
transverse intersections of these segments with one another and with
the edges, and at the endpoints of common segments. There are only
finitely many such points, since the segments are locally straight
at regular points and radial near their endpoints in cone coordinates.

Triangulate the resulting convex polygons by diagonals without adding
vertices. All new edges lie in triangles of diameter at most $\epsilon$.
Each new vertex inherits a length-minimizing subpath to $z$. At each
vertex other than $z$ choose one outgoing edge along such a path.
The distance to $z$ decreases by the length of each chosen edge, so
these edges form the required tree.
\end{proof}

\smallskip\noindent\emph{Geometric construction common to both proofs.}
Put $A=\Area_q(X)=1/2$. We work on the
full-measure subset of $\cQ_n$ described in \secref{Sec:Bad-Set}.
The bottom of each ear is a single saddle connection from $z$ to
itself. By \corref{cor:R-long:ear:circumference} and
\propref{Prop:Tall-Ears-Intersection}, distinct $R$-long ears meet
only at $z$. By the same Corollary and \lemref{Lem:Core-Diameter},
the circumference $\ell$ of each such ear and the distance from any
point of the core to $z$ satisfy
\[
 \ell<\frac{16}{5}R,\qquad
 d_q(x,z)\le K_0R\quad(x\in Y_q),\qquad K_0=\frac4{\sqrt3}.
\]

If an $R$-long ear has area at least $A/3$, cut off a portion of area
$A/3$ adjacent to its folded top by a waist curve (by the bottom in
the case of equality). Thus
\[
 \mathfrak h(q)\le\frac{3\ell}{A}
 \le\frac{96}{5}R<16\sqrt3\,R.
\]
Henceforth we assume that every $R$-long ear has area less than $A/3$.

We shall construct a graph $G$ on $X$ and a spanning tree $T$ in $G$
such that every edge outside $T$ closes up a short simple cycle.
The two proofs differ in the choice of a cycle with sufficient area
on both sides.

Start with a flat triangulation of $X$ containing the bottom of each
$R$-long ear as a union of at least three edges. Apply
\lemref{lm:epsilon:mesh} with $\epsilon>0$ small enough that
$\epsilon<R$ and $\delta:=\epsilon^2/2<A$. Delete the vertices and
open edges outside $Y_q$. By \corref{Cor:Core-Ambient-Diameter},
the length-minimizing tree paths from all remaining vertices to $z$
stay in $Y_q$. They form a spanning tree of the remaining graph.

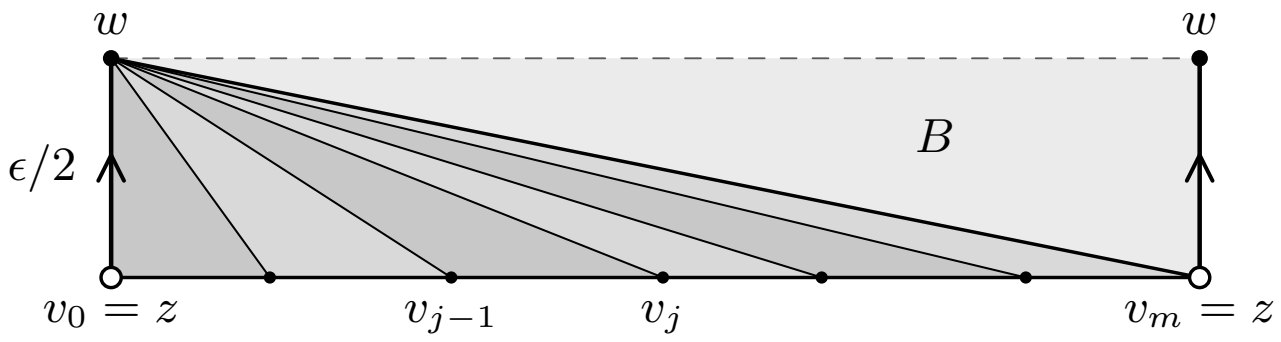
\begin{figure}[htb]
\centering
\begin{tikzpicture}[font=\small,line cap=round,line join=round]
  \coordinate (w) at (0,1.45);
  \coordinate (wcopy) at (7.2,1.45);
  \foreach \i/\x in {0/0,1/1.05,2/2.25,3/3.65,4/4.7,5/6.05,6/7.2}
    \coordinate (v\i) at (\x,0);
  \fill[gray!16] (w)--(wcopy)--(v6)--cycle;
  \fill[gray!30] (w)--(v0)--(v6)--cycle;
  \foreach \i/\j in {0/1,2/3,4/5}
    \fill[gray!43] (w)--(v\i)--(v\j)--cycle;
  \foreach \i in {1,...,5}
    \draw[line width=0.38pt] (w)--(v\i);
  \draw[black!65,dashed,line width=0.35pt] (w)--(wcopy);
  \draw[line width=0.65pt] (w)--(v6)--(v0);
  \foreach \x in {0,7.2} {
    \draw[line width=0.85pt] (\x,0)--(\x,1.45);
    \draw[line width=0.75pt] (\x,0.64)++(-0.085,0)--++(0.085,0.17)--++(0.085,-0.17);
  }
  \foreach \i in {1,...,5}
    \fill (v\i) circle[radius=1.15pt];
  \foreach \p in {w,wcopy} {
    \fill (\p) circle[radius=1.55pt];
    \node[above=1pt] at (\p) {$w$};
  }
  \foreach \p in {v0,v6}
    \filldraw[fill=white,line width=0.65pt] (\p) circle[radius=1.9pt];
  \node[below=1pt] at (v0) {$v_0=z$};
  \node[below=1pt] at (v2) {$v_{j-1}$};
  \node[below=1pt] at (v3) {$v_j$};
  \node[below=1pt] at (v6) {$v_m=z$};
  \node[left=3pt] at (0,0.725) {$\epsilon/2$};
  \node at (5.45,0.94) {$B$};
\end{tikzpicture}
\caption{A fan along the bottom of an ear. Both vertical sides represent
the same edge $wz$ of $T$. The bigon $B$ extends above the dashed line.}
\label{fig:ear-fan}
\end{figure}

\smallskip\noindent\emph{A fan of triangles along the bottom of an ear.}
The bottom of an ear may consist of arbitrarily many edges. To obtain
faces with at most three sides, we subdivide a thin strip along the
bottom of each $R$-long ear as in \figref{fig:ear-fan}.

Represent the ear by the rectangle $[0,\ell]\times[0,h]$ with
identified vertical sides and folded top. Write the vertices on its
bottom as
\[
 v_j=(s_j,0),\qquad 0=s_0<s_1<\cdots<s_m=\ell,\qquad v_0=v_m=z.
\]
Introduce a single vertex $w=(0,\epsilon/2)$ and join it by straight
segments in the rectangle to all $v_j$, including both copies of $z$.
Their interiors remain pairwise disjoint after identification, since
for $j>0$ the open segment $wv_j$ lies in the interior of the rectangle.
Add the vertical edge $wv_0$ to the tree.

Each triangle of the fan has base at most $\epsilon$ and area at most
$\epsilon^2/4$. The two distinct edges $wv_0$ and $wv_m$ bound a
topological bigon $B$ containing the folded top. Thus every face of
the resulting graph $G$ is a triangle of area at most $\delta$ or a
bigon of area less than $A/3$. Denote the extended tree by $T$.

\smallskip\noindent\emph{Short simple closed curves.}
For each edge $e$ outside $T$, denote by $C_e$ the unique simple
cycle in $T\cup\{e\}$. If $e$ lies in the core, closing it by the
two tree paths to $z$ and canceling their common part gives
$\operatorname{length}_q(C_e)\le 2K_0R+\epsilon$.
For an edge $e=wv_j$ of a fan, $1\le j\le m$, the complementary
bottom arc from $v_j$ to $z$ has length $\ell-s_j$. Since the tree
path from $v_j$ to $z$ is length-minimizing, we get
\[
\begin{aligned}
 \operatorname{length}_q(C_e)
 &\le \frac{\epsilon}{2}
       +\sqrt{s_j^2+\frac{\epsilon^2}{4}}+d_q(v_j,z)\\
 &\le \frac{\epsilon}{2}+s_j+\frac{\epsilon}{2}+(\ell-s_j)
 =\ell+\epsilon<2K_0R+\epsilon.
\end{aligned}
\]

It remains to find an edge $e$ outside $T$ such that each side of
$C_e$ has area at least $b:=(A-\delta)/3$. Indeed, rounding the
corners of this simple closed curve in arbitrarily small disks
changes its length and the areas on either side by arbitrarily
little. Hence
\[
 \mathfrak h(q)\le \frac{2K_0R+\epsilon}{b}
 =\frac{3(2K_0R+\epsilon)}{A-\epsilon^2/2}.
\]
Letting $\epsilon$ tend to zero, we obtain
\[
 \mathfrak h(q)\le\frac{6K_0}{A}R=16\sqrt3\,R.
\]
By \corref{Cor:Expected-Embedded-Radius} we then get
$\EE_n\mathfrak h(q_n)\le 16\sqrt3\,\EE_n[R_n]=O(\sqrt{\log n/n})$.

\begin{proof}[Proof of Theorem~\ref{Thm:Intro-Expected-Cheeger}]
We use chains with coefficients in $\ZZ/2\ZZ$. For each edge $e$
outside $T$, let $F_e$ be the sum of the faces on the side of $C_e$
of smaller area, with either choice in a tie. For $e\in T$ put
$C_e=0$ and $F_e=0$. Thus $\partial F_e=C_e$ for every edge $e$.

Suppose that all the fillings $F_e$ have area strictly less than $b$.
For each face $f$ of $G$ the chain
\[
 f+\sum_{e\subset\partial f}F_e
\]
is a $2$-cycle. Indeed, writing $C_e=P_u+e+P_v$ for $e=uv$, where
$P_u$ and $P_v$ are the paths in $T$ to $z$, we see that each vertex
path occurs twice in the boundary. If $f$ is a triangle,
the area of the $2$-cycle is strictly less than $\delta+3b=A$.
If $f$ is a bigon, it is strictly less than $A/3+2b<A$.
Hence the cycle vanishes, since the only nonzero cellular $2$-cycle
on the sphere is the entire sphere. Summing these identities over
all faces gives a contradiction. Each $F_e$ occurs twice, whereas
the faces sum to the entire sphere. Thus for some $e$ both sides of
$C_e$ have area at least $b$. \thmref{Thm:Intro-Expected-Cheeger} is proved.
\end{proof}

\begin{proof}[Alternative proof of Theorem~\ref{Thm:Intro-Expected-Cheeger} by a fundamental-cycle separator]
We follow the construction of Klein and Mozes
\cite[Chapter~5, \S5.3, Lemma~5.3.1, pp.~57--58]{Klein:Mozes}.

Put one dual vertex in each face of $G$. To form the
\emph{complementary dual tree} $T^*$, retain precisely the dual edges
$e^*$ corresponding to edges $e$ outside $T$. Since the complement
of $T$ in the sphere is connected, any two faces can be joined by a
path crossing only edges outside $T$. Thus $T^*$ is connected. By
Euler's formula,
\[
 |E(T^*)|=|E(G)|-|V(G)|+1=|F(G)|-1,
\]
where $V(G)$, $E(G)$ and $F(G)$ are the sets of vertices, edges and
faces of $G$. Hence $T^*$ is a tree (see also
\cite[Corollary~4.5.2 and Lemma~4.6.1]{Klein:Mozes}).

Give each dual vertex a weight equal to the area of its face.
We find a weighted centroid of $T^*$ as follows (see
\cite[Lemma~1.2.3]{Klein:Mozes}). Orient each edge towards the heavier
of the two components obtained by deleting it, choosing either
orientation in case of equality. A finite oriented tree has a sink
$f$. Each component of $T^*\setminus\{f\}$, called a \emph{branch}
at $f$, has weight at most $A/2$.

Each bigon gives a leaf of $T^*$, since its vertical side belongs
to $T$ and its other side does not. Its only branch has weight
greater than $2A/3$. Thus $f$ corresponds to a triangle. There are
at most three branches at $f$, of total weight at least $A-\delta$.
The heaviest branch therefore has weight between $(A-\delta)/3$
and $A/2$.

Let $e^*$ be the edge joining $f$ to this branch. The corresponding
edge $e$ lies outside $T$. The cycle $C_e$ crosses $e^*$ once and
crosses no other edge of $T^*$, since all its other edges belong
to $T$. Hence the two components of $T^*\setminus\{e^*\}$ lie on
opposite sides of $C_e$. Their weights are precisely the areas of
these two sides, each of which is at least $b$. This completes the
alternative proof of \thmref{Thm:Intro-Expected-Cheeger}.
\end{proof}

\section{Expected pole-to-pole systole}
\label{Sec:Systole}

The Poisson limit identifies the scale of the shortest pole-to-pole saddle
connection, but computation of its expectation requires additional control
of rare surfaces on which it is much longer. We estimate the tails separately at three length scales. We show in
\lemref{Lem:Systole-Embedded-Radius} that the pole-to-pole systole can
be bounded from above in terms of the maximal embedded radius. The
estimates obtained in \secref{Sec:Embedded-Disks} then allow us to show
that particularly large values of the systole make an asymptotically
negligible contribution to its expectation.

To deal with moderately large values of the systole, we return to counting
ears with short tops. This time the first two factorial moments suffice,
but we need to control the error term uniformly over a growing range of
lengths. Fortunately, the resulting probability estimate at the upper
endpoint of this range is already strong enough to control the contribution
of the entire intermediate range of lengths left between the two estimates.

For $(X,q)\in\cQ_n$, put
\[
\sys_{\mathrm{pp}}(q)
:=\min_{\gamma\in\SC_{\mathrm{pp}}(q)}|\gamma|_q,
\qquad
\sigma_n(q):=2\sqrt2\,n\,\sys_{\mathrm{pp}}(q).
\]
The next lemma relates the pole-to-pole systole to the embedded radius.

\begin{lemma}[Systole and embedded radius]
\label{Lem:Systole-Embedded-Radius}
For every $n>4$ and every $(X,q)\in\cQ_n$,
\[
\sys_{\mathrm{pp}}(q)\le C_r R.
\]
One can take $C_r=2K_0=8/\sqrt{3}\approx 4.6188$.
\end{lemma}

\begin{proof}
If there is an $R$-long ear, its top is a pole-to-pole
saddle connection of length less than $8R/5$ by
\corref{cor:R-long:ear:circumference}.

Otherwise $Y_q=X$. Join the unique zero $z$ to each of the $n$ poles by
a shortest segment, choosing any one if there are several. The chosen
segments have distinct initial directions. Indeed, two with the same
initial direction would coincide up to the nearer pole, and the longer
segment would then pass through that pole, whose cone angle is $\pi$.
This is impossible for a shortest segment.
The total angle at $z$ is $(n-2)\pi$. Choose a sector of smallest angle
between consecutive segments, and let $p,p'$ be the corresponding poles.
Its angle is at most $(n-2)\pi/n<\pi$.
Shortening the broken path $pzp'$ inside this sector gives
\[
d_q(p,p')<d_q(p,z)+d_q(z,p').
\]
A shortest path from $p$ to $p'$ therefore avoids $z$. It also avoids
every other pole, so it is a pole-to-pole saddle connection. By
\corref{Cor:Core-Ambient-Diameter},
\[
\sys_{\mathrm{pp}}(q)\le d_q(p,p')\le\diam_{d_q}(Y_q)\le 2K_0R.
\]
Since $8/5<2K_0$, the same constant works in both cases.
\end{proof}

Let $n>4$ be any integer and write
$F_n(t)=\PP_n(\sigma_n(q_n)>t)$. By \lemref{Lem:Systole-Embedded-Radius},
$\sigma_n(q_n)\le 2\sqrt{2}\,n C_r R_n$. Applying
\propref{Prop:Embedded-Disk-Tail} at radius $t/(2\sqrt{2}\,n C_r)$ gives
absolute constants $c,C>0$ such that
\begin{equation}
\label{eq:upper-bound-for-F}
F_n(t)\le C\frac{n^7}{t^6}e^{-ct^2/n},\qquad t>0.
\end{equation}
More precisely, if $c_7$ denotes the exponential constant in
\propref{Prop:Embedded-Disk-Tail}, one can take $c=c_7/(8C_r^2)$.
In \lemref{lm:tail:for:pp:systole} we use this bound to show that particularly large values of $\sys_{\mathrm{pp}}(q_n)$ make an asymptotically negligible contribution to $\EE_n[\sys_{\mathrm{pp}}(q_n)]$.

\begin{remark}[Regularity of $F_n$]
The tail $F_n$ is right-continuous and nonincreasing. The Stieltjes
measure $-dF_n$ in \eqnref{Eq:Systole-Coarse-Tail} is the law of
$\sigma_n(q_n)$. In the present setting \thmref{Thm:Siegel-Veech-Area}
gives more. If $0\le a<b$ and $a<\sigma_n(q_n)\le b$, then at least one
normalized pole-to-pole length lies in $(a,b]$. Applying
\thmref{Thm:Siegel-Veech-Area} with area threshold zero and taking the
difference of the expected counts up to $b$ and up to $a$ gives
\[
0\le F_n(a)-F_n(b)
\le \EE_n[\eta_n^{\mathrm{sc}}((a,b])]
=\frac{n-1}{4\pi n}(b^2-a^2).
\]
Thus $F_n$ is locally Lipschitz, and the law of $\sigma_n(q_n)$ has density
$-F_n'$ on $(0,\infty)$. In particular $0\le -F_n'(t)\le (n-1)t/(2\pi n)$
almost everywhere. Since $F_n(0)=1$ and $F_n(t)\to0$ as $t\to\infty$,
$\int_0^\infty |F_n'(t)|\,dt=1$.
\end{remark}

\begin{lemma}
\label{lm:tail:for:pp:systole}
Put $L_n=D\sqrt{n\log n}$, where $D>0$ is chosen so that
$cD^2=9/2$, with $c$ as in \eqnref{eq:upper-bound-for-F}. Then
\begin{equation}
\label{eq::tail:for:pp:systole}
\EE_n\big[\sigma_n(q_n)\mathbf1_{\{\sigma_n(q_n)>L_n\}}\big]
  =O\big((\log n)^{-5/2}\big)\longrightarrow 0\,.
\end{equation}
\end{lemma}
\begin{proof}

For $t\ge L_n$ we have $e^{-ct^2/n}\le e^{-cL_n^2/n}$, so integration by parts gives
\begin{multline}
\label{Eq:Systole-Coarse-Tail}
\EE_n\big[\sigma_n(q_n)\mathbf1_{\{\sigma_n(q_n)>L_n\}}\big]
=-\int_{(L_n,\infty)} t\,dF_n(t)
=L_n F_n(L_n)+\int_{L_n}^{\infty} F_n(t)\,dt\\
\le Cn^7 e^{-cL_n^2/n}
     \left(L_n^{-5}+\int_{L_n}^{\infty} t^{-6}\,dt\right)
=\frac{6C}{5}\,n^7 L_n^{-5}e^{-cL_n^2/n}
\\=\frac{6C}{5D^5}\,\frac{n^7 e^{-cD^2\log n}}{(n\log n)^{5/2}}=\frac{6C}{5D^5}\,\frac{n^{7-5/2-9/2}}{(\log n)^{5/2}}
  =O\big((\log n)^{-5/2}\big)\longrightarrow 0\,.
\end{multline}
\end{proof}

To estimate the tail below $L_n$, we count ears with short tops.

For $t>0$, let
\[
N_n(t;q):=
\#\left\{\gamma\in\SC_{\mathrm{pp}}(q):
2\sqrt2\,n|\gamma|_q\le t,\quad
2n\Area_q(C_\gamma)\ge1\right\}.
\]
The area condition requires each ear to occupy at least $1/n$ of the
surface. Applying \thmref{Thm:Siegel-Veech-Area} with $A=1$ and
$L=t/(\sqrt2\,n)$ gives, for every integer $n>4$,
\begin{equation}
\label{Eq:Systole-Count-Mean}
\lambda_n(t):=\EE_n[N_n(t;q_n)]
=\frac{n-1}{n}\left(1-\frac1n\right)^{n-3}\frac{t^2}{4\pi}.
\end{equation}
In particular, $\lambda_n(t)\asymp t^2$ uniformly for large $n$.

The proof of \corref{Cor:Intro-Poisson-Area} uses factorial moments of all
orders with the normalized length cutoff $t$ held fixed as $n\to\infty$.
For the systole tail we need a one-sided estimate that also applies when
$t$ grows with $n$.  \propref{Prop:Systole-Four-Moments} bounds how far
the second factorial moment can exceed $\lambda_n(t)^2$, uniformly for
$1\le t\le n^{1/3}$.

\begin{proposition}[Second factorial moment with an error term]
\label{Prop:Systole-Four-Moments}
There is an absolute constant $C$ such that, for all sufficiently large
odd $n$ and all $1\le t\le n^{1/3}$, the count $N=N_n(t;q_n)$ satisfies
\begin{equation}
\label{eq:second:factorial:moment:upper:bound}
\EE_n[N(N-1)]\le \lambda_n(t)^2\left(1+C\frac{t^4}{n^2}\right).
\end{equation}
\end{proposition}

\begin{proof}
The product $N(N-1)$ counts ordered pairs of distinct ears. Write
$a_i$ for their top lengths. Since an ear of height $h_i$ has area
$2a_i h_i$, each counted ear satisfies
\begin{equation}\label{eq:conditions:on:two:ears}
 a_i\le a_0:=\frac{t}{2\sqrt2\,n},\qquad
 h_i\ge h_0:=\frac{1}{\sqrt2\,t}.
\end{equation}
Here $h_0/a_0=2n/t^2\ge 2n^{1/3}$. Thus for large $n$ both ears are
tall, and \corref{Cor:Successive-Ear-Removal} allows us to remove first
ear~$1$, then ear~$2$. We obtain a sphere with $n-4$ poles and two
pillowcases $\Pi_1,\Pi_2$. Put $u_i=2n\Area(\Pi_i)$, keeping the
original area normalization throughout. The area of the
first ear is preserved upon removal, so $u_1\ge1$.

The new height $h$ of the second ear might become smaller after the
removal of the first one. By \lemref{Lem:Tall-Ear-Persistence} we have
$h\ge h_2-a_1\gg a_2$.
We now make a more accurate calculation taking into account the
change in height.

As in \secref{Sec:Factorial-Moments} we consider the set
$\widehat{\cQ}_n$ of triples $((X,q_n),E_1,E_2)$, where the ordered ears $E_1,E_2$
are distinct and satisfy $a_i\le a_0$ and $4na_i h_i\ge1$ for $i=1,2$.
These are the defining conditions of the count. The height bound
in \eqnref{eq:conditions:on:two:ears} follows from them.
We omit $t$ from the notation for $\widehat{\cQ}_n$. In the notation of
\secref{Sec:Factorial-Moments}, this is a subset of
$\calI_{n,2}(t/\sqrt2)$, since $h_0>\log n/n$ uniformly in the stated range.
Here we count the marked pairs on the whole stratum.
We also consider an appropriate set $\widetilde{\cQ}_n$
in the space of disconnected flat surfaces
$S'\sqcup\Pi_1\sqcup\Pi_2$ of total
area $\frac12$, where
$S'$ belongs to the cone over $\cQ(n-8,-1^{n-4})$ and $\Pi_i$ are
pillowcases. The underlying space is $\calP_{n,2}(t/\sqrt2)$,
with measure $\lambda_{n,2}$ as in \secref{Sec:Factorial-Moments}. We retain one extra index
$j=1,\ldots,m$, where $m=n-4$, for the sector used in the last insertion.
Thus $\widetilde{\cQ}_n$ is a subset of $m$ copies of this space. Its measure
$\widetilde\lambda_{n,2}$ is the sum of $\lambda_{n,2}$ over the copies.

We shall choose $\widetilde{\cQ}_n$ to contain the image of
$\widehat{\cQ}_n$ under removal of the two ears, with the last sector
recorded. Since $t$ may grow with $n$, we apply the construction of
$\Phi_{n,2}$ only to the marked pairs in $\widehat{\cQ}_n$.
For these pairs $h_i\ge h_0>a_1+a_2$, so the first assertion of
\corref{Cor:Successive-Ear-Removal} applies. Each branch preserves
measure in period coordinates by \secref{Sec:Ear-Surgery-Construction}.
We shall use the exact density in \eqnref{Eq:Scaled-Model-Density}.
No uniform version of \propref{Prop:Factorial-Moments-Regions} is required.
Only the two marked ears enter the height estimates, so there is no
need to discard a surface because of a third short ear.

A point in a specified copy already records the sector used
to insert $\Pi_1$ last. The remaining choices are the two disjoint
unordered pairs of original pole labels, in removal order, and one of the
$n-6$ sectors for inserting $\Pi_2$. Given these choices and the recorded
index, the inverse is unique whenever it is admissible, as in the proof of
\lemref{Lem:Inverse-Ear-Gluing}. Thus the multiplicity over each copy is
at most
\[
 \operatorname{deg}(n)=(n-6)\binom n2\binom{n-2}2=\frac{M_2(n)}{m},
 \qquad
 M_2(n)=(n-4)(n-6)\binom n2\binom{n-2}2 .
\]
Counting each surface once for each ordered pair gives
\begin{equation}
\label{eq:Qhat:deg:times:Qtilde}
\EE_n[N(N-1)]=
 \frac{\mu_n(\widehat{\cQ}_n)}{V_n}
\le \operatorname{deg}(n)\cdot
 \frac{\widetilde\lambda_{n,2}(\widetilde{\cQ}_n)}{V_n}\,.
\end{equation}
Our goal is to find $\widetilde{\cQ}_n$ as small as possible
while still containing the full removal image of $\widehat{\cQ}_n$. For
this we have to trace the change of the height of the second ear caused
by removal of the first one.

\smallskip\noindent\emph{The change of height.}
The single zero of $S'$ has cone angle
$\pi(n-6)$. To reconstruct the sphere with two ears, first insert
$\Pi_2$ at the zero of $S'$
in one of the $n-6$
lifts of the direction of its distinguished top $\gamma_2$.
On the resulting sphere with $n-2$ poles, ear~$E_2$ has height $h$ and
normalized area $u_2=4na_2h$. We now insert $\Pi_1$ in one of the
$m=n-4$
lifts of the direction of its distinguished top $\gamma_1$.
Denote the final height of ear~$E_2$ by $h'$.

The height $h'$ may depend on this last choice.
Let $\theta$ be the angle between the two top directions and put
$d=a_1|\sin\theta|$. For the $m$ choices of the last gluing sector, we claim that
\begin{equation}\label{Eq:Systole-Area-Error}
 |h'-h|\le d\quad\text{for every choice},\qquad
 h'=h-d\quad\text{for at least $(m+1)/2$ choices}.
\end{equation}

After inserting $\Pi_2$, consider the $m=n-4$ geodesic rays that issue
in the direction of $\gamma_1$ from the zero of degree $n-6$. We assume that
$\gamma_1$ and $\gamma_2$ are not parallel (which is true
on a set of full measure).
Thus, exactly one ray starts into the ear $E_2$
at its bottom zero, where the inward sector has angle $\pi$.
The condition on the height of the ear $E_2$ implies
that this ray does not reach the top within distance $a_1$.
Indeed $h\ge h_0-a_1>2a_1$ for every pair under consideration.

We first bound the change of height under the splitting of the
zero. As in the proof of \eqnref{Eq:Ear-Height-Rel-Lipschitz}, every slit
entering $E_2$ must enter through its bottom. Since each slit has length
$a_1$ and makes an angle $\theta$ with the direction of $\gamma_2$, it cannot
penetrate deeper than $d=a_1|\sin\theta|$ into the ear, even if it enters
away from the zero. Thus the upper part of the ear of height $h-d$
survives isometrically, including its folded top. The new height is
therefore at least $h-d>a_1$. The inverse slits have the same length and
direction, so the same argument gives the upper bound $h+d$. Attaching
$\Pi_1$ does not change the resulting maximal ear, as in the proof of
\lemref{Lem:Inverse-Ear-Gluing}.

The marked slit tips in the left picture of
Figure~\ref{Fig:Ear-Zero-Splitting} become the single zero in the right
picture. The $m$ choices of the gluing sector give the $m$ cyclic
translates of the configuration of marked rays. Since each configuration
contains $(m+1)/2$ marked rays, the unique ray starting into $E_2$ is
marked in exactly $(m+1)/2$ configurations. In each of these cases the
slit tip lies at height $d$ above the old bottom and becomes a zero.
The surviving part of the ear cannot extend past this zero, so $h'=h-d$.
If the ray which enters $E_2$ is one of the remaining $(m-1)/2$
rays without any marked points, then the surgery does not create a zero along this ray. This does not prevent one of the rays containing
a marked tip from going around the
surface and entering the ear $E_2$ at some other point
of the bottom.

\smallskip\noindent\emph{Averaging over the sectors.}
Fix both top holonomies and put $\delta=4na_2d$.
Denote by $U_2$ the normalized area of the second ear on the
reconstructed sphere. By \eqnref{Eq:Systole-Area-Error},
\[
 u_2=2n\Area(\Pi_2)=4na_2h,\qquad
 U_2=2n\Area(E_2)=4na_2h',\qquad
 |U_2-u_2|\le\delta.
\]
For the $(m+1)/2$ choices marking the inward tip we have
$U_2=u_2-\delta$, so $U_2\ge1$ requires $u_2\ge1+\delta$.
For the remaining choices we use only the necessary condition
$u_2\ge1-\delta$, since $U_2\le u_2+\delta$. This weaker condition
may include extra disconnected data.

We now define the three sets used to construct $\widetilde{\cQ}_n$. For
$P=S'\sqcup\Pi_1\sqcup\Pi_2\in\calP_{n,2}(t/\sqrt2)$, write
$u_i(P)=2n\Area(\Pi_i)$ and $\mathbf v_i=2\sqrt2\,n\hol(\gamma_i)$.
Both scaled holonomies belong to the disk
$D_t=\{\mathbf v\in\mathbb R^2/\{\pm1\}:|\mathbf v|\le t\}$.
In these coordinates,
\[
 \delta(P)=\delta(\mathbf v_1,\mathbf v_2)
 =\frac{|\det(\mathbf v_1,\mathbf v_2)|}{2n}
 =4na_1a_2|\sin\theta|.
\]
The absolute value makes this expression independent of the signs
chosen for the holonomies. Define
\[
\begin{aligned}
 \widetilde{\cQ}_n^{1-\delta}
 &=\{P\in\calP_{n,2}(t/\sqrt2): u_1(P)\ge1,\ u_2(P)\ge1-\delta(P)\},\\
 \widetilde{\cQ}_n^1
 &=\{P\in\calP_{n,2}(t/\sqrt2): u_1(P)\ge1,\ u_2(P)\ge1\},\\
 \widetilde{\cQ}_n^{1+\delta}
 &=\{P\in\calP_{n,2}(t/\sqrt2): u_1(P)\ge1,\ u_2(P)\ge1+\delta(P)\}.
\end{aligned}
\]

Take $(m+1)/2$ separate copies of $\widetilde{\cQ}_n^{1+\delta}$ and
$(m-1)/2$ separate copies of $\widetilde{\cQ}_n^{1-\delta}$. Their disjoint union
is $\widetilde{\cQ}_n$. For each choice of pole labels and of the sector used to
insert $\Pi_2$, index the $m$ sectors of the last insertion so that
the choices marking the inward tip come first (use cyclic order
within each group). Send a counted pair to its disconnected data
in the copy indexed by that last choice. The necessary thresholds
proved above place its image in $\widetilde{\cQ}_n$. Even for data in the larger set $\widetilde{\cQ}_n^{1-\delta}$, we have
$h=u_2/(4na_2)\ge 1/(4na_2)-d\ge h_0-a_1>2a_1$.
Thus the one-step height comparison applies wherever it is needed,
including when $t$ grows with $n$. We claim that
\begin{equation}\label{Eq:Systole-Moment-Comparison}
\begin{aligned}
 \widetilde\lambda_{n,2}(\widetilde{\cQ}_n)
 &=\frac{m+1}{2}\,\lambda_{n,2}(\widetilde{\cQ}_n^{1+\delta})
   +\frac{m-1}{2}\,\lambda_{n,2}(\widetilde{\cQ}_n^{1-\delta})\\
 &\le m\left(1+C\,\frac{t^4}{n^2}\right)\lambda_{n,2}(\widetilde{\cQ}_n^1).
\end{aligned}
\end{equation}
The equality follows by adding the measures of the copies. To prove the
inequality, we compute the three measures by integrating first at
fixed holonomies.

\smallskip
By \eqnref{Eq:Scaled-Model-Density}, for fixed holonomies the integral
over $u_1\ge b_1,\ u_2\ge b_2$ depends only on $s=b_1+b_2$. For
$b_1,b_2\ge0$ and $s<n$, translating these two variables and integrating
gives
\begin{multline}
\label{Eq:Systole-Disconnected-Integral}
 I_n(s)
 :=\int_{\substack{u_i\ge b_i\\u_1+u_2<n}}
     \left(1-\frac{u_1+u_2}{n}\right)^{n-6}du_1\,du_2\\
 =\int_0^{n-s} w\left(1-\frac{s+w}{n}\right)^{n-6}dw
 =\frac{n^2}{(n-5)(n-4)}
       \left(1-\frac{s}{n}\right)^{n-4}.
\end{multline}
Here $w=(u_1-b_1)+(u_2-b_2)$. At fixed $w$, the first translated
variable ranges from $0$ to $w$. The last equality follows on putting
$w=(n-s)x$ and using
$\int_0^1 x(1-x)^{n-6}\,dx=1/((n-5)(n-4))$.

The measure $m_\pm$ on the holonomy plane modulo sign gives
$m_\pm(D_t)=\pi t^2/2$. Write $dm_\pm^2$ for the product measure on
$D_t\times D_t$. By \eqnref{Eq:Scaled-Model-Density} with $r=2$, the
three measures are
\[
\begin{aligned}
 \lambda_{n,2}(\widetilde{\cQ}_n^{1-\delta})
 &=\frac{V_{n-4}}{n^6}
   \int_{D_t\times D_t} I_n\bigl(2-\delta(\mathbf v_1,\mathbf v_2)\bigr)\,dm_\pm^2,\\
 \lambda_{n,2}(\widetilde{\cQ}_n^1)
 &=\frac{V_{n-4}}{n^6}\left(\frac{\pi t^2}{2}\right)^2 I_n(2),\\
 \lambda_{n,2}(\widetilde{\cQ}_n^{1+\delta})
 &=\frac{V_{n-4}}{n^6}
   \int_{D_t\times D_t} I_n\bigl(2+\delta(\mathbf v_1,\mathbf v_2)\bigr)\,dm_\pm^2.
\end{aligned}
\]
Only in the middle formula is the area integral independent of the
holonomies.

At fixed holonomies, the larger threshold has the smaller integral
and the larger multiplicity. Thus the sector-weighted average is
bounded above by the ordinary arithmetic mean. Indeed,
\[
 \frac{m+1}{2m}I_n(2+\delta)+\frac{m-1}{2m}I_n(2-\delta)
 =
 \frac{I_n(2+\delta)+I_n(2-\delta)}{2}
 -\frac{I_n(2-\delta)-I_n(2+\delta)}{2m}.
\]
To estimate the arithmetic mean, put $x=\delta/(n-2)$. Dividing the
formula for $I_n(2\pm\delta)$ in \eqnref{Eq:Systole-Disconnected-Integral}
by the same formula at $s=2$ gives
\[
 \frac{I_n(2+\delta)}{I_n(2)}=(1-x)^{n-4},\qquad
 \frac{I_n(2-\delta)}{I_n(2)}=(1+x)^{n-4}.
\]
Since $0\le\delta\le t^2/(2n)\le 1/(2n^{1/3})<1$, both bases are positive.
Applying the inequality $1+z\le e^z$ first to $z=-x$ and then to $z=x$,
and raising both sides to the power $n-4$, we obtain
\[
 \frac{I_n(2+\delta)+I_n(2-\delta)}{2I_n(2)}
 \le \frac{e^{-y}+e^y}{2}=\cosh y,
 \qquad y=(n-4)x=\frac{n-4}{n-2}\delta.
\]
The linear terms cancel in the arithmetic mean of the two exponentials.
Since $\cosh y=1+O(y^2)$ for $|y|\le1$ and
\[
 0\le y\le\delta\le\frac{t^2}{2n}\le\frac{1}{2n^{1/3}},
\]
the above ratio is bounded by $1+Ct^4/n^2$ uniformly in the holonomies.
Integrating the bound for the sector-weighted average against
$(V_{n-4}/n^6)\,dm_\pm^2$ and multiplying by $m$ proves the inequality
in \eqnref{Eq:Systole-Moment-Comparison}.

This factor $m$ comes from summing over the copies. Together with
$\operatorname{deg}(n)$ in \eqnref{eq:Qhat:deg:times:Qtilde} it gives
precisely the $M_2(n)$ choices in \eqnref{Eq:Ear-Surgery-Multiplicity}.
Write $B_n(t)$ for the resulting
probability-normalized contribution at the common threshold.
Each ordered pair determines its disconnected data by removal in the
specified order. The inverse choices preserve measure by
\secref{Sec:Ear-Surgery-Construction}.
Hence the preceding bound gives
$\EE_n[N(N-1)]\le(1+Ct^4/n^2)B_n(t)$, where
\[
 B_n(t)=\frac{M_2(n)}{V_n}\lambda_{n,2}(\widetilde{\cQ}_n^1)=
 \frac{M_2(n)V_{n-4}}{V_n n^6}
        \left(\frac{\pi t^2}{2}\right)^2 I_n(2).
\]
Substituting the multiplicity, the genus-zero volumes
\eqref{eq:volume:in:genus:0}, and the mean \eqref{Eq:Systole-Count-Mean}
gives
\begin{align*}
 \frac{V_{n-4}}{V_n}&
 =\frac{(n-3)(n-5)}{\pi^4(n-4)(n-6)},\\
 \frac{B_n(t)}{\lambda_n(t)^2}
 &=\frac{(n-2)(n-3)^2}{n(n-1)(n-4)}
      \frac{(1-2/n)^{n-4}}{(1-1/n)^{2n-6}}\\
 &\le\frac{n(n-2)}{(n-1)^2}\,
       \frac{(n-3)^2}{(n-1)(n-4)}\le1 .
\end{align*}
The first inequality uses $1-2/n\le(1-1/n)^2$. Both factors in the
last product are at most one for $n\ge5$. This completes the proof of
Proposition~\ref{Prop:Systole-Four-Moments}.
\end{proof}

\begin{corollary}[Systole tail bound]
\label{Cor:Systole-Tail}
There is an absolute constant $C>0$ such that, for all sufficiently large
odd $n$ and all $1\le t\le n^{1/3}$,
\[
F_n(t)\le\PP_n\big(N_n(t;q_n)=0\big)
\le \frac{C}{t^2}\,.
\]
\end{corollary}

\begin{proof}
If $\sigma_n(q_n)>t$, there is no pole-to-pole saddle connection with
normalized length at most $t$, and hence $N=N_n(t;q_n)=0$.
Put $\lambda=\EE_n[N]=\lambda_n(t)$. By \propref{Prop:Systole-Four-Moments},
\[
\operatorname{Var}_n(N)
=\lambda+\EE_n[N(N-1)]-\lambda^2
\le\lambda+C\lambda^2t^4/n^2 .
\]
Recall that the Chebyshev inequality gives
$\PP(|X-\EE X|\ge s)\le\operatorname{Var}(X)/s^2$ for a random
variable of finite variance and $s>0$. On $\{N=0\}$ we have
$|N-\lambda|=\lambda$. Applying the inequality with $s=\lambda$ gives
\[
\PP_n(N=0)\le\frac{\operatorname{Var}_n(N)}{\lambda^2}
\le \frac1\lambda+C\frac{t^4}{n^2}.
\]
By \eqnref{Eq:Systole-Count-Mean}, $\lambda_n(t)\asymp t^2$.
Since $t\le n^{1/3}$, we have $t^6\le n^2$ and hence
$t^4/n^2\le 1/t^2$. This proves the claim.
\end{proof}

The Poisson limit determines the contribution of bounded normalized
lengths to the expectation.  We now combine the preceding bound with
\eqnref{Eq:Systole-Coarse-Tail} to control the rest and thus
complete the proof of Theorem~\ref{Thm:Intro-Expected-Systole}.

\begin{proof}[Proof of Theorem~\ref{Thm:Intro-Expected-Systole}]
We have $\sigma_n=2\sqrt{2}\,n\,\sys_{\mathrm{pp}}(q_n)=\sqrt2\,n\,\sys(q_n)$
and $F_n(t)=\PP_n(\sigma_n>t)$. The measure $-dF_n$ is the law of $\sigma_n$.
Since $\sigma_n$ is nonnegative, integrating the identity
$\sigma_n=\int_0^\infty \mathbf 1_{\{\sigma_n>t\}}\,dt$ gives
\[
\EE_n[\sigma_n]=-\int_{(0,\infty)}t\,dF_n(t)=\int_0^\infty F_n(t)\,dt.
\]

Let $n$ tend to infinity through odd integers. Put $T_n=n^{1/3}$ and
$L_n=D\sqrt{n\log n}$, with $D$ as in \lemref{lm:tail:for:pp:systole}.
For all sufficiently large $n$ we have $T_n<L_n$, so we can write
\[
\EE_n[\sigma_n]
=\int_0^{T_n}F_n(t)\,dt
 +\int_{T_n}^{L_n}F_n(t)\,dt
 +\int_{L_n}^\infty F_n(t)\,dt .
\]

\smallskip\noindent\emph{The interval $[0,T_n]$.}
Recall that $D_t$ denotes the closed disk of radius $t$ centered
at the origin in $\RR^2_\pm$. This disk is compact and its boundary has
zero measure with respect to the limiting intensity measure
$\Lambda_{\mathrm{hol}}$. By \corref{Cor:Intro-Holonomy-Scalar}, for every
fixed $t>0$ we have
\begin{equation}
\label{Eq:Systole-Limiting-Law}
\begin{aligned}
 F_n(t)&=\PP_n\bigl(\eta_n^{\mathrm{hol}}(D_t)=0\bigr)\\
 &\longrightarrow
 \exp\bigl(-\Lambda_{\mathrm{hol}}(D_t)\bigr)
 =\exp\left(-\frac{t^2}{4\pi}\right).
\end{aligned}
\end{equation}
This also holds at $t=0$, since the systole is positive.
Since $T_n\to\infty$, for every fixed $t\ge0$ the product
$F_n(t)\mathbf 1_{[0,T_n]}(t)$ has the same limit as $F_n(t)$.
Moreover, by \corref{Cor:Systole-Tail}, for all sufficiently large odd $n$,
\[
0\le F_n(t)\mathbf 1_{[0,T_n]}(t)\le
\begin{cases}
  1, & 0\le t\le1,\\
  C/t^2, & t>1.
\end{cases}
\]
The function on the right is integrable on $[0,\infty)$. Thus the
dominated convergence theorem gives
\[
\lim_{n\to\infty}\int_0^{T_n}F_n(t)\,dt
=\int_0^\infty e^{-t^2/(4\pi)}\,dt
=2\sqrt\pi\int_0^\infty e^{-u^2}\,du=\pi .
\]

\smallskip\noindent\emph{The interval $[T_n,L_n]$.}
Since $F_n$ is nonincreasing, applying \corref{Cor:Systole-Tail}
at $t=T_n$ gives
\[
0\le\int_{T_n}^{L_n}F_n(t)\,dt
\le L_n F_n(T_n)
\le C\frac{L_n}{T_n^2}
=CD\,n^{-1/6}\sqrt{\log n}\longrightarrow0 .
\]

\smallskip\noindent\emph{The interval $[L_n,\infty)$.}
By \eqnref{Eq:Systole-Coarse-Tail}, for some absolute constant $C'>0$,
\[
0\le\int_{L_n}^\infty F_n(t)\,dt
\le\EE_n[\sigma_n\mathbf 1_{\{\sigma_n>L_n\}}]
\le C'(\log n)^{-5/2}\longrightarrow0 .
\]

Adding the three integrals, we obtain $\EE_n[\sigma_n]\to\pi$,
which proves Theorem~\ref{Thm:Intro-Expected-Systole}.
\end{proof}

\section{Short zero-to-zero saddle connections}
\label{App:ZZJoint}

In studying short pole-to-pole saddle connections, we have implicitly treated zero-to-zero saddle connections (also called \textit{separatrix
loops}) separating two poles from the remaining $n-2$ poles. For almost
every sphere, these saddle connections are precisely the bottoms of
pockets. Each of them is parallel to the pole-to-pole saddle connection
at the top of the corresponding pocket and is twice as long. Thus the
results obtained for pole-to-pole saddle connections immediately
translate into analogous results for these particular zero-to-zero
saddle connections.

Recall that when we cut off a pocket along its bottom, we zipped the two
resulting boundary components. We obtained a pillowcase $\Pi$ with a
marked saddle connection $\gamma$ and a sphere $S\in\cQ(n-5,-1^{n-1})$
with a marked zero-to-pole saddle connection $\gamma'$ having the same
holonomy vector as $\gamma$. Figure~\ref{Fig:Ear-Cutting-Zipping}
illustrates the construction on the complementary component. This is
precisely where we needed our assumption that $n$ is odd. Since $n-5$
is then even, we could contract $\gamma'$ by a \textit{local}
deformation and obtain a sphere $X'\in\cQ(n-6,-1^{n-2})$.

What changes if we consider zero-to-zero saddle connections separating
$k$ poles from the remaining $n-k$ poles, where
$k=3,4,\dots,\lfloor n/2\rfloor$? Already for $k=3$ the approach used
for pockets encounters a difficulty. When we cut the original sphere $X$
along such a saddle connection and zip the two boundary components, we
obtain a pillowcase $S_0\in\cQ(0,-1^4)$ with a marked regular point
(as on the right of Figure~\ref{Fig:Ear-Cutting-Zipping}) and a sphere
$S_1\in\cQ(n-6,-1^{n-2})$. The marked saddle connections $\gamma_0$
on $S_0$ and $\gamma_1$ on $S_1$ have the same holonomy. We can no
longer contract $\gamma_1$ by a local deformation since the order $n-6$
of the zero is now odd. But we can contract $\gamma_0$ on $S_0$,
where the marked regular point plays the role of a zero of order $0$,
which is even!

In general, denote by $S_0$ and $S_1$ the spheres obtained by zipping
the sides containing $k$ and $n-k$ poles, respectively. When $k\ge2$ is
even, we can contract the marked saddle connection $\gamma_1$ on $S_1$
as in the pocket case. When $k\ge3$ is odd, we can contract $\gamma_0$
on $S_0$ by a local deformation and obtain a sphere $X'\in\cQ(k-4,-1^k)$.
Thus in either case we obtain a pair of disjoint spheres of total area
$1/2$. Exactly one of them carries a distinguished saddle connection
whose holonomy vector is half that of the original zero-to-zero saddle
connection. As usual, both vectors are defined up to sign.

The construction just described is particularly convenient when we
consider a single zero-to-zero saddle connection. To compute factorial
moments, however, we have to consider several such saddle connections
simultaneously. Contracting a slit on the complementary component may
affect the other saddle connections based at the same zero. We therefore
postpone the contraction.

Suppose first that the disks we wish to cut off, which we call \emph{caps},
have pairwise disjoint interiors. We replace each cap by a pocket of
the same area and circumference, leaving the complementary part of
the sphere unchanged. Having replaced all the distinguished caps by
pockets, we are back in the setting of Sections~\ref{Sec:Ear-Surgery}
and~\ref{Sec:Factorial-Moments}, provided that the resulting sphere
still has an odd number of poles. We explain in
\secref{Sec:ZZ-Recovering-Parity} how to overcome the difficulty
arising in the complementary case.

One might think that we now encounter another difficulty. In the case
of pockets we used explicit coordinates on pillowcases to perform the
integration. Can we dispense with these coordinates in the general case?

After cutting along a zero-to-zero saddle connection and zipping the
two boundary components, we retain both marked slits. We will see in
\lemref{AppZZ:lem:disint} that once we prescribe the areas of the two
components and the common holonomy vector of the two slits, the two
resulting spheres are independent under the conditional measure.
This allows us to keep the exterior fixed and integrate over all
possible caps that can be attached to it.

How do we compute the volume of the space of surfaces endowed with a
marked saddle connection of length at most $L$? Fortunately, the
Siegel--Veech formula gives an exact answer to this question for
every $L>0$.

Let $\cQ_A$ be a stratum of flat surfaces of fixed area $A$, or a
connected component of such a stratum, endowed with the Masur--Veech
measure $\mu_A$. Fix a type $\cC$ of saddle connection.
We count each unoriented saddle connection once.

For $L>0$, consider the space of pairs
\[
 \widehat{\cQ}_A(\cC,L)
 =\{(q,\gamma): q\in\cQ_A,\quad \gamma\text{ is of type }\cC,\quad
                             |\gamma|_q\le L\}.
\]
We give this space the measure obtained by counting the points in
each fiber of the forgetful map $(q,\gamma)\mapsto q$ and integrating
with respect to $\mu_A$. Write $c_{\cC}$ for the Siegel--Veech
constant at area one, with the same counting convention. By the
Siegel--Veech formula of Veech~\cite{Veech:Siegel}, for every $L>0$ we have
\begin{equation}\label{eq:mark}
 \Vol\widehat{\cQ}_A(\cC,L)
 =\Vol\cQ_A\cdot c_{\cC}\,\frac{\pi L^2}{A}.
\end{equation}

Note the following subtlety concerning the volume of marked surfaces.
A surface carrying $m$ eligible saddle connections is counted $m$ times.
In particular, \eqnref{eq:mark} gives an exact formula for the volume
of a stratum of quadratic differentials with a marked zero-to-pole
saddle connection of length at most $L$.

There remains, however, one last difficulty. We have seen that for
almost every sphere in the minimal stratum, the bottoms of distinct
tall ears meet only at their common zero. This allowed us to remove
several sufficiently tall ears in succession, controlling the effect
of each removal on the remaining ears. This construction was crucial
in our computation of factorial moments.

Two zero-to-zero saddle connections may intersect away from the zero.
Moreover, when we consider several types simultaneously, one cap may
contain another. We show in \lemref{AppZZ:bad} that for any fixed
finite collection of types and any fixed $T>0$, the probability that
either occurs for two distinct saddle connections of these types and
of lengths at most $T/n$ tends to zero as $n\to\infty$.

For the computation of factorial moments it is convenient to impose
a slightly stronger condition. We require that the cap contain no
geodesic segment of length at most $T/n$ transverse to its boundary,
with both endpoints on the boundary and its interior in the open cap.
We call such caps \emph{isolated}. The advantage of this condition is
that it can be verified on the cap alone, independently of the geometry
of its complement. We compute the factorial moments of the counts of
isolated caps on the whole stratum. With probability tending to one,
all the short saddle connections under consideration bound isolated
caps, so these counts agree with the original ones.

\subsection{Statements and normalizations}

Give $\cQ(n-4,-1^n)$ its Masur--Veech probability measure $\PP_n$ on
the locus of area $1/2$. We may label all poles and then forget their
labels. Let $z$ be the zero. A saddle connection $\gamma$ from $z$ to
itself is a simple loop. Its complementary components are disks.
The angle at $z$ on a side containing $k$ poles is $(k-1)\pi$, by
the Gauss--Bonnet formula. Both sides therefore contain at least two
poles. We write \emph{type $k$} for type $(k,n-k)$, introduced just before Proposition~\ref{Prop:Zero-Zero-Siegel-Veech}. Here
$k$ is the smaller of the two pole counts. Since $n$ is odd, $2\le k<n/2$.
We call the closure of the side with $k$ poles, cut open along
$\gamma$, the \emph{cap}. Write
\[
  \ell_\gamma=|\gamma|,\qquad
  y_\gamma=2\Area(\text{cap of }\gamma),\qquad
  t_\gamma=n\ell_\gamma,\qquad u_\gamma=ny_\gamma .
\]
Thus $y_\gamma$ is a fraction of the total area. For type $2$ the cap
is a pocket, also called an ear. The length $\ell_\gamma$ is its
circumference, twice the length of its pole-to-pole saddle connection.

The following is the joint formulation of \thmref{Thm:Intro-ZZ-Joint}
for lengths and cap areas.

\begin{theorem}\label{AppZZ:thm:joint}
For each finite set of types $k\ge2$, the point processes
$\sum_{\gamma\ {\rm of\ type}\ k}\delta_{(t_\gamma,u_\gamma)}$
converge jointly, as $n\to\infty$ through odd integers, to independent
Poisson point processes. The intensity for type $k$ is
\begin{equation}\label{AppZZ:eq:intensity}
  d\Lambda_k(t,u)=2a_k t\,d t\,
           \frac{u^{k-2}e^{-u}}{(k-2)!}\,d u,\qquad
  a_k=\frac1{\pi k}\int_0^{\pi/2}\sin^{k-1}\theta\,d\theta .
\end{equation}
In particular the number of type-$k$ connections of length at most
$T/n$ converges in law to a Poisson variable of mean $a_kT^2$.
\end{theorem}

\begin{corollary}\label{AppZZ:cor:systole}
Let $\sys_{\mathrm{zz}}$ be the shortest zero-to-zero length, and let $K_n$ be the
type of a minimizing loop, with any measurable choice in case of a tie.
As $n\to\infty$ through odd integers, for $T\ge0$ and each fixed $k\ge2$,
\begin{equation}\label{AppZZ:eq:systole}
 \lim_{n\to\infty}\PP_n(n\sys_{\mathrm{zz}}>T)=e^{-a_{\mathrm{tot}} T^2},
 \qquad
 \lim_{n\to\infty}\PP_n(K_n=k)=\frac{a_k}{a_{\mathrm{tot}}},
 \qquad
 a_{\mathrm{tot}}=\frac{3\pi-4}{8}.
\end{equation}
The limiting length and type are independent.
\end{corollary}

\corref{AppZZ:cor:systole} gives the joint limiting law in
\thmref{Thm:Intro-ZZ-Systole}. We relate the type probabilities to the
Siegel--Veech constants in \propref{Prop:ZZ-Type-Probability} and prove
convergence of the expectations in \propref{AppZZ:meanodd}.

Theorem~\ref{Thm:Siegel-Veech-Area} and
Proposition~\ref{Prop:Zero-Zero-Siegel-Veech} give the first moments and a
summable bound over types. To prove Theorem~\ref{AppZZ:thm:joint} we
replace the marked caps by pockets. We apply
Propositions~\ref{Prop:Weighted-Bad-Set} and~\ref{Prop:Factorial-Moments-Regions}
only when the resulting sphere has an odd number of poles.

\subsection{First moments and the geometry of the cut}

We use $n'$ for the current number of poles, which will change during
replacement, and reserve $n$ for the original number of poles.
Although $n$ is odd, $n'$ can be even. For $2\le k<n'/2$ the proof
of Proposition~\ref{Prop:Zero-Zero-Siegel-Veech} applies to either
parity of $n'$. Indeed the choice of the $k$ pole labels still
specifies the smaller side uniquely, and the volume formulas hold
for both parities. Let $c_{n',k}$ be the corresponding unit-area
Siegel--Veech constant, counting each unoriented connection once.
At area $1/2$ the mean count with $\ell_\gamma\le L$ equals
$2\pi c_{n',k}L^2$. We recall that
\begin{equation}\label{AppZZ:eq:sv}
 \begin{split}
 c_{n',2}&=\frac{n'(n'-1)}{4\pi^2},\\
 c_{n',k}&=\frac18\binom{n'}{k}(k-2)(n'-k-2)
       \frac{(k-2)!(n'-k-2)!}{(n'-3)!}\frac{W_kW_{n'-k}}{W_{n'}}
       \qquad(k\ge3).
 \end{split}
\end{equation}
Here $W_j=\operatorname{Vol}\cQ(j-4,-1^j)$ in the normalization of
Equation~\eqref{eq:volume:in:genus:0}. The second formula follows from
the type-II formula of~\cite[Theorem~4.4]{Athreya:Eskin:Zorich}.
The pocket formula follows from Theorem~\ref{Thm:Siegel-Veech-Area}.

For each fixed $k\ge2$, the proof of \lemref{Lem:ZZ-Type-Intensity}
applies to either parity of $n'$, since the volume asymptotics used there
hold for both parities. Thus
\[
 \lim_{n'\to\infty}\frac{2\pi c_{n',k}}{(n')^2}=a_k.
\]
Proposition~\ref{Prop:Zero-Zero-Siegel-Veech} also gives $c_{n,k}\le Cn^2k^{-3/2}$
uniformly for $2\le k\le\lfloor n/2\rfloor$.

\subsubsection{Opening and closing a slit}
We use the gluing in the proof of
\cite[Lemma~6.5]{Nguyen:Pan:Su}. Consider either of the two disks obtained by
cutting a marked loop.
Its boundary is one geodesic edge from $z$ to $z$. Mark the
arclength midpoint $p$ of this edge and identify the two half-edges by
arclength, matching $z$ with $z$ and $p$ with $p$. This operation, which
we call \emph{zipping}, closes the disk. Its boundary becomes a
distinguished saddle connection $\sigma$ from $z$ to $p$. If the disk
contained $j$ poles, the angle at $z$ is still $(j-1)\pi$ and that
at $p$ is $\pi$. The closed sphere thus belongs to
$\cQ(j-3,-1^{j+1})$, with the old corner $z$ and the new pole $p$
distinguished. For $j=3$ we retain $z$ as a marked regular point.
For $j=2$ the result is a pillowcase on which $z$ and $p$ are two
specified poles. The other $j$ poles are the original ones.

A slit-marked sphere in this discussion includes the actual saddle
connection. Its vector $v$ is defined up to sign and has length
$\ell_\gamma/2$. To invert the construction, open the slits on two
such spheres with the same unsigned vector. Each boundary is a circle of
length $2|v|$. There is exactly one orientation-reversing arclength
isometry of these circles taking the first $z$ to the second $z$.
It also matches their midpoints $p$. Along the edges the transition maps
are translations or half-turns, since the two slit vectors agree up to
sign. The two angles of $\pi$ at $p$ make it regular. At $z$ the angles
add to $(n'-2)\pi$ when $j$ and $n'-j$ are the numbers of original poles.
The seam is straight through $p$ and gives back the marked loop.
Consequently any such pair of slits gives a surface with the required
marked loop and splitting. There is no continuous gluing choice.

For clarity we describe the measure on the space of marked loops.
Let $\Gamma_k(q)$ denote the set of all unoriented zero-to-zero saddle
connections separating $k$ poles from $n'-k$ poles. Integrating a function
$F$ on pairs $(q,\gamma)$ means computing
\[
  \int_{\cQ_{1/2}(n'-4,-1^{n'})}
     \sum_{\gamma\in\Gamma_k(q)} F(q,\gamma)\,d\PP_{n'}(q).
\]
Here and below the subscript $1/2$ prescribes the area.
A sphere admitting several eligible saddle connections contributes once
for each of them. A length cutoff, when needed, is included in $F$.

Denote by $C_\gamma$ the cap and by $E_\gamma$ the complementary
\emph{exterior}, both cut open along $\gamma$. We retain the corner $z$
of each disk. Equivalently we may specify either disk by its zipped
sphere with the distinguished slit. In particular we keep the actual
slit even if several saddle connections join its endpoints.

\begin{lemma}[Cutting a sphere along a marked saddle connection]
\label{AppZZ:lem:disint}
Fix $2\le k<n'/2$. Consider all pairs $(q,\gamma)$ as above.
Cut along $\gamma$ and zip the two boundary curves.

The following construction gives the measure of the resulting pairs
of slit-marked spheres. Write $\ell=|\gamma|$, let $\theta$ be its
direction modulo $\pi$, and let $y=2\Area(C_\gamma)$. The measure
on these three parameters is
\begin{equation}\label{AppZZ:eq:beta}
 2\pi c_{n',k}\,d(\ell^2)\,\frac{d\theta}{\pi}\,
 \frac{y^{k-2}(1-y)^{n'-k-2}}{\mathrm B(k-1,n'-k-1)}\,dy,
 \qquad 0<y<1 .
\end{equation}
Here $\mathrm B(a,b)=\int_0^1 x^{a-1}(1-x)^{b-1}\,dx$.

For prescribed values of these parameters, form the two sides
independently. They have respectively $k$ and $n'-k$ original poles,
areas $y/2$ and $(1-y)/2$, and the same unsigned slit vector
$v=(\ell/2)e^{i\theta}$. On each side use the Masur--Veech measure
counting every choice of the specified slit, restricted by
disintegration to the given area and vector and normalized to mass one.
Open the two slits and glue the resulting boundaries, matching the corners. There is no further gluing parameter.
\end{lemma}

\begin{proof}
First work on the cones of surfaces of arbitrary positive area, with
a fixed partition of the pole labels. For a side with $j$ original
poles let $d\mu_j^\sigma$ denote the Masur--Veech measure on the
incidence space of slit-marked spheres. Thus a sphere with several
admissible slits is counted once for each slit. The complex dimension
is $j$ since there are $j+2$ singular or marked points on a sphere.
Locally choose a sign for $v$, use it as one period coordinate, and
complete it to coordinates $(v,\xi)$ on this side. Write
$(v,\eta)$ on the other side. The two marked sides with the same
vector then have coordinates $(v,\xi,\eta)$, of complex dimension
$1+(k-1)+(n'-k-1)=n'-1$.

We justify the measure in these coordinates, since the replacement
below will allow arbitrary restrictions on the exterior. Triangulate
each slit-marked sphere by saddle connections, keeping its slit as an
edge and its distinguished endpoints as vertices. Signed edge vectors
satisfy the linear relations closing the triangles. Cutting and gluing
identifies the two slit vectors. All remaining triangle relations are
those within the two pieces. In the glued surface the midpoint is an
auxiliary regular vertex. Subdividing the loop there prescribes each
half-edge vector to be half the vector of the loop, so it supplies no
further free coordinate. Conversely each triangulated pair satisfying
the matching equation glues. Triangle orientations persist on a
neighborhood of its periods. This realizes the cut and its inverse by
linear maps in period coordinates on every such chart.

The Masur--Veech densities are normalized Lebesgue densities in the
anti-invariant relative period spaces of the orienting covers. Hence
in the preceding chart the glued density is a constant multiple of
the product of the two side densities with the common $d^2v$ counted
once. To see why this multiple is global for the chosen labeled cut type,
recall that the
linear map on edge periods is the map induced by subdivision, restriction
to the two disks and identification of the common edge. On passing to
relative period bases, integral changes of basis on the covers preserve
the lattice densities. Subdivision at the midpoint can introduce a
factor of two, fixed by the same topological subdivision on every chart.
Any two oriented topological disks with the given labeled interior
points, marked boundary corner and midpoint are related by a
label-preserving homeomorphism. The sign local system is determined by
the orders at the marked points. Transporting the cut by such
homeomorphisms identifies the period lattices and the subdivision map.
Thus its covolume factor is independent of the periods of either
piece. A local choice of sign of $v$ or an enumeration of the labels
also changes only a constant multiplicity. We determine the overall
constant below from the mean count of one marked loop.

We retain the distinguished slit on each zipped sphere. When $j\ge4$
is even, its endpoints have odd orders $j-3$ and $-1$. Merging
them would require a nonlocal surgery and could change the area.
Instead we apply the Siegel--Veech formula on the fixed-area stratum
of the zipped sphere, counting each choice of slit separately.
For the vector formula and its specialization to disks of any radius,
see \cite[\S4.5.1, Equations~(4.12)--(4.13), and \S4.6,
Equation~(4.16)]{Athreya:Eskin:Zorich}. For $j\ge4$ the constant
for these specified endpoints is given in Theorem~4.3,
Equation~(4.24), of the same paper.

For completeness, the pushforward of $d\mu_j^\sigma$ to the slit vector
and area $A$ has the form
\begin{equation}\label{AppZZ:eq:cone}
       C_j A^{j-2}\,d^2v\,d A .
\end{equation}
The measure at fixed area is $\mathrm{SL}_2(\RR)$-invariant, and the slit vector
transforms by its standard action. The Siegel--Veech formula for the
specified pair of endpoints gives locally finite vector intensity,
a positive multiple of Lebesgue measure. For the pillowcase with $j=2$,
twice a slit vector lifts to a primitive lattice vector on its torus
cover, and the lattice mean formula gives local finiteness. For $j=3$
the old corner is a free regular mark on a pillowcase. For a fixed torus,
integrating its position over a fundamental domain unfolds the count
of lattice translates in a bounded vector region to a constant times
the area of that region. In both cases an open family of slit-marked
surfaces gives positive intensity. Multiplication of lengths by $s$ multiplies the cone
measure by $s^{2j}$, while both $d^2v$ and $dA$ acquire a factor $s^2$.
This gives Equation~\eqref{AppZZ:eq:cone}. The disintegrated side measures are
therefore probability measures once their vector and area have been fixed.

The area of the glued sphere is the sum of the two side areas,
since the identifications are along intervals of area zero. Restricting
the cone measure to total area $1/2$ disintegrates the product in
the two areas along $A_1+A_2=1/2$. Radial cone normalization changes
only a constant on this slice. Substitution of $y=2A_1$ into
$A_1^{k-2}A_2^{n'-k-2}\,dA_1$ gives the beta density in
Equation~\eqref{AppZZ:eq:beta}. The two normalized measures on the
pieces remain a product. Finally the Siegel--Veech formula for a
single loop gives mass $2\pi c_{n',k}L^2$ to $0<\ell\le L$,
with uniform direction. This determines the remaining constant.
\end{proof}

\subsection{Replacing a marked cap by a pocket}

Our purpose is to reduce the enumeration of disjoint caps of prescribed
types to the enumeration of disjoint pockets in Section~\ref{Sec:Factorial-Moments}.
Remove a marked cap with $k$ poles. Keep its exterior unchanged and
attach a pocket of the same area and circumference as the removed cap.
There are now $M=n'-k+2$ poles. We compare the volumes obtained by
allowing all fillings of a given exterior in the two constructions.

\begin{proposition}[Pocket replacement]\label{AppZZ:prop:replacement}
Let $2\le k<n'/2$ and $M=n'-k+2$. Consider flat spheres of area $1/2$
in the two strata
\[
 \cQ(n'-4,-1^{n'})\qquad\text{and}\qquad \cQ(M-4,-1^M).
\]
On a sphere $q$ in the first stratum consider all the unoriented
saddle connections $\gamma\in\Gamma_k(q)$. On a sphere $q'$ in the
second stratum consider all the pocket bottoms $\eta\in\Gamma_2(q')$.

Remove the cap bounded by $\gamma$ from $q$ and the pocket bounded by $\eta$ from $q'$. Denote the resulting flat disks by $E_\gamma$ and $E_\eta$, respectively. Both belong to the same space of flat disks $E$ with
$n'-k$ interior simple poles and one geodesic boundary edge from the
distinguished corner $z$ to itself. Write
\[
 y_\gamma=1-2\Area(E_\gamma),\qquad y_\eta=1-2\Area(E_\eta).
\]
For every nonnegative measurable function $f$ on this common space
of exteriors, invariant under relabeling of the original poles, we have
\begin{equation}\label{AppZZ:eq:replace}
\begin{aligned}
 &\int_{\cQ_{1/2}(n'-4,-1^{n'})}
       \sum_{\gamma\in\Gamma_k(q)} f(E_\gamma)\,d\PP_{n'}(q)\\
 &\qquad = h_{n',k}
   \int_{\cQ_{1/2}(M-4,-1^M)}
       \sum_{\eta\in\Gamma_2(q')} y_\eta^{k-2} f(E_\eta)\,d\PP_M(q'),
\end{aligned}
\end{equation}
where
\[
 h_{n',k}=\frac{c_{n',k}}
 {c_{M,2}(M-3)\mathrm B(k-1,n'-k-1)}.
\]
Thus the change in the measure on exteriors depends only on the
area of the removed disk.
\end{proposition}

The area fraction $y=1-2\Area(E)$ and the unsigned slit vector $v$
are both determined by $E$. Hence we can impose restrictions on the
area, length and direction in Equation~\eqref{AppZZ:eq:replace}.
If a test also involves the removed cap, first average this part of
the test over all $k$-pole fillings of area $y/2$ and slit vector $v$,
using the probability measure in Lemma~\ref{AppZZ:lem:disint}.
This leaves a function of $E$ to which the proposition applies.

\begin{proof}
Fix first the labels on the exterior, identifying them on the two
spheres. At given $v,y$, the exterior in each construction is a
slit-marked sphere of area $(1-y)/2$ with the same distinguished
endpoints, the same slit period and the same original exterior poles.
Lemma~\ref{AppZZ:lem:disint} identifies its entire conditional probability law
on the two sides. In particular we may count other distinguished disks
inside the open exterior, with their actual geometries. This is the
reason it suffices to compare the two marginal measures of $(v,y)$.

Sum over the possible label sets of the cap in each stratum. The
conditional exterior law after forgetting labels is the same for every
set, by permutation symmetry. The resulting unconditioned length
intensities are $2\pi c_{n',k}\,d(\ell^2)$ and
$2\pi c_{M,2}\,d(\ell^2)$, with the same uniform angular measure
on unoriented directions and $\ell=2|v|$ in both. All label and
lattice factors are thus calibrated by the constants for a \emph{single}
loop. From Equation~\eqref{AppZZ:eq:beta} the two area-fraction densities are
\[
  \frac{y^{k-2}(1-y)^{n'-k-2}}{\mathrm{B}(k-1,n'-k-1)}
  \quad\text{and}\quad
  (M-3)(1-y)^{M-4}.
\]
Since $M-4=n'-k-2$, their ratio times the ratio of length intensities is
exactly $h_{n',k}y^{k-2}$. Integrating the common exterior expectation
gives Equation~\eqref{AppZZ:eq:replace}. The assertion on averaging the removed
cap follows from the independence in Lemma~\ref{AppZZ:lem:disint}. In particular $h_{n',2}=1$.
\end{proof}

\begingroup
\smallskip\noindent\textbf{Example.} \emph{The case $k=3$.}
On a sphere with $n$ poles, replace a cap containing three poles by a
pocket. The resulting sphere has $n-1$ poles. To recover the measure on exteriors for the original
caps, we weight each pocket by $h_{n,3}y$, where $y$ is the fraction
of the total area occupied by the pocket. Since
$\mathrm B(2,n-4)=1/((n-4)(n-3))$, we obtain
\[
 h_{n,3}=(n-3)\frac{c_{n,3}}{c_{n-1,2}}.
\]
We use the original $n$ to normalize the area on both spheres.
Putting $u=ny$ and keeping $u$ fixed, we get
\[
 h_{n,3}\frac{u}{n}
 =\frac{n-3}{n}\frac{c_{n,3}}{c_{n-1,2}}\,u
 \longrightarrow \frac{a_3}{a_2}\,u=\frac{\pi}{6}\,u.
\]
The two factors have a simple interpretation. The factor $u$ transforms
the limiting density $e^{-u}\,du$ of the normalized area of a pocket
into the limiting density $u e^{-u}\,du$ for a cap containing three
poles. The factor $\pi/6$ is the limiting ratio of the Siegel--Veech
constants and hence the ratio of the limiting length intensities.
Here we use only the first moments, which are available also for the
even number $n-1$ of poles.
\par\endgroup
\smallskip

We will use Equation~\eqref{AppZZ:eq:replace} with $n'=n+O(1)$ and fixed $k$.
The beta integral gives
\[
 \mathrm{B}(k-1,n'-k-1)=\frac{(k-2)!(n'-k-2)!}{(n'-3)!}
                \sim (k-2)!\,n^{-(k-1)} .
\]
Consequently, uniformly for $u$ in a bounded interval,
\begin{equation}\label{AppZZ:eq:weight-limit}
 h_{n',k}(u/n)^{k-2}
 \longrightarrow
 \frac{a_k}{a_2}\,\frac{u^{k-2}}{(k-2)!}.
\end{equation}

\subsection{Short loops entering the same cap}

We want to replace several caps in succession, leaving the other
marked disks intact at each step. Two short loops might cross away
from $z$, or the cap of one might contain the other. We introduce
a condition that can be checked on the removed disk alone. This
will enable us to average it over the fillings of a prescribed exterior.

Fix a length bound $T/n$. If another loop of length at most $T/n$
enters the cap, follow it from one boundary hit to the next.
We obtain a straight segment in the cap with endpoints on its
boundary. If the entire loop lies in the cap, both endpoints are $z$.
We exclude all such transverse segments, whether or not they extend
to saddle connections in the particular exterior under consideration.

Call a cap \emph{isolated at $T/n$} if its
opened disk contains no straight arc of length at most $T/n$ with both
endpoints on the boundary, interior in the open disk, and direction
transverse to the boundary. The corner $z$ is an allowed endpoint at
either or both ends. This property can be tested on the zipped cap by
opening its distinguished slit. To verify measurability, in a marked
triangulation, prescribe the finite ordered list of triangles traversed
by the arc. After development, existence amounts to finding two points
on the indicated copies of the slit whose joining segment crosses the
prescribed edges in order and satisfies the length and transversality
conditions. These are semialgebraic conditions in the edge vectors and
the two endpoint parameters, including endpoints at vertices. Projection
in the two parameters and the countable union over itineraries give a
measurable set. A triangulation edge followed by the arc can also be
included as a closed edge itinerary.

\begin{lemma}[Isolation of a marked cap]\label{AppZZ:lem:isolation}
Fix $k,T$ and $0<b<T$, $0<\delta<B<\infty$. Conditional on a marked
type-$k$ loop with
\begin{equation}\label{AppZZ:eq:windows}
 b\le n\ell\le T,\qquad \delta\le ny\le B ,
\end{equation}
the probability that its cap fails to be isolated at $T/n$ tends to
zero uniformly in the vector and area in these ranges. This conditional probability is taken with respect to the cap law in
Lemma~\ref{AppZZ:lem:disint}. In particular the expected number of discarded
loops in these ranges tends to zero.
\end{lemma}

\begin{proof}
Rescale the zipped cap of area $y/2$ to area one and rotate its slit to
the horizontal. Its length becomes $\rho=(\ell/2)\sqrt{2/y}$.
In Equation~\eqref{AppZZ:eq:windows} we have $\rho\le T/\sqrt{2\delta n}$.
An arc of original length at most $T/n$ now has length at most
$C\rho$, with $C=2T/b$.

We describe the conditional measures in this fixed stratum precisely.
On unit-area slit-marked surfaces the slit-vector map is a submersion
in local orbifold charts since the tangent directions to the $\mathrm{SL}_2(\RR)$-orbit
already span the tangent plane at any nonzero vector. Divide the smooth
invariant density by the Lebesgue density $d^2v$ in this map, choosing
a local sign for $v$. The resulting fiber density transforms under
$g\in\mathrm{SL}_2(\RR)$ into the one at $gv$. Its total mass is finite and positive
for almost every vector by the single-slit Siegel--Veech formula, hence
for every nonzero vector by transitivity. After normalization this
gives a version of the conditional law on each fiber. In particular a
cap with horizontal slit length $\rho$ is obtained in law by applying
$g_\rho=\operatorname{diag}(\rho,\rho^{-1})$ to a reference cap with a
unit horizontal slit.

Here is the geometric reason why an additional short transverse
segment is unlikely. Besides the prescribed short slit, it gives us
a second short period, transverse to the first, on a surface in a
\emph{fixed} stratum. Lift the segment to the orienting double cover
of the zipped cap. Complete it at both ends by horizontal subsegments
of lifts of the slit to obtain a path between lifts of $z$. Its length
is at most $(C+2)\rho$, and the absolute value of its vertical
displacement is positive and at most $C\rho$.

Apply $g_\rho^{-1}$. On the reference surface the completed path has
length at most $C+2$ for $\rho\le1$ and its period $w$ satisfies
\[
 0<|\operatorname{Im}w|\le C\rho^2\le CT^2/(2\delta n).
\]
On each fixed reference surface there are only finitely many periods
of paths of length at most $C+2$ between lifts of $z$. Indeed, fix a lift
of the initial point to the universal cover of the compact translation
surface, with its cone points included. The closed ball of radius $C+2$
is compact and contains only finitely many lifts of the possible endpoints.
The translation differential has a primitive on the universal cover.

The nonzero absolute vertical components in this finite collection
are bounded away from zero. The dominated convergence theorem on the
reference probability space now proves the uniform assertion.
The bounded first moment from Equation~\eqref{AppZZ:eq:sv} proves the last
assertion.
\end{proof}

The same argument also gives the following uniform estimate.
For fixed $k$ and $D>0$, the probability of a transverse return of
length at most $D\ell$ tends to zero as $\ell/\sqrt y\to0$, uniformly
in the direction. Indeed the preceding argument applies with $C=2D$.
In particular, this conclusion requires no upper bound on $ny$.

\begin{lemma}[The bad set]\label{AppZZ:bad}
Fix a finite set $\mathcal K$ of types and $T>0$. Denote by
$\mathcal B_n(\mathcal K,T)$ the set of spheres carrying two distinct
loops of types in $\mathcal K$ and lengths at most $T/n$ which
cross away from $z$ or whose caps have nested interiors.
Then, as $n$ tends to infinity through odd integers,
\[
 \PP_n\bigl(\mathcal B_n(\mathcal K,T)\bigr)\longrightarrow0 .
\]
For a single type $k$ it suffices to exclude crossings away from $z$.
\end{lemma}

\begin{proof}
Almost surely distinct zero-to-zero loops are nonparallel. Indeed, the
generic configurations on a flat sphere are listed in
\cite[Section~2.1, Proposition~2.1]{Athreya:Eskin:Zorich}. A type-II configuration has
one zero-to-zero loop, and a type-III pocket has one such loop and a
pole-to-pole connection. The type-IV configuration requires two distinct
zeros. Thus if a second short loop crosses the boundary of an isolated
cap, its portion from one boundary hit to the next gives a forbidden
transverse return. If the second loop lies inside that cap, its entire
arc from $z$ to $z$ gives such a return. Consequently the small sides
of any fixed tuple of isolated short loops have disjoint interiors when
$n$ is large. Indeed, two simple loops with the common vertex $z$ and
no other intersection have sides which are disjoint, nested, or cover
the sphere together. The last possibility would place all $n$ poles
in two sets of bounded size.
For the same type, strict nesting without crossing would leave a
disk between the two loops with two corners over $z$ and no poles.
By the Gauss--Bonnet formula the sum of its two positive angles
would have to be zero.

For $b\le n\ell\le T$ and $\delta\le ny\le B$ the expected number
of nonisolated caps tends to zero by Lemma~\ref{AppZZ:lem:isolation}.
The expected number with $n\ell<b$ is $O_{\mathcal K}(b^2)$.
By Equation~\eqref{AppZZ:eq:beta}, among loops with $n\ell\le T$ the
area variable $ny$ has limiting density $u^{k-2}e^{-u}/(k-2)!$.
Thus the expected number outside the area window becomes arbitrarily
small by taking $\delta$ small and $B$ large after letting $n$ tend
to infinity. The Markov inequality gives the assertion, even for
the larger exceptional set on which at least one of the indicated
caps fails the isolation test.
\end{proof}

\subsubsection{The additional periods on the original sphere}

There is a related geometric observation which does not require
cutting off a cap. We include it to explain the number of short
periods forced by an intersection. The preceding argument on a
single cap avoids estimating volumes in strata of growing dimension.

\begin{lemma}\label{AppZZ:three}
If two distinct zero-to-zero saddle connections $\gamma_1,\gamma_2$
meet away from the zero, their union carries at least three independent
relative periods represented by paths of length at most
$|\gamma_1|+|\gamma_2|$. Independence here refers to anti-invariant
relative homology on the orienting double cover.
\end{lemma}
\begin{proof}
If there are $m\ge1$ regular crossings, the graph $G$ of the two loops
has $m+1$ vertices, $2m+2$ edges and $m+3$ disk faces. Let $p$ count
the faces containing poles. A face without poles develops with sides in
two directions, both occurring at an ordinary corner. Closing the developed
boundary requires at least two sides in each direction. Every face has
at least two sides. Since the sum of $4-d_f$ over faces of degrees $d_f$
is $8$, we have $p\ge4$.

Relative to all lifts of $z$, the anti-invariant chain groups of the
lifted graph in degrees one and zero have dimensions $2m+2$ and $m$.
The boundary is onto since each component meets a lift of $z$.
A basis of the kernel consists of the anti-invariant parts of lifts of the original
two loops and of the $m$ paths following $\gamma_1$ up to a crossing
and then $\gamma_2$ to its end, for fixed orientations of the loops.
Indeed the successive terminal portions of $\gamma_2$ give a triangular
system on its edges.

Filling in a face without poles gives two faces exchanged by the
involution, hence one anti-invariant relation. A face with poles has
connected preimage and its relative fundamental class is invariant.
These relations are independent since the fundamental class of the
closed cover is invariant. Thus the image of the graph has rank
\[
 (m+2)-(m+3-p)=p-1\ge3 .
\]
All the indicated paths satisfy the required length bound.
\end{proof}

\subsection{Joint factorial moments}
\label{Sec:ZZ-Joint-Moments}

We now prove \thmref{Thm:Intro-ZZ-Joint} in the form of
\thmref{AppZZ:thm:joint}. Recall that the initial number $n$ of poles is odd.
A cell specifies a type and two bounded half-open intervals of scaled
lengths $t$ and scaled areas $u$, both bounded away from zero. These cells are test regions in the sense of Definition~\ref{Def:Approximating-Test-Class}
since their boundaries have zero measure by Equation~\eqref{AppZZ:eq:intensity}.
Whether we include the endpoints is immaterial by Equations~\eqref{AppZZ:eq:sv}
and~\eqref{AppZZ:eq:beta}.
Choose finitely many pairwise disjoint cells $I_i$ and integers $r_i\ge0$.
Fix $T$ above every length endpoint and let $X_{n,i}$ count the loops
in $I_i$ isolated at $T/n$. By Lemma~\ref{AppZZ:lem:isolation}, with
probability tending to one these counts agree simultaneously with
the original counts.

We compute the moments of the isolated counts on the whole stratum.
Small probability of the bad set alone would give no estimate for its
contribution to high moments. In the terminology of
Definition~\ref{Def:Disjoint-Tuple-Count}, a tuple is admissible if
the corresponding caps have pairwise disjoint interiors. This follows
from isolation, as in the proof of Lemma~\ref{AppZZ:bad}. Thus, for
large $n$, the product $\prod_i\fall{X_{n,i}}{r_i}$ counts precisely
the admissible ordered tuples of distinct isolated loops, almost surely.
Here $\fall{x}{r}=x(x-1)\cdots(x-r+1)$ for $r\ge1$ and $\fall{x}{0}=1$.

\subsubsection{Tuples which preserve parity}
List the $\sum_i r_i=m$ slots of the tuple in a fixed order. Let $k_j$
and $J_j$ be the type and the $(t,u)$ region of slot $j$. For any
fixed list set
\[
 n_0=n,\qquad n_j=n_{j-1}-(k_j-2),\quad 1\le j\le m .
\]
Replace the slots in order. When we remove a cap, every other marked
disk lies in the resulting exterior and can meet its boundary only at $z$.
Inserting another side changes only the sector it occupies at that
corner. The remaining disks retain their boundaries, lengths, areas,
and isolation tests. Since $n_j=n+O(1)$ and all types are fixed, each
retains its designation as the side with fewer poles. Previously
inserted pockets are retained as distinguished disks too.

Here is the integral resulting from the repeated replacement. Let
$p_{k,n,T}(v,y)$ be the conditional probability of isolation of the
$k$-pole side at $(v,y)$. For a terminal pocket $\eta$ set
$w_\eta=(2n|v_\eta|,ny_\eta)$, with the \emph{original} value of $n$.
Then
\begin{equation}\label{AppZZ:eq:iteration}
\begin{split}
 \EE_n\prod_i\fall{X_{n,i}}{r_i}
  =\EE_{n_m}\sum_{(\eta_1,\ldots,\eta_m)}^{*}
   \prod_{j=1}^m \big[
     \mathbf{1}_{J_j}(w_{\eta_j})\,h_{n_{j-1},k_j}
     y_{\eta_j}^{k_j-2}\,
     p_{k_j,n,T}(v_{\eta_j},y_{\eta_j})\big].
\end{split}
\end{equation}
The star specifies ordered distinct pockets with disjoint interiors.
To verify Equation~\eqref{AppZZ:eq:iteration}, first write the left member
as a sum over disjoint marked disks with their isolation indicators.
In applying Proposition~\ref{AppZZ:prop:replacement} to the first slot, sum
over every choice of the remaining distinguished disks in the opened
exterior. This sum is a nonnegative measurable function of that exterior.
Integration over the removed cap replaces its isolation indicator by
$p_{k_1,n,T}$. Its area and vector are retained in the replacement
weight. Conversely, filling the new pocket opening with any of the
admissible marked caps recovers exactly one choice for that slot.
Nothing is selected on the basis of unmarked loops. Repeating the same
identity with the other slots proves the formula. Ordering the slots
avoids any permutation factor. For a type-$2$ slot the same identity
resamples a pocket. It is also valid with $h_{n',2}=1$.

Assume first that $\sum_j(k_j-2)$ is even, so that $n'=n_m$ is odd.
The empty tuple contributes $1$, so suppose $m\ge1$. We need the
factorial moments of the terminal pockets on the \emph{whole} stratum
in Equation~\eqref{AppZZ:eq:iteration}. We explain how to recover them
from the conditional moments of Proposition~\ref{Prop:Factorial-Moments-Regions}.

Choose $\delta>0$ below all the area endpoints. First use fixed
rectangles in the coordinates $(n'\ell,n'y)$ with closures contained
in $(0,T)\times(\delta,\infty)$. Since the top has length $\ell/2$,
we have $\|\mathbf v_{n'}\|=\sqrt2\,n'\ell$ and $U_{n'}=n'y$ in
Section~\ref{Sec:Factorial-Moments}. Fix $M>\sqrt2\,T$. Every pocket
in these rectangles has top length less than $M/(2n')$ and height
\[
  \frac{y}{2\ell}>\frac{\delta}{2T}>\frac{\log n'}{n'}
\]
for large $n'$. In particular these pockets are tall. By
Proposition~\ref{Prop:Tall-Ears-Intersection}, distinct ones almost
surely have disjoint interiors. Thus on these rectangles the star in
Equation~\eqref{AppZZ:eq:iteration} only requires distinctness.

Let $D$ count ordered tuples of $m$ distinct pockets, one in the
rectangle prescribed for each slot. The rectangles can overlap once
we forget the types. Subdivide them into disjoint half-open rectangles
and sum over the possible assignments of slots to the resulting cells.
For $r$ slots assigned to the same cell we use the $r$-th falling
factorial of its count. In holonomy and area coordinates these cells
are products of annuli and area intervals, as required in
Proposition~\ref{Prop:Factorial-Moments-Regions}.

Put $G=\mathsf{Gen}_{n'}(M)$. Its complement consists of terminal spheres
carrying a pocket with top length at most $M/(2n')$ and height at most
$\log n'/n'$. Such a pocket can occur in addition to the marked ones.
We have
\[
 \EE_{n'} D=\PP_{n'}(G)\,\EE_{n'}[D\mid G]+\EE_{n'}[D\,\mathbf1_{G^c}].
\]
By Proposition~\ref{Prop:Bad-Set-Volume}, $\PP_{n'}(G)\to1$, and
Proposition~\ref{Prop:Factorial-Moments-Regions} gives the product limit
for the conditional expectation. Every marked pocket is counted by
$T_{n',M}$ of Section~\ref{Sec:Factorial-Moments}, even on $G^c$.
Hence Proposition~\ref{Prop:Weighted-Bad-Set} gives
\[
  0\le\EE_{n'}[D\,\mathbf1_{G^c}]
  \le\EE_{n'}[\fall{T_{n',M}}{m}\,\mathbf1_{G^c}]
  =O_{m,M}\!\left(\sqrt{\frac{\log n'}{n'}}\right)=o(1).
\]
Thus $\EE_{n'} D$ has the same product limit. To compute each factor,
write $dm_\pm=x\,dx\,d\theta$ in polar coordinates, where
$x=\|\mathbf v_{n'}\|$ and $\theta$ is taken modulo $\pi$. In the
coordinates $(t,u)=(n'\ell,n'y)$ we have $x=\sqrt2\,t$. Integrating
the intensity of Proposition~\ref{Prop:Factorial-Moments-Regions}
over the direction gives
\[
  \frac{2t}{2\pi^2}\left(\int_0^\pi d\theta\right)dt\,e^{-u}\,du
    =2a_2 t\,dt\,e^{-u}\,du=d\Lambda_2(t,u).
\]

Since $n'/n\to1$, we can bound each $(n'/n)J_j$ between fixed
slightly smaller and larger rectangles in $(0,T)\times(\delta,\infty)$
for large $n$. Their $\Lambda_2$-measures can be taken arbitrarily
close to $\Lambda_2(J_j)$. This gives the same limit for $(n\ell,ny)$.

Lemma~\ref{AppZZ:lem:isolation} gives $p_{k_j,n,T}=1-o(1)$ uniformly on each
window. The weights in Equation~\eqref{AppZZ:eq:weight-limit} converge
uniformly there. We may approximate the limiting area weights uniformly
by step functions, since the expected number of terminal tuples stays
bounded. Combining these observations with Equation~\eqref{AppZZ:eq:iteration} gives
\begin{equation}\label{AppZZ:eq:even-moments}
 \lim_{n\to\infty}\EE_n\prod_i\fall{X_{n,i}}{r_i}
       =\prod_{j=1}^m\Lambda_{k_j}(J_j)
 \quad\text{if the number of slots of odd type is even.}
\end{equation}
In addition, the expected number of isolated loops in each cell of type $k$ with region $J$, including cells of odd type, converges to $\Lambda_k(J)$ by \lemref{Lem:ZZ-Type-Intensity},
\eqnref{AppZZ:eq:beta} and \lemref{AppZZ:lem:isolation}.

\subsubsection{Recovering moments of the other parity}
\label{Sec:ZZ-Recovering-Parity}
Suppose now that the number of slots of odd type is odd. We add
one more saddle connection of type $3$ to restore the parity required
in Equation~\eqref{AppZZ:eq:even-moments}. We shall choose its length
interval so that the number of choices for this saddle connection,
divided by its limiting mean, is close to one in mean square.

Write $X_{n,i}(T)$ for $X_{n,i}$ to indicate the threshold $T/n$
in the isolation condition. Put
\[
 G_n(T)=\prod_i\fall{X_{n,i}(T)}{r_i},
 \qquad p_G=\prod_{j=1}^m\Lambda_{k_j}(J_j).
\]
We first bound $\EE_n[G_n(T)^2]$ uniformly in $n$. Indeed,
\[
 G_n(T)^2\le\max_i X_{n,i}(T)^{2m}
 \le C_m\sum_i\bigl(1+\fall{X_{n,i}(T)}{2m}\bigr).
\]
Since $2m$ is even, Equation~\eqref{AppZZ:eq:even-moments} applies
to each factorial moment on the right, whatever the type of the cell.
Thus $\EE_n[G_n(T)^2]\le C_G^2$ for all sufficiently large $n$.

Fix $S>T$ and $0<u_0<u_1$. For the additional saddle connection
of type $3$ we take the rectangle
\[
 J_S=(S,2S]\times(u_0,u_1],
 \qquad
 \lambda_S=\Lambda_3(J_S)=3a_3 S^2\int_{u_0}^{u_1}u e^{-u}\,du .
\]
This rectangle is disjoint from all the original rectangles.
We now use the same isolation threshold $3S/n$ for all $m+1$ slots.
Denote by $H_{n,S}$ the number of isolated loops of type $3$ in $J_S$.
By the first-moment formula above and Equation~\eqref{AppZZ:eq:even-moments},
as $n\to\infty$ with $S$ fixed, we have
\[
 \EE_n H_{n,S}\longrightarrow\lambda_S,\qquad
 \EE_n\fall{H_{n,S}}{2}\longrightarrow\lambda_S^2,\qquad
 \EE_n[G_n(3S)H_{n,S}]\longrightarrow p_G\lambda_S.
\]
Since $H_{n,S}^2=\fall{H_{n,S}}{2}+H_{n,S}$, the first two limits give
\[
 \EE_n\left[\left(1-\frac{H_{n,S}}{\lambda_S}\right)^2\right]
 \longrightarrow\frac1{\lambda_S}.
\]

Let us check that strengthening the isolation condition has a
negligible effect on the moment we wish to compute. We have
$0\le G_n(3S)\le G_n(T)$. By \lemref{AppZZ:lem:isolation}, with
probability tending to one every loop in the original cells is
isolated even at $3S/n$. Hence the Cauchy--Schwarz inequality gives
\[
 0\le\EE_n[G_n(T)-G_n(3S)]
 \le C_G\,\PP_n\bigl(G_n(T)\ne G_n(3S)\bigr)^{1/2}
 \longrightarrow0.
\]
Applying the Cauchy--Schwarz inequality once more, we obtain
\[
 \left|\EE_n G_n(3S)-
 \frac{\EE_n[G_n(3S)H_{n,S}]}{\lambda_S}\right|
 \le C_G\left(\EE_n\left[
 \left(1-\frac{H_{n,S}}{\lambda_S}\right)^2\right]\right)^{1/2}.
\]
Combining these estimates and letting $n\to\infty$ for fixed $S$, we get
\[
 \limsup_{n\to\infty}\left|\EE_n G_n(T)-p_G\right|
 \le\frac{C_G}{\sqrt{\lambda_S}}.
\]
The left-hand side and $C_G$ are independent of $S$. Since
$\lambda_S\to\infty$ as $S\to\infty$, we conclude that
$\EE_n G_n(T)\to p_G$.

Thus Equation~\eqref{AppZZ:eq:even-moments} holds for any number of
slots of odd type. By \lemref{Lem:Brun-Method}, the isolated counts converge
jointly to independent Poisson variables. By \lemref{AppZZ:lem:isolation},
with probability tending to one they coincide with the original counts,
which therefore have the same joint limit. The approximation argument
for half-open rectangles in the proof of \thmref{Thm:Axiomatic-Poisson}
now gives joint convergence of the point processes.

Finally, for each fixed $T$ the expected
counts with $t<b$ vanish as $b\downarrow0$, and those with $t\le T$
and $u\notin[\delta,B]$ vanish in the successive limits
$n\to\infty$, $\delta\downarrow0$, $B\to\infty$, by the first moment
and Equation~\eqref{AppZZ:eq:beta}. Thus, by \corref{Cor:Admissible-Pushforward}
applied to the projection $(k,t,u)\mapsto(k,t)$, we can include zero
as an endpoint of the length interval and forget the areas of the caps.
This proves
\thmref{AppZZ:thm:joint} for odd $n$ and hence
\thmref{Thm:Intro-ZZ-Joint}.

\subsection{The shortest zero-to-zero saddle connection}
\label{Sec:ZZ-Shortest}

We begin the proof of \thmref{Thm:Intro-ZZ-Systole} with the joint
limiting law of the length and type of the shortest saddle connection
from the zero to itself.

\begin{proof}[Proof of Corollary~\ref{AppZZ:cor:systole}]
In the coordinate $s=t^2$, the limiting length process of type $k$ is a
homogeneous Poisson process of rate $a_k$. We first compute the sum of these rates. For
$0\le x<1$ put $G(x)=\sum_{k\ge2} a_kx^k$. Differentiating the series
for $G$ term by term, substituting the integral for $a_k$ from
\eqnref{AppZZ:eq:intensity} and summing the resulting geometric series,
we get
\[
 G'(x)=\frac1\pi\int_0^{\pi/2}
      \left(\frac1{1-x\sin\theta}-1\right)\,d\theta
 =\frac{\pi/2+\arcsin x}{\pi\sqrt{1-x^2}}-\frac12 .
\]
For the last equality use $v=\tan(\theta/2)$ and integrate
$2/((v-x)^2+1-x^2)$ from $0$ to $1$. Integrating from $0$ to $x$ and
then increasing $x$ to $1$ yields
\[
 G(x)=\frac{\arcsin x-x}{2}+\frac{(\arcsin x)^2}{2\pi},
 \qquad a_{\mathrm{tot}}=\sum_{k\ge2}a_k=\frac{3\pi-4}{8}.
\]

On the original spheres distinct loops have different lengths almost surely.
Indeed a rotation followed by a fixed nontrivial diagonal deformation
breaks the equality of lengths of any two nonparallel vectors for
almost every rotation. Apply invariance and countability, using the
generic nonparallelism in the proof of Lemma~\ref{AppZZ:bad}.
For finitely many limiting types the first point is unique almost surely.
For the countable family of independent limiting processes, the sum of
the rates is finite. Thus the density that the first point occurs at
$s$ and has type $k$ is $a_k e^{-a_{\mathrm{tot}} s}\,ds$. Integrating over $s>T^2$
gives $e^{-a_{\mathrm{tot}} T^2}a_k/a_{\mathrm{tot}}$. In particular the limiting type is
independent of the limiting length.

It remains to justify the use of this first point on the original
spheres. By \eqnref{Eq:Zero-Zero-Type-Tail}, the probability that a
zero-to-zero saddle connection of length at most $T/n$ separates off
at least $K$ poles on each side is at most $CT^2/\sqrt K$.
If there is no zero-to-zero loop of length at most $T/n$, there is no
pocket bottom of such length either. By \thmref{AppZZ:thm:joint} for
$k=2$, the probability of the first event therefore has limit superior
at most $e^{-a_2T^2}$. Given an error tolerance, first take $T$ large
to control the latter probability, and then choose $K$ large to
control $CT^2/\sqrt K$. For these fixed cutoffs the convergence in
Theorem~\ref{AppZZ:thm:joint} gives the limiting distribution of the first point:
in the limiting finite process there are almost surely no ties and no
point at an interval endpoint. A lower endpoint tending to zero is
allowed by the first-moment bound. The same two truncations converge
for the limiting countable family since $\sum_j a_j<\infty$.
This proves Equation~\eqref{AppZZ:eq:systole} and the joint assertion
along the odd subsequence.
\end{proof}

\subsection{The type of the shortest zero-to-zero saddle connection}
\label{Sec:ZZ-Type-Probability}

Recall that $K_n$ counts the poles on the smaller side of a shortest
zero-to-zero saddle connection among all types. For any $L>0$,
\propref{Prop:Zero-Zero-Siegel-Veech} gives
\[
 \frac{\EE_n[N_{n,k}(q_n,L)]}
      {\sum_{j=2}^{\lfloor n/2\rfloor}\EE_n[N_{n,j}(q_n,L)]}
 =\frac{c_{n,k}}{\sum_{j=2}^{\lfloor n/2\rfloor}c_{n,j}}.
\]
Here each surface contributes once for every connection of length
at most $L$. In computing $\PP_n(K_n=k)$ we retain only the shortest
connection on each surface. The two quantities have the same limit.

\begin{proposition}\label{Prop:ZZ-Type-Probability}
For every fixed integer $k\ge2$, as $n$ tends to infinity through
odd integers, we have
\[
 p_k:=\lim_{n\to\infty}\PP_n(K_n=k)
 =\lim_{n\to\infty}
    \frac{c_{n,k}}{\displaystyle\sum_{j=2}^{\lfloor n/2\rfloor}c_{n,j}}
 =\frac{8a_k}{3\pi-4},
\]
where $c_{n,k}$ is the Siegel--Veech constant of
\propref{Prop:Zero-Zero-Siegel-Veech} and $a_k$ is given by
\eqnref{AppZZ:eq:intensity}.
In particular, for any two fixed integers $k,j\ge2$,
\[
 \frac{p_k}{p_j}=\lim_{n\to\infty}\frac{c_{n,k}}{c_{n,j}}.
\]
\end{proposition}

\begin{proof}
By \corref{AppZZ:cor:systole}, $p_k=a_k/a_{\rm tot}$.
It remains to identify the normalizing constant in the sum of
the Siegel--Veech constants. Set $c_{n,j}=0$ for $j>n/2$.
By \lemref{Lem:ZZ-Type-Intensity},
\[
  \lim_{n\to\infty}\frac{2\pi c_{n,j}}{n^2}=a_j
  \qquad\text{for each fixed }j\ge2.
\]
By \propref{Prop:Zero-Zero-Siegel-Veech} we have
$2\pi c_{n,j}/n^2\le Cj^{-3/2}$ for all $n$ and $j$.
The series $\sum_{j\ge2}j^{-3/2}$ converges. Hence the dominated
convergence theorem gives
\[
 \lim_{n\to\infty}\frac{2\pi}{n^2}
       \sum_{j=2}^{\lfloor n/2\rfloor}c_{n,j}
 =\sum_{j\ge2}a_j=a_{\rm tot}=\frac{3\pi-4}{8}.
\]
Dividing the two limits proves the proposition.
\end{proof}

The following table gives the limiting probabilities for $2\le k\le10$.
We write $\Delta=3\pi-4$ and use the recurrence
$a_{k+2}=k^2a_k/((k+1)(k+2))$.
\[
 \renewcommand{\arraystretch}{1.27}
 \begin{array}{c|c|c|c}
  k & a_k & p_k & \text{Approximation}\\ \hline
  2 & 1/(2\pi) & 4/(\pi\Delta) & 23.47\%\\
  3 & 1/12 & 2/(3\Delta) & 12.29\%\\
  4 & 1/(6\pi) & 4/(3\pi\Delta) & 7.82\%\\
  5 & 3/80 & 3/(10\Delta) & 5.53\%\\
  6 & 4/(45\pi) & 32/(45\pi\Delta) & 4.17\%\\
  7 & 5/224 & 5/(28\Delta) & 3.29\%\\
  8 & 2/(35\pi) & 16/(35\pi\Delta) & 2.68\%\\
  9 & 35/2304 & 35/(288\Delta) & 2.24\%\\
  10 & 64/(1575\pi) & 512/(1575\pi\Delta) & 1.91\%
 \end{array}
\]

\subsubsection{Comparison with the constants at finite \texorpdfstring{$n$}{n}}
The limiting probabilities for the first three types satisfy
\[
 p_2:p_3:p_4=a_2:a_3:a_4=1:\frac{\pi}{6}:\frac13 .
\]
For comparison, when $n\ge9$ is odd, the exact ratios of the
Siegel--Veech constants are
\begin{equation}\label{AppZZ:eq:finite-ratios}
 c_{n,2}:c_{n,3}:c_{n,4}
 =
 1:
 \frac{n-2}{3}\left(\frac{(n-5)!!}{(n-4)!!}\right)^2:
 \frac{(n-2)(n-3)}{3(n-4)^2}.
\end{equation}
Indeed, for $3\le k<n/2$, dividing the second formula in
\eqnref{AppZZ:eq:sv} by the first gives
\[
 \frac{c_{n,k}}{c_{n,2}}
 =\frac{\pi^2}{2}\,
 \frac{(n-2)(k-2)(n-k-2)}{k(k-1)(n-k)(n-k-1)}
 \frac{W_kW_{n-k}}{W_n}.
\]
Substituting $W_3=2\pi^2$, $W_4=4\pi^2$ and the double factorial
formula for $W_j$ gives the stated ratios. For example, at $n=9$
the ratio is $1:448/675:14/25$. The joint Poisson limit is what
allows us to pass from ratios of expected counts to limiting
probabilities for the shortest connection.

\subsection{The expected length of the shortest zero-to-zero saddle connection}
\label{Sec:ZZ-Unrestricted-Mean}

Write $Z_n=\sys_{\mathrm{zz}}(q_n)$ for the length of the shortest
zero-to-zero saddle connection, with all types allowed.

\begin{proposition}\label{AppZZ:meanodd}
As $n$ tends to infinity through odd integers,
\begin{equation}\label{AppZZ:meanall}
 \lim_{n\to\infty} n\,\EE_n Z_n
 =\int_0^\infty e^{-a_{\rm tot}t^2}\,dt
 =\sqrt{\frac{2\pi}{3\pi-4}} .
\end{equation}
\end{proposition}
\begin{proof}
The bottom of a pocket has twice the length of its top. Consequently
$0\le nZ_n\le 2n\sys_{\mathrm{pp}}(q_n)=\sigma_n/\sqrt2$
almost surely. By Equation~\eqref{Eq:Systole-Limiting-Law} and
Theorem~\ref{Thm:Intro-Expected-Systole}, $\sigma_n$ converges in law
and its expectation converges to the mean of the limiting variable
$\sigma$. For fixed $T$, subtracting the convergent expectations of
$\min(\sigma_n,T)$ gives
$\lim_n\EE_n[(\sigma_n-T)_+]=\EE[(\sigma-T)_+]$.
The right-hand side tends to zero as $T\to\infty$. Since
\[
  \EE_n[(nZ_n-T)_+]\le
  \frac1{\sqrt2}\,\EE_n[(\sigma_n-\sqrt2\,T)_+],
\]
the same holds for $\limsup_{n\to\infty}\EE_n[(nZ_n-T)_+]$.
For each fixed $T$, Corollary~\ref{AppZZ:cor:systole} gives
\[
 \lim_{n\to\infty}\EE_n[\min(nZ_n,T)]
 =\int_0^T e^{-a_{\rm tot}t^2}\,dt .
\]
Letting $T$ tend to infinity proves the proposition.
\end{proof}

Together with \corref{AppZZ:cor:systole} and
\propref{Prop:ZZ-Type-Probability}, this proves \thmref{Thm:Intro-ZZ-Systole}.

\section{The embedded radius and the area of long ears}
\label{Sec:Typical-Radius-Long-Ears}

Recall that $R_n=R(q_n)$ is the supremum of the radii of embedded
Euclidean disks on the random sphere $(X_n,q_n)$. We first determine its
order with probability tending to one. We then use this estimate to compute
the order of the expected area occupied by ears of height greater than $8R_n/5$.

\begin{proposition}[Typical embedded radius]
\label{Prop:Typical-Embedded-Radius}
There is an absolute constant $D>0$ such that, as $n\to\infty$ through odd integers,
\[
\PP_n\!\left(
  \frac1{16}\sqrt{\frac{\log n}{n}}\le R_n
  \le D\sqrt{\frac{\log n}{n}}
\right)\longrightarrow 1.
\]
One can choose $D=5$.
\end{proposition}

\begin{proof}
Put $v_n=\sqrt{\log n/n}$. To make the upper bound explicit, consider
the square centered at the origin with side vectors $1/3$ and $i/3$.
Its vertices have distance $\sqrt{2}/6<1/4$ from the origin, and its
area is $1/9>1/10$. Thus throughout a sufficiently small compact
neighborhood of $(0,1/3,i/3)$ in $\CC^3$, the parallelograms lie in
the disk of radius $1/4$ and have area at least $1/10$. Taking this
neighborhood as the positive-measure family $\mathcal P$ in the proof
of \propref{Prop:Taxing-Map} gives $c_1=1/10$. The volume factor
in the proof of \propref{Prop:Embedded-Disk-Tail} is then bounded by
\[
 (1-2c_1r^2)^{n+2}
 = (1-r^2/5)^{n+2}\le e^{-nr^2/5}
 \qquad (0<r<r_{\max}).
\]
Hence we may take $c=1/5$ in that proposition. With $D=5$ we have
$cD^2=5$, so substituting $r=Dv_n$ gives
\[
 \PP_n(R_n>Dv_n)
 \le \frac{C}{D^6}\frac{n^{4-cD^2}}{(\log n)^3}
 =\frac{C}{5^6 n(\log n)^3}=O(n^{-1}).
\]
For the lower bound we look for a cylinder that will contain a disk of
radius $v_n/16$ after an area-preserving linear deformation.
Masur--Veech probability is invariant under this deformation.

\smallskip\noindent\emph{Counting ears before the deformation.}
Put $d_n=n^{-2/3}$ and $b_n=(\log n)/(4n)$. Let $J$ be the set of
unsigned directions making an angle of at most $\pi/3$ with the horizontal.
Count ears $C$ with circumference $w$, top direction $\theta$ and area
fraction $x=2\Area(C)$ satisfying
\[
 d_n/2<w\le d_n,\qquad \theta\in J,\qquad x\ge b_n .
\]
Denote this count by $M_n$. Applying \thmref{Thm:Siegel-Veech-Area} to the two endpoints
of the circumference interval and using rotation invariance gives
\[
 \lambda_n:=\EE_n M_n
 =\frac{|J|}{\pi}\,\frac{n(n-1)}{2\pi}\,
   \frac{3d_n^2}{4}(1-b_n)^{n-3}
 \asymp n^{5/12}.
\]
Indeed, $(1-b_n)^{n-3}\sim n^{-1/4}$, and $n(n-1)d_n^2\sim n^{2/3}$.

We now bound the probability that there is no such ear. Each
counted ear has top length $a=w/2\le d_n/2$ and height at least
$b_n/(2d_n)>2d_n$ for large $n$. Thus two marked ears can be removed
successively by \corref{Cor:Successive-Ear-Removal}. The first pillowcase
has the area of the first ear. By \lemref{Lem:Tall-Ear-Persistence}, the change in
the area fraction of the second is at most $4a_1a_2\le e_n:=d_n^2$,
and its top holonomy is preserved. Consequently the two area fractions
in the disconnected model are at least $b_n$ and $b_n-e_n$.

Since the normalized length and area cutoffs depend on $n$, we
use here the first assertion of \corref{Cor:Successive-Ear-Removal},
the multiplicity bound obtained in the proof of
\lemref{Lem:Inverse-Ear-Gluing}, and the exact density in
\eqnref{Eq:Disconnected-Model-Density}. No uniform version of
\propref{Prop:Factorial-Moments-Regions} is required.

At fixed holonomies the two area fractions $x_i=2\Area(\Pi_i)=u_i/n$
have density proportional to $(1-x_1-x_2)^{n-6}$ on $x_1+x_2<1$.
By \eqnref{Eq:Systole-Disconnected-Integral}, imposing $x_1\ge b_n$
and $x_2\ge b_n-e_n$ gives the factor
\[
 \frac{I_n\bigl(n(2b_n-e_n)\bigr)}{I_n(0)}
 =(1-2b_n+e_n)^{n-4}.
\]
The one-ear factor is
$(1-b_n)^{n-3}$. Both holonomy integrals cancel on dividing by
$\lambda_n^2$. The label and sector multiplicity and the remaining volume
factors are the same as in the proof of \propref{Prop:Systole-Four-Moments}.
We therefore get
\[
 \frac{\EE_n[M_n(M_n-1)]}{\lambda_n^2}
 \le \frac{(n-2)(n-3)^2}{n(n-1)(n-4)}
      \frac{(1-2b_n+e_n)^{n-4}}{(1-b_n)^{2n-6}}
 \le 1+O(n^{-1/3}).
\]
Indeed, the rational factor is at most one, and expanding the logarithm
of the second factor gives $O(ne_n+nb_n^2+b_n)=O(n^{-1/3})$.
As in the proof of \corref{Cor:Systole-Tail}, the Chebyshev inequality gives
\[
 \PP_n(M_n=0)\le\frac{\operatorname{Var}_n(M_n)}{\lambda_n^2}\le\frac1{\lambda_n}+O(n^{-1/3})=O(n^{-1/3}).
\]

\smallskip\noindent\emph{An embedded disk.}
Apply the diagonal matrix $g_n=\operatorname{diag}(s_n,s_n^{-1})$ with
$s_n=\tfrac12 n^{1/6}\sqrt{\log n}$. For large $n$ we have $s_n\ge1$.
If an ear is counted by $M_n$, its circumference vector has length $w$
and horizontal component of absolute value at least $w/2$.
Its image has circumference $w'$ satisfying
\[
 \frac{v_n}{8}=\frac{s_nd_n}{4}<w'\le s_nd_n=\frac{v_n}{2}.
\]
Its area is preserved, so its new height is
$h'=x/(2w')\ge b_n/v_n=v_n/4$. An open Euclidean disk of radius $v_n/16$
centered at midheight embeds in this cylinder, since its diameter is
at most both $w'$ and $h'$. Thus $M_n(q)>0$ implies $R(g_nq)\ge v_n/16$.
By invariance of $\PP_n$ under $g_n$, we have proved the quantitative bounds
\begin{equation}\label{Eq:Typical-Radius-Exceptional}
 \PP_n(R_n<v_n/16)=O(n^{-1/3}),\qquad
 \PP_n(R_n>Dv_n)=O(n^{-1}).
\end{equation}
We record the rates of decay of these probabilities since in the proof
of \propref{Prop:Total-Long-Ear-Area} we will need to neglect the
contribution of the exceptional sets on the scale $1/\log n$.
This proves the proposition.
\end{proof}

\begin{corollary}[Order of the expected embedded radius]
\label{Cor:Order-Mean-Embedded-Radius}
As $n\to\infty$ through odd integers,
\[
 \EE_n[R_n]\asymp\sqrt{\frac{\log n}{n}}.
\]
\end{corollary}

\begin{proof}
Put $v_n=\sqrt{\log n/n}$. By \propref{Prop:Typical-Embedded-Radius},
$\PP_n(R_n\ge v_n/16)\to1$. Since $R_n\ge0$,
\[
 \EE_n[R_n]
 \ge \frac{v_n}{16}\,\PP_n(R_n\ge v_n/16)
 =\frac{v_n}{16}(1-o(1)).
\]
The upper bound $\EE_n[R_n]\le C v_n$ follows from
\corref{Cor:Expected-Embedded-Radius}.
\end{proof}

For a deterministic height $t>0$, denote by $S_t(q)$ the sum of the
areas of the maximal ears of height greater than $t$, and by $P_t(q)$
the sum of their circumferences. These sums count each ear once, even
when some of their interiors overlap.

\begin{proposition}[Areas and circumferences above a fixed height]
\label{Prop:Fixed-Height-Ear-Weights}
For every odd integer $n>4$ and every $t>0$,
\[
 \EE_n[S_t(q_n)]=\frac{3}{8\pi(n-2)t^2},\qquad
 \EE_n[P_t(q_n)]=\frac{1}{4\pi(n-2)t^3}.
\]
\end{proposition}

\begin{proof}
Multiply the joint density of the circumference $w$ and height $h$ in
\eqnref{Eq:Ear-Circumference-Height-Intensity} by $w$. At fixed $h$,
the substitution $x=2wh$ gives
\[
\begin{aligned}
 &\frac{2n(n-1)(n-3)}{\pi}\int_0^{1/(2h)}w^3(1-2wh)^{n-4}\,dw\\
 &\qquad=\frac{n(n-1)(n-3)}{8\pi h^4}\int_0^1 x^3(1-x)^{n-4}\,dx
 =\frac{3}{4\pi(n-2)h^4}.
\end{aligned}
\]
Integrating over $h>t$ gives the formula for $P_t$. For $S_t$ the
weight of each ear is $wh$, so we multiply the last expression by $h$
before integrating. Fubini's theorem applies since the integrands
are nonnegative.
\end{proof}

\begin{proposition}[Total area of the long ears]
\label{Prop:Total-Long-Ear-Area}
Let $A_{\mathrm{long}}(q)$ be the sum of the areas of the $R$-long
ears on $(X,q)\in\cQ_n$ in the sense of \defref{Def:Long-Ear}. As
$n\to\infty$ through odd integers,
\[
 \EE_n[A_{\mathrm{long}}(q_n)]\asymp\frac{1}{\log n}.
\]
\end{proposition}

\begin{proof}
Put $\alpha=8/5$, so that an ear is $R$-long if $h>\alpha R$.
By \corref{cor:R-long:ear:circumference} and the argument following
it, the corresponding sets $U_\gamma$ are pairwise disjoint.
Since the bottoms have area zero, $A_{\mathrm{long}}(q)\le 1/2$
for every $(X,q)\in\cQ_n$. In the following comparisons we use
deterministic height cutoffs on the two sides of $\alpha R$.

For the upper bound put $r_-=v_n/16$, where $v_n=\sqrt{\log n/n}$.
On $\{R_n\ge r_-\}$ every long ear has height greater than $\alpha r_-$.
By \propref{Prop:Fixed-Height-Ear-Weights} and
\eqnref{Eq:Typical-Radius-Exceptional},
\[
\begin{aligned}
 \EE_n[A_{\mathrm{long}}(q_n)]
 &\le \EE_n[S_{\alpha r_-}(q_n)]+\tfrac12\PP_n(R_n<r_-)\\
 &=\frac{3}{8\pi(n-2)(\alpha r_-)^2}
       +o\bigl((\log n)^{-1}\bigr)
 =O\bigl((\log n)^{-1}\bigr).
\end{aligned}
\]

For the lower bound put $r_+=Dv_n$ with $D$ as in
\propref{Prop:Typical-Embedded-Radius}, and let $t=\alpha r_+$.
Consider the ears of height $h>t$ whose area fraction $x=2wh$ lies in
$[1/n,2/n]$. Write $B_t(q)$ for their total area.
Since $x\le 2/n<4t^2$ for all sufficiently large $n$, their
circumferences satisfy $w<x/(2t)<\sqrt{x}$. Thus these ears are tall,
and $B_t(q)\le1/2$ almost surely. On $\{R_n\le r_+\}$ each of them is
also $R$-long.

Using the density of $w,x$ as in the proof of
\corref{Cor:Total-Tall-Ear-Area}, and integrating $w$ from $0$ to
$x/(2t)$, we obtain
\[
 \EE_n[B_t(q_n)]
 =\frac{n(n-1)(n-3)}{16\pi t^2}
       \int_{1/n}^{2/n}x^3(1-x)^{n-4}\,dx
 \asymp\frac{1}{nt^2}\asymp\frac1{\log n}.
\]
Indeed, $(1-x)^{n-4}$ is bounded above and below by positive absolute
constants throughout this interval, and its length is $1/n$.
Discarding the event $\{R_n>r_+\}$ costs at most
$\tfrac12\PP_n(R_n>r_+)=O(n^{-1})$ in expectation by
\eqnref{Eq:Typical-Radius-Exceptional}. This proves the lower bound.
\end{proof}

\section{Extremal values of geometric characteristics of flat spheres}
\label{s:extremal:values}

We now turn from typical flat spheres to the rare exceptional species
exhibiting the extremal properties announced in Table~\ref{Tab:Extremal-Geometry}.

We have seen that a random flat sphere with many poles usually has very
short pole-to-pole saddle connections. Can we bring arbitrarily many
poles arbitrarily close together while keeping the pole-to-pole systole
bounded away from zero? Surprisingly, we can! We do this by modifying
a regular tetrahedron near one of its vertices. The point is that a very
short path joining two nearby poles may pass through the zero, in which
case it is no longer a saddle connection.

We then fold a cylinder to obtain a flat sphere of particularly small
diameter and fold a regular polygon to obtain a flat sphere containing
an embedded Euclidean disk occupying almost its entire area.

Our last example shows that such a large embedded disk is compatible
with a diameter tending to infinity and a Cheeger constant tending to zero.

We study extremal values of the Cheeger constant in
\secref{Sec:Cheeger:constants:of:flat:spheres}.

In this section we extend the notation $\cQ_n$ to $n=4$ by
writing $\cQ_4$ for the locus of area $1/2$ in $\cQ(0,-1^4)$.
The entry $0$ specifies a marked regular point on a pillowcase.
We forget this mark when measuring the pole-to-pole systole.
For $n=3$ the entry $n-4=-1$ gives a fourth simple pole, so
$\cQ(n-4,-1^n)=\cQ(-1^4)$.

\subsection{Pole-to-pole systoles}
\label{ss:extremal:Pole:to:pole:systole}

The regular tetrahedral pillowcase $\Pi_{A_4}$ is the quotient of the
area-one hexagonal torus by $v\mapsto-v$.  Its pole-to-pole systole is
$1/(\sqrt2\,3^{1/4})$, the largest possible among pillowcases of area
$1/2$; see \secref{ss:diameters:of:tori}.
This maximum also gives a lower bound for the supremum on each minimal
stratum $\cQ_n$ with $n>4$: we replace one pillowcase pole with the zero and
$n-3$ nearby poles.

\begin{figure}[htb]
\centering
\includegraphics[scale=0.6]{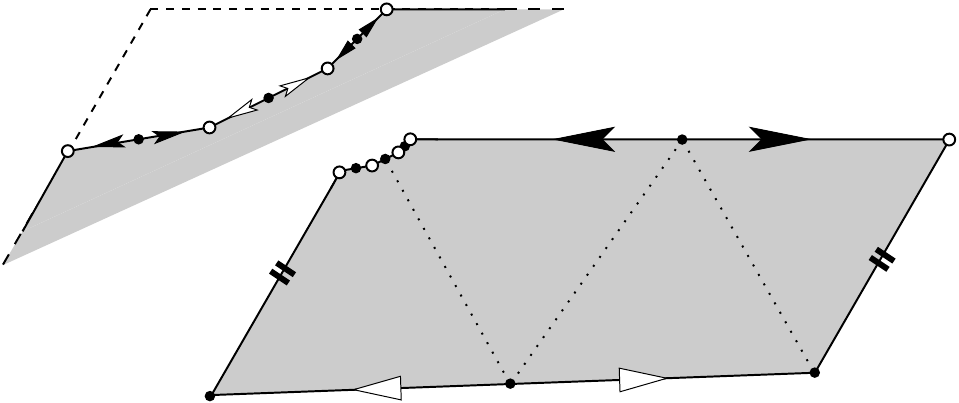}
\caption{Surgery on the optimal pillowcase near a corner, with an enlarged view of the convex cut.  Each boundary segment is folded at its midpoint except for the two lateral sides of the original parallelogram, which are identified by a translation. Black vertices become simple poles. All white vertices are identified into a single zero.}
\label{fig:sup:pp:systole}
\end{figure}

\begin{proposition}[Large pole-to-pole systoles]
\label{prop:max:syst}
For every $n\ge 4$, one has
\begin{equation}
\label{eq:sup:sys:lower:bound}
\sup_{q\in\cQ_n} \sys_{\mathrm{pp}}(q)
\ge \sys_{\mathrm{pp}}(\Pi_{A_4})
=\frac{1}{\sqrt{2}\,3^\frac{1}{4}}\,.
\end{equation}
Here the flat area is $1/2$, with no further length normalization.
\end{proposition}
\begin{proof}
For $n=4$ take the regular tetrahedral pillowcase $\Pi_{A_4}$ with
any regular point marked. This gives equality by
\eqnref{eq:max:pp:systole:for:pillowcases}.
Consider a parallelogram obtained by unfolding a regular tetrahedron of area $1/2$ by cutting along a pair of skew edges and one more edge. We place the parallelogram in the plane in such a way that the skew edges become horizontal. See Figure~\ref{fig:sup:pp:systole}. Fix any integer $n\ge 5$. We perform a local surgery in a tiny neighborhood of one of the vertices of the regular tetrahedron resulting in a quadratic differential $q_\epsilon$ of area $1/2$ in $\cQ_n$. Namely, consider a pair of sides of the parallelogram sharing the same corner (say, the top left as in Figure~\ref{fig:sup:pp:systole}), take a point at a distance $\epsilon$ from the corner on each of the sides, and join the two points by a segment. Chop this segment into $n-3$ pieces and deform the resulting broken line by pushing the intermediate vertices further from the corner in such a way that the resulting broken line becomes strictly convex. See Figure~\ref{fig:sup:pp:systole}. Chop off the resulting convex neighborhood of the corner. This operation shortens the original lateral side of the parallelogram. Extend it at the other corner in the same direction in such a way that it attains its original length. The top and the bottom sides of the resulting polygon are not parallel anymore. However, the area of the polygon changes by $O(\epsilon)$, so rescaling the area to $1/2$ changes the length of any line segment by a factor $(1+O(\epsilon))$. Now identify the pair of lateral sides by a parallel translation (as for the original parallelogram), and fold all other sides at their midpoints. We get a flat sphere $q_\epsilon$ in $\cQ_n$. The convexity of the broken line chosen in the construction guarantees that the shortest pole-to-pole saddle connections correspond to small deformations of edges of the original tetrahedron. Thus, by choosing $\epsilon$ small enough, we can make the pole-to-pole systole arbitrarily close to the side length of the original tetrahedral sphere.
\end{proof}

\begin{remark}[Degeneration to the pillowcase]
In this family with $n>4$ the zero and $n-3$ poles collapse to one corner of the
pillowcase, while the other three poles remain unchanged before
rescaling.  The construction approaches the bound through a degeneration.
Although the distances between the collapsing poles tend to zero, the
lengths of pole-to-pole saddle connections stay bounded away from zero.
Short paths through the zero are not saddle connections.
\end{remark}

The above construction admits a simple generalization for any stratum in genus zero.

\begin{proposition}[Large pole-to-pole systoles in any stratum]
\label{prop:max:syst:any:stratum}
For every stratum $\cQ$ of meromorphic quadratic differentials with simple poles in genus zero one has
\begin{equation}
\label{eq:sup:sys:lower:bound:any:stratum}
\sup_{q\in\cQ} \sys_{\mathrm{pp}}(q)
\ge \sys_{\mathrm{pp}}(\Pi_{A_4})
=\frac{1}{\sqrt{2}\,3^\frac{1}{4}}\,.
\end{equation}
Here the flat area is $1/2$, with no further length normalization.
\end{proposition}

The proof uses the following statement:
\begin{NNproposition}[{\cite[Proposition~7]{Zorich:ExplicitJS}}]
\label{pr:Q:0}
Let $d_1,\dots,d_m$ $(m\ge1)$ be an arbitrary
collection of strictly positive integers, and let $n= d_1+\dots+d_m+4$.

The generalized permutation obtained by erasing the symbols
\begin{multline*}
\underbrace{3,5,\dots,2d_1-1}_{d_1-1},\quad \underbrace{2d_1+3,\dots,2(d_1+d_2)-1}_{d_2-1},\quad  \underbrace{\dots \dots}_{\dots}\ ,
\\
\underbrace{\dots \dots}_{\dots}\ ,\quad
\underbrace{2(d_1+\dots+d_{m-1})+3,\dots,2(d_1+\dots+d_m)-1}_{d_m-1}
\end{multline*}
from the generalized permutation
\begin{equation}
\label{eq:generalized:permutation}
\begin{pmatrix}
2,2,3,\quad 4,4,5,\ \dots,\ 2n-8,\ 2n-8,\ 2n-7,\quad 2n-7,\ 2n-9,\ \dots,\ 3,1,\quad 1, 0\\
0,\ 2n-6,\ 2n-6\\
\end{pmatrix}
\end{equation}
represents the stratum $\cQ(d_1,\dots,d_m,-1^n)$.
\end{NNproposition}
\begin{figure}[htb]
\centering
\includegraphics[scale=0.6]{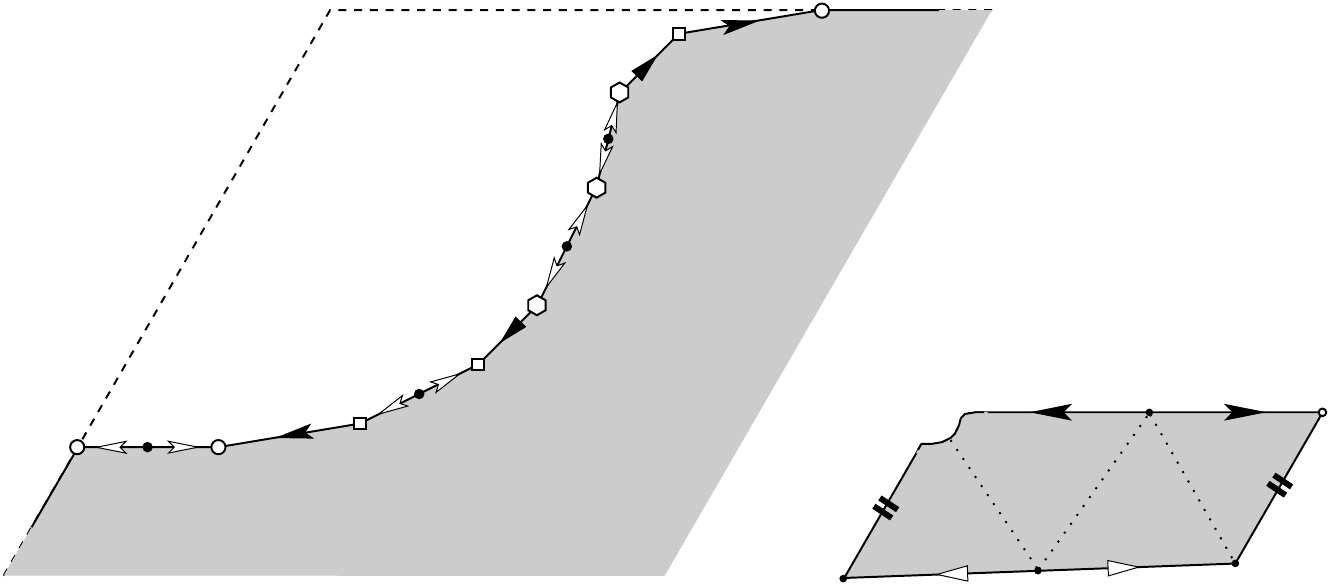}
\begin{picture}(0,0)(350,-100)
\put(-32,-80){$\scriptstyle 0$}
\put(-5,-69){$\scriptstyle 2$}
\put(10,-69){$\scriptstyle 2$}
\put(42,-65){$\scriptstyle 3$}
\put(77,-56){$\scriptstyle 4$}
\put(90,-50){$\scriptstyle 4$}
\put(110,-35){$\scriptstyle 5$}
\put(124,-15){$\scriptstyle 6$}
\put(131,0){$\scriptstyle 6$}
\put(140,20){$\scriptstyle 7$}
\put(143,30){$\scriptstyle 7$}
\put(152,45){$\scriptstyle 5$}
\put(178,53){$\scriptstyle 3$}
\put(215,58){$\scriptstyle 1$}
\put(216,-72){$\scriptstyle 0$}
\put(338,-71){$\scriptstyle 0$}
\put(234,-105){$\scriptstyle 8$}
\put(290,-103){$\scriptstyle 8$}
\put(260,-48){$\scriptstyle 1$}
\put(322,-48){$\scriptstyle 1$}
\end{picture}
\caption{Surgery on the optimal pillowcase producing a sphere
in $\cQ(1^3,-1^7)$. The picture on the left shows an enlarged view \mbox{of the corner}.}
\label{fig:sup:pp:systole:general}
\end{figure}
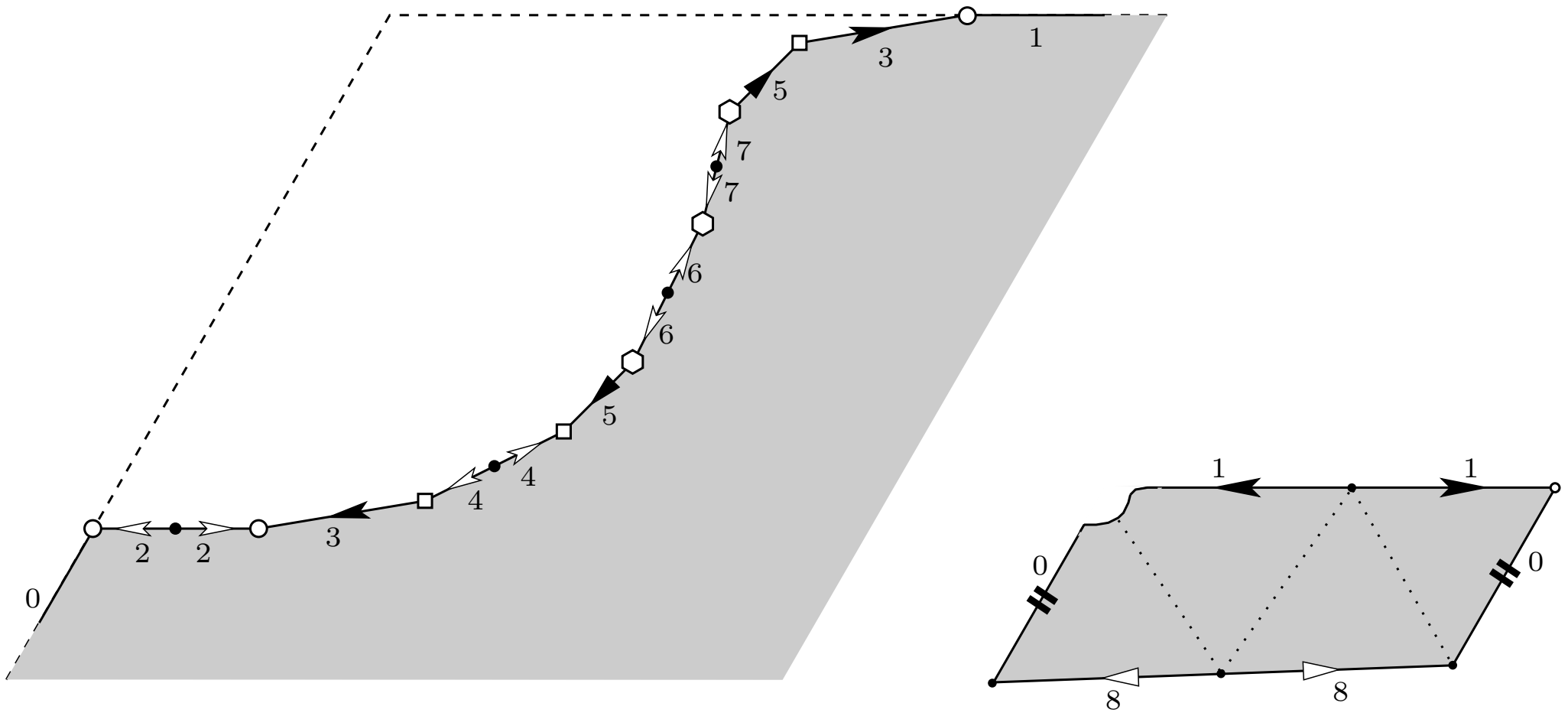
\begin{proof}[Proof of Proposition~\ref{prop:max:syst:any:stratum}]
The proof consists of a modification of the corner
surgery which brings us to any given stratum.

If the target stratum is $\cQ(-1^4)$, we can take the regular tetrahedron and no surgery is needed.

For any other stratum $\cQ(d_1,\dots,d_m,-1^n)$ we consider a generalized permutation as described above. To simplify the notation, we consider the case of the principal stratum $\cQ(1^{n-4},-1^n)$. The construction for the other strata is analogous.
The surgery is similar to the surgery in Proposition~\ref{prop:max:syst}; we just change the shape of the cut. See Figure~\ref{fig:sup:pp:systole:general}.
We label the lateral sides of the original parallelogram
with the index $0$. We label both halves of the bottom side with the index $2n-6$ and both halves of the top side with the index $1$.

Now we construct a broken line as in Figure~\ref{fig:sup:pp:systole:general} to chop off the upper left corner of the parallelogram generalizing the broken line from Figure~\ref{fig:sup:pp:systole}. It starts from the lateral side and goes around the corner counterclockwise. The part
corresponding to the first $2n-8$ segments is convex. We label both halves of the first segment $2$, the next segment $3$, both halves of the following segment $4$, and so on. We end by labeling both halves of one segment $2n-8$ and the next segment $2n-7$. So far the broken line is convex. We now place parallel translates of segments with odd labels from $2n-7$ down to $3$. See Figure~\ref{fig:sup:pp:systole:general}. By construction, our labeling
follows the generalized permutation~\eqref{eq:generalized:permutation},
so by isometrically identifying the pairs of sides with identical indices, we get a flat sphere in the principal stratum $\cQ(1^{n-4},-1^n)$. By construction the midpoints of the sides with even indices give simple poles. The common endpoint of the two consecutive intervals labeled $2n-7,2n-7$ gives the remaining pole of the cut. These poles all lie on the convex part of the broken line. All other vertices of the broken line are zeros. This implies that the shortest
pole-to-pole saddle connections
of the resulting flat sphere have length close to the edge length of the original regular tetrahedron.

To get to a non-principal stratum, one has to modify the construction of the broken line by omitting the sides indicated in the above combinatorial proposition. Geometrically, it can be seen as contracting
several groups of saddle connections and thus merging the first $d_1$ simple zeros, then the next $d_2$ simple zeros, etc. Note that this
procedure preserves the convexity of the part of the broken line containing the simple poles. Merging all the simple zeros, we get the sphere
from Figure~\ref{fig:sup:pp:systole}.
\end{proof}

We will now derive an upper bound for the pole-to-pole systole by comparing the area of the flat sphere with that of a disjoint union of cone disks centered at those poles which are located sufficiently far from the zero.

\begin{proposition}[Uniform upper bound]
\label{Prop:Systole-Upper-Bound}
For every $n\ge 4$ and every $q\in\cQ_n$, of area $1/2$,
\[
\sys_{\mathrm{pp}}(q)\le\frac{2}{\sqrt{3\pi}}\,.
\]
\end{proposition}

\begin{proof}
Let $z$ be the unique zero (the marked regular point when $n=4$), put $s=\sys_{\mathrm{pp}}(q)$, and fix
$0<r<s/2$.
We will show that $\Area(q)\ge3\frac{\pi r^2}{2}$. For $\Area(q)=\frac{1}{2}$ this implies that $2r\le \frac{2}{\sqrt{3\pi}}$.
Since $2r$ can be chosen arbitrarily close to $s=\sys_{\mathrm{pp}}(q)$,
this inequality implies the claim of the Proposition.

First note that every pole $p$ with $d_q(p,z)\ge r$ is the center of
an embedded open cone disk of radius $r$ and angle $\pi$.
Recall that the direction of a straight segment on a flat surface
defined by a quadratic differential is well defined modulo $\pi$.
Since the total angle at $p$ is $\pi$, there is just one ray issuing
from $p$ in each such direction. Thus a straight segment with regular
interior cannot join $p$ to itself. Otherwise the segment and its
reverse would start along the same ray and coincide up to their common
midpoint, where their tangent vectors are opposite.

A ray issuing from $p$ cannot reach $z$ before traveling distance $r$,
since $d_q(p,z)\ge r$. Nor can it reach another pole before traveling
this distance, since $r<s$. Following the rays from $p$ therefore
defines a local isometry from the open cone disk of radius $r$ to the
sphere.

Suppose that this map is not injective. By compactness of closed
subdisks and local injectivity, there is a first radius $\rho<r$ at
which two distinct points of the closed cone disk have the same image.
Both points must lie on the boundary circle. At their common image the
two boundary arcs must be tangent with opposite inward normals.
Indeed, in any other case the two images of the interior would already
overlap at a smaller radius. Thus the two radial segments join smoothly
at the point of contact and give a straight segment of length $2\rho$
from $p$ to itself, which we have just ruled out.

When $n=4$ the sphere is a pillowcase. In this particular case the statement follows from~\eqref{eq:max:pp:systole:for:pillowcases}. From now on we assume that $n\ge 5$.

Now let $p_1,\ldots,p_k$ be the poles with $d_q(p_i,z)<r$, and join
them to $z$ by shortest segments.  Their interiors are disjoint.
The angle between consecutive segments is at least $\pi$.
Otherwise their concatenation through $z$ could be shortened to give a
path shorter than $d_q(p_i,z)+d_q(p_{i+1},z)<2r$.  A shortest path
with the same endpoints would then avoid $z$, again contradicting the
definition of $s$.
The total angle at $z$ is $(n-2)\pi$, so $k\le n-2$.
If $k\le n-3$, the cone disks about any three remaining poles are disjoint. Indeed, a shortest
path of length less than $2r$ between their centers could not pass
through $z$ and would be a pole-to-pole saddle connection. This gives $\Area(q)\ge3\frac{\pi r^2}{2}$, which completes the proof of the proposition in the case $k\le n-3$.

It remains to consider $k=n-2$.  Every intervening angle is then $\pi$.
Cut along the $n-2$ segments.  Their union is a tree, and the cut surface
is a disk with geodesic boundary and two interior poles: the boundary
angles at the copies of $z$ and at the cut poles are all $\pi$.
Join the two interior poles by a shortest path in this disk and cut
along it. The resulting flat annulus has no singularities and its
boundary is geodesic, since the angle at each pole was $\pi$.
Thus we obtain a Euclidean cylinder whose upper boundary consists
of two copies of this path. Identifying the two copies folds the upper
boundary onto the saddle connection joining the two poles.
This is the folded-cylinder construction of \figref{Fig:Folded-Cylinder},
with possibly unequal lower intervals and a different position of the upper fold. Let $L$ and $H$ be its circumference and height. The upper fold is a
pole-to-pole saddle connection of length $L/2$, so $L\ge 2s$.
The two halves of each lower interval have length $d_q(z,p_i)<r$.
Hence successive lower poles have horizontal gaps less than $2r$,
and an upper pole lies at horizontal displacement $\delta<r$ from
some lower pole. The straight segment across the cylinder between
these poles is a saddle connection. Thus $H^2+\delta^2\ge s^2$, and
$H>\sqrt{s^2-r^2}>\sqrt{3}\,s/2$. Consequently
$\Area(q)=LH>\sqrt{3}\,s^2>3\pi r^2/2$, as required.
\end{proof}

Combining this with \propref{prop:max:syst}, we obtain
\[
\frac{1}{\sqrt2\,3^{1/4}}
\le\sup_{(X,q)\in\cQ_n}\sys_{\mathrm{pp}}(q)
\le\frac{2}{\sqrt{3\pi}}.
\]

\subsection{Small and large diameters}
\label{Sec:Extremal-Diameters}

The large cone angle at the zero allows a surface of area $1/2$ to have small diameter.

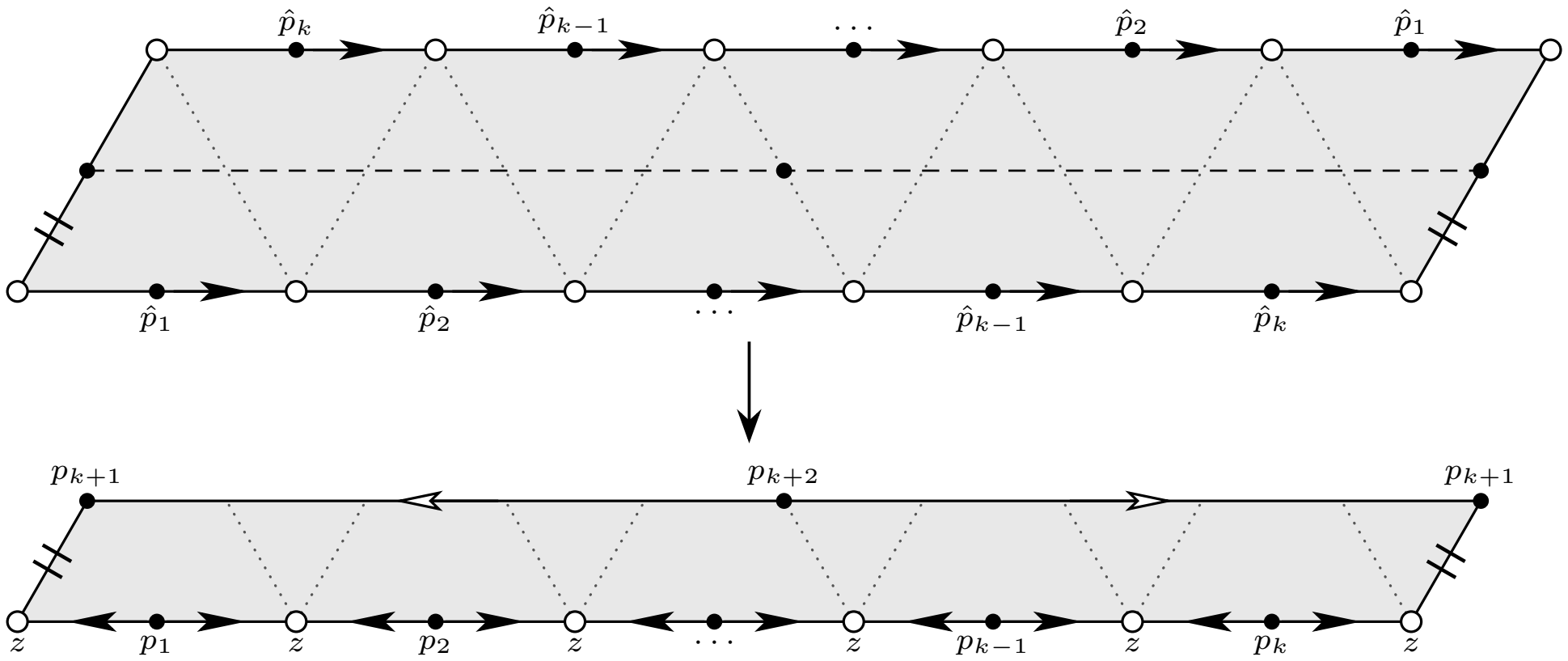
\begin{figure}[htb]
\centering
\usetikzlibrary{arrows.meta}
\begin{tikzpicture}[
  x=1.14cm,y=1.14cm, font=\small,
  outline/.style={line width=.60pt,line join=round},
  tile/.style={draw=black!67,line width=.62pt,line cap=round,
               dash pattern=on 0pt off 2.3pt},
  midline/.style={line width=.5pt,dash pattern=on 4pt off 2.7pt},
  arrow/.style={line width=.6pt,
                -{Stealth[length=4mm,width=1.65mm,inset=.85mm,fill=#1]}},
  arrow/.default=black,
  pole/.style={circle,fill=black,inner sep=0pt,minimum size=3.7pt},
  zero/.style={circle,draw=black,fill=white,line width=.6pt,
               inner sep=0pt,minimum size=4.7pt},
  tag/.style={font=\scriptsize,inner sep=1pt}
]
\def\K{5}
\pgfmathtruncatemacro{\Last}{\K-1}
\pgfmathtruncatemacro{\Period}{2*\K}
\pgfmathsetmacro{\HalfHeight}{sqrt(3)/2}
\pgfmathsetmacro{\FullHeight}{sqrt(3)}
\newcommand{\polelabel}[2]{%
  \ifnum#2=1 #1_1\else\ifnum#2=2 #1_2\else
  \ifnum#2=\Last\relax #1_{k-1}\else\ifnum#2=\K\relax #1_k\else
  \cdots\fi\fi\fi\fi}

\newcommand{\triangulardiagonals}[1]{%
  \foreach \j in {0,...,\Last}{
    \draw[tile] ({2*\j+2},0)--({2*\j+2-#1},{#1*\FullHeight});
  }
  \foreach \j in {1,...,\Last}{
    \draw[tile] ({2*\j},0)--({2*\j+#1},{#1*\FullHeight});
  }
}
\newcommand{\band}[1]{%
  \path[fill=gray!18] (0,0)--(\Period,0)--
    ({\Period+#1},{#1*\FullHeight})--(#1,{#1*\FullHeight})--cycle;
  \triangulardiagonals{#1}
  \draw[outline] (0,0)--(\Period,0)--
    ({\Period+#1},{#1*\FullHeight})--(#1,{#1*\FullHeight})--cycle;
}
\newcommand{\sidemarks}[1]{%
  \foreach \base in {0,\Period}{
    \begin{scope}[shift={({\base+#1},{#1*\FullHeight})},rotate=60]
      \foreach \offset in {-.76mm,.76mm}{
        \draw[line width=.85pt] (\offset,-1.35mm)--(\offset,1.35mm);
      }
    \end{scope}
  }
}

\band{1}
\draw[midline] (.5,\HalfHeight)--({\Period+.5},\HalfHeight);
\sidemarks{.26}
\foreach \j in {0,...,\Last}{
  \pgfmathtruncatemacro{\bottomindex}{\j+1}
  \pgfmathtruncatemacro{\topindex}{\K-\j}
  \draw[arrow] ({2*\j+1.12},0)--({2*\j+1.66},0);
  \draw[arrow] ({2*\j+2.12},\FullHeight)--({2*\j+2.66},\FullHeight);
  \node[pole,label={[tag]below:$\polelabel{\hat p}{\bottomindex}$}] at ({2*\j+1},0) {};
  \node[pole,label={[tag]above:$\polelabel{\hat p}{\topindex}$}]
    at ({2*\j+2},\FullHeight) {};
}
\foreach \j in {0,...,\K}{
  \node[zero] at ({2*\j},0) {};
  \node[zero] at ({2*\j+1},\FullHeight) {};
}
\foreach \x in {.5,{\K+.5},{\Period+.5}}
  \node[pole] at (\x,\HalfHeight) {};

\draw[-{Stealth[length=2.8mm,width=2mm]},line width=.7pt]
  ({\K+.25},-.36)--({\K+.25},-1.09);

\begin{scope}[yshift=-2.70cm]
  \band{.5}
  \sidemarks{.25}
  \foreach \j in {0,...,\Last}{
    \pgfmathtruncatemacro{\idx}{\j+1}
    \draw[arrow] ({2*\j+.93},0)--({2*\j+.36},0);
    \draw[arrow] ({2*\j+1.07},0)--({2*\j+1.64},0);
    \node[pole,label={[tag]below:$\polelabel{p}{\idx}$}] at ({2*\j+1},0) {};
  }
  \foreach \j in {0,...,\K}
    \node[zero,label={[tag]below:$z$}] at ({2*\j},0) {};
  \draw[arrow=white] ({.5+.59*\K},\HalfHeight)--({.5+.44*\K},\HalfHeight);
  \draw[arrow=white] ({.5+1.41*\K},\HalfHeight)--({.5+1.56*\K},\HalfHeight);
  \foreach \x in {.5,{\Period+.5}}
    \node[pole,label={[tag]above:$p_{k+1}$}] at (\x,\HalfHeight) {};
  \node[pole,label={[tag]above:$p_{k+2}$}]
    at ({\K+.5},\HalfHeight) {};
\end{scope}
\end{tikzpicture}
\caption{The folded sphere (bottom) and its canonical double cover (top).
Each equilateral triangle in the upper picture has side length $2a$.
The cylinder in the lower picture has height $h=\sqrt3\,a/2$, half the
height of the strip above it.}
\label{Fig:Folded-Cylinder}
\end{figure}

\begin{example}[A folded cylinder]
\label{Ex:Folded-Cylinder}
Fix an integer $n\ge4$ and let $k=n-2$.
Consider a parallelogram of area $1$ tiled with $2k$ equilateral
triangles as in the upper picture in Figure~\ref{Fig:Folded-Cylinder}.
Identifying its lateral sides by a parallel translation and identifying
by parallel translations
the bottom horizontal sides of the triangles with the top horizontal
sides in reverse order, we get a translation surface. The surface
admits an involution realized by central symmetry with respect to the center of the parallelogram. The quotient by this involution is
a flat sphere $q_n$ in the minimal stratum $\cQ_n$ of quadratic differentials. It is also represented by a single maximal horizontal cylinder where the top boundary component of the cylinder is folded
at a midpoint and the bottom boundary component is subdivided into $k$
segments of the same length, and each such segment is folded at its midpoint. All endpoints of these $k$ horizontal intervals are identified with a single point $z$.
To see this, move a tiny distance $\epsilon$ to the right of the bottom left vertex and start turning around it (on the sphere!) keeping the distance to the vertex fixed. We will go around all points
marked with the label $z$ before coming back and will cover
the angle $k\pi$.
For $n>4$ the point $z$ is a zero of order $n-4$.
For $n=4$ we mark the regular point $z$.
The hollow points in Figure~\ref{Fig:Folded-Cylinder} represent $z$ and the filled points represent the poles.
By construction, the area of the resulting sphere is equal to $1/2$.

Denote by $2a$ the length of each of the $k$ bottom segments (i.e. the common side length of the $2k$ equilateral triangles
on top). By construction, the area of each triangle is $1/(2k)$, so
\[
a=a_n=\frac1{\sqrt{2\sqrt3\,(n-2)}},
\qquad h=\frac{\sqrt3}{2}a.
\]
Here $h$ is the height of the cylinder on the sphere and
$r_\triangle=2a/\sqrt3$ is the radius of the circumscribed circle of each triangle.
Each triangle is covered by the three closed
disks of radius $r_\triangle$ centered at its vertices.
Thus every point of the sphere is within $r_\triangle$ of $z$, and
\[
\diam(q_n)\le 2r_\triangle=\frac{4a}{\sqrt3}
=\sqrt{\frac{8}{3\sqrt3\,(n-2)}}.
\]
For sufficiently large $n$, equality holds: the diameter is realized
on paths joining pairs of centers of conveniently chosen triangles of the tiling. To see this, note that one of the edges of each triangle
is folded, so each triangle shares edges with at most two other triangles. In the planar equilateral tiling, a straight segment between triangle centers of length strictly less than $2r_\triangle$ can cross at most two edges. Thus, there are at most five triangles (counting the initial one) whose centers can be reached from the center of a given triangle by a segment of
length strictly less than $2r_\triangle$. Hence, for $k\ge 6$ there
are pairs of triangles for which the shortest path joining their centers goes through the zero and hence has length $2r_\triangle$.
We have proved that
\[
\diam(q_n)
=\sqrt{\frac{8}{3\sqrt3\,(n-2)}}
=\frac{2\sqrt2}{3^{3/4}}\cdot\frac{1}{\sqrt{n}}+O(n^{-3/2})
\quad\text{as }n\to+\infty\,.
\]

For fixed $n$, stretch the sphere vertically by a factor
$s\ge1$ and contract it horizontally by the same factor. Denote the
resulting sphere by $q_{a,h}$, where
\[
 a=\frac{a_n}{s},\qquad h=s\,\frac{\sqrt3}{2}a_n,\qquad
 2(n-2)ah=\frac12.
\]
The cylinder has circumference $2(n-2)a$ and height $h$. Its folded
top is a pole-to-pole saddle connection of length $(n-2)a$. Thus
\[
 0<\sys_{\mathrm{pp}}(q_{a,h})\le (n-2)a\longrightarrow0
 \qquad\text{as }s\to\infty,
\]
which proves the assertion about the infimum of the pole-to-pole
systole in Table~\ref{Tab:Extremal-Geometry}.
\end{example}

\begin{proposition}[Extremal diameters]
\label{Prop:Extremal-Diameters}
For every integer $n\ge4$, at area $1/2$,
\[
\frac{2}{\sqrt{\pi(n+6)}}
\le\inf_{q\in\cQ_n}\diam(q)
\le\sqrt{\frac{8}{3\sqrt3\,(n-2)}}\,.
\]
The diameter is unbounded above on each $\cQ_n$.
\end{proposition}

\begin{proof}
For the upper bound, use~\exaref{Ex:Folded-Cylinder}.
For unboundedness, stretch the flat sphere from~\exaref{Ex:Folded-Cylinder} vertically by a very large factor and contract it horizontally by the same factor. In this way we can make the resulting cylinder arbitrarily tall and narrow.
Indeed, $\diam(q_{a,h})\ge h\to\infty$ as $s\to\infty$,
since the vertical coordinate descends to a $1$-Lipschitz function
on the sphere.

For the lower bound, fix $(X,q)\in\cQ_n$, let $z$ be its unique zero for $n>4$ or its marked regular point for $n=4$, and put
\[
D=\diam(q),\qquad D_z=\max_{y\in X}d_q(z,y).
\]
Choose $x$ with $d_q(z,x)=D_z$.  Paths through $z$ give $D\le2D_z$,
so $D-D_z\le D/2$.
A shortest path
between two points on our flat sphere
cannot pass through a pole in its interior, because the
cone angle there is $\pi$.  Points that can be reached from $x$ by a
shortest path avoiding $z$ are therefore covered by straight rays of
length at most $D$ issuing from $x$.  The angle at $x\ne z$ is at most
$2\pi$, so flat polar coordinates bound the area of this set by
$\pi D^2$.  Here each ray is stopped at its first singularity; overlaps
can only decrease the area covered.

For every other point $y$, a shortest path from $x$ to $y$ passes through
$z$, and hence $d_q(z,y)\le D-D_z$.
Shortest segments issuing from $z$, whose angle is $(n-2)\pi$, similarly
give
\[
\Area_q\bigl( B(z,D-D_z)\bigr)
\le\frac{(n-2)\pi}{2}(D-D_z)^2.
\]
The two sets cover $X$, so
\[
\frac12
\le\pi D^2+\frac{(n-2)\pi}{2}(D-D_z)^2
\le\frac{\pi(n+6)}8D^2.
\]
Rearranging proves the lower bound.
\end{proof}

Thus the infimum of the diameter is of order $n^{-1/2}$, while its
supremum is infinite for every $n\ge4$. Recall that its expectation
tends to $3/4$ as $n\to\infty$ through odd integers by
\thmref{Thm:Expected-Diameter}.

\subsection{Extremal embedded radii}
\label{Sec:Extremal-Embedded-Radius}

To make a large embedded disk, we fold the boundary of a regular polygon
without changing its interior.  As the number of sides grows, the
inscribed disk occupies almost all of the area.

\begin{figure}[htb]
\centering
\begin{tikzpicture}[x=1cm,y=1cm,>=stealth,font=\small,
  zero/.style={circle,draw,fill=white,inner sep=0pt,minimum size=4pt},
  pole/.style={circle,fill=black,inner sep=0pt,minimum size=4pt}]
  \pgfmathsetmacro{\radiusOfTheInscribedCircle}{2.25*cos(180/7)}
  \coordinate (O) at (0,0);
  \foreach \j in {0,...,6} {
    \coordinate (v\j) at ({-180/7+360*\j/7}:2.25);
  }
  \fill[gray!18] (v0)--(v1)--(v2)--(v3)--(v4)--(v5)--(v6)--cycle;
  \filldraw[fill=gray!38,draw=black,line width=0.35pt] (O) circle (\radiusOfTheInscribedCircle);
  \foreach \j in {0,...,6} {
    \pgfmathtruncatemacro{\next}{mod(\j+1,7)}
    \pgfmathtruncatemacro{\poleindex}{\j+1}
    \coordinate (m\j) at ($(v\j)!0.5!(v\next)$);
    \draw[line width=0.6pt] (v\j)--(v\next);
    \draw[<-] ($(v\j)!0.18!(m\j)$)--($(v\j)!0.67!(m\j)$);
    \draw[<-] ($(v\next)!0.18!(m\j)$)--($(v\next)!0.67!(m\j)$);
    \node at ({-180/7+360*\j/7}:2.53) {$z$};
    \node at ({360*\j/7}:2.29) {$p_{\poleindex}$};
  }
  \draw[dashed,gray] (O)--(v0);
  \draw[red!75!black] (O)--node[above,text=black]{$r_n$}(m0);
  \draw[gray] (0.62,0) arc[start angle=0,end angle={-180/7},radius=0.62];
  \node[font=\scriptsize] at ({-180/14}:1.0) {$\pi/n$};
  \draw[gray] ($(m0)+(-0.13,0)$)--($(m0)+(-0.13,-0.13)$)
    --($(m0)+(0,-0.13)$);
  \node[below left,inner sep=2pt] at (O) {$O$};
  \foreach \j in {0,...,6} {
    \node[zero] at (v\j) {};
    \node[pole] at (m\j) {};
  }
\end{tikzpicture}
\caption{The folded regular polygon, shown for $n=7$.
Pair the arrows on each side separately.  All hollow vertices become
the zero $z$, and the filled side midpoints become the poles.
The open inscribed disk, shaded here, has radius
$R(q_n^{\mathrm{poly}})=r_n$.}
\label{Fig:Folded-Polygon}
\end{figure}
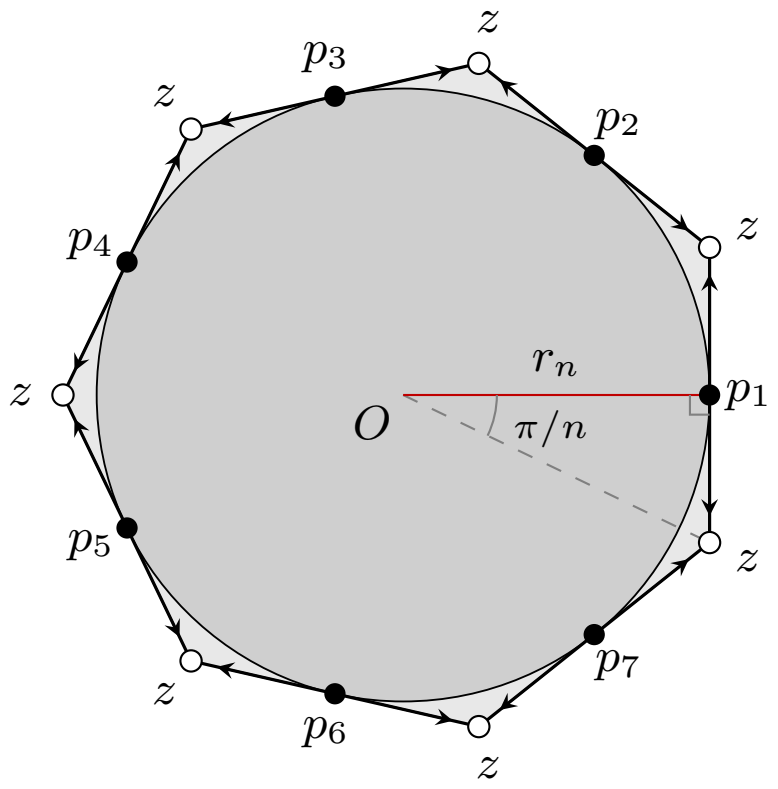

\begin{example}[A folded regular polygon]
\label{Ex:Folded-Polygon}
Fix an integer $n\ge4$, and let $P_n$ be a regular $n$-gon of area $1/2$.
Fold each side at its midpoint, identifying the two half-sides by a
half-turn; see \figref{Fig:Folded-Polygon}.
The boundary becomes a tree with $n$ edges: all vertices have a common
image $z$, and the midpoints give its $n$ other endpoints.
The quotient is a closed oriented surface of Euler characteristic $2$,
hence a sphere.  Each midpoint becomes a pole of angle $\pi$, while
the total angle at $z$ is the sum of the polygon's interior angles,
namely $(n-2)\pi$. For $n=4$ we mark the regular point $z$.
Thus the resulting differential
$q_n^{\mathrm{poly}}$ belongs to $\cQ_n$.

Let $r_n$ be the radius of the inscribed circle of $P_n$.  Dividing the polygon into $n$
triangles with apex at its center gives
\[
\frac12=nr_n^2\tan(\pi/n),
\qquad
r_n=\frac1{\sqrt{2n\tan(\pi/n)}}.
\]
The quotient map is injective and a local isometry on the polygon's
interior, so the open inscribed disk remains an embedded Euclidean disk.
In fact,
\[
R(q_n^{\mathrm{poly}})=r_n.
\]
To prove the reverse inequality, let $O$ be the center of $P_n$ and $m$
the midpoint of a side with endpoints $v,w$.  The distances from $m$ to
$O,v,w$ are $r_n,r_n\tan(\pi/n),r_n\tan(\pi/n)$, all at most $r_n$
since $\tan(\pi/n)\le1$ for $n\ge4$.  By convexity, the triangle $Ovw$ lies in the closed
Euclidean disk of radius $r_n$ centered at $m$.  These triangles cover
$P_n$, so every point of the quotient can be joined to a pole by a path
of length at most $r_n$.  An embedded flat disk has radius at most the
distance from its center to the singularities: a path from its center
shorter than the radius lifts inside the disk and cannot reach a singularity.
This proves the upper bound, including for disks centered on a folded edge.
\end{example}

Area bounds the radius of any embedded disk from above.  At the other
extreme, the long thin cylinders of \exaref{Ex:Folded-Cylinder} have
arbitrarily small embedded radius.

\begin{proposition}[Extremal embedded radius]
\label{Prop:Extremal-Embedded-Radius}
For every integer $n\ge4$, at area $1/2$,
\[
\inf_{q\in\cQ_n}R(q)=0,
\qquad
\frac1{\sqrt{2n\tan(\pi/n)}}
\le\sup_{q\in\cQ_n}R(q)
\le\frac1{\sqrt{2\pi}}.
\]
The infimum is not attained.  As $n\to\infty$ through all integers,
the supremum tends to $1/\sqrt{2\pi}$, and the folded regular polygons
are asymptotically optimal: their embedded radii differ from the
supremum by $O(n^{-2})$.
\end{proposition}

\begin{proof}
An embedded disk of radius $r$ has area $\pi r^2\le1/2$.
This proves the upper bound; \exaref{Ex:Folded-Polygon} gives the lower
bound for the supremum.  Moreover,
\[
r_n=\frac1{\sqrt{2\pi}}
\left(1-\frac{\pi^2}{6n^2}+O(n^{-4})\right),
\]
so the same bounds prove the asymptotic claims.

For the infimum, fix $n$ and use the family $q_{a,h}$ from \exaref{Ex:Folded-Cylinder} with
circumference $\ell=2(n-2)a$ and height $h=1/(2\ell)$.
The area is $1/2$.  An embedded disk centered in the open cylinder has
radius at most $\ell/2$: otherwise the endpoints of two opposite
horizontal segments of length $\ell/2$ from its center would have the
same image, contradicting injectivity.
Since the open cylinder is dense in the sphere, any embedded disk of
radius greater than $\ell/2$ contains a slightly smaller disk, still
of radius greater than $\ell/2$, centered in the cylinder.
It follows that $R(q_{a,h})\le\ell/2\to0$ as $\ell\to0$.
Every flat sphere contains a small Euclidean disk about a regular point,
so the infimum is not attained.
\end{proof}

\begin{figure}[htb]
\centering
\includegraphics[scale=0.08]{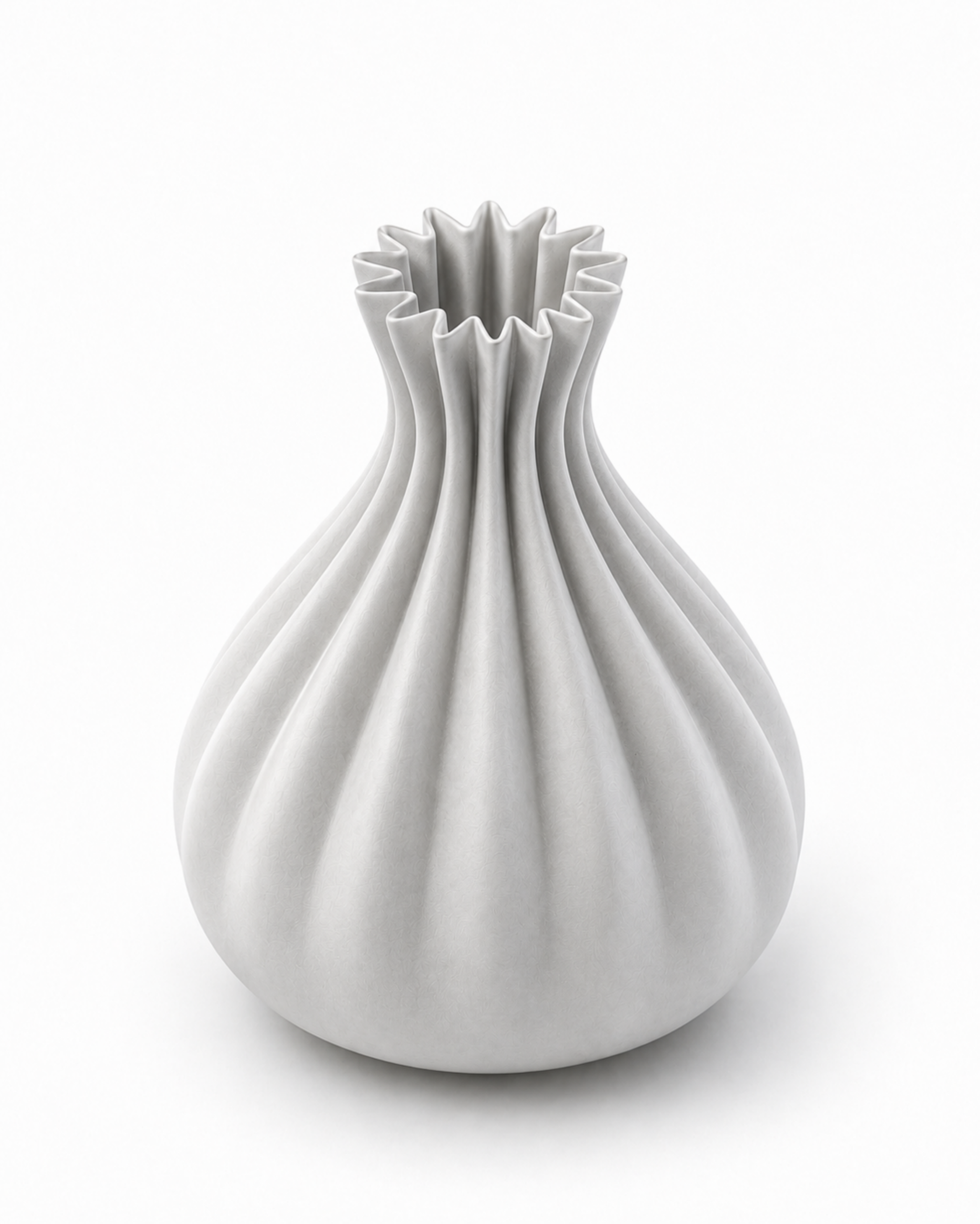}\qquad
\includegraphics[scale=0.08]{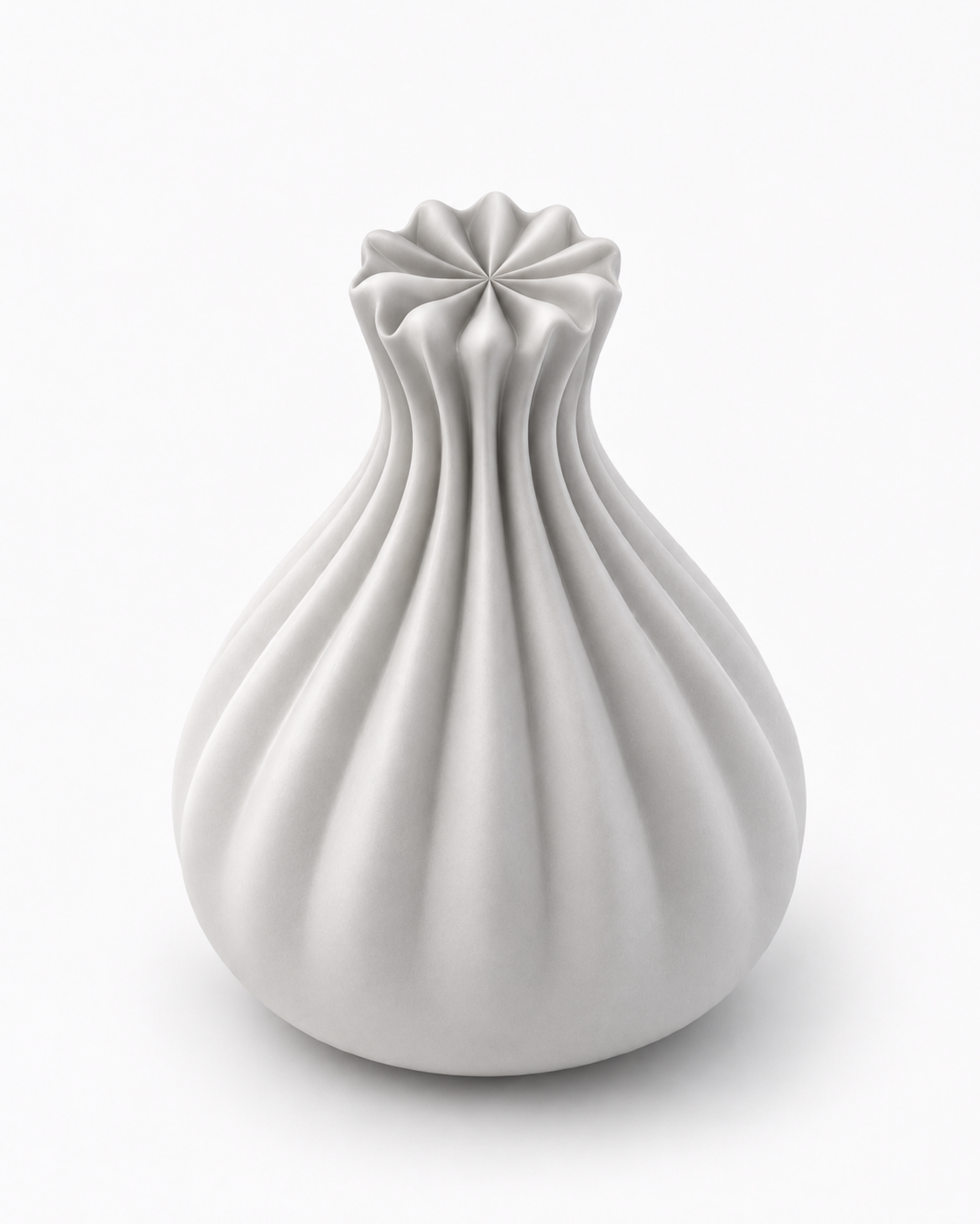}
\caption{Two stages of folding the sides of a regular polygon at their midpoints. Left, the fold is partial. Right, all vertices meet at the unique zero of the resulting flat sphere. Both views are schematic.}
\label{fig:dumpling}
\end{figure}

In contrast with these polygons,
the embedded radius of a random sphere tends to zero in expectation
by \corref{Cor:Expected-Embedded-Radius}.

\subsection{A large disk and a long ear}
\label{Sec:Large-Disk-Long-Ear}

In this section we construct a sequence of flat spheres with a growing number $n$ of poles.
As $n\to\infty$, the area of an embedded disk approaches that of the entire sphere,
the diameter tends to infinity, and the Cheeger constant tends to zero.

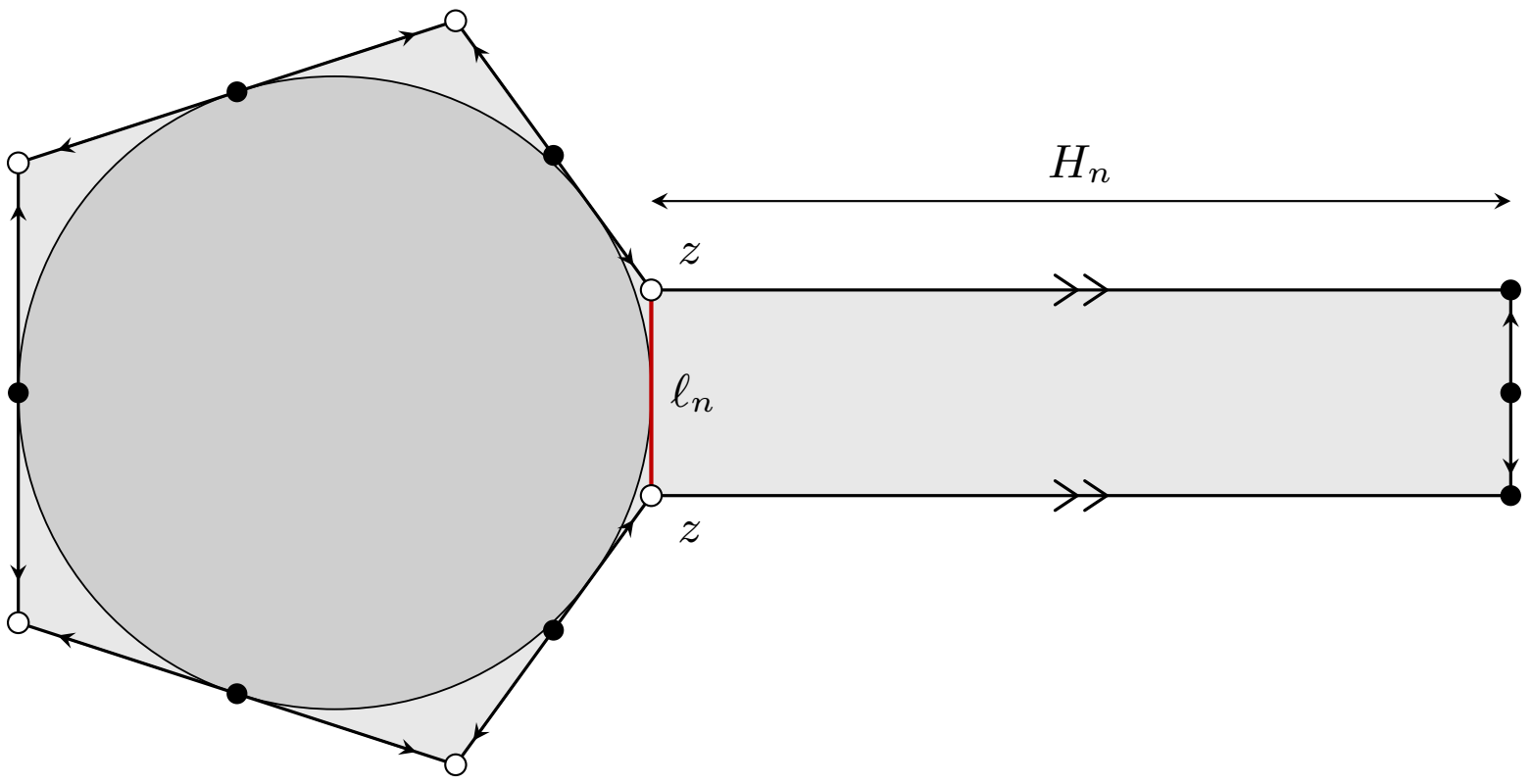
\begin{figure}[htb]
\centering
\begin{tikzpicture}[x=1cm,y=1cm,>=stealth,font=\small,
  zero/.style={circle,draw,fill=white,inner sep=0pt,minimum size=4pt},
  pole/.style={circle,fill=black,inner sep=0pt,minimum size=4pt}]
  \coordinate (O) at (0,0);
  \pgfmathsetmacro{\outerradius}{1.2*2.2}
  \pgfmathsetmacro{\radiusOfTheInscribedCircle}{\outerradius*cos(36)}
  \foreach \j in {0,...,4} {
    \coordinate (v\j) at ({72*\j}:\outerradius);
  }
  \pgfmathsetmacro{\cutfraction}{(1-cos(36))/(1-cos(72))}
  \coordinate (A) at ($(v0)!\cutfraction!(v1)$);
  \coordinate (B) at ($(v0)!\cutfraction!(v4)$);
  \coordinate (C) at ($(A)+(5.8,0)$);
  \coordinate (D) at ($(B)+(5.8,0)$);
  \coordinate (F) at ($(C)!0.5!(D)$);
  \fill[gray!18] (A)--(v1)--(v2)--(v3)--(v4)--(B)--cycle;
  \fill[gray!18] (A)--(C)--(D)--(B)--cycle;
  \filldraw[fill=gray!38,draw=black,line width=0.35pt] (O) circle (\radiusOfTheInscribedCircle);
  \foreach \u/\v in {A/v1,v1/v2,v2/v3,v3/v4,v4/B} {
    \coordinate (M) at ($(\u)!0.5!(\v)$);
    \draw[line width=0.6pt] (\u)--(\v);
    \draw[<-] ($(\u)!0.18!(M)$)--($(\u)!0.67!(M)$);
    \draw[<-] ($(\v)!0.18!(M)$)--($(\v)!0.67!(M)$);
    \node[pole] at (M) {};
  }
  \draw[line width=0.6pt] (A)--(C)--(D)--(B);
  \foreach \u/\v in {A/C,B/D} {
    \coordinate (M) at ($(\u)!0.5!(\v)$);
    \foreach \dx in {-1mm,1mm} {
      \draw[semithick,line cap=round,line join=round]
        ([xshift=\dx]M) ++(-0.75mm,1mm) -- ++(1.5mm,-1mm) -- ++(-1.5mm,-1mm);
    }
  }
  \foreach \v in {C,D} {
    \draw[<-] ($(\v)!0.2!(F)$)--($(\v)!0.7!(F)$);
    \node[pole] at (\v) {};
  }
  \node[pole] at (F) {};
  \draw[red!75!black,thick] (A)--node[right,text=black]{$\ell_n$}(B);
  \foreach \v in {v1,v2,v3,v4} {\node[zero] at (\v) {};}
  \node[zero,label=above right:{$z$}] at (A) {};
  \node[zero,label=below right:{$z$}] at (B) {};
  \draw[<->] ($(A)+(0,0.6)$)--node[above]{$H_n$}($(C)+(0,0.6)$);
\end{tikzpicture}
\caption{The construction in \exaref{Ex:Large-Disk-Long-Ear} for $n=7$.
The inscribed circle is tangent to the red segment at the midpoint of
the segment. Thus truncating the vertex leaves the entire open disk intact.
All the white vertices are identified, giving rise to the unique zero.
Black vertices represent simple poles. The two right-hand corners of the
rectangle represent the same pole. For large $n$, the cylinder becomes
very narrow and carries a very small fraction of the sphere's area.}
\label{Fig:Large-Disk-Long-Ear}
\end{figure}

\begin{example}[A large disk and a long ear]
\label{Ex:Large-Disk-Long-Ear}
There exists a sequence of flat spheres $(X_n,q_n)\in\cQ(n-4,-1^n)$, with $n=5,6,\dots$, such that
\[
\diam(X_n,q_n)\longrightarrow\infty,
\qquad \sys_{\mathrm{pp}}(X_n,q_n)\longrightarrow0,
\qquad \mathfrak h(X_n,q_n)\longrightarrow0,
\]
while
\[
R(q_n)\longrightarrow
\frac{1}{\sqrt{2\pi}}\qquad\text{as }n\to+\infty\,.
\]

\begin{proof}
Put $m=n-2\ge3$ and consider a regular $m$-gon of area $1/2$.
Truncate one vertex with a segment tangent to the inscribed circle so that the segment
cuts off an isosceles triangle. The length $\ell_n$ of the segment and the area $T_n$ of the triangle satisfy
\begin{align*}
  \ell_n =& \sqrt{\frac{\pi}{2}}\cdot\frac{1}{n} +O\left(\frac{1}{n^2}\right) \\
  T_n =& \frac{\pi^2}{8}\frac{1}{n^3}+O\left(\frac{1}{n^4}\right)\,.
\end{align*}

Fold each of the other $m$ sides at its midpoint, as in \exaref{Ex:Folded-Polygon},
leaving the new side unpaired (see \figref{Fig:Large-Disk-Long-Ear}).
The vertices of the truncated polygon are all identified with a single point $z$.
The quotient is a disk with $m$ poles and a boundary of length $\ell_n$.
Attach a cylinder of circumference $\ell_n$ and height $H_n$ to this boundary.
Then fold the cylinder's other boundary in half to form a segment with a pole at each endpoint.
The resulting flat sphere corresponds to a quadratic differential with $n$ poles and a single zero.

Choose $H_n=\frac{1}{\sqrt{\ell_n}}$. The cylinder has area $\sqrt{\ell_n}$,
and the removed triangle has area $T_n=O(n^{-3})$. Thus the total area $A_n$ of the sphere satisfies
\[
A_n=\frac{1}{2}+O\left(\frac{1}{\sqrt{n}}\right)\,.
\]

Rescaling the metric by the factor $s_n=(2A_n)^{-1/2}$ gives a sphere
$(X_n,q_n)\in\cQ(n-4,-1^n)$ of area exactly $\frac{1}{2}$.
By construction, $s_n\to 1$ as $n\to+\infty$.
The inscribed circle bounds an embedded disk of radius $s_n/\sqrt{2m\tan(\pi/m)}$,
which gives the stated limit for $R(q_n)$.
The diameter is at least the rescaled cylinder height, so $\diam(X_n,q_n)\ge s_n H_n\to\infty$.
The folded end of the cylinder is a pole-to-pole saddle connection of length $s_n\ell_n/2$,
which tends to zero.
Finally, the base of the cylinder separates the ear from the rest of the sphere.
For sufficiently large $n$, the area $s_n^2\ell_n H_n$ of the ear is smaller than the area
of its complement. This gives
\[
\mathfrak h(X_n,q_n)\le
\frac{s_n\ell_n}{s_n^2\ell_n H_n}=\frac{1}{s_n H_n}\longrightarrow0.
\]
\end{proof}
\end{example}

\section{Cheeger constants of flat spheres}
\label{Sec:Cheeger:constants:of:flat:spheres}

Putting all or most of the area of a flat sphere on a particularly narrow cylinder, one gets spheres with Cheeger constants arbitrarily close to zero. As usual, the difficult part is to find examples of surfaces with relatively large Cheeger constants, especially taking into account that, by Theorem~\ref{Thm:Intro-Expected-Cheeger}, the expected Cheeger constant tends to zero as $O(\sqrt{\log n/n})$ when $n$ grows. In Section~\ref{Sec:Cheeger-of-planar-domains} we recall
results on the relative Cheeger constants of convex planar domains and
convex polygons. This subsection contains no new results.
We prove in Section~\ref{Sec:Cheeger:constants:min:stratum} that
almost every flat sphere in the minimal stratum can be unfolded to a
(non-strictly) convex polygon. Thus, the results of Section~\ref{Sec:Cheeger-of-planar-domains} lead to upper and lower bounds for the Cheeger constant
of the flat sphere.
For the spheres obtained by folding regular polygons in
Section~\ref{Sec:Extremal-Embedded-Radius},
Corollary~\ref{cor:Cheeger:for:q:n:poly} gives a positive limiting Cheeger
constant. In Section~\ref{Sec:Extremal-Cheeger} we use a corner surgery on
a regular tetrahedron to obtain a lower bound for the supremum in every
genus-zero stratum.
We complete Section~\ref{Sec:Extremal-Cheeger}
with a compilation of known results leading to a reasonable a priori upper bound for the Cheeger constant of a sphere with at most conical singularities.

\subsection{Survey of relative Cheeger constants of planar domains}
\label{Sec:Cheeger-of-planar-domains}
\begingroup
\setlength{\emergencystretch}{4em}

In this section we recall some facts about the relative Cheeger constants of polygons and convex domains in the Euclidean plane.
We give the original sources of these results and
explain in the following subsection how to apply them to flat spheres
in the minimal stratum.
Throughout this section, $\mathfrak h(K)$ denotes the infimum of the \textit{relative perimeter}
(see~\cite[\S18.1.1]{Burago:Zalgaller:Geometric} for a formal definition)
of a cut divided by the smaller of the two areas. Only the interface inside $K$ contributes to the relative perimeter, and a closed interior loop is also an admissible cut.

\begin{NNTheorem}
The Cheeger constant $\mathfrak h(B_r)$ of a Euclidean disk of radius $r$ is attained by cutting the disk along a diameter and therefore equals
\begin{equation}
\label{eq:Cheeger:const:of:disk}
\mathfrak h(B_r)=\frac{4}{\pi r}\,.
\end{equation}
In particular, the Cheeger constant of a disk of area $\frac{1}{2}$ equals
\begin{equation}
\label{eq:Cheeger:const:of:disk:of:area:one:half}
\mathfrak h(B_\frac{1}{\sqrt{2\pi}})=4\sqrt{\frac{2}{\pi}}\,.
\end{equation}
\end{NNTheorem}
Böröczky, Figalli and Ramos~\cite[Remark~4.7.4(i),(iii)]{Boroczky:Figalli:Ramos}
present an analogous result for a Euclidean ball of any dimension.
They use
the reciprocal convention, so their constant for the unit ball in $\mathbb R^d$ is $\omega_d/(2\omega_{d-1})$, where $\omega_k$ is the volume of the unit ball in $\mathbb R^k$. For the particular case $d=2$, they cite Almgren~\cite{Almgren:Constraints} and Bokowski and Sperner, Jr.~\cite{Bokowski:Sperner:Partition}. An earlier treatment of the relative isoperimetric problem in a disk in the Euclidean plane is due to Burago and Maz'ya~\cite{Burago:Mazya:67}.

For completeness, we deduce Formula~\eqref{eq:Cheeger:const:of:disk} from the planar case of the following sharp relative isoperimetric inequality.
\begin{NNTheorem}[{\cite[Theorem~18.1.3, Inequality~(2), p.~131]{Burago:Zalgaller:Geometric}}]
Suppose $E$ is a measurable subset of the planar disk $B_r$ with area $V(E)\le \frac{1}{2}V(B_r)$. Then
\[
V(E)\le\frac{1}{2}\cdot\frac{V(B_r)}{(2r)^2}\cdot (p(E))^2.
\]
\end{NNTheorem}
Here $p(E)=P(E,\mathring{B}_r)$ is the \textit{relative perimeter}. For a piecewise smooth cut, it is the length of the interface inside the disk.
Note that in~\cite[Theorem~18.1.3]{Burago:Zalgaller:Geometric}
the inequality is stated
in dimension $d$, where the denominator is the $(d-1)$-dimensional volume of the ball of radius $r$ raised to the power $d/(d-1)$. For the particular case $d=2$, this ball is the interval $[-r,r]$, giving the denominator $(2r)^2$.

\begin{proof}[Cheeger constant of a disk as a corollary of the isoperimetric inequality]
Let $p=p(E)$ be the length of a rectifiable cut of the disk $B_r$ and let $m=V(E)$ be the area of the smaller piece, with $m>0$. Since $V(B_r)=\pi r^2$, the relative isoperimetric inequality gives
\[
m\le\frac{1}{2}\cdot\frac{\pi r^2}{4r^2}\cdot p^2=\frac{\pi p^2}{8}\,,
\]
with equality for a half-disk. Dividing the resulting bound $p\ge\sqrt{\frac{8m}{\pi}}$ by $m$ and using $m\le\frac{\pi r^2}{2}$ gives
\[
 \frac{p}{m}\ge\sqrt{\frac{8}{\pi m}}
 \ge\sqrt{\frac{8}{\pi(\pi r^2/2)}}=\frac{4}{\pi r}.
\]
A diameter attains equality, so $\mathfrak h(B_r)=\frac{4}{\pi r}$.
\end{proof}

The next theorem shows that the Euclidean disk maximizes the relative Cheeger constant among bounded convex planar domains of the same area.

\begin{NNTheorem}[{\cite[Corollary 1.1]{Esposito:Ferone:Kawohl:Nitsch:Trombetti}}]
If $K$ is a bounded open convex subset of $\RR^2$, we have
\[
\mathfrak{h}(K)\le \mathfrak{h}(B)
\]
where $B$ is the disk of the same area as $K$. Moreover, equality holds if and only if $K$ is a disk.
\end{NNTheorem}
This is the case $\alpha=1$ of the inequality of Esposito et al.~\cite{Esposito:Ferone:Kawohl:Nitsch:Trombetti} for the relative isoperimetric constants $\gamma_\alpha(K)$.

For a regular polygon, the relative Cheeger constant has an explicit formula that depends on the parity of the number of sides.

\begin{NNTheorem}[Cianchi~{\cite{Cianchi:86}}]
The Cheeger constant $\mathfrak{h}(P_n(A))$ of a regular $n$-gon
of area $A$, with $n\ge3$, is given by
\begin{equation}
\label{eq:Cheeger:for:finite:P:n}
\mathfrak h(P_n(A))=
\begin{cases}
\dfrac{4}{\sqrt{A n\tan(\pi/n)}}, & n\ \text{even},\\[8pt]
\dfrac{2\sqrt{\pi}}{n\sqrt A}\cot\!\left(\dfrac{\pi}{2n}\right),
   & n\ \text{odd}.
\end{cases}
\end{equation}
\end{NNTheorem}
Bogosel--Bucur--Fragalà refer in~\cite{Bogosel:Bucur:Fragala} to the \textit{Tesi di laurea}
of Cianchi~\cite{Cianchi:86} for the first appearance
of this formula and thank Cianchi ``for informing them about a misprint in the expression
given in the paper~\cite{Cianchi:89} for odd $n$ and about the corrected formula contained
in~\cite{Cianchi:86}''. Expanding the two formulas as $n\to\infty$ gives
\begin{equation}
\label{eq:Cheeger:const:of:regular:n:gon:of:area:one:half}
\mathfrak{h}(P_n(\tfrac{1}{2}))=
4\sqrt{\frac{2}{\pi}}
\begin{cases}
1-\dfrac{\pi^2}{6n^2}+O(n^{-4}), & n\ \text{even},\\[7pt]
1-\dfrac{\pi^2}{12n^2}+O(n^{-4}), & n\ \text{odd}.
\end{cases}
\end{equation}

\begin{NNTheorem}[{\cite[Proposition~2.1\ and proof of Corollary~1.1]{Esposito:Ferone:Kawohl:Nitsch:Trombetti}}]
If $K$ is a bounded open convex subset of $\RR^2$ of area $A$, we have
\begin{equation}
\label{eq:Cheger:equals:2:minbisector:over:A}
\mathfrak h(K)=\frac{2L(K)}{A},
\end{equation}
where $L(K)$ is the length of the shortest curve that divides $K$ into two parts of equal area.
\end{NNTheorem}
Thus an area-bisecting cut attains the infimum over all cuts.

To see how the identity follows from the cited results, consider the authors' auxiliary constant
\begin{equation}
\label{eq:C:of:K}
C(K)=\inf_{\substack{G\subset K\\0<|G|\le A/2}}
\frac{\operatorname{Per}(G;K)^2}{|G|},
\end{equation}
where $|G|$ denotes area and $\operatorname{Per}(G;K)$ denotes relative perimeter. Proposition~2.1 of Esposito et al.\ gives a minimizer of area $A/2$. Since the denominator is fixed at this area, its relative perimeter equals $L(K)$. Consequently,
\[
C(K)=\frac{L(K)^2}{A/2}=\frac{2L(K)^2}{A}.
\]

Now take any cut. Let \(m>0\) be the smaller of the two areas and \(p\) its relative perimeter. By the definition of \(C(K)\), we have \(p^2/m\ge C(K)\). Since \(m\le A/2\),
\[
\frac{p}{m}
=\sqrt{\frac{p^2}{m}\,\frac1m}
\ \ge\
\sqrt{\frac{2L(K)^2}{A}\,\frac{2}{A}}
=\frac{2L(K)}{A}.
\]
A shortest bisection attains equality. Moreover, if \(m<A/2\), then \(1/m>2/A\), so the inequality is strict. Thus every minimizing Cheeger cut bisects the area, and~\eqref{eq:Cheger:equals:2:minbisector:over:A} follows.

The following restatement describes the minimizers of $C(K)$, including the shortest area-bisecting cuts.

\begin{NNTheorem}[{\cite[Proposition~2.1]{Esposito:Ferone:Kawohl:Nitsch:Trombetti}}]
Let $K\subset\mathbb{R}^2$ be a bounded open convex set of positive
area. Define $C(K)$ as in~\eqref{eq:C:of:K}.
There exists a convex set attaining this infimum whose area
is $|K|/2$.

For every minimizer $E$ of $C(K)$, the following statements hold.
\begin{enumerate}
\renewcommand{\labelenumi}{\textup{(\alph{enumi})}}
\item The interface $\Gamma=\partial E\cap K$ is a line segment
or a circular arc. Neither of the two pieces is a disk.

\item At each endpoint of $\Gamma$, the boundary $\partial K$ has
a tangent line, and $\Gamma$ meets this line orthogonally.
At least one of the sets $E$ and $K\setminus E$ is convex.

\item If $|E|<|K|/2$, then $E$ is a circular sector whose two radial
sides lie on $\partial K$. There is also a minimizing circular sector
of area $|K|/2$ with the same vertex and with both radial sides
on $\partial K$.

\item If $\Gamma$ is a circular arc, its central angle is at most
$\sqrt{3}$ radians.
\end{enumerate}
\end{NNTheorem}
For parts (a)--(c), Esposito et al.\ refer to Cianchi~\cite{Cianchi:89}.

We conclude with a lower bound for the relative Cheeger constant in terms of the diameter. The argument applies in every dimension.

\begin{NNTheorem}[Acosta--Dur\'an {\cite[Theorem~3.2]{Acosta:Duran:Poincare}}]
Let $K\subset\mathbb{R}^d$ be a bounded convex domain of diameter $\diam(K)$.
If $u\in W^{1,1}(K)$ satisfies $\int_K u\,dx=0$, then
\begin{equation}
\label{eq:Acosta:Duran}
  \int_K |u|\,dx
  \le \frac{\diam(K)}{2}\int_K |\nabla u|\,dx .
\end{equation}
The factor $1/2$ is optimal uniformly over bounded convex domains.
\end{NNTheorem}

Here $W^{1,1}(K)$ denotes the Sobolev space of integrable functions
on $K$ whose first weak partial derivatives are also integrable.

\begin{NNcorollary}
Let $K\subset\mathbb R^d$ be a bounded convex domain. With $d$-dimensional volume in the denominator, its relative Cheeger constant satisfies
\begin{equation}
\label{eq:Cheeger:greater:2:over:diameter}
{\mathfrak h}(K)\ge \frac{2}{\diam(K)}\,.
\end{equation}
\end{NNcorollary}
\begin{proof}
Let $G\subset K$ be a set of finite perimeter with $0<|G|<|K|$, and write $a=|G|$ and $b=|K\setminus G|$.
The mean of $\mathbf 1_G$ on $K$ is $c=a/(a+b)$.
The function $u=\mathbf 1_G-c$ has zero mean and belongs to $BV(K)$, the space of functions of bounded variation. Integrating $|u|$ over $G$ and its complement gives
\[
\|u\|_{L^1(K)}=
  \|\mathbf 1_G-c\|_{L^1(K)}
  =a(1-c)+bc
  =a\,\frac{b}{a+b}+b\,\frac{a}{a+b}
  =\frac{2ab}{a+b}.
\]

Write $p=\operatorname{Per}(G;K)$. The distributional gradient $Du=D\mathbf 1_G$ is the inward measure-theoretic unit normal times $(d-1)$-dimensional Hausdorff measure on the reduced boundary of $G$ inside $K$. Its total variation is therefore $|Du|(K)=p$.

By strict approximation~\cite[Theorem~3.9, p.~122]{Ambrosio:Fusco:Pallara:BV},
there are smooth mean-zero functions $v_j\to u$ in $L^1(K)$ with
$\int_K|\nabla v_j|\,dx\to |Du|(K)=p$.
Applying~\eqref{eq:Acosta:Duran} to $v_j$ and passing to the limit gives
\[
  \frac{2ab}{a+b}=\|u\|_{L^1(K)}\le \frac{\diam(K)}{2}\,p.
\]
Since $2\max\{a,b\}\ge a+b$, we obtain
\[
  \min\{a,b\}\le\frac{2ab}{a+b}
  \le\frac{\diam(K)}{2}\,p,
\]
which implies
\[
  \frac{p}{\min\{a,b\}}\ge\frac{2}{\diam(K)}\,.
\]
Taking the infimum over $G$ gives~\eqref{eq:Cheeger:greater:2:over:diameter}.
\end{proof}
\endgroup

\subsection{Cheeger constants of flat spheres in the minimal stratum}
\label{Sec:Cheeger:constants:min:stratum}

In this section we study Cheeger constants of flat spheres in the
minimal strata.

We start by unwrapping almost every flat sphere into a convex polygon. Using the results of the preceding subsection, we obtain
an upper bound for the Cheeger constant of almost every sphere in every minimal stratum.

Next we study the Cheeger constant for the spheres $q_n^{\mathrm{poly}}\in\cQ(n-4,-1^n)$ constructed in Example~\ref{Ex:Folded-Polygon}. These spheres are obtained by folding the sides of a regular $n$-gon at their midpoints. For such spheres we have a more efficient formula for the lower bound on $\mathfrak{h}(q_n^{\mathrm{poly}})$ and we can compute the limiting value of the Cheeger constant as $n\to+\infty$.
By \corref{cor:Cheeger:for:q:n:poly} and
\propref{Prop:Extremal-Cheeger:inf}, for all sufficiently large $n$
the Cheeger constant of $q_n^{\mathrm{poly}}$ is strictly smaller than
the supremum of the Cheeger constant over the stratum $\cQ(n-4,-1^n)$.

In Section~\ref{Sec:Extremal-Cheeger} we show that the infimum is zero
and give lower and upper bounds for the supremum in every genus-zero
stratum at area $1/2$.

The stratum $\cQ(-1^4)$ is special. We give the explicit value
of the Cheeger constant $\mathfrak{h}(\Pi)$ of any pillowcase
and compute its maximum over  $\cQ(-1^4)$ in Appendix~\ref{ss:Cheeger:constant:of:a:torus}.

\begin{proposition}
\label{Prop:any:unwrapps:to:convex}
For any $n\ge 3$, almost every flat sphere $q$ in the minimal stratum $\cQ(n-4,-1^n)$ can be obtained by folding the sides of a strictly convex $n$-gon at the midpoints.
\end{proposition}
\begin{proof}
The statement is true for the sphere $q_n^{\mathrm{poly}}$. Sufficiently small
deformations of a regular polygon produce strictly convex polygons and cover an open
domain in period coordinates in the ambient stratum. Hence the claim is valid for an open domain $\mathcal{O}(q_n^{\mathrm{poly}})$ around $q_n^{\mathrm{poly}}$ in the ambient stratum. The property of being representable by a strictly convex polygon is preserved by the Teichmüller geodesic flow.
The claim now follows from ergodicity
(see~\cite{masur:IE} and~\cite{Veech:Gauss:measures}).
\end{proof}

How can a flat sphere obtained by folding a convex polygon like a
dumpling, as in \figref{fig:dumpling}, look like a sea urchin, as in
\figref{fig:urchins}? There is no contradiction. The convex polygon
may be extremely long and narrow. One can imagine it as a thin strip
winding many times around the sphere and progressively covering its
entire surface without overlaps.

\begin{proposition}
\label{Prop:Cheeger:for:unwrapping}
Suppose that $q\in\cQ(n-4,-1^n)$ of area $\frac{1}{2}$ can be obtained by folding the sides of a convex $n$-gon $P(q)$ at their midpoints. The polygon need not be strictly convex. Let $\ell_1\ge\ell_2$ be the lengths of the two longest sides of $P(q)$.
The (relative) Cheeger constants of $q$ and $P(q)$ satisfy the following relation:
\begin{equation}
\label{eq:Cheeger:q:greater:Cheeger:P}
\mathfrak{h}(P(q))\le \mathfrak{h}(q)\le \mathfrak{h}(P(q))+2(\ell_1+\ell_2)\,.
\end{equation}
\end{proposition}
\begin{proof}
Pull back an admissible set on $q$ to the interior of $P(q)$. The areas
of the set and its complement are preserved. Its relative perimeter can
only decrease, since portions of the boundary on the folded seams do not
contribute in the polygon. Taking the infimum gives the left inequality.

Choose a shortest area-bisecting arc in $P(q)$. By
\eqref{eq:Cheger:equals:2:minbisector:over:A}, its length divided by
$1/4$ equals $\mathfrak h(P(q))$. Its endpoints cannot lie in the interior
of the same side. Indeed, the arc meets the side orthogonally at both endpoints,
and a circular arc doing so would subtend $\pi$, whereas its opening
angle is at most $\sqrt{3}$~\cite[Proposition~2.1]{Esposito:Ferone:Kawohl:Nitsch:Trombetti}.
A straight segment perpendicular to a side cannot return to that side either.
Give the two pieces different colors and carry these colors to the sphere.
Each color still occupies area $1/4$. On a side of length $L$ containing an endpoint
at distance $t$ from one end, the fold pairs $s$ with $L-s$.
The two colors disagree along a seam segment of length $\min(t,L-t)\le L/2$.
All other side interiors have matching colors. An endpoint at a polygon
vertex adds no seam length. The resulting boundary on $q$ therefore has
length at most the length of the arc plus $(\ell_1+\ell_2)/2$. Dividing
by $1/4$ gives the right inequality.
\end{proof}

For each integer $n\ge 4$, let $P_n$ be the regular $n$-gon of area $1/2$. The diameter $\diam(P_n)$ is realized on its longest diagonal. Denote by $A_n$ the area of the smaller of the two parts
into which the longest diagonal divides $P_n$. Recall that the
Cheeger constant $\mathfrak{h}(P_n(\frac{1}{2}))$ is given by
Equation~\eqref{eq:Cheeger:for:finite:P:n} and its asymptotic
expansion is given by Equation~\eqref{eq:Cheeger:const:of:regular:n:gon:of:area:one:half}.

Let $q_n^{\mathrm{poly}}$ be the flat sphere obtained by folding each side of $P_n$ at its midpoint.

\begin{corollary}
\label{cor:Cheeger:for:q:n:poly}
The Cheeger constants of
$q_n^{\mathrm{poly}}$ admit the following bounds:
\[
\mathfrak{h}(P_n(\frac{1}{2}))\le \mathfrak{h}(q_n^{\mathrm{poly}})\le
\frac{\diam(P_n)}{A_n}\,.
\]
The two bounds have the following asymptotics:
\[
4\sqrt{\frac{2}{\pi}}\left(1+O(n^{-2})\right)\le \mathfrak{h}(q_n^{\mathrm{poly}})\le
4\sqrt{\frac{2}{\pi}}\left(1+O(n^{-1})\right)\,.
\]
\end{corollary}
\begin{proof}
The lower bound follows from \eqnref{eq:Cheeger:q:greater:Cheeger:P}.
After folding, a longest diagonal becomes a closed loop.
Cutting along this loop gives the stated upper bound.

It is easy to compute that
\[
A_n=
\begin{cases}
\frac{1}{4}, & n\ \text{even},\\[7pt]
\frac{1}{4}-\frac{1+\sec(\pi/n)}{4n}
=\frac{1}{4}-\frac{1}{2n}+O(n^{-3}), & n\ \text{odd}
\end{cases}
\]
and that
\[
\operatorname{diam}(P_n)=
\begin{cases}
\dfrac{2}{\sqrt{n\sin(2\pi/n)}}, & n\ \text{even},\\[14pt]
\dfrac{2\cos(\pi/(2n))}{\sqrt{n\sin(2\pi/n)}}, & n\ \text{odd}\,,
\end{cases}
\]
which implies
\[
\frac{\operatorname{diam}(P_n)}{A_n}
 =4\sqrt{\frac{2}{\pi}}\,
 \begin{cases}
  1+\dfrac{\pi^2}{3n^2}+O(n^{-4}), & n\ \text{even},\\[7pt]
  1+\dfrac{2}{n}+O(n^{-2}),
      & n\ \text{odd}.
 \end{cases}
\]
This completes the proof of the asymptotic expansion for the upper bound.
\end{proof}

\subsection{Extremal Cheeger constants}
\label{Sec:Extremal-Cheeger}

Recall that the Cheeger constant of a flat surface $(X,q)$ is
\[
   \mathfrak h(q)=\inf_U
     \frac{\operatorname{length}_q(\partial U)}
          {\min\{\Area_q(U),\Area_q(X\setminus U)\}},
\]
where $U$ is open with piecewise smooth boundary and both areas are positive.

\begin{proposition}
\label{Prop:Extremal-Cheeger:inf:0}
For every connected component $\mathcal C$ of every stratum of
meromorphic quadratic differentials with at most simple poles, and
for every connected component $\mathcal C$ of every stratum of Abelian
differentials, one has, at any fixed positive area,
\[
   \inf_{q\in\mathcal C}\mathfrak h(q)=0 .
\]
\end{proposition}
\begin{proof}
Every connected component of every stratum of Abelian differentials or of meromorphic quadratic differentials with at most simple poles contains a flat surface that decomposes into a single horizontal cylinder filled with regular closed geodesics. In fact, such surfaces are dense in each
component. For Abelian differentials, this follows from Kontsevich and
Zorich~\cite[Lemma~18 and Remark~7, pp.~664--665]{kontsevich:CA}, and for
quadratic differentials, from Lanneau~\cite[Theorem~2.11,
pp.~18--19]{Lanneau:CS}. Masur had earlier proved that, on every fixed
compact Riemann surface $X$ of genus at least two, one-cylinder
Jenkins--Strebel differentials are dense in the principal stratum of holomorphic
quadratic differentials on $X$~\cite[Theorem~1, p.~179]{Masur:OneCylinder}.
Note that Lanneau's proof applies to an arbitrary connected component and
therefore also covers the additional nonhyperelliptic components
subsequently identified by Chen and M\"oller~\cite[Theorem~1.2,
p.~310]{Chen:Moeller} in the genus-four strata $\cQ(9,3)$, $\cQ(6,6)$,
$\cQ(6,3,3)$, and $\cQ(3,3,3,3)$.

Apply the Teichm\"uller geodesic flow in the direction that contracts
the horizontal closed geodesics. Their common length $L$ tends to zero
and the total area $A$ stays fixed. Take the middle half of the cylinder,
between one quarter and three quarters of its height. Its two boundary
geodesics have total length $2L$, and both pieces have area $A/2$.
Thus $\mathfrak h(q)\le 4L/A$, which can be made arbitrarily small.
\end{proof}

\begin{proposition}[Extremal Cheeger constants]
\label{Prop:Extremal-Cheeger:inf}
For every genus-zero stratum $\cQ$ of meromorphic quadratic
differentials with at most simple poles, the supremum of the Cheeger
constants of flat spheres of area $\frac12$ satisfies
\begin{equation}
\label{eq:Cheeger:lower:bound:for:sup}
  \sup_{\substack{q\in\cQ\\ \Area(q)=1/2}} {\mathfrak h}(q)
      \ \ge\ 4\sqrt{\frac{2}{\sqrt3}}\approx 4.2982797273 .
\end{equation}
\end{proposition}
\begin{proof}
Applying an arbitrarily small \textit{local} surgery as in
Figure~\ref{fig:sup:pp:systole:general} and rescaling it proportionally
to the total area $\frac{1}{2}$ we can get a flat sphere
$q$ in any stratum $\cQ$ of quadratic differentials in genus zero
arbitrarily close in the Hausdorff distance to the regular tetrahedron
$\Pi_{A_4}$ of area $\frac{1}{2}$. By this construction the Cheeger constant of such a flat sphere $q$ in the stratum $\cQ$
can be made arbitrarily close to the Cheeger constant
of the regular tetrahedron. The value
$\mathfrak h(\Pi_{A_4})=4\sqrt{\frac{2}{\sqrt3}}$ will be obtained in
Propositions~\ref{prop:Cheeger:torus} and~\ref{prop:Cheeger:pillowcase}.

\end{proof}

\begin{proposition}[Universal upper bound]
\label{Prop:Extremal-Cheeger:sup}
Consider a sphere of finite area $A>0$ with at most conical singularities.
Denote its Riemannian metric by $g$ and compute lengths and areas in
this metric. Its Cheeger constant satisfies
\begin{equation}
\label{eq:Cheeger:universal:upper:bound}
    \mathfrak h(g)\le C\sqrt{\frac{\pi}{A}},
    \qquad C=\frac{2}{1-b}\approx 3.06970731.
\end{equation}
Here $b=\sqrt{1-\alpha}\approx 0.34847209$, where
\begin{equation}
\label{eq:alpha}
   \alpha=\min_{0<\theta\le\pi}
          \frac{2\theta}{\pi(1-\cos\theta)}
          \approx 0.87856721.
\end{equation}
In particular, for every genus-zero stratum $\cQ$ of meromorphic
quadratic differentials with at most simple poles,
\begin{equation}
\label{eq:Cheeger:upper:bound:for:area:1:2}
   \sup_{\substack{q\in\cQ\\ \Area(q)=1/2}}\mathfrak h(q)
       \ \le\ C\sqrt{2\pi}\ \approx\ 7.69462.
\end{equation}
\end{proposition}
The proof of this Proposition is a compilation of known results cited below. This upper bound is not sharp. See Remark~\ref{rm:Antipodal:cancellation} at the end of the section. Our goal was to present a reasonable upper bound which would be easy to justify by a clear self-contained proof.

We look for a short curve that leaves a definite area on each
side. For smooth Riemannian spheres, Papasoglu~\cite[Proposition~2.3]{Papasoglu:Cheeger}
constructed a short simple closed curve leaving at least a quarter of
the area on either side. Allais~\cite[Proposition~2.4]{Allais:Papasoglu}
improved the length estimate using Pu's systolic inequality.
Here we use a different family of cuts. We identify the given sphere
conformally with the round sphere, place the center of mass at the
origin, and cut by a great circle. A related construction occurs in
the work of Miller, Teng, Thurston and Vavasis on finite-element
meshes~\cite[\S~6]{Miller:Teng:Thurston:Vavasis}. They use a centerpoint
to ensure that both sides contain a prescribed fraction of the vertices,
and then average the cost of the cut over great circles.

Start by identifying $\CP$ with the unit sphere $\SS^2$ in the Euclidean space $\RR^3$. We consider the horizontal plane tangent to the sphere at the north pole (the point with coordinates $(0,0,1)$ in $\RR^3$) as a complex plane endowed with a coordinate $\zeta=x+iy$. The stereographic projection from the south pole (the point with coordinates $(0,0,-1)$ in $\RR^3$) to the horizontal plane tangent to the sphere at the north pole defines the complex structure on the unit sphere. The group $\operatorname{PSL}(2,\CC)$ of Möbius transformations acts as $\zeta\mapsto(a\zeta+b)/(c\zeta+d)$ with $ad-bc\ne 0$. It is generated by rotations of the round sphere and dilations in the stereographic coordinate.

\begin{NNlemma}[Hersch's centering lemma~{\cite[\S~1, Lemma~1.1]{Hersch}}]
Let $\mu$ be a measure of finite positive mass on the unit sphere
$\SS^2\subset\RR^3$ with a density with respect to round area.
There exists a M\"obius transformation of $\SS^2$ for which the
transported measure has its Euclidean center of mass at the origin.
\end{NNlemma}

Hersch credits Szeg\H{o}'s work on eigenvalues of plane membranes
for the idea of the proof~\cite{Szego}. We recall the argument.
\begin{proof}
For $P\in\SS^2$, project stereographically from $-P$ onto the plane
tangent to $\SS^2$ at $P$. Give this plane a complex coordinate
$\zeta$ with origin at $P$. For $0<t\le1$ the dilation
$\zeta\mapsto t\zeta$ induces a M\"obius transformation $H_{P,t}$
fixing $P$ and $-P$. Write $G_{P,t}$ for the center of mass of the
transported measure. At $t=1$ this is the original center of mass $G$,
independently of $P$. At $t=0$ put $G_{P,0}=P$.

The map $(P,t)\mapsto G_{P,t}$ is continuous up to $t=0$. Indeed,
as $(P,t)\to(P_0,0)$, the image of each $x\ne-P_0$ tends to $P_0$.
The exceptional point has zero mass, and each coordinate of an image
point is bounded by $1$. Thus we can pass to the limit under the
integral defining the center of mass.
On the closed unit ball put $F(rP)=G_{P,1-r}$ for $0\le r\le1$.
This is a continuous map with $F(0)=G$ and $F(P)=P$ on the boundary.
If $F$ never vanished, $F/|F|$ would retract the closed ball onto
its boundary, contrary to Brouwer's no-retraction theorem. A zero
of $F$ in the interior gives the required transformation.
\end{proof}

\begin{proof}[Proof of Proposition~\ref{Prop:Extremal-Cheeger:sup}]
Choose an orientation on the given sphere. Away from the finitely many
cone points, the metric $g$ determines a conformal structure.
We understand conical singularities in the sense of
Troyanov~\cite[\S~1.1, (1.3)]{Troyanov:Conical}. Thus, near a cone
point of angle $2\pi(1+\beta)$ there is a coordinate $w$ centered
at the point in which $g=e^{2v(w)}|w|^{2\beta}|dw|^2$, with $\beta>-1$
and $v$ continuous at $0$.
This coordinate extends the conformal structure across the cone point.
The area of $|w|<r$ is $O(r^{2+2\beta})$, so the point itself has
zero area. By genus-zero uniformization the resulting compact Riemann
surface is conformally equivalent to the unit round sphere
$\SS^2\subset\RR^3$. Compose this identification with the M\"obius
transformation given by Hersch's lemma for the area measure of $g$.

Write $ds$ and $d\sigma$ for round arclength and area on $\SS^2$.
In this identification, write $\rho\,ds$ and $\rho^2d\sigma$ for
arclength and area in the metric $g$. Normalize each area measure
to have mass one and put
\[
    d\omega=\frac{d\sigma}{4\pi},\qquad
    d\nu=\frac{\rho^2}{A}\,d\sigma.
\]
The values of $\rho$ at the cone points may be set to zero, since
these points have zero round area. For any measurable set $B$,
$\nu(B)$ is its fraction of the total $g$-area.
Hersch's centering condition reads
\begin{equation}
\label{eq:center}
    \int_{\SS^2} x\,d\nu(x)=0 .
\end{equation}
It says that the signed height above any plane through the origin
has mean zero for the area measure of $g$.

\smallskip
\noindent\textit{Bound for the Cheeger constant.}
Choose a direction $u$ uniformly on the round sphere. Its equator
$C_u=\{x:x\cdot u=0\}$ separates the two hemispheres
$H_u^\pm=\{x:\pm x\cdot u>0\}$. Write $\ell(u)=\int_{C_u}\rho\,ds$
for the length of $C_u$ in the metric $g$ and
$D(u)=\nu(H_u^+)-\nu(H_u^-)$ for the difference of the two area fractions.
The smaller $g$-area is $m(u)=A(1-|D(u)|)/2$. Every equator has zero
$g$-area, since it has zero round area. For each cone point the normals
of equators through it form a single great circle, so almost every
equator avoids all cone points. Its inverse image is then a smooth
simple closed curve with positive area on both sides. By the definition
of the Cheeger constant, $\mathfrak h(g)\,m(u)\le\ell(u)$.
Averaging over directions gives
\[
    \mathfrak h(g)\,\frac A2(1-\EE|D(u)|)\le\EE\ell(u)\,,
\]
where $\EE$ denotes integration in $u$ against $d\omega$. Thus
\begin{equation}
\label{eq:cut}
    \mathfrak h(g)\le\frac{2}{A}\cdot\frac{\EE\ell(u)}{1-\EE|D(u)|}\,.
\end{equation}
We start with an upper bound for $\EE\ell(u)$.

\begin{NNlemma}[The mean length of a cut]
The expected length of a great circle in the metric $g$ satisfies
\begin{equation}
\label{eq:length}
   \EE\ell(u)=2\pi\int_{\SS^2}\rho\,d\omega\le\sqrt{\pi A}\,.
\end{equation}
\end{NNlemma}
\begin{proof}
Having chosen $u$, choose a point uniformly in round arclength on
$C_u$. Its distribution on the sphere is invariant under all rotations,
so it is uniform for round area. The mean of $\rho$ on $C_u$ is
$\ell(u)/(2\pi)$. Averaging first over the circle and then over $u$
gives the equality in~\eqref{eq:length}. Since $\rho$ is nonnegative,
Fubini's theorem justifies this averaging even when $\rho$ is unbounded
near the cone points. By the Cauchy--Schwarz inequality,
\[
  2\pi\int_{\SS^2}\rho\,d\omega
  \le 2\pi\left(\int_{\SS^2}\rho^2\,d\omega\right)^{1/2}
  =2\pi\sqrt{\frac{A}{4\pi}}=\sqrt{\pi A}\,.
\]
\end{proof}

Averaging conformal lengths
over rotations goes back to Pu~\cite[\S~2]{Pu:Systolic}. For the
great-circle calculation see also Miller, Teng, Thurston and
Vavasis~\cite[\S~6, (5)--(6)]{Miller:Teng:Thurston:Vavasis} and
Bangert, Croke, Ivanov and Katz~\cite[Appendix~B.2, proof of
Proposition~B.1]{Bangert:Croke:Ivanov:Katz}, who estimate the mean
square of the length.

We proceed with an upper bound for $\EE|D(u)|$.

\begin{NNlemma}[The areas on the two sides]
Let $\lambda$ be a (non-normalized) measure with
a density on $\SS^2$, of finite total mass $M$, satisfying $\int x\,d\lambda(x)=0$.
Let $D_\lambda(u)=\lambda(H_u^+)-\lambda(H_u^-)$ and put
$b=\sqrt{1-\alpha}$, where the absolute constant $\alpha$ is
given in~\eqref{eq:alpha}. The following bound is valid:
\begin{equation}
\label{eq:area}
    \EE|D_\lambda(u)|\le bM .
\end{equation}
\end{NNlemma}
\begin{proof}
Fix two points $x,y$ at spherical distance
$\theta=\arccos(x\cdot y)$. The fraction of great circles separating
them is $\theta/\pi$. Indeed, the possible normals that give opposite
signs to $x\cdot u$ and $y\cdot u$ form two spherical lunes of angle
$\theta$. Together they occupy the fraction $2\theta/(2\pi)$ of the
round sphere. The cases $y=x$ and $y=-x$ follow directly.

First fix the direction $u$. The function $\varepsilon_u(x)=\sgn(x\cdot u)$
is $+1$ on $H_u^+$ and $-1$ on $H_u^-$. Thus integrating it against
$\lambda$ gives the difference $D_\lambda(u)$ of the two masses.
To square this number, write the same integral twice, using the variable
$x$ for the first copy and $y$ for the second. Then
\begin{align*}
 D_\lambda(u)^2
 &=\left(\int_{\SS^2}\varepsilon_u(x)\,d\lambda(x)\right)
   \left(\int_{\SS^2}\varepsilon_u(y)\,d\lambda(y)\right)\\
 &=\int_{\SS^2}\left(\int_{\SS^2}
       \varepsilon_u(x)\varepsilon_u(y)\,d\lambda(y)\right)d\lambda(x).
\end{align*}
Indeed, in the inner integral $x$ is fixed, so we can take the factor
$\varepsilon_u(x)$ outside the integral in $y$.

Now average over the direction $u$ with respect to the round probability
measure $\omega$. We can first fix the pair $x,y$ and average its sign
product over $u$. Written out, this change of order gives
\begin{align*}
 \EE\big[D_\lambda(u)^2\big]
 &=\int_{\SS^2}\left(\iint_{\SS^2\times\SS^2}
    \varepsilon_u(x)\varepsilon_u(y)\,d\lambda(y)\,d\lambda(x)\right)d\omega(u)\\
 &=\iint_{\SS^2\times\SS^2}\left(\int_{\SS^2}
    \varepsilon_u(x)\varepsilon_u(y)\,d\omega(u)\right)d\lambda(y)\,d\lambda(x).
\end{align*}
Fubini's theorem applies because the absolute value of the integrand
is at most $1$ and the product measure has finite mass $1\cdot M\cdot M$.
For a fixed pair $x,y$, the sign product is $+1$ if the two points
lie on the same side and $-1$ if the equator separates them. Directions
whose equator contains either point have round measure zero.
The lune calculation gives the fraction $\theta/\pi$ of separating
directions. Thus the inner average in the last line is
$(+1)(1-\theta/\pi)+(-1)\theta/\pi=1-2\theta/\pi$. We have proved the identity
\[
  \EE\big[D_\lambda(u)^2\big]
  =\iint_{\SS^2\times\SS^2}
      \left(1-\frac{2\arccos(x\cdot y)}{\pi}\right)d\lambda(y)\,d\lambda(x).
\]

For each $0<\theta\le\pi$, the definition of the minimum gives
$\alpha\le 2\theta/[\pi(1-\cos\theta)]$. Multiply by $1-\cos\theta>0$
and rearrange to obtain
\[
   \alpha(1-\cos\theta)\le\frac{2\theta}{\pi},
   \qquad
   1-\frac{2\theta}{\pi}\le (1-\alpha)+\alpha\cos\theta .
\]
At $\theta=0$ the second inequality is an equality. Substituting this
bound for the inner average, and recalling that $\cos\theta=x\cdot y$,
we obtain
\[
 \EE\big[D_\lambda(u)^2\big]\le
 (1-\alpha)\iint 1\,d\lambda(y)\,d\lambda(x)
 +\alpha\iint x\cdot y\,d\lambda(y)\,d\lambda(x).
\]
The first double integral is $M^2$, since each copy of $\lambda$ has
mass $M$. To compute the second, expand the scalar product in the
three Euclidean coordinates. The two factors in each term then depend
on separate variables, so
\begin{align*}
 \iint x\cdot y\,d\lambda(y)\,d\lambda(x)
 &=\sum_{j=1}^3
      \left(\int_{\SS^2}x_j\,d\lambda(x)\right)
      \left(\int_{\SS^2}y_j\,d\lambda(y)\right)\\
 &=\sum_{j=1}^3\left(\int_{\SS^2}x_j\,d\lambda(x)\right)^2
   =\left|\int_{\SS^2}x\,d\lambda(x)\right|^2 .
\end{align*}
The two factors in each term are equal because $x_j$ and $y_j$ denote
the same coordinate function integrated against the same measure.
The sum of their squares is the squared Euclidean norm of the vector
$\int x\,d\lambda(x)$. This vector is zero by the centering condition.
We conclude that
$\EE[D_\lambda(u)^2]\le(1-\alpha)M^2$.

We need the mean of $|D_\lambda(u)|$. Applying the Cauchy--Schwarz inequality to
$|D_\lambda|$ and the constant function $1$ on the sphere of directions gives
\begin{align*}
  \EE|D_\lambda(u)|
  &=\int_{\SS^2}|D_\lambda(u)|\cdot 1\,d\omega(u)\\
  &\le\left(\int_{\SS^2}D_\lambda(u)^2\,d\omega(u)\right)^{1/2}
       \left(\int_{\SS^2}1^2\,d\omega(u)\right)^{1/2}
   \le M\sqrt{1-\alpha}.
\end{align*}
The second factor is $1$ since $\omega$ has total mass $1$. This proves
\eqref{eq:area}.
\end{proof}

The angle formula is also the geometric form of Sheppard's formula
for Gaussian quadrant probabilities~\cite[\S~27]{Sheppard:Correlation}.
Goemans and Williamson used the random hyperplane cut and the constant
$\alpha$ in their work on the maximum cut of a
graph~\cite[Lemmas~3.2, 3.4 and 3.5]{Goemans:Williamson}. The closest
finite version of~\eqref{eq:area} occurs in Frieze and
Jerrum~\cite[\S~3]{Frieze:Jerrum}. For centered unit vectors they
estimate the expected product of the numbers of points on the two
sides. If those numbers are $a$ and $M-a$, then
$4a(M-a)=M^2-(2a-M)^2$, which gives precisely the same second-moment
estimate. The double-integral identity above is the hemisphere version
of Stolarsky's invariance principle~\cite{Stolarsky:Distances}. For its
statement for measures see Bilyk, Dai and
Matzke~\cite[Theorem~4.1]{Bilyk:Dai:Matzke}.

Taking $\lambda=\nu$ in the above Lemma shows that the smaller piece
has, on average, at least $(1-b)/2\approx 32.58\%$ of the total
$g$-area. Together with~\eqref{eq:cut} and~\eqref{eq:length}, this gives
\[
    \mathfrak h(g)\le\frac{2\sqrt{\pi A}}{A(1-b)}
    =\frac{2}{1-b}\sqrt{\frac{\pi}{A}}\,.
\]
On $(0,\pi)$ the derivative of the function minimized in~\eqref{eq:alpha}
has the sign of $\tan(\theta/2)-\theta$. The latter function decreases
from $0$ on $(0,\pi/2)$ and increases to $+\infty$ on $(\pi/2,\pi)$.
Thus the minimum defining $\alpha$ occurs at the unique root of
$\tan(\theta/2)=\theta$ in $(\pi/2,\pi)$, namely
$\theta\approx2.33112237$. This gives $b\approx0.34847209$ and
$C\sqrt{2\pi}\approx7.69462$.
\end{proof}

\begin{remark}[Antipodal cancellation]
\label{rm:Antipodal:cancellation}
With some extra effort one can improve the bound
in~\eqref{eq:Cheeger:universal:upper:bound} by simultaneously reducing
the masses at antipodal points. Indeed, subtracting the smaller of
the two densities at $x$ and $-x$ from both leaves $D(u)$ unchanged,
since the removed measure gives equal mass to opposite hemispheres.
This symmetry also appears in the discussion of hemisphere masses
by Bilyk, Dai and
Matzke~\cite[\S~4]{Bilyk:Dai:Matzke}.

Let $z_0\approx0.53972266$ be the unique positive root of
$z+z^3=2b$. One can then take
$C=2/\big((1-z_0^2)\sqrt{1+z_0^2}\big)$
in~\eqref{eq:Cheeger:universal:upper:bound}. In particular, for $A=1/2$
one obtains
\[
    \mathfrak h(g)\le
    \frac{2\sqrt{2\pi}}{(1-z_0^2)\sqrt{1+z_0^2}}
    \approx 6.22506896.
\]
\end{remark}

\appendix
\section{Flat tori and pillowcases}
\label{App:Mean-Diameter}

We record the torus and pillowcase calculations used for comparison in
\secref{s:extremal:values}, then compute their mean diameters.
Throughout, tori have area one and their pillowcase quotients have area
$1/2$, unless otherwise indicated.

\subsection{Diameter and systole}
\label{ss:diameters:of:tori}

After rotating and rescaling, every flat torus can be written as
$T(x,y)=\RR^2/\bigl(\ZZ(1,0)+\ZZ(x,y)\bigr)$, where $(x,y)$ belongs
to the standard fundamental domain $\Omega$:
\begin{equation}
\label{eq:modular:surface}
\begin{cases}
-\frac{1}{2}\le x\le\frac{1}{2}\,,\\
y>0\,,\\
x^2+y^2\ge 1\,.
\end{cases}
\end{equation}
Here $(1,0)$ is a shortest nonzero lattice vector, and $(x,y)$ is a
shortest lattice vector independent of it.  The torus $T(x,y)$ has area
$y$; write $T_{\mathrm{area}=1}(x,y)$ for its rescaling to area one.

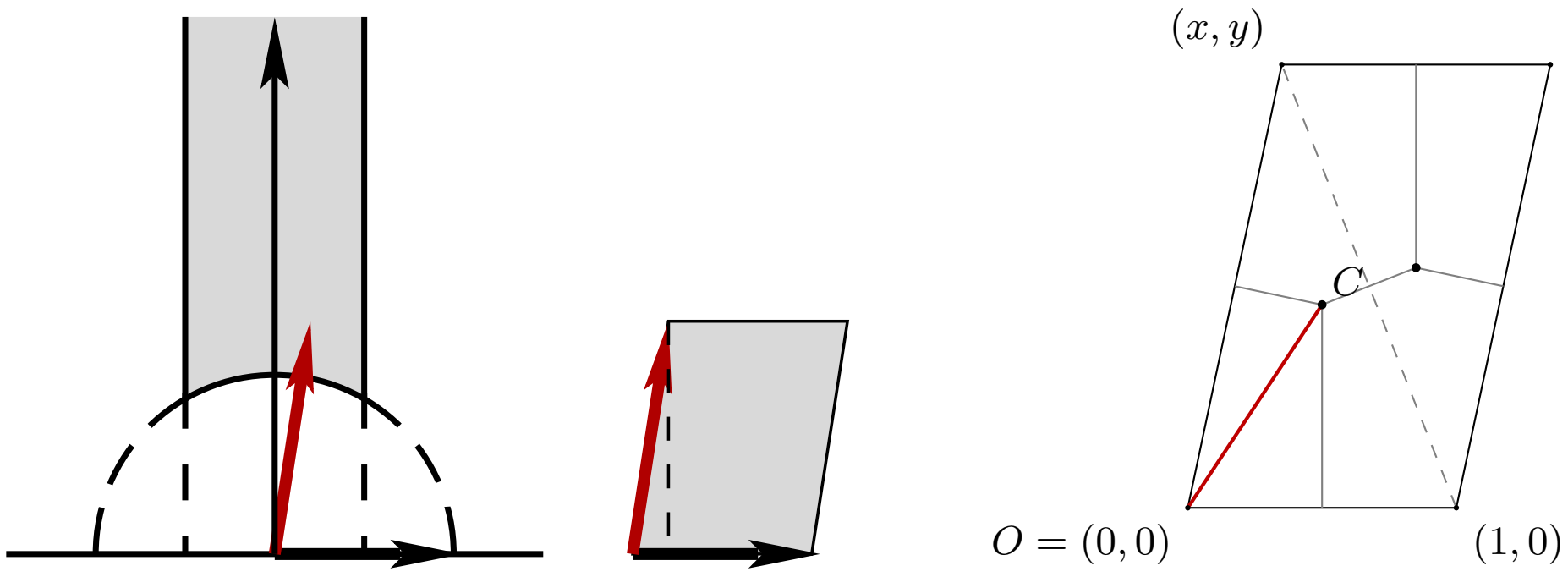
\begin{figure}[htb]
\centering
\includegraphics[scale=1.4]{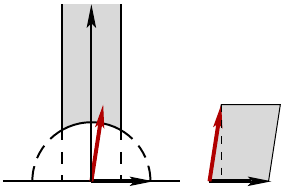}
\hspace{20pt}
\begin{tikzpicture}[x=2.1cm,y=2.1cm,font=\small]
  \coordinate (O) at (0,0);
  \coordinate (A) at (1,0);
  \coordinate (B) at (0.35,1.65);
  \coordinate (E) at (1.35,1.65);
  \coordinate (C) at (0.5,{(0.35^2+1.65^2-0.35)/(2*1.65)});
  \coordinate (Cp) at ($(A)+(B)-(C)$);
  \draw (O)--(A)--(E)--(B)--cycle;
  \draw[dashed,gray] (A)--(B);
  \draw[gray] ($(O)!0.5!(A)$)--(C)--(Cp)--($(B)!0.5!(E)$);
  \draw[gray] ($(O)!0.5!(B)$)--(C);
  \draw[gray] (Cp)--($(A)!0.5!(E)$);
  \draw[red!75!black,thick] (O)--(C);
  \fill (O) circle (0.6pt) (A) circle (0.6pt)
    (B) circle (0.6pt) (E) circle (0.6pt);
  \fill (C) circle (1pt) (Cp) circle (1pt);
  \node[below left] at (O) {$O=(0,0)$};
  \node[below right] at (A) {$(1,0)$};
  \node[above left] at (B) {$(x,y)$};
  \node[above right,inner sep=2pt] at (C) {$C$};
\end{tikzpicture}
\caption{Left: the reduced fundamental domain and a corresponding
fundamental parallelogram.  Right: a Delaunay triangulation of the
parallelogram, with the Voronoi edges in gray.  The circumcenter $C$ is a
farthest point from $O$ on the torus; the highlighted segment $OC$ has
length $\diam(T(x,y))$.}
\label{fig:Voronoi}
\end{figure}

\begin{proposition}
\label{Prop:Torus-Diameter}
Let $T(x,y)$ be a flat torus represented by a point $(x,y)$
of the fundamental domain $\Omega$.
For $x\ge0$, let $O=(0,0)$ be the origin and let $C$
be the circumcenter of the triangle with
vertices at $(0,0), (1,0), (x,y)$. The diameter of the torus $T(x,y)$
is realized on the pair of points $(O,C)$.

After rescaling to area one,
\begin{equation}
\label{eq:diam:T}
\diam(T_{\mathrm{area}=1}(x,y))=
\cfrac{\frac{1}{2}\sqrt{1+\left(y-\frac{|x|(1-|x|)}{y}\right)^2}}{\sqrt{y}}\,.
\end{equation}

For any flat torus $T$, its pillowcase quotient $S=T/\tau$ under
$\tau(v)=-v$ has the same diameter:
\begin{equation}
\label{eq:diam:S:equals:diam:T}
\diam(S)=\diam(T)\,.
  \end{equation}
\end{proposition}
\begin{proof}
Reflection in the vertical axis allows us to assume $x\ge0$.
The diameter of a flat torus is the covering radius of the corresponding
lattice. In the reduced fundamental domain~\eqref{eq:modular:surface}, this
covering radius is realized at the circumcenter $C$ of the Delaunay triangle
with vertices $(0,0)$, $(1,0)$, and $(x,y)$; see \figref{fig:Voronoi}.
The perpendicular bisectors give
\[
C=\left(\frac12,\frac{y^2-x(1-x)}{2y}\right).
\]
Dividing $|OC|$ by $\sqrt y$ and replacing $x$ by $|x|$ proves
\eqnref{eq:diam:T}.
Finally, the quotient map $T\to S=T/\tau$ does not increase distances, so
$\diam(S)\leq \diam(T)$. The origin $O$ is fixed by $\tau$, and the points
$C$ and $-C$ have the same distance from $O$. Hence the images of $O$ and $C$
in the quotient are still at distance $\diam(T)$, proving
\[
\diam(S)=\diam(T). \qedhere
\]
\end{proof}

The diameter of an area-$1/2$ pillowcase, or of an area-one torus, is
unbounded above.  Its minimum is attained by the regular tetrahedral
pillowcase $\Pi_{A_4}$ and the hexagonal torus $T_{\ZZ/3}$,
represented by $\left(\frac12,\frac{\sqrt3}{2}\right)\in\Omega$.
Indeed, an area-one torus has a Delaunay triangle of area $1/2$ for which
the radius of the circumscribed circle is $D=\diam(T)$.  Among triangles
for which the radius of the circumscribed circle is $D$, the
equilateral triangle has the largest area, so
\[
\frac12\le\frac{3\sqrt3}{4}D^2,
\]
with equality for the hexagonal torus.  By
\eqnref{eq:diam:S:equals:diam:T},
\begin{align*}
  \min_{T\in\calH_1(0)}\diam(T)&=\diam(T_{\ZZ/3})=\frac{\sqrt{2}}{3^\frac{3}{4}}\approx 0.620403\,,
\\
  \min_{\substack{\Pi\in\calQ(-1^4)\\\Area(\Pi)=1/2}}\diam(\Pi)&=\diam(\Pi_{A_4})=\frac{\sqrt{2}}{3^\frac{3}{4}}\approx 0.620403\,.
\end{align*}

For this comparison, let $\sys$ denote the length of the shortest regular
closed geodesic, and let
$\sys_{\mathrm{pp}}(q)=\min_{\gamma\in\SC_{\mathrm{pp}}(q)}|\gamma|_q$.
The hexagonal torus also maximizes the shortest lattice-vector length.
An area-one torus and its area-$1/2$ pillowcase quotient have the same
regular systole, while the pole-to-pole systole of the pillowcase is half
that length.  Thus
\begin{align}
\label{eq:max:systole:torus}
  \max_{T\in\calH_1(0)}\sys(T)&=\sys(T_{\ZZ/3})= \frac{\sqrt{2}}{3^\frac{1}{4}}\approx 1.074570,
\\
  \max_{\substack{\Pi\in\calQ(-1^4)\\\Area(\Pi)=1/2}}\sys(\Pi)&=\sys(\Pi_{A_4})=\frac{\sqrt{2}}{3^\frac{1}{4}}\approx 1.074570,
\\
\label{eq:max:pp:systole:for:pillowcases}
  \max_{\substack{\Pi\in\calQ(-1^4)\\\Area(\Pi)=1/2}}\sys_{\mathrm{pp}}(\Pi)&=
  \sys_{\mathrm{pp}}(\Pi_{A_4})
  =\frac{1}{\sqrt{2}\,3^\frac{1}{4}}\approx 0.537285.
\end{align}
\begin{remark*}
The torus maximum follows from \cite[Theorem~3.3]{Boissy:Geninska},
applied with $g=r=1$, that is, to a torus with one regular point marked.
Their relative systole is then the shortest nonzero lattice-vector length,
which equals the regular systole.  For $T=\RR^2/\Lambda$, the quotient
$\Pi=T/\{x\sim-x\}$ has area $1/2$.  A regular closed geodesic on $\Pi$
lifts to one of the same length on $T$, and a shortest torus geodesic can
be translated to avoid the branch points.  Hence $\sys(\Pi)=\sys(T)$.
The poles of $\Pi$ lift to $\tfrac12\Lambda$, so
$\sys_{\mathrm{pp}}(\Pi)=\tfrac12\sys(T)$.  This gives both pillowcase
maxima above without further rescaling.
\end{remark*}

\subsection{Mean diameter}

To average the diameter formula in \propref{Prop:Torus-Diameter}, we
first identify the probability measure on the fundamental domain $\Omega$.

\begin{proposition}
\label{Prop:Torus-Measure}
Normalized Masur--Veech measure on area-one flat tori projects to
normalized hyperbolic area on $\Omega$, with density
\[
\frac3\pi\frac{dx\,dy}{y^2}.
\]
\end{proposition}

\begin{proof}
Write the periods as $A=\zeta u$, $B=\zeta$, where $u=x+iy\in\Omega$
and $\zeta=\rho e^{i\varphi}$, with $\rho>0$.
If $d^2$ denotes Euclidean area measure on $\CC$, the cone measure and
the flat area $r^2$ satisfy
\begin{align}
d\nu&=d^2A\,d^2B=|\zeta|^2d^2\zeta\,dx\,dy,\label{1}\\
d^2\zeta&=\rho\,d\rho\,d\varphi,
\qquad r^2=\rho^2y.\label{dzz}
\end{align}
Changing from $\rho$ to $r$ gives
\begin{equation}
\label{2}
d\nu=\rho^3\,d\rho\,d\varphi\,dx\,dy
=r^3\,dr\,d\varphi\,\frac{dx\,dy}{y^2}.
\end{equation}
Comparing with the radial disintegration $d\nu=r^3\,dr\,d\nu_1$, we obtain
\begin{equation}
\label{3}
d\nu_1=d\varphi\,\frac{dx\,dy}{y^2}.
\end{equation}
The rotation fibers have constant angular length away from the
measure-zero set of tori with extra symmetries.  Integrating over them
therefore gives a constant multiple of hyperbolic area.  Since
$\int_\Omega y^{-2}\,dx\,dy=\pi/3$, normalization gives the stated
probability measure.
\end{proof}

\begin{proposition}
\label{Prop:Mean-Torus-Diameter}
The mean diameter of area-one flat tori with respect to normalized
Masur--Veech measure is
\begin{equation}
\label{eq:average:diameter:tori}
\mathbb{E}(\diam(T))=
\frac{3}{\pi}
\int_{0}^{\frac{1}{2}}\int_{\sqrt{1-x^2}}^{+\infty}
\left(\frac{y^2+\big(y^2-x(1-x)\big)^2}{y^7}\right)^\frac{1}{2} dy\,dx
\approx 1.043472.
\end{equation}
\end{proposition}

\begin{proof}
Integrate \eqnref{eq:diam:T} against the probability measure of
\propref{Prop:Torus-Measure}.  The symmetry $x\mapsto-x$ allows us to
restrict to $0\le x\le1/2$ and multiply by two, canceling the factor
$1/2$ in the diameter formula.  This gives the displayed integral,
whose value is computed numerically.
\end{proof}

\begin{remark}
Uniformly for $|x|\le1/2$, the diameter is asymptotic to $\sqrt y/2$ as
$y\to\infty$.  Against the density $y^{-2}\,dx\,dy$, the first moment is
therefore finite, whereas the second moment is infinite.
\end{remark}

The same mean applies to pillowcases, with the area halved by the quotient.

\begin{corollary}
\label{Cor:Mean-Pillowcase-Diameter}
For an area-$1/2$ pillowcase $(X,q_{-1})\in\calQ(-1^4)$ sampled from
normalized Masur--Veech measure,
\begin{equation}
\label{eq:max:diam}
\mathbb{E}(\diam(X,q_{-1}))=
\mathbb{E}(\diam(T))\approx1.043472.
\end{equation}
\end{corollary}

\begin{proof}
The canonical double cover of an area-$1/2$ pillowcase is an area-one
torus.  The covering correspondence is linear in period coordinates,
with constant Jacobian, and labeling the poles gives a constant generic
multiplicity.  Since the area ratio is fixed, the induced fixed-area
measures also differ by a constant.  These constants disappear after
normalization, so the distribution of the covering torus is normalized
Masur--Veech measure.  Now apply \eqnref{eq:diam:S:equals:diam:T}; no
rescaling of lengths is needed.
\end{proof}

\subsection{Cheeger constant}
\label{ss:Cheeger:constant:of:a:torus}

\begin{NNTheorem}[{Kahn and Wright~\cite[Theorem~5.4]{Kahn:Wright:Nearly:Fuchsian}}]
The Cheeger constant of any flat torus is realized
by cutting the torus along two parallel systoles into two
isometric cylinders and thus has the value
\begin{equation}
\label{eq:Cheeger:torus}
\mathfrak{h}(T)=\frac{4\sys(T)}{\Area(T)}\,.
\end{equation}
\end{NNTheorem}

\begin{proposition}
\label{prop:Cheeger:torus}
In the standard coordinates of the modular domain, the Cheeger constant
of an area-one flat torus is
\[
  \mathfrak h(T_{\mathrm{area}=1}(x,y))=\frac{4}{\sqrt y}.
\]

Among area-one flat tori, the hexagonal torus is, up to isometry, the unique local and global maximizer of the Cheeger constant:
\begin{equation}
\label{eq:max:Cheeger:torus}
\max_{T\in\cH_1(0)}\mathfrak{h}(T)=
\mathfrak{h}(T_{\ZZ/3})=
4\sys(T_{\ZZ/3})= 4\sqrt{\frac{2}{\sqrt3}}\approx4.2982797273\,.
\end{equation}
For area-one tori with normalized Masur--Veech measure $\mu_1$,
the expected Cheeger constant satisfies
\begin{multline*}
\EE(\mathfrak{h}(T))=\int_{\cH_1(0)}\mathfrak{h}(T)\,d\mu_1
=\frac{12}{\pi}\int_{-1/2}^{1/2}\int_{\sqrt{1-x^2}}^\infty y^{-5/2}\,dy\,dx\\
  =\frac{8}{\pi}\int_{-1/2}^{1/2}(1-x^2)^{-3/4}\,dx
    \approx 2.7307179903\,.
\end{multline*}
\end{proposition}
\begin{proof}
\eqnref{eq:Cheeger:torus} gives the formula in the stated coordinates.
The maximum follows from the maximum of the systole in
Appendix~\ref{ss:diameters:of:tori}. Integration against the measure in
\propref{Prop:Torus-Measure} gives the expectation.
For completeness, we recall why the cut in the theorem of Kahn and
Wright is optimal.

It is known that the shapes minimizing the boundary length of a flat torus region of a given area are disks, when the area is at most $\frac{(\sys(T))^2}{\pi}$;  complements of round disks when the area is at least $\Area(T)-\frac{(\sys(T))^2}{\pi}$; and cylinders between a pair of parallel systolic geodesics for the remaining area range, see, for example~\cite[\S7]{Howards:Hutchings:Morgan}, which attributes this result to Howards's undergraduate thesis \cite[Theorem~3.1]{Howards}. Write $A=\Area(T)$ and $s=\sys(T)$. For the smaller area $0<v\le A/2$
the optimal perimeter divided by $v$ is $2\sqrt{\pi/v}$ on the disk
branch and $2s/v$ on the cylinder branch. Both expressions decrease in
$v$ and agree at $v=s^2/\pi$. The minimum is attained at $v=A/2$.
Scaling~\eqref{eq:max:systole:torus} gives $s^2\le 2A/\sqrt3$, and hence
\[
\frac{(\sys(T))^2}{\pi}< \frac{\Area(T)}{2} < \Area(T)-\frac{(\sys(T))^2}{\pi}
\]
which implies that the minimum is realized on a pair of cylinders of equal area separated by a pair of parallel systoles.
\end{proof}

\begin{proposition}
\label{prop:Cheeger:pillowcase}
The Cheeger constant of any pillowcase is realized
by cutting the pillowcase along a shortest regular closed geodesic into two isometric ears (pockets) and has the same value as the Cheeger constant of the torus $T(\Pi)$ obtained as a double cover branched over the four conical singularities
\begin{equation}
\label{eq:Cheeger:pillowcase}
\mathfrak{h}(\Pi)=\mathfrak{h}(T(\Pi))=\frac{2\sys(\Pi)}{\Area(\Pi)}\,.
\end{equation}
\end{proposition}
\begin{proof}
Let $\pi:T(\Pi)\to\Pi$ be the canonical double cover. Consider an
arbitrary admissible open subset $U$ of the pillowcase $\Pi$. Passing
to its complete preimage under $\pi$ doubles both the area of $U$ and
the area of its complement. It also doubles the length of the boundary,
since the four branch points contribute zero length. Taking the
infimum over $U$, we obtain
\[
  \mathfrak h(T(\Pi))\le\mathfrak h(\Pi).
\]

Conversely, consider the cylinder of closed regular geodesics in a
systolic direction on the pillowcase. Its middle waist curve has length
$\sys(\Pi)$ and separates the pillowcase into two isometric ears.
Hence, by \eqnref{eq:Cheeger:torus} and the equality
$\sys(\Pi)=\sys(T(\Pi))$ established in \secref{ss:diameters:of:tori},
\[
  \mathfrak h(\Pi)
  \le\frac{2\sys(\Pi)}{\Area(\Pi)}
  =\mathfrak h(T(\Pi)). \qedhere
\]
\end{proof}

\raggedbottom
\begingroup
\def\fullAuthorKey{Esposito:Ferone:Kawohl:Nitsch:Trombetti}
\let\originalBibitem\bibitem
\renewcommand{\bibitem}[2][]{%
  \def\currentBibKey{#2}%
  \ifx\currentBibKey\fullAuthorKey
    \originalBibitem[EFKNT12]{#2}%
  \else
    \originalBibitem[#1]{#2}%
  \fi}
\newcommand{\etalchar}[1]{$^{#1}$}

\endgroup

\end{document}